\documentclass[11pt,reqno]{amsart}
\usepackage[margin=1.15in]{geometry}
\usepackage{amsmath,amssymb,amsthm,mathrsfs,mathtools}
\usepackage[T1]{fontenc}
\usepackage{enumitem}
\usepackage{array}
\usepackage{booktabs}
\usepackage{xcolor}
\usepackage{tikz}
\usetikzlibrary{cd,calc}

\usepackage[colorlinks=true,linkcolor=blue,citecolor=blue,urlcolor=blue,backref=page]{hyperref}
\renewcommand*{\backrefalt}[4]{%
  \ifcase #1 \or $\uparrow$\,#2\else $\uparrow$\,#2\fi}

\usepackage{orcidlink}
\allowdisplaybreaks
\numberwithin{equation}{section}

\newcommand{\Mob}{\operatorname{M\ddot{o}b}}
\newcommand{\Conf}{\operatorname{Conf}}
\newcommand{\Sim}{\operatorname{Sim}}
\newcommand{\Gr}{\operatorname{Gr}}
\renewcommand{\O}{\operatorname{O}}
\newcommand{\Grass}[2]{\Gr_{#1}(\R^{#2})}
\newcommand{\rank}{\operatorname{rank}}
\newcommand{\spn}{\operatorname{span}}
\newcommand{\Sym}{\operatorname{Sym}}
\newcommand{\Int}{\operatorname{int}}
\newcommand{\Ind}{\operatorname{Ind}}
\newcommand{\tr}{\operatorname{tr}}
\newcommand{\Mcal}{\mathcal{M}}
\newcommand{\Ncal}{\mathcal{N}}
\newcommand{\Pcal}{\mathcal{P}}
\newcommand{\Lcone}{\mathcal{L}^{+}}

\newcommand{\MDM}[2]{\overline{\Mcal}^{\mathrm{DM}}_{#1}(S^{#2})}

\newcommand{\Hh}{\mathcal{H}_\ell}
\newcommand{\Q}{\mathbb{Q}}
\newcommand{\R}{\mathbb{R}}
\newcommand{\C}{\mathbb{C}}
\newcommand{\Z}{\mathbb{Z}}

\newcommand{\RP}{\mathbb{RP}}
\newcommand{\CP}{\mathbb{CP}}
\newcommand{\id}{\mathrm{id}}
\newcommand{\sgn}{\mathrm{sgn}}

\newcommand{\Lie}{\mathrm{Lie}}
\newcommand{\bone}{\mathbf{1}}
\newcommand{\Wh}{\mathrm{Wh}}
\newcommand{\Tcal}{\mathcal{T}}
\newcommand{\trop}{\operatorname{trop}}
\newcommand{\Mq}{\overline{M}}
\newcommand{\Mqt}[2]{\overline{\Mcal}_{#1}(S^{#2})}
\newcommand{\FM}{\operatorname{FM}}
\newcommand{\val}{\operatorname{val}}
\newcommand{\fl}{\operatorname{fl}}
\newcommand{\Tri}{\mathbb{T}}
\newcommand{\Qcal}{\mathcal{Q}}
\newcommand{\Bcal}{\mathfrak{B}}
\newcommand{\Mps}[2]{\overline{\Mcal}^{\,\mathrm{ps}}_{#1}(S^{#2})}
\newcommand{\crit}{\mathrm{crit}}
\newcommand{\PGL}{\operatorname{PGL}}
\newcommand{\longisom}{\xrightarrow{\hspace{3pt}\smash{\raisebox{-0.3ex}{\ensuremath{\scriptstyle\simeq}}}\hspace{3pt}}}

\newcommand{\Fcal}{\mathcal{F}}
\newcommand{\Gcal}{\mathcal{G}}
\newcommand{\GL}{\operatorname{GL}}
\newcommand{\SO}{\operatorname{SO}}
\newcommand{\Th}{\operatorname{Th}}
\newcommand{\im}{\operatorname{im}}
\newcommand{\gr}{\operatorname{gr}}
\newcommand{\ind}{\operatorname{Ind}}

\newcommand{\pr}{\mathrm{pr}}
\newcommand{\ch}{\operatorname{ch}}
\newcommand{\res}{\operatorname{res}}
\newcommand{\pos}{\operatorname{pos}}

\newcommand{\Com}{\operatorname{Com}}
\newcommand{\Dcal}{\mathcal{D}}
\newcommand{\Ecal}{\mathcal{E}}

\theoremstyle{plain}
\newtheorem{theorem}{Theorem}[section]
\newtheorem{proposition}[theorem]{Proposition}
\newtheorem{lemma}[theorem]{Lemma}
\newtheorem{corollary}[theorem]{Corollary}
\newtheorem{problem}[theorem]{Problem}
\theoremstyle{definition}
\newtheorem{definition}[theorem]{Definition}
\newtheorem{remark}[theorem]{Remark}

\newtheorem{example}[theorem]{Example}

\newtheorem{theoremletter}{Theorem}

\newcommand{\CGK}[2]{\mathsf{T}_{#1,#2}}
\newcommand{\Eul}[2]{\mathsf{E}_{#1}^{(#2)}}
\newcommand{\Lift}[2]{\mathsf{F}_{#1}^{(#2)}}
\newcommand{\stir}[2]{\genfrac{[}{]}{0pt}{}{#1}{#2}}
\newcommand{\Hom}{\operatorname{Hom}}
\newcommand{\bK}{\mathbb{K}}
\newcommand{\MG}[1]{M^{\mathrm{GIT}}_{0,#1}}
\newcommand{\MK}[1]{M^{\mathrm{K}}_{0,#1}}
\newcommand{\MKc}[1]{\overline{\Mcal}^{\,\mathrm{K}}_{#1}(S^2)}

\begin{document}

\title[Topology of the moduli spaces $\mathcal{M}_{\ell}(S^n)$ and their compactifications]%
{Topology of the moduli spaces $\mathcal{M}_{\ell}(S^n)$ and their compactifications}

\author[Boris Botvinnik]{Boris Botvinnik}
\address{Department of Mathematics, University of Oregon, Eugene, OR 97403, USA}
\email{botvinn@uoregon.edu}

\author[Alexander~I.~Suciu]{Alexander~I.~Suciu\,\orcidlink{0000-0002-5060-7754}}
\address{Department of Mathematics, Northeastern University, Boston, MA 02115, USA}
\email{a.suciu@northeastern.edu}
\urladdr{\href{https://suciu.sites.northeastern.edu}%
{suciu.sites.northeastern.edu}}

\date{December 31, 2026}

\subjclass[2020]{Primary
55R80; 
Secondary
05A15, 
05E18, 
14H10, 
14M15, 
14T15, 
16T30, 
20C30, 
51B10, 
52A20, 
55P62, 
55T05} 

\keywords{configuration space, M\"obius group, moduli of punctured spheres,
positive semidefinite cone, quartet compactification, Fulton--MacPherson
compactification, space of phylogenetic trees, tropical moduli space, Whitehouse
module, Eulerian representation, complex of disconnected graphs, balanced
configuration, equilateral polygon, Kendall shape space, Schubert cell, Gram class,
Leray spectral sequence, Hopf monoid, species, FI-module, rational formality}

\begin{abstract}
Let $\Mcal_\ell(S^n)$ be the moduli space of $\ell$ labeled distinct points on the
sphere $S^n$ modulo the full M\"obius group; for $n=1,2$ it is closely related to
$M_{0,\ell}$. We study the topology of these spaces and of a symmetric
compactification. For all $n\ge2$ and all $\ell$ we determine the rational
cohomology of the compactification and the compactly supported rational cohomology
of $\Mcal_\ell(S^n)$.

For $n\le\ell-2$ we identify $\Mcal_\ell(S^n)$ with a rank-truncated slice of the
cone of positive semidefinite quadratic forms, with a union of exposed faces
deleted. So the space is contractible for $n\ge\ell-2$, and its topology at infinity
is governed by collisions. The M\"obius invariants of four-point subconfigurations
define a compactification $\Mqt{\ell}{n}$ of Deligne--Mumford type, on which
$S_\ell$ acts. Its boundary is covered by products of smaller compactifications,
with nerve the space of phylogenetic trees.

The cohomology of $\Mqt{\ell}{n}$ is built from that of the spaces of positive
semidefinite forms of trace one and rank at most $n$, which we describe with
products and the orthogonal action. We show that $H^*(\Mqt{\ell}{n};\Q)$ has a basis
indexed by forests of rooted trees decorated by classes pulled back from these
spaces; an implicit generating function gives all Betti numbers. In each degree the
cohomology is a free FI-module, finitely generated exactly when $n$ is odd. For odd
$n$ the decorating classes are the classes that vanish on the boundary, and they
span a square-zero ideal; for even $n$ they generate the ring.

As an $S_\ell$-module, $H^*_c(\Mcal_\ell(S^n);\Q)$ is a sum of cohomology groups of
$M_{0,\ell}(\C)$ if $n$ is even, and of Whitehouse's lifts of the Eulerian
representations if $n$ is odd. We also show that $\Mqt{\ell}{n}$ is rationally
formal in a range of $\ell$, and we determine the ring $H^*(\Mqt{\ell}{3};\Q)$ for
$\ell\le13$.
\end{abstract}

\maketitle

\setcounter{tocdepth}{1}
\tableofcontents

\section{Introduction}
\label{sec:intro}

Fix $\ell\ge4$, and consider $\ell$ labeled, pairwise distinct points on the
round sphere $S^n$. Two configurations are identified whenever they are related
by an element of the full M\"obius group $\Mob(S^n)\cong\mathrm{PO}(n+1,1)$, the
group of conformal transformations of $S^n$, including reflections. We write
\[
\Mcal_\ell(S^n) = \Conf_\ell(S^n)/\Mob(S^n)
\]
for the resulting moduli space. A point of $\Mcal_\ell(S^n)$ records everything
about a configuration that is invariant under conformal transformations, for
instance the absolute cross-ratios of its four-point subconfigurations. Since
$\Mob(S^n)$ acts transitively on $S^n$, and the stabilizer of a point is the
similarity group of $\R^n$, we may also send the last point to infinity by
stereographic projection: $\Mcal_\ell(S^n)$ is then the space of configurations of
$\ell-1$ distinct labeled points in $\R^n$ up to translations, rotations,
reflections, and dilations (Lemma \ref{lem:infty}).

For small $n$ these are classical objects. For $n=1$, the M\"obius
group of the circle is $\PGL_2(\R)$, and $\Mcal_\ell(S^1)$ is the
space $M_{0,\ell}(\R)$ of real points of the moduli space of
$\ell$-pointed rational curves; it is a disjoint union of
$(\ell-1)!/2$ open cells, one for each dihedral order of the
labels. For $n=2$, the orientation-preserving M\"obius maps are the
fractional linear transformations of the Riemann sphere, and
$\Mcal_\ell(S^2)=M_{0,\ell}(\C)/\mathrm{conj}$ is the quotient of the
classical moduli space of $\ell$-punctured Riemann spheres by complex
conjugation (Remark \ref{rem:noduality}); the rational cohomology of
$M_{0,\ell}(\C)$ has been understood since the work of Arnol'd
\cite{Arn}. For $n\ge3$, the M\"obius group preserves no complex
structure, and the topology of $\Mcal_\ell(S^n)$ has remained largely
open, although these spaces arise naturally in several contexts. In
conformal geometry, $\ell$ punctures on $S^n$ determine canonical
scalar-flat, asymptotically flat metrics on their complement, which
for $n=3$ are the Brill--Lindquist initial data for $\ell$ black
holes. These metrics determine a \emph{mass matrix}, whose
entries are the \emph{masses} and \emph{pair masses}, and so a
natural map on $\Mcal_\ell(S^n)$ \cite{BotI,BotII}. This map has a
unique renormalization that extends to the compactification
$\Mqt{\ell}{n}$ of Deligne--Mumford type studied here
(\cite[Thm.~F]{BotII} and Proposition~\ref{prop:cdm}); this is a main
reason for the geometric importance of this compactification.

In shape analysis,
$\Mcal_\ell(S^n)$ is an open subset of Kendall's space of shapes of
$\ell-1$ landmarks in $\R^n$, taken modulo reflections
(\S\ref{subsec:kendall}).  And, as we shall see, the ways in which the
points of a configuration can collide are governed by the space of
phylogenetic trees of Billera, Holmes, and Vogtmann \cite{BHV}, which
also underlies the tropical moduli space $\trop M_{0,\ell}$
\cite{SpSt}.

The main results of this memoir are the computation of $H^*(\Mqt{\ell}{n};\Q)$ for
all $n\ge2$ and all $\ell$, as a representation of $S_{\ell-1}$ (Theorems~\ref{thmG}
and~\ref{thmH}), and, as a consequence, that of $H^*_c(\Mcal_\ell(S^n);\Q)$, as a
representation of $S_\ell$ (Theorem~\ref{thmL}).

Several features make $\Mcal_\ell(S^n)$ harder to study than its complex
counterpart. It is not compact. It is not a manifold in general: configurations
contained in a lower-dimensional round subsphere have nontrivial stabilizers, and
the quotient can be singular along them (Remark \ref{rem:noduality}). Because
$\Mob(S^n)$ contains reflections, $\Mcal_\ell(S^n)$ need not have a rational
fundamental class: for $2\le n\le\ell-3$ it has one if and only if $\ell+n$ is odd
(Proposition \ref{prop:fundclass}). So Poincar\'e duality is not available; nor, for
$n\ge3$, are the methods of complex algebraic geometry. The
purpose of Part~\ref{part:one} is to analyze the topology and equivariant structure of
$\Mcal_\ell(S^n)$ by constructing two concrete geometric models: a \emph{convex
model}, based on the cone of positive semidefinite quadratic forms, which makes the
cohomology computable, and a symmetric compactification of Deligne--Mumford type,
the \emph{quartet compactification}, based on the M\"obius invariants of
four-point subconfigurations, which carries the full symmetry of the labels. For
four points both models can be drawn, and after setting up the basic trichotomy we
begin with this case in \S\ref{subsec:four-points}. The cohomology of the
quartet compactification itself, below the stable range, is the subject of
Part~\ref{part:two}, described from \S\ref{sec:intro-below} on.

\subsection{Three geometric cases}
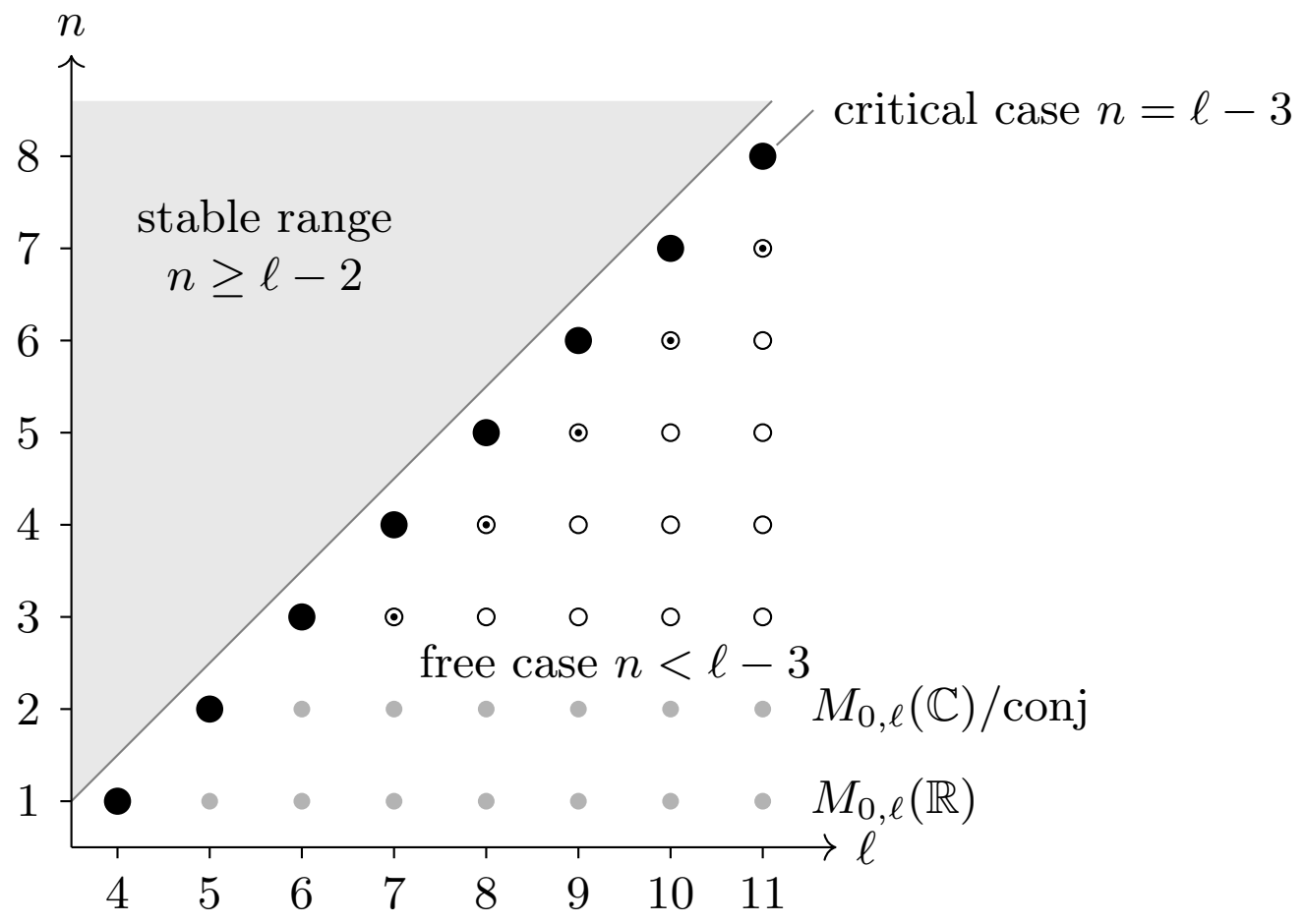
\begin{figure}[ht]
\centering
\begin{tikzpicture}[x=0.62cm,y=0.62cm,font=\footnotesize]
\fill[gray!18] (3.5,1.0) -- (11.1,8.6) -- (3.5,8.6) -- cycle;
\draw[gray] (3.5,1.0) -- (11.1,8.6);
\draw[->] (3.5,0.5) -- (11.8,0.5) node[right] {$\ell$};
\draw[->] (3.5,0.5) -- (3.5,9.1) node[above] {$n$};
\foreach \l in {4,...,11} \draw (\l,0.5) -- (\l,0.38) node[below] {$\l$};
\foreach \n in {1,...,8} \draw (3.5,\n) -- (3.38,\n) node[left] {$\n$};
\foreach \l in {4,...,11}{
  \foreach \n in {1,...,8}{
    \pgfmathtruncatemacro{\c}{\n-\l+3}
    \ifnum\c=0 \fill (\l,\n) circle (2.6pt);
    \else\ifnum\c<0
      \ifnum\n<3 \fill[gray!60] (\l,\n) circle (1.6pt);
      \else\ifnum\c=-1 \draw (\l,\n) circle (1.6pt); \fill (\l,\n) circle (0.7pt);
      \else \draw (\l,\n) circle (1.6pt);
      \fi\fi
    \fi\fi
  }
}
\node[align=center] at (5.6,7.0) {stable range\\ $n\ge\ell-2$};
\draw[gray] (11.15,8.12) -- (11.55,8.5) node[right,black] {critical case $n=\ell-3$};
\node at (9.4,2.5) {free case $n<\ell-3$};
\node[anchor=west] at (11.3,1) {$M_{0,\ell}(\R)$};
\node[anchor=west] at (11.3,2) {$M_{0,\ell}(\C)/\mathrm{conj}$};
\end{tikzpicture}
\caption{The three geometric cases in the $(\ell,n)$-plane. In the shaded stable
range, $\Mcal_\ell(S^n)$ is contractible and does not depend on $n$ (Theorem
\ref{thmA}). On the critical line (black), its compactly supported cohomology, with
the action of $S_\ell$, is given by Theorem \ref{thmB}. In the free case it is given by
Theorem \ref{thmL}, and the Euler characteristics of all strata by Theorem
\ref{thmC}; the first line $n=\ell-4$ (dotted circles) is treated separately in Theorem
\ref{thmE}, and for $n\le2$ (gray) the answer is classical.}
\label{fig:ranges}
\end{figure}

Any configuration of $\ell$ points on $S^n$ lies on a round subsphere of
dimension at most $\ell-2$. Consequently, the topology of $\Mcal_\ell(S^n)$
stabilizes for $n\ge\ell-2$. This naturally divides the problem into three
distinct geometric cases:
\[
\underbrace{n\ge\ell-2}_{\text{stable range}},\qquad
\underbrace{n=\ell-3}_{\text{critical case}},\qquad
\underbrace{n<\ell-3}_{\text{free case}}.
\]
For $n\le\ell-2$ a generic configuration spans $S^n$ and has trivial stabilizer
(Lemma \ref{lem:free}), whereas for $n\ge\ell-1$ every configuration lies on a
proper round subsphere, so that its stabilizer is nontrivial, and
positive-dimensional for $n\ge\ell$; by Lemma \ref{lem:stab}, the space itself,
and in particular its dimension, stops changing at $n=\ell-2$. The
corresponding dimensions are $D_0=\ell(\ell-3)/2$ in the stable range and
$D=D_0-1$ in the critical case. The three cases, and what is known in each, are
displayed in Figure \ref{fig:ranges}.

\subsection{Four points and the convex model}
\label{subsec:four-points}
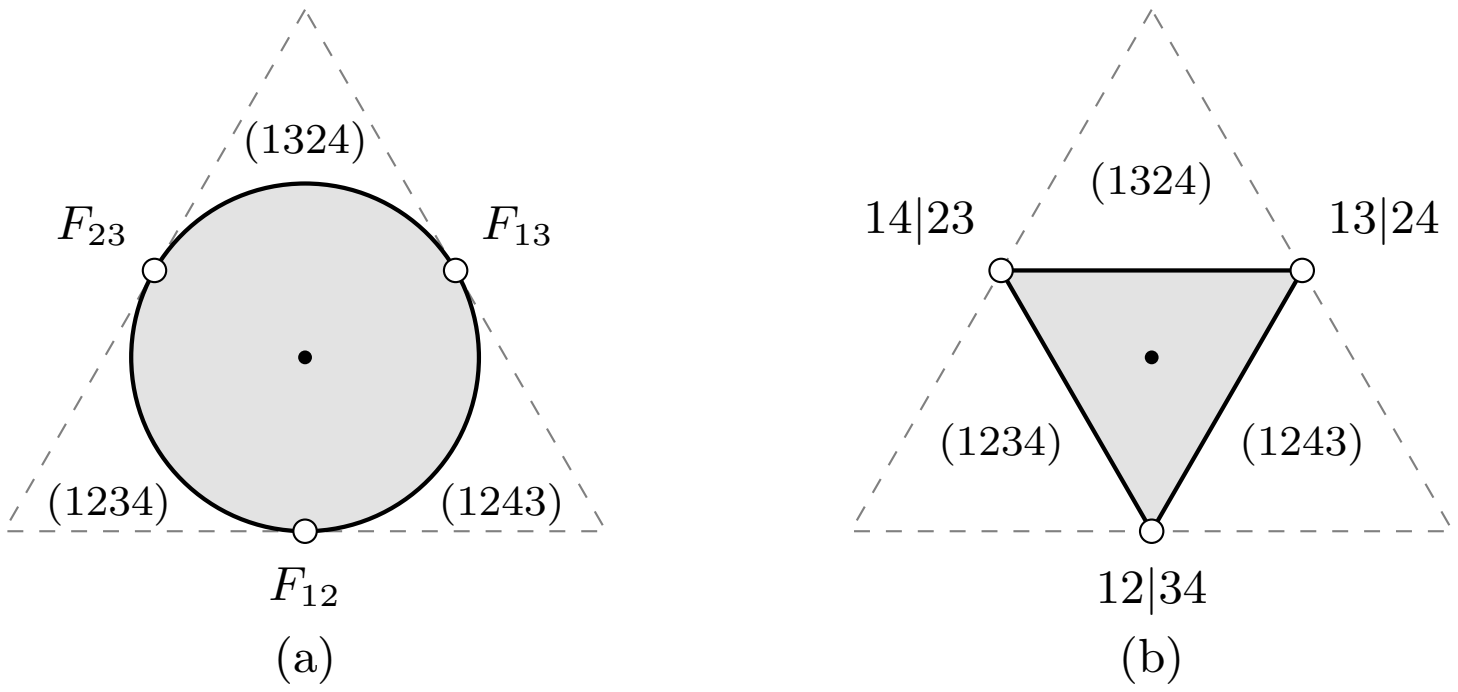
\begin{figure}[ht!]
\centering
\begin{tikzpicture}[font=\footnotesize]
\def\R{2.3}
\begin{scope}
\coordinate (A) at (90:\R); \coordinate (B) at (210:\R); \coordinate (C) at (330:\R);
\draw[dashed,gray] (A)--(B)--(C)--cycle;
\fill[gray!22] (0,0) circle (\R/2);
\draw[thick] (0,0) circle (\R/2);
\fill (0,0) circle (1.3pt);
\foreach \a in {270,30,150} \draw[fill=white] (\a:\R/2) circle (2.2pt);
\node[below=3pt] at (270:\R/2) {$F_{12}$};
\node[above right=1pt] at (30:\R/2) {$F_{13}$};
\node[above left=1pt] at (150:\R/2) {$F_{23}$};
\node[font=\scriptsize] at (0,1.42) {$(1324)$};
\node[font=\scriptsize] at (-1.3,-0.97) {$(1234)$};
\node[font=\scriptsize] at (1.3,-0.97) {$(1243)$};
\node at (0,-\R/2-0.85) {(a)};
\end{scope}
\begin{scope}[xshift=5.6cm]
\coordinate (A) at (90:\R); \coordinate (B) at (210:\R); \coordinate (C) at (330:\R);
\draw[dashed,gray] (A)--(B)--(C)--cycle;
\coordinate (P) at (270:\R/2); \coordinate (Q) at (30:\R/2); \coordinate (S) at (150:\R/2);
\fill[gray!22] (P)--(Q)--(S)--cycle;
\draw[thick] (P)--(Q)--(S)--cycle;
\fill (0,0) circle (1.3pt);
\foreach \p in {P,Q,S} \draw[fill=white] (\p) circle (2.2pt);
\node[below=3pt] at (P) {$12|34$};
\node[above right=1pt] at (Q) {$13|24$};
\node[above left=1pt] at (S) {$14|23$};
\node[font=\scriptsize] at (90:\R/2) {$(1324)$};
\node[font=\scriptsize] at (210:\R/2) {$(1234)$};
\node[font=\scriptsize] at (330:\R/2) {$(1243)$};
\node at (0,-\R/2-0.85) {(b)};
\end{scope}
\end{tikzpicture}
\caption{The case $\ell=4$. (a) The convex model: the disk $\Delta_4$ of
normalized squared side lengths $(d_{12},d_{13},d_{23})$ of triangles $x_1x_2x_3$,
with $x_4=\infty$, inscribed in the simplex $d_{12}+d_{13}+d_{23}=1$ (dashed).
Interior points are nondegenerate triangles, and the boundary circle consists of
collinear configurations. The three points of tangency $F_{ij}=\{d_{ij}=0\}$ form
the collision locus $C_4$, and the three open arcs between them form
$\Mcal_4(S^1)$; they are labeled by dihedral orders. (b) The quartet triangle
$\Tri$, the image of (a) under taking square roots. Its vertices are the splits,
which are attained only in the limit, and its open edges are the three components
of $\Mcal_4(S^1)$; the closed triangle is the quartet compactification
$\Mqt{4}{n}$, $n\ge2$. The center of each picture is the regular tetrahedron.}
\label{fig:four-points}
\end{figure}

For $\ell=4$, the stable range is $n\ge2$, the critical case is $n=1$, and there
is no free case. This case already displays most features of the general theory,
and it can be drawn; see Figure \ref{fig:four-points}.

Given four distinct points $x_1,x_2,x_3,x_4$ of $S^n\subseteq\R^{n+1}$, consider the
products of chordal distances
\[
P_1=|x_1-x_2|\,|x_3-x_4|,\qquad
P_2=|x_1-x_3|\,|x_2-x_4|,\qquad
P_3=|x_1-x_4|\,|x_2-x_3|,
\]
one for each way of splitting the four points into two pairs. A
M\"obius transformation multiplies all three products by a common
factor, so the normalized triple
\[
\kappa=(P_1,P_2,P_3)/(P_1+P_2+P_3)
\]
is a M\"obius invariant. By Ptolemy's inequality, each $P_i$ is at
most the sum of the other two, with equality exactly when the four
points lie on a circle on which the two pairs defining $P_i$ separate
each other. Hence $\kappa$ takes values in the closed triangle
\[
\Tri=\bigl\{t\in\R^3:\ t_1+t_2+t_3=1,\ 0\le t_a\le\tfrac12\bigr\},
\]
and the configurations lying on a circle are those mapped to its
edges. The vertices of $\Tri$ are never attained, but they are limits:
as $x_1$ and $x_2$ come together, or $x_3$ and $x_4$, $\kappa$ tends
to the vertex $(0,\frac12,\frac12)$, which we label by the split
$12|34$. In fact $\kappa$ is a complete invariant, and for every
$n\ge2$ it identifies $\Mcal_4(S^n)$ with the
  triangle $\Tri$ minus its three vertices
(\S\ref{subsec:quartet-coords}), while $\Mcal_4(S^1)$ is the union of
the three open edges. Adding the vertices gives the quartet
compactification $\Mqt{4}{n}$ of Theorem \ref{thmD} below, whose
boundary consists of three points, one for each split. Although
$\Mcal_4(S^2)$ is contractible, $H^1_c(\Mcal_4(S^2);\Q)$ is the
reduced cohomology $\Q^2$ of these three points, and similarly
$H^1_c(\Mcal_4(S^1);\Q)=\Q^3$, one dimension for each open edge.

There is a second, asymmetric way to draw the same space. Send $x_4$ to infinity
by stereographic projection, so that $x_1,x_2,x_3$ become the vertices of a
triangle in $\R^n$, determined up to similarity by its squared side lengths
$d_{ij}$, normalized by $d_{12}+d_{13}+d_{23}=1$. By Heron's formula, the triples
that arise, degenerate triangles included, form the disk inscribed in the simplex
of nonnegative triples with sum $1$ and tangent to its sides at their midpoints,
where some $d_{ij}$ vanishes. Passing from squared side lengths to side lengths
maps the disk homeomorphically onto $\Tri$, and the points of tangency onto the
vertices; indeed, with $x_4=\infty$, $\kappa$ is the normalized triple of side
lengths of the triangle $x_1x_2x_3$.

The disk is the convex body $\Delta_4$ of Theorem \ref{thmA} below,
and the triangle is $\Mqt{4}{n}$; for $\ell\ge5$ the two pictures
generalize in different directions. Sending $x_\ell$ to infinity turns
a configuration into $\ell-1$ distinct points $y_1,\dots,y_{\ell-1}$
of $\R^n$, up to similarity. By classical multidimensional scaling,
the tables of squared distances of $\ell-1$ points in Euclidean space,
collisions allowed, correspond exactly to the positive semidefinite
quadratic forms $t\mapsto|\sum_it_iy_i|^2$ on the space
\[
W=\{t\in\R^{\ell-1}:\sum t_i=0\},
\]
on which $S_{\ell-1}$ acts by permuting coordinates, and the dimension
of the affine span of the points is the rank of the form. Normalizing
the scale cuts this cone down to a compact convex body, and the
collisions $y_i=y_j$ correspond to the exposed faces on which
$d_{ij}(q)=q(e_i-e_j)$ vanishes:

\begin{theoremletter}
\label{thmA}
Let $\ell\ge4$, and let $\Delta_\ell\subseteq\Sym^2W^{\vee}$ be the
compact convex body of positive semidefinite forms
$q$ normalized by the
  condition $\sum_{i<j}d_{ij}(q)=1$. Put
$F_{ij}=\{q\in\Delta_\ell:d_{ij}(q)=0\}$ and
$C_\ell=\bigcup_{i<j}F_{ij}$. Then for every $1\le n\le\ell-2$, there
is a homeomorphism, natural with respect to the $S_{\ell-1}$-action,
\[
\Mcal_\ell(S^n) \cong \{q\in\Delta_\ell:\ \rank q\le n\}\setminus C_\ell,
\]
under which the span of a configuration corresponds to $\rank q$. In particular,
\[
\Mcal_\ell(S^{\ell-2})\cong\Delta_\ell\setminus C_\ell,
\qquad
\Mcal_\ell(S^{\ell-3})\cong\partial\Delta_\ell\setminus C_\ell,
\]
and $\Mcal_\ell(S^n)$ is contractible for every $n\ge\ell-2$.
\end{theoremletter}

The last assertion is now transparent: a convex body with some of its boundary
faces removed is star-shaped about any interior point (Corollary
\ref{cor:contractible}). The body $\Delta_\ell$ depends on the choice of the point
sent to infinity, which breaks the symmetry down to $S_{\ell-1}$. The complete
M\"obius invariant of a configuration is the Gram matrix of its null lifts in
$\R^{1,n+1}$ modulo positive diagonal congruence, and Theorem \ref{thmA} is the
normalization of this congruence that yields convexity (Section
\ref{sec:lightcone}). Fixing the row products instead gives the mass matrix of
\cite{BotI}, which is symmetric: in its logarithmic coordinates the stable-range
space becomes a closed region $R_\ell\subseteq\R^{D_0}$, which is not convex
(Corollary \ref{cor:nonconvex}) but is asymptotic to the tropical moduli space
$\trop M_{0,\ell}$, the cone over the space $\Delta_{0,\ell}$ of phylogenetic trees
(Theorem \ref{thm:tropical}). By theorems of Ardila and Klivans \cite{AK} and of
Feichtner \cite{Fei}, the order complex
that governs $C_\ell$ is a subdivision of $\Delta_{0,\ell}$, so $\Delta_{0,\ell}$ is
the $S_\ell$-symmetric counterpart of the collision locus. Fixing the row sums gives
a normalization that is both symmetric and convex (Section \ref{sec:balanced}).

\subsection{Cohomology in the critical case}
Since $\Mcal_\ell(S^n)$ is contractible in the stable range, its
topology is concentrated at infinity, and the natural invariant is
cohomology with compact supports. If a space $X$ is obtained by
removing a closed subset $C$ from a compact space $K$, then, for
reasonable pairs, $H^*_c(X)\cong H^*(K,C)$; in particular, if $K$ is
rationally acyclic, then $H^k_c(X;\Q)\cong\widetilde
H^{k-1}(C;\Q)$. According to Theorem \ref{thmA}, the
critical space $\Mcal_\ell(S^{\ell-3})$ is the complement of the
collision locus $C_\ell$ in the sphere $\partial\Delta_\ell\cong S^D$,
so its compactly supported cohomology is determined by $C_\ell$
together with the fundamental class of this sphere.

The nerve of the cover of $C_\ell$ by the faces $F_{ij}$ is the complex
$\Ncal_{\ell-1}$ of disconnected graphs on $\ell-1$ vertices, which is homotopy
equivalent to a wedge of $(\ell-2)!$ spheres of dimension $\ell-4$
\cite{Fol,Bjo80}. This gives the following.

\begin{theoremletter}
\label{thmB}
For every $\ell\ge5$, with $D=\binom{\ell-1}2-2$,
\[
H^k_c\bigl(\Mcal_\ell(S^{\ell-3});\Q\bigr)=
\begin{cases}
\Q^{(\ell-2)!}, & k=\ell-3,\\
\Q, & k=D,\\
0,&\text{otherwise.}
\end{cases}
\]
For $\ell=4$, the two degrees coincide and the group is
$\Q^3\cong S^{(2,2)}\oplus S^{(1^4)}$ as an $S_4$-module. For $\ell\ge5$, there are
isomorphisms of $S_\ell$-modules
\[
H^{\ell-3}_c\bigl(\Mcal_\ell(S^{\ell-3});\Q\bigr)\cong
\widetilde H^{\ell-4}(\Delta_{0,\ell};\Q)\cong\sgn\otimes\Wh_\ell ,
\]
where $\Delta_{0,\ell}$ is the space of phylogenetic trees and $\Wh_\ell$ is the
Whitehouse module (Theorem \ref{thm:wh-all}). The restriction of this module to
$S_{\ell-1}$ is $\Lie_{\ell-1}\otimes\sgn$, and for $\ell=5,6,7$ it is
\[
S^{(3,1,1)},\quad
S^{(4,1,1)}\oplus S^{(3,3)}\oplus S^{(2,2,1,1)},\quad
S^{(5,2)}\oplus S^{(4,2,1)}\oplus S^{(3,2,2)}\oplus S^{(3,2,1,1)}\oplus
S^{(3,1,1,1,1)}
\]
respectively (Corollary \ref{cor:small} and Theorem
\ref{thm:whitehouse}).
\end{theoremletter}

Here, and throughout, $S^\lambda$ denotes the irreducible rational representation
(Specht module) of the symmetric group $S_k$ indexed by a partition $\lambda$ of
$k$; thus $S^{(k)}$ is the trivial representation and $S^{(1^k)}=\sgn$ is the sign
representation. The module $\Lie_k$ is the representation of $S_k$ on the
multilinear part of the free Lie algebra on $k$ generators, of dimension
$(k-1)!$. The Whitehouse module $\Wh_\ell$ is an $S_\ell$-module of
dimension $(\ell-2)!$ whose restriction to $S_{\ell-1}$ is $\Lie_{\ell-1}$; it
arose in work of Robinson and Whitehouse on a space of trees \cite{RW}, and we
recall it in \S\ref{subsec:whitehouse}. The module $\sgn\otimes\Wh_\ell$ is also
the top cohomology $H^{\ell-3}(M_{0,\ell}(\C);\Q)$ of the complex moduli space
(Remark \ref{rem:M0l}). Geometrically, the $(\ell-2)!$
middle-dimensional classes of Theorem \ref{thmB} come from the $(\ell-1)!/2$ cells
of $\Mcal_\ell(S^1)$, one for each dihedral order of the labels (Corollary
\ref{cor:circular}).

The restriction $\Lie_{\ell-1}\otimes\sgn$ of $H^{\ell-3}_c$ to $S_{\ell-1}$, which
the convex model provides, does not determine the $S_\ell$-module: there are two
$S_6$-modules with this restriction, and nine $S_8$-modules. The Lefschetz
fixed-point theorem reduces the $S_\ell$-module to finitely many Euler
characteristics of fixed loci of permutations (Theorem \ref{thm:character}). To
determine it for every $\ell$, we use a model with the full symmetry, the
\emph{quartet compactification} $\Mqt{\ell}{n}$ of Theorem \ref{thmD} below. In the
stable range it is
contractible, and its boundary has a natural cover, indexed by the splits of
$[\ell]$, whose nerve is $\Delta_{0,\ell}$. Together with the convex model, this
identifies $H^{\ell-3}_c$ with the top cohomology of $\Delta_{0,\ell}$ as an
$S_\ell$-module, which is $\sgn\otimes\Wh_\ell$ by a theorem of Robinson and
Whitehouse \cite[Thm.~3.1]{RW}; no Poincar\'e duality is used. A second model with
the full symmetry, which is moreover convex, is the balanced body of Section
\ref{sec:balanced}. Its collision locus is governed by the poset of partitions of
$[\ell]$ with blocks of size at most $\ell/2$, whose homology was determined by
Sundaram \cite{Su}; this gives a second proof of the $S_\ell$-structure in Theorem
\ref{thmB}, and the Euler characteristics of the fixed loci of all permutations
(Theorem \ref{thm:fixedloci}).

\subsection{Euler characteristics in the free case}
In the free case $n<\ell-3$, we begin with Euler characteristics. Each stratum
$T_j$ of constant span $j$ fibers over a real Grassmannian with convex fibers.
Combining this with M\"obius inversion over the partition lattice $\Pi_{\ell-1}$, we
obtain a closed formula:

\begin{theoremletter}
\label{thmC}
For all $\ell\ge3$ and all $n\ge\ell-2$,
\[
\chi_c(\Mcal_\ell(S^n))=(-1)^{\ell-3}(\ell-2)!.
\]
Furthermore, for each $1\le j\le\ell-2$, the span-$j$ stratum $T_j$ satisfies
\[
\chi_c(T_j)=(-1)^{\binom{j+1}2-1}\sum_{c=1}^{\ell-1}s(\ell-1,c)\,
\chi\bigl(\Grass{j}{c-1}\bigr),
\]
where $s(\cdot,\cdot)$ denotes the signed Stirling numbers of the first kind.
Moreover, $\chi_c(\Mcal_\ell(S^n))=\sum_{j\le n}\chi_c(T_j)$ for every $n$.
\end{theoremletter}

\subsection{A symmetric compactification}
The convex model singles out one puncture. To recover the full symmetry, we use
the triangle of Figure \ref{fig:four-points}(b) in place of the disk: every
four-element subset of the labels gives a quartet invariant with values in $\Tri$,
and we compactify $\Mcal_\ell(S^n)$ by taking the closure of its image under all of
them.

\begin{figure}[ht]
\centering
\begin{tikzpicture}[scale=0.94,font=\footnotesize]
\begin{scope}
\draw[fill=gray!8] (0,0) circle (1.3);
\draw[gray] (-1.3,0) arc (180:360:1.3 and 0.32);
\draw[gray,dashed] (1.3,0) arc (0:180:1.3 and 0.32);
\fill (-0.55,-0.55) circle (1.4pt) node[below] {$4$};
\fill (0.35,-0.75) circle (1.4pt) node[below] {$5$};
\fill (-0.6,0.55) circle (1.4pt) node[left] {$6$};
\coordinate (cl) at (0.55,0.6);
\fill ($(cl)+(-0.06,0.03)$) circle (0.9pt);
\fill ($(cl)+(0.07,0.04)$) circle (0.9pt);
\fill ($(cl)+(0.0,-0.07)$) circle (0.9pt);
\draw (cl) circle (0.2);
\draw[gray] ($(cl)+(45:0.2)$) -- (1.55,1.45);
\draw[fill=white] (1.95,1.75) circle (0.55);
\fill (1.72,1.88) circle (1.4pt) node[above] {$1$};
\fill (2.2,1.86) circle (1.4pt) node[above] {$2$};
\fill (1.98,1.47) circle (1.4pt) node[right] {$3$};
\end{scope}
\draw[->] (2.8,0) -- node[above] {limit} (3.7,0);
\begin{scope}[xshift=5.4cm]
\draw[fill=gray!8] (0,0) circle (1.3);
\draw[gray] (-1.3,0) arc (180:360:1.3 and 0.32);
\draw[gray,dashed] (1.3,0) arc (0:180:1.3 and 0.32);
\fill (-0.55,-0.55) circle (1.4pt) node[below] {$4$};
\fill (0.35,-0.75) circle (1.4pt) node[below] {$5$};
\fill (-0.6,0.55) circle (1.4pt) node[left] {$6$};
\coordinate (p) at (45:1.3);
\coordinate (c) at (45:1.95);
\draw[fill=gray!8] (c) circle (0.65);
\draw[gray] ($(c)+(-0.65,0)$) arc (180:360:0.65 and 0.16);
\draw[gray,dashed] ($(c)+(0.65,0)$) arc (0:180:0.65 and 0.16);
\fill ($(c)+(-0.22,0.2)$) circle (1.4pt) node[above] {$1$};
\fill ($(c)+(0.28,0.22)$) circle (1.4pt) node[above] {$2$};
\fill ($(c)+(0.12,-0.35)$) circle (1.4pt) node[right] {$3$};
\draw[fill=white] (p) circle (1.8pt);
\end{scope}
\begin{scope}[xshift=9.6cm]
\coordinate (v) at (0,0); \coordinate (w) at (1.2,0);
\draw[very thick] (v) -- (w);
\foreach \a/\l in {145/6,180/4,215/5} \draw (v) -- ++(\a:0.8) node[shift={(\a:0.17)}] {$\l$};
\foreach \a/\l in {35/1,0/2,-35/3} \draw (w) -- ++(\a:0.8) node[shift={(\a:0.17)}] {$\l$};
\fill (v) circle (1.8pt); \fill (w) circle (1.8pt);
\node[below=3pt] at (v) {$v$};
\node[below=3pt] at (w) {$w$};
\end{scope}
\end{tikzpicture}
\caption{Bubbling for $\ell=6$. Left: a configuration in which $x_1,x_2,x_3$ are
close together, with a magnified view of the cluster. Center: the limit as the
cluster shrinks at a single rate, a tree of two spheres joined at a node (open
circle). The bubble carries $x_1,x_2,x_3$ and the node, the main sphere carries
$x_4,x_5,x_6$ and the node, and each is taken up to its own M\"obius group. Right:
the corresponding stable tree, whose internal edge is the split $123|456$. For
instance, $\kappa_{1245}$ is the split vertex $12|45$ of $\Tri$, while
$\kappa_{1234}$ is the quartet invariant of $x_1,x_2,x_3$ and the node on the
bubble. The stable conformal trees of this shape form a copy of
$\Mcal_4(S^n)\times\Mcal_4(S^n)$ in the boundary of $\Mqt{6}{n}$.}
\label{fig:bubble}
\end{figure}
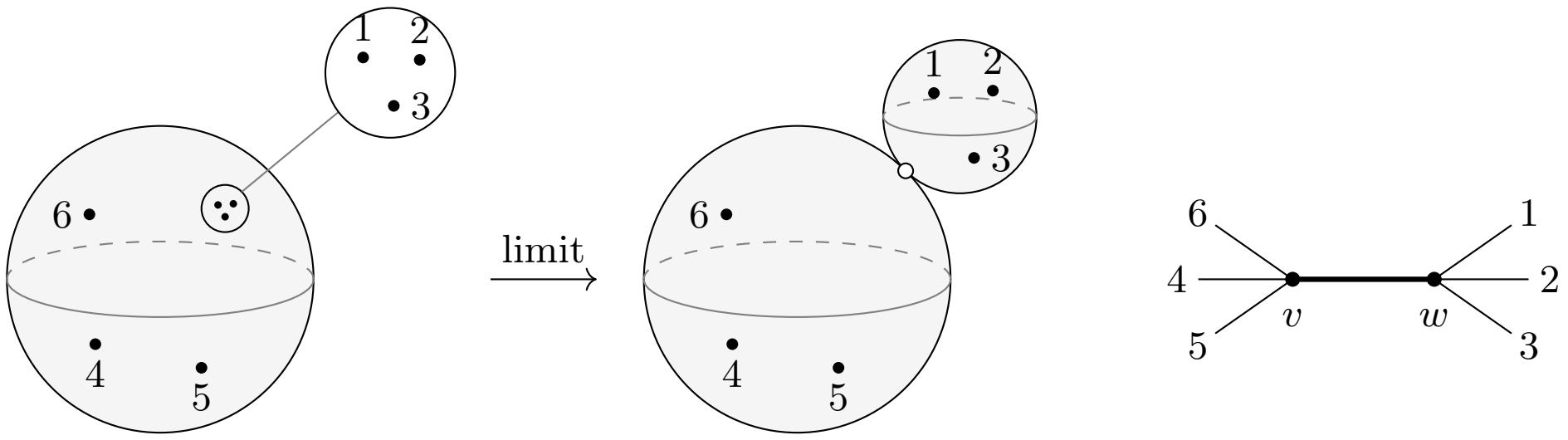

The points added in this way have a transparent geometric meaning. When several
points of a configuration come together, one can magnify the region where they
collide and obtain a configuration of points on a new sphere, a \emph{bubble};
clusters forming at different scales produce a tree of bubbles (Figure
\ref{fig:bubble}). A quartet invariant depends on at most one bubble: if a node of the tree
separates its four points into two pairs, the invariant is the vertex of $\Tri$
labeled by this split, and otherwise it is the quartet invariant of four distinct
special points on one bubble. Since quartet invariants are M\"obius invariant, each
bubble is recorded only up to its own M\"obius group, and the relative positions
and scales of different bubbles are forgotten.

\begin{theoremletter}
\label{thmD}
Let $\ell\ge4$ and $n\ge2$, and let $\Mqt{\ell}{n}$ be the closure of the image of
$\Mcal_\ell(S^n)$ in $\Tri^{\binom{\ell}{4}}$ under the map given by its four-point
invariants.
Then $\Mqt{\ell}{n}$ is a compact semialgebraic set containing $\Mcal_\ell(S^n)$
as a dense open subset, the action of $S_\ell$ extends to it, and its points
correspond bijectively to stable trees of conformal spheres, each component being
taken modulo its own full M\"obius group. Moreover:
\begin{enumerate}[label=\textup{(\arabic*)},leftmargin=*]
\item \label{D1} The boundary is the union of closed subsets $B_s$, one for each split
$s=\{A,A^c\}$ of $[\ell]$, with $B_s\cong\Mqt{|A|+1}{n}\times\Mqt{|A^c|+1}{n}$,
and a family of these subsets has nonempty intersection if and only if the
splits are pairwise compatible. Thus the nerve of this cover is the space
$\Delta_{0,\ell}$ of phylogenetic trees.
\item \label{D2} There is a natural continuous surjection from $\Mqt{\ell}{n}$ onto
$\{q\in\Delta_\ell:\rank q\le n\}$, extending the homeomorphism of Theorem
\ref{thmA}, whose fibers are products of quartet compactifications with fewer
labels.
\item \label{D3} If $n\ge\ell-2$, then $\Mqt{\ell}{n}$ is contractible, its boundary is
homotopy equivalent to $\Delta_{0,\ell}$, and there are isomorphisms of
$\Z[S_\ell]$-modules
$H^k_c(\Mcal_\ell(S^n);\Z)\cong\widetilde H^{k-1}(\Delta_{0,\ell};\Z)$ for all $k$.
\end{enumerate}
\end{theoremletter}

The Fulton--MacPherson compactification dominates the quartet compactification:
it retains the relative frames at the nodes, and forgetting them gives a continuous
surjection $\FM_{\ell-1}(\R^n)/\O(n)\to\Mqt{\ell}{n}$ (Proposition \ref{prop:points}).
In fact $\Mqt{\ell}{n}$ is the quotient by this forgetting, that is, the
Deligne--Mumford form of the bubble-tree compactification of \cite{BotII}
(Proposition \ref{prop:cdm}); in particular, this form is Hausdorff, as asked
in \cite[Question~9.2]{BotII}. The closure in $\Mqt{\ell}{n}$ of the real locus
$\Mcal_\ell(S^1)=M_{0,\ell}(\R)$ is $\Mq_{0,\ell}(\R)$ (Proposition \ref{prop:real}),
the closures of the other strata
of constant span are the quartet compactifications of the lower spheres
(Proposition \ref{prop:spanclosure}), and the polygon space of \cite{BotI} is a
blow-down of $\Mqt{\ell}{n}$ (Proposition \ref{prop:contraction}), homotopy
equivalent to it for $\ell\le2n+3$ (Proposition \ref{prop:polygon-range}). For $n=2$,
$\Mqt{\ell}{2}$ is a quotient of $\Mq_{0,\ell}(\C)/\mathrm{conj}$, a proper one for
$\ell\ge6$, since the components of a limiting tree may be reflected independently
(Remark \ref{rem:quartet-mass}). In this case the polygon space is the quotient by
complex conjugation of the variety $(\mathbb{P}^1)^\ell/\!/\mathrm{SL}_2$ of geometric
invariant theory, and for $\ell\le8$ the rational cohomology of $\Mqt{\ell}{2}$ can
also be obtained from that of Kirwan's partial desingularization of this variety
\cite{Kir}, which was studied for $\ell=8$ by Hulek and Maeda \cite{HM} in connection
with ball quotients (Proposition \ref{prop:kirwan}).

For $\ell=5$ the boundary of $\Mqt{5}{n}$ is a union of ten closed triangles, one for
each pair of labels, glued at their vertices in the pattern of the Petersen graph, which
is the space of trees $\Delta_{0,5}$ (\S\ref{subsec:qt-examples} and Figure
\ref{fig:petersen}). Its six independent cycles account for the group
$H^2_c(\Mcal_5(S^n);\Q)\cong\Q^6$, for every $n\ge2$, on which $S_5$ acts by
$S^{(3,1,1)}\cong\sgn\otimes\Wh_5$.

\subsection{The first line of the free case}
Below the stable range, the compactly supported cohomology of $\Mcal_\ell(S^n)$ can
still be computed from the quartet compactification, through a spectral sequence whose
$E_1$ term consists of the rational cohomology of the boundary strata $B_s$ and their
intersections, which are products of quartet compactifications with fewer labels
(Proposition \ref{prop:treeSS}). In degrees below $\binom{n+2}2-2=\dim\Mcal_{n+3}(S^n)$
only the space of trees contributes, so that
$H^k_c(\Mcal_\ell(S^n);\Q)\cong\widetilde H^{k-1}(\Delta_{0,\ell};\Q)$
for these $k$ and all $\ell$. On the first line of the free case the spectral
sequence has two rows, and we obtain the following.

\begin{theoremletter}
\label{thmE}
Let $n\ge2$, and let $V$ be the standard $(n+3)$-dimensional representation of
$S_{n+4}$. As $S_{n+4}$-modules,
\[
H^k_c\bigl(\Mcal_{n+4}(S^n);\Q\bigr)\cong
\begin{cases}
\sgn\otimes\Wh_{n+4},& k=n+1,\\[2pt]
\bigwedge^{n+1}V,& k=\binom{n+2}2-1,\ n\ \text{odd},\\[2pt]
S^{(n+2,2)},& k=\binom{n+2}2-1,\ n\ \text{even},\\[2pt]
0,&\text{otherwise.}
\end{cases}
\]
\end{theoremletter}

For $n=2$ this recovers $H^3$ and $H^1$ of $M_{0,6}(\C)$. Beyond this line the
spectral sequence needs the cohomology of the spaces $\Mqt{k}{n}$ below the stable
range, which is the subject of Part~\ref{part:two}. The result, for all $\ell$ and all
$n\ge2$, is Theorem~\ref{thmL} below.

\subsection{The quartet compactification below the stable range}
\label{sec:intro-below}
In Part~\ref{part:two} we compute the rational cohomology of $\Mqt{\ell}{n}$ below the
stable range, for every $\ell$ and every $n\ge2$: the groups, as
$S_{\ell-1}$-modules, and much of the ring structure. The spaces $\Mqt{\ell}{3}$ are
contractible for $\ell\le5$, but not rationally acyclic beyond: $\Mqt{6}{3}$ is
homotopy equivalent to $S^8$ (Lemma~\ref{lem:lowdegree}\ref{ld2}).

The dependence on $n$ enters through a single family of spaces. Choose an output
label and send it to infinity. The remaining $m=\ell-1$ points, centered and
normalized, have a Gram form of rank at most $n$ on the $(m-1)$-dimensional space
of vectors in $\R^m$ with coordinate sum zero, and the rooted blow-down
$b\colon \Mqt{\ell}{n}\to K_{n,m-1}$ of Proposition~\ref{prop:blowdown} records this form. Here
\[
K_{n,d}=\{Q\ge0:\ \tr Q=1,\ \rank Q\le n\}
\]
is the space of positive semidefinite forms of trace one and rank at most $n$ on
$\R^d$; it is Kendall's space of unoriented shapes of $d+1$ landmarks in $\R^n$.
The fibers of $b$ are products of quartet compactifications with fewer labels.
Through these spaces the classes that occur depend on the residue of $n$ modulo $4$;
we explain why in \S\ref{subsec:mod4}.

\subsection{Gram bodies}
A \emph{domino} is a pair $D_k=\{2k,2k+1\}$ of consecutive integers, $k\ge1$. For
a finite set $S$ of positive integers we put $D_S=\bigcup_{k\in S}D_k$ and
$\|S\|=\sum_{k\in S}k$.

\begin{theoremletter}
\label{thmF}
Let $n\ge1$ and $d\ge1$.
\begin{enumerate}[label=\textup{(\arabic*)},leftmargin=*]
\item \label{tF1} If $n$ is even, $\widetilde H^*(K_{n,d};\Q)$ has a basis $\{\chi_S\}$
indexed by the sets $S$ of $n/2$ dominoes with $D_S\subseteq\{2,\ldots,d\}$, and
$\deg\chi_S=\tfrac n2-1+4\|S\|$.
\item \label{tF2} If $n$ is odd, $K_{n,d}$ is rationally acyclic for $d$ odd, and for $d$ even
$\widetilde H^*(K_{n,d};\Q)$ has a basis $\{\chi_S\}$ indexed by the sets $S$ of
$(n-1)/2$ dominoes with $D_S\subseteq\{2,\ldots,d-1\}$, with
$\deg\chi_S=d-1+\tfrac{n-1}2+4\|S\|$.
\item \label{tF3} If $n\ge2$, every positive class restricts to zero on $K_{n-1,d}$, and if
$n\ge3$, all products of positive classes vanish.
\item \label{tF4} The group $\O(d)$ acts on $\widetilde H^*(K_{n,d};\Q)$ by the determinant if
$n$ is odd, and trivially if $n$ is even.
\item \label{tF5} Let $\R^{d'}$ be a proper subspace of $\R^d$. If $n$ is odd, the pullback of
positive classes to $K_{n,d'}$ is zero. If $n$ is even, it is surjective, sending
$\chi_S$ to $\chi_S$ when $D_S\subseteq\{2,\ldots,d'\}$ and to zero otherwise.
\end{enumerate}
\end{theoremletter}

In particular $\widetilde H^*(K_{n,d};\Q)\ne0$ if and only if $d\ge n+1$ and, for odd
$n$, $d$ is even, and $K_{n,n+1}$ is a sphere of dimension $\binom{n+2}2-2$. The
groups in \ref{tF1} and \ref{tF2} were computed by Kendall, Barden, Carne, and Le
\cite{KBCL} by means of a cell decomposition; see also
Proposition~\ref{prop:kendall} and Remark~\ref{rem:thom}. We give an independent proof, which identifies an
explicit cycle for each class and gives the products, the group action, and the
restrictions in \ref{tF3}--\ref{tF5}. For $n=2$, $K_{2,d}=\CP^{d-1}/\mathrm{conj}$,
and products do not vanish. Moreover, $K_{n,d}$ is rationally formal when $n\le3$ or
$n\equiv0,1\pmod4$ (Proposition~\ref{prop:open-formal}).

\subsection{The cohomology of the quartet compactification}
Pulling back the classes of Theorem~\ref{thmF} along the blow-down gives the
\emph{Gram classes}. On $a$ inputs there is one Gram class for every \emph{Gram
type} $(a,S)$, that is, for every set $S$ of dominoes as in Theorem~\ref{thmF}
with $d=a-1$, and its degree is
\begin{equation}
\label{eq:gram-degree}
 q(a,S)=\begin{cases}
 a-2+\tfrac{n-1}{2}+4\|S\|,& n\text{ odd},\ a\text{ odd},\ |S|=\tfrac{n-1}2,\
  D_S\subseteq\{2,\ldots,a-2\},\\[2pt]
 \tfrac n2-1+4\|S\|,& n\text{ even},\ |S|=\tfrac n2,\ D_S\subseteq\{2,\ldots,a-1\}.
 \end{cases}
\end{equation}
The symmetric group of the inputs acts on it by the sign if $n$ is odd and
trivially if $n$ is even. Gram types exist on $a$ inputs if and only if $a\ge n+2$
and, for odd $n$, $a$ is odd. The smallest Gram degree is
\[
c_n^{\crit}=\tbinom{n+2}2-2 ;
\]
it is attained exactly by the types $(a,\{1,\ldots,\lfloor n/2\rfloor\})$, with
$a=n+2$ if $n$ is odd and with any $a\ge n+2$ if $n$ is even.
For odd $n$ we also put $c_n=c_n^\crit-n-2=\frac12(n-2)(n+3)$; then
$q(a,S)\ge a+c_n$ for every Gram type, with equality exactly for
$S=\{1,\ldots,\frac{n-1}2\}$.
\begin{theoremletter}
\label{thmG}
Let $n\ge2$. Fix an output label $o$, let $I$ be the set of the other
labels, and write $H(I)=H^*(\Mqt{I\sqcup\{o\}}{n};\Q)$.
\begin{enumerate}[label=\textup{(\arabic*)},leftmargin=*]
\item \label{tG1} There is a decomposition $H(I)=\bigoplus_{S\subseteq I}f_S^*\Dcal(S)$, where
$f_S$ forgets the labels outside $S\sqcup\{o\}$, and the spaces $\Dcal(S)$ form a
connected, commutative, and cocommutative Hopf monoid in species of graded vector
spaces, under cup products of pullbacks and restriction to boundary strata.
\item \label{tG2} The primitives $\Ecal(S)$ of this Hopf monoid are exactly the classes that
vanish on every fiber of the blow-down of $\Mqt{S\sqcup\{o\}}{n}$. Cup product of
pullbacks induces an isomorphism $H^k(I)\cong\bigoplus\bigotimes_v\Ecal^{q_v}(S_v)$,
the sum being over all families of disjoint subsets $S_v\subseteq I$ and degrees
$q_v>0$ with $\sum_vq_v=k$.
\item \label{tG3} As species of graded representations there is a noncanonical isomorphism
$\Ecal\cong\Gamma_n\circ(X+\Ecal)$, where $X$ is the singleton species and $\Gamma_n$ is
the species of Gram classes.
\end{enumerate}
\end{theoremletter}

Thus $H(I)$ is described by forests of rooted trees whose vertices carry Gram
types: a vertex with $a$ inputs and decoration $S$ contributes a class of degree
$q(a,S)$, and the sign or the trivial representation of its inputs. The proof has
two steps. First we compute the direct images $R^qb_*\Q$ under the blow-down
(Theorem~\ref{thm:coeff}). The Hopf monoid enters here through a family of self-maps
of $\Mqt{\ell}{n}$, one for each partition of the inputs, whose composition is given
by common refinement of partitions (Proposition~\ref{prop:forest}). Then we show that
the Leray spectral sequence of $b$ degenerates or, equivalently, that $b^*$ is
injective (Theorem~\ref{thm:degeneration}). For $n\equiv2,3\pmod4$ this holds for
reasons of parity. For even $n$ it follows from the surjectivity in
Theorem~\ref{thmF}\ref{tF5}, which lets products of permanent cycles fill the
spectral sequence. For odd $n$ we combine this argument, applied to the forms of
rank at most $n-1$, with a push-forward along $b$ over the forms of rank $n$, which
we compute in $\O(n)$-equivariant cohomology.

Counting these forests gives the Betti numbers. Let
\[
 G_n(z,t)=\sum_{(a,S)}t^{q(a,S)}\frac{z^a}{a!},
\]
the sum over all Gram types; it is the exponential generating function of a single
Gram vertex, with $t$ recording the degree.

\begin{theoremletter}
\label{thmH}
Let $n\ge2$ and $\ell\ge3$.
\begin{enumerate}[label=\textup{(\arabic*)},leftmargin=*]
\item \label{tH1} The positive-degree rational cohomology of $\Mqt{\ell}{n}$ vanishes in
degrees below $c_n^\crit$ and in degrees above $\dim \Mqt{\ell}{n}$. It vanishes
entirely for $\ell\le n+2$, and in all odd degrees if $n\equiv2,3\pmod4$.
\item \label{tH2} Let $e(z,t)$ be the unique power series without constant term such that
\[
 e=G_n(z+e,t).
\]
Then the Poincar\'e series are given by
\[
 \sum_{m\ge0}\sum_{k\ge0}b_k(\Mqt{m+1}{n})\,t^k\frac{z^m}{m!}=\exp(z+e),
\]
the terms with $m\le1$ being $z^m/m!$. Equivalently, define integers $d_{k,a}$ by
$\exp(e)=\sum_{a,k}d_{k,a}t^kz^a/a!$; then
$b_k(\Mqt{\ell}{n})=\sum_ad_{k,a}\binom{\ell-1}{a}$ for all $k$ and $\ell$.
\end{enumerate}
\end{theoremletter}

In part \ref{tH2}, $e$ is the exponential generating function of the Gram-decorated
trees of Theorem~\ref{thmG}, which count the primitive classes, and $\exp(e)$ that
of the forests. So $d_{k,a}$ is the number of forests of degree $k$ that use all
of $a$ given labels, which is the dimension of the space $\Dcal^k([a])$ of
Theorem~\ref{thmG}\ref{tG1}; the factor $\exp(z)$ accounts for the unused labels, and
gives the binomial expansion. For $n=3$ we have $c_3^\crit=8$, $c_3=3$, and
$\dim \Mqt{\ell}{3}=3\ell-10$, so the positive cohomology of $\Mqt{\ell}{3}$ is
concentrated in the even degrees $8\le k\le3\ell-10$. The equivariant version of
Theorem~\ref{thmH} is Theorem~\ref{thm:equivariant}.

\subsection{Products}
The additive calculation does not determine the cohomology ring. For odd $n$ we
obtain the following.

\begin{theoremletter}
\label{thmI}
Let $n\ge3$ be odd and let $L$ be a finite set with $|L|\ge3$.
\begin{enumerate}[label=\textup{(\arabic*)},leftmargin=*]
\item \label{tI1} In each positive degree, the classes on $\Mqt{L}{n}$ that restrict to zero on
every closed boundary stratum are the Gram classes on $|L|-1$ inputs; they form a
sum of copies of the sign representation of $S_L$, one for each Gram type of that
degree. They form a square-zero ideal that annihilates all classes of positive
degree, and $H^{>0}(\Mqt{L}{n};\Q)^{S_{L\setminus\{o\}}}=0$ for every $o\in L$.
\item \label{tI2} For each Gram type with $a$ inputs, the span of the pullbacks of its Gram
class along all forgetful maps is isomorphic to $\bigwedge^aV_L$, where $V_L$ is
the standard representation of $S_L$.
\item \label{tI3} Let $\beta_A$ and $\beta_B$ be Gram classes pulled back from input sets
$A,B\subseteq L\setminus\{o\}$. Then $\beta_A\beta_B=0$ if and only if
$|A\cap B|\ge2$. For $|A\cap B|=1$, the linear relations among such products on a
fixed union are, up to rescaling, the kernel of the incidence matrix of an explicit
graph, unsigned if $n\equiv3\pmod4$ and oriented if $n\equiv1\pmod4$.
\item \label{tI4} A Gram monomial whose incidence graph is a forest is nonzero.
\end{enumerate}
\end{theoremletter}

In particular, for odd $n$ the unordered quotients $\Mqt{\ell}{n}/S_\ell$ are
rationally acyclic. For the critical class, the products on $2n+3$ inputs span a
space of dimension $\binom{2n+3}{n+2}$ if $n\equiv3\pmod4$, and one less if
$n\equiv1\pmod4$, the difference being due to the Koszul sign rule. For even $n$ all
of this fails: the Gram classes are invariant, almost all of them are detected on
the boundary, and they can have nonzero products with other classes
(Proposition~\ref{prop:even-boundary}). On the other hand, for every even $n$ the
cohomology ring is generated by forgetful pullbacks of Gram classes
(Corollary~\ref{cor:gram-generation}); for $n=3$ this fails
(Proposition~\ref{prop:nu}).

\subsection{Many labels}
For fixed $k$, the groups $H^k(\Mqt{I\sqcup\{o\}}{n};\Q)$ form an FI-module in the
sense of Church, Ellenberg, and Farb \cite{CEF}, under forgetful pullbacks. Its
structure can be determined for every $n$; it depends only on the parity
of $n$.

\begin{theoremletter}
\label{thmJ}
Let $n\ge2$ and $k>0$, and consider the FI-module
$I\mapsto H^k(\Mqt{I\sqcup\{o\}}{n};\Q)$.
\begin{enumerate}[label=\textup{(\arabic*)},leftmargin=*]
\item \label{tJ1} It is the free FI-module on the species $\Dcal^k$ of normalized classes:
\[
H^k(\Mqt{I\sqcup\{o\}}{n};\Q)\cong\bigoplus_{S\subseteq I}\Dcal^k(S),
\]
compatibly with injections. Hence it is generated by its values on at most $N$ inputs if and only
if $\Dcal^k([a])=0$ for all $a>N$, and $b_k(\Mqt{\ell}{n})=\sum_ad_{k,a}\binom{\ell-1}{a}$
for every $\ell\ge3$, where $d_{k,a}=\dim \Dcal^k([a])$.
\item \label{tJ2} If $n$ is odd, then $d_{k,a}=0$ for $a>k-c_n$. So the FI-module is
generated by its values on at most $k-c_n$ inputs, and $b_k(\Mqt{\ell}{n})$ is a
polynomial in $\ell$ of degree at most $k-c_n$. If moreover $k-c_n$ is odd and
$k\ge c_n^\crit$, then
\[
 b_k(\Mqt{\ell}{n})=\binom{\ell-1}{k-c_n}+\sum_{a\le k-c_n-3}d_{k,a}\binom{\ell-1}{a},
\]
and $H^k(\Mqt{\ell}{n};\Q)\cong\bigwedge^{k-c_n}V_{[\ell]}\oplus J$ as
$S_\ell$-modules, where $V_{[\ell]}=\ker(\Q^{\ell}\to\Q)$ is the standard
representation. The exterior-power summand is spanned, modulo $J$, by Gram
classes; it is zero for $\ell<k-c_n+1$ and is the irreducible hook
$S^{(\ell-k+c_n,1^{k-c_n})}$ for $\ell\ge k-c_n+1$. The summand $J$ contains all
products of classes of positive degree and has dimension $O(\ell^{k-c_n-3})$.
\item \label{tJ3} If $n$ is even and $H^k(\Mqt{\ell}{n};\Q)\ne0$ for some $\ell$, then
$d_{k,a}\ne0$ for all large $a$, so that the FI-module is not finitely generated,
and
\[
 \lim_{\ell\to\infty}b_k(\Mqt{\ell}{n})^{1/\ell}=1+r_k,
\]
where $r_k$ is the largest integer $r\ge1$ with $rc_n^\crit\le k$ and
$rc_n^\crit\equiv k\pmod4$.
\end{enumerate}
\end{theoremletter}

Part \ref{tJ1} uses only the support decomposition of Theorem~\ref{thmG}\ref{tG1}. The
dichotomy between parts \ref{tJ2} and \ref{tJ3} comes from the dependence of the Gram
degrees on the number of inputs, explained in \S\ref{subsec:mod4}. Thus for odd $n$
the cohomology is finitely generated as an FI-module, as for ordered configuration
spaces \cite{CEF}, with an exact binomial expansion of the Betti numbers at every
arity; for even $n$ it is not, and the Betti numbers grow exponentially, as for the
Deligne--Mumford spaces $\Mq_{0,\ell}$ \cite{Keel}. For fixed $k$ and even $n$ the
generating function $\sum_\ell b_k(\Mqt{\ell}{n})z^\ell$ is rational, with poles at
inverses of positive integers; Tosteson \cite{Tos} proved this for the spaces
$\Mq_{g,\ell}$. For odd $n$ the homology is also a right module under substitution of
fixed children, generated by its values on at most $k-c_n+1$ inputs
(Theorem~\ref{thm:growth}). For every $n$ the direct limit over finite input sets is
presented by its primitives and their overlap products (\S\ref{sec:stable}).

\subsection{The role of \texorpdfstring{$n$}{n} modulo \texorpdfstring{$4$}{4}}
\label{subsec:mod4}
The results above hold for every $n\ge2$, but the classes that enter depend on the
residue of $n$ modulo $4$. This does not happen for ordinary configuration spaces:
the cohomology of $\Conf_k(\R^n)$ is generated by classes of degree $n-1$, and $n$
enters only through the parity of $n-1$, which decides whether these generators
commute or anticommute \cite{Arn,Cohen}. In $\Mqt{\ell}{n}$ the M\"obius group and
the rotations of the individual bubbles are divided out, the local models are the
Gram bodies $K_{n,d}$, and their rational cohomology has two independent switches.

The first is the parity of $n$, and it comes from the reflections: by
Theorem~\ref{thmF}\ref{tF4}, permutations of the inputs act on Gram classes by the
sign if $n$ is odd and trivially if $n$ is even. It also decides how Gram degrees
depend on the number of points: by Theorem~\ref{thmF}, they grow with $d$ for odd
$n$, as for $K_{1,d}=\RP^{d-1}$, which has rationally only its top class, and do not
depend on $d$ for even $n$, as for $K_{2,d}=\CP^{d-1}/\mathrm{conj}$, which has
classes in the fixed degrees $4k$. So for odd $n$, Gram classes are alternating,
restrict to zero on every proper coincidence flat, and in a fixed degree involve
boundedly many points; for even $n$ they are symmetric, generate the cohomology ring, and
involve arbitrarily many points, and almost all of them restrict nontrivially to the
boundary.

The second switch is the parity of the Gram degrees. The critical class is the
fundamental class of the sphere $K_{n,n+1}$, which for $n=2$ is the sphere
$\CP^2/\mathrm{conj}\cong S^4$ of Kuiper and Massey \cite{Kuiper,Massey}. Its
dimension $\binom{n+2}2-2$ has the parity of $\binom{n+2}2$, which is periodic of
period $4$ in $n$, and by \eqref{eq:gram-degree} every other Gram degree differs
from it by an even number. So all Gram degrees are even if $n\equiv2,3\pmod4$ and
odd if $n\equiv0,1\pmod4$, as recorded in \eqref{eq:parity}. With even degrees no
Koszul signs occur; with odd degrees they enter, as in Theorem~\ref{thmI}\ref{tI3}.
The four cases are as follows.

\begin{center}\small
\begin{tabular}{c>{\centering\arraybackslash}p{5.5pc}c>{\raggedright\arraybackslash}p{17.5pc}}
\toprule
$n\bmod4$ & action of the inputs & Gram degrees & degeneration of the Leray
spectral sequence\\
\midrule
$3$ & sign & even & by parity\\
$2$ & trivial & even & by parity\\
$0$ & trivial & odd & by surjectivity of restriction to the flats\\
$1$ & sign & odd & by push-forward along the blow-down\\
\bottomrule
\end{tabular}
\end{center}

\subsection{The three-sphere and formality}
For $n=3$ we go further. Beyond quadratic products, the cohomology ring
$H^*(\Mqt{\ell}{3};\Q)$ is not generated by Gram classes: already in degree
$18$ on twelve labels there is a primitive class
$\nu$, spanning a sign representation of $S_{12}$, that is not a combination of
products and Gram classes (Proposition~\ref{prop:nu}). For Gram monomials with
more factors, a monomial whose incidence graph has a cycle lies in the Gram line
of its support and vanishes when the support has at most sixteen inputs
(Corollary~\ref{cor:sixteen}). Through thirteen labels these results determine
the cohomology ring completely (Theorem~\ref{thm:ring13}): it is generated by the Gram
classes, by $\nu$, and by a second such class $\nu'$ in degree $22$, and the only
nonzero products of two generators are forest products and products of the
critical class with a Gram class of degree $8$, $10$, or $14$ whose support meets
it in one label; all triple products vanish.

The vanishing ranges of Theorem~\ref{thmH} also give rational formality in a range
of $\ell$, for every $n$. Throughout, formality means that $A_{\mathrm{PL}}$ is
connected to the cohomology algebra with zero differential by a zigzag of
quasi-isomorphisms of commutative differential graded algebras; we assume no simple
connectivity or nilpotence.

\begin{theoremletter}
\label{thmK}
Let $n\ge2$ and $c=\binom{n+2}2-2$. The space $\Mqt{\ell}{n}$ is rationally formal if
$n\ell\le4c$ and, for $n\equiv2,3\pmod4$, also if $n\ell<5c$.
\end{theoremletter}

For $n=2,3,6,7$ the second condition means $\ell\le9,13,21,24$. For $n=3$ it covers
the range of Theorem~\ref{thm:ring13}, and the two results together give an explicit
commutative differential graded model, with zero differential, for every
$\Mqt{\ell}{3}$ with $\ell\le13$ (Corollary~\ref{cor:model13}).

\subsection{The open moduli spaces}
\label{subsec:intro-open}
We return to $\Mcal_\ell(S^n)$. With Theorem~\ref{thmG} as input, the spectral
sequence of Proposition~\ref{prop:treeSS} can be evaluated completely. Two classical
families of $S_\ell$-modules appear. One consists of the groups
$H^i(M_{0,\ell}(\C);\Q)$, $0\le i\le\ell-3$, whose structure as $S_\ell$-modules is known
\cite{Get,Gai}. The other consists of the modules
$\Lift{\ell}{a}$, $1\le a\le\ell-1$, constructed by Whitehouse \cite{Whi}, whose
restrictions to $S_{\ell-1}$ are the Eulerian representations. The dimension of
$\Lift{\ell}{a}$ is the number of permutations of $\ell-1$ letters with $a$ cycles,
$\Lift{\ell}{1}=\sgn\otimes\Wh_\ell$, and $\Lift{\ell}{\ell-1}=\sgn$. By a theorem of
Early and Reiner \cite{ER} these modules are, up to a sign twist, the cohomology
groups of $\Conf_\ell(\mathrm{SU}_2)/\mathrm{SU}_2$.

\begin{theoremletter}
\label{thmL}
Let $n\ge2$ and $\ell\ge4$. As an $S_\ell$-module, $H^*_c(\Mcal_\ell(S^n);\Q)$ is the
direct sum of $\sgn\otimes\Wh_\ell$, in degree $\ell-3$, and of the following modules.
\begin{enumerate}[label=\textup{(\arabic*)},leftmargin=*]
\item \label{tL1} If $n$ is even, one copy of $H^{\ell-1-a}(M_{0,\ell}(\C);\Q)$, in degree
$\ell-1-a+q(a,S)$, for every set $S$ of $\frac n2$ positive integers with
$a\coloneqq2\max S+2\le\ell-1$.
\item \label{tL2} If $n$ is odd, one copy of $\Lift{\ell}{a}$, in degree $\ell-1-a+q(a,S)$, for
every Gram type $(a,S)$ with $a\le\ell-1$.
\end{enumerate}
\end{theoremletter}

For instance, $H^*_c(\Mcal_9(S^3);\Q)$ has dimensions $5040$, $1988$, and $28$ in
degrees $6$, $11$, and $15$. So $M_{0,\ell}(\C)$, which is the space of
configurations on $S^2$ modulo $\PGL_2(\C)$, is the model for all even $n$, and the
space of configurations on the group $S^3$ modulo translations is the model for all
odd $n$. We do not know a geometric reason for this. For $n=\ell-3$ and $n=\ell-4$ the
theorem contains Theorem~\ref{thmE} and the cohomological part of
Theorem~\ref{thmB}, which are proved independently in Part~\ref{part:one}.

\subsection{Related compactifications and operads}
\label{subsec:related}
For $M_{0,\ell}$, the construction of a compactification from the invariants of
four-point subconfigurations is due to Gerritzen, Herrlich, and van der Put
\cite{GHP}, who used complex cross-ratios. In higher dimensions, the closest
relatives of $\Mqt{\ell}{n}$ are the smooth projective varieties $\CGK{d}{m}$ of
Chen, Gibney, and Krashen \cite{CGK}, which compactify the space of $m$ distinct
points in affine $d$-space modulo translations and homotheties. Their boundary strata
are products of varieties of the same kind, $\CGK{1}{m}=\Mq_{0,m+1}$, and they are
wonderful models in the sense of De Concini and Procesi \cite{DCP}, by a theorem of
Gallardo and Routis \cite{GaR}. We show in Proposition~\ref{prop:cgk} that
$\Mqt{m+1}{n}$ is a quotient of the space of real points of $\CGK{n}{m}$ and, for
$n=2d$, of $\CGK{d}{m}(\C)$, in which every component is taken modulo all
similarities.

This last step changes the cohomology. The operads formed by the open parts of the
varieties $\CGK{d}{m}$ and by the varieties themselves were studied by Westerland
\cite{Wes} and by Dotsenko, Hoefel, Shadrin, and Solomadin \cite{DHSS}, who show that
the second one represents a homotopy quotient by the circle of an operad of framed
little $2d$-disks; for $d=1$ see also \cite{DC,OV}, and see \cite{KW} for the action of
the orthogonal group on the little disks operads. By contrast, $\Mqt{\ell}{n}$ is a
strict quotient by a copy of $\O(n)$ at every component, and these groups do not act
freely. The Gram classes vanish on the open moduli space
(Proposition~\ref{prop:open-formal}), and for $n=2d\ge4$ all positive-degree classes of
$\Mqt{m+1}{n}$ pull back to zero on $\CGK{d}{m}(\C)$ (Proposition~\ref{prop:cgk-zero}).
So for even $n\ge4$ the cohomology computed here is not detected on these varieties.

\subsection{Dependence on other work, and computations}
\label{subsec:dependence}
The geometric motivation for $n\ge3$ comes from \cite{BotI,BotII}, but no result of
this memoir depends on those preprints: the facts about the mass matrix, its tropical
limit, the polystable quotient, and the contraction onto it that we use are proved
here.

Two statements rest on enumerations by computer: the numbers $E(\ell)$ in
Proposition~\ref{prop:notrigid}, and the M\"obius number for the class $(4,4)$ of
$S_8$ in \S\ref{subsec:fixedloci}. They serve only to compare our methods for small
$\ell$, and the theorems of this introduction do not use them. The tables and
low-degree formulas in Sections~\ref{sec:betti} and~\ref{sec:ring3} are expansions of
the generating functions.

\subsection{Organization}
\label{sec:organization}
The memoir is divided into two parts. Part~\ref{part:one} studies $\Mcal_\ell(S^n)$
and proves Theorems~\ref{thmA}--\ref{thmE}: Section~\ref{sec:conv} constructs
$\Delta_\ell$ and proves Theorem~\ref{thmA}; Section~\ref{sec:lightcone} develops the
light-cone picture and relates the mass normalization to $\trop M_{0,\ell}$;
Section~\ref{sec:collision} computes the groups in Theorem~\ref{thmB} and studies
the $S_\ell$-action through characters; Section~\ref{sec:quartet} constructs the
quartet compactification, proves Theorem~\ref{thmD}, and completes the proof of
Theorem~\ref{thmB}; Section~\ref{sec:strata} treats the free case and proves
Theorems~\ref{thmC} and~\ref{thmE}; Section~\ref{sec:examples} treats
$\ell=4,5,6$; and Section~\ref{sec:balanced} introduces the balanced model and
relates the quartet compactification to polygon spaces and, for $n=2$, to the
partial desingularization of $(\mathbb{P}^1)^\ell/\!/\mathrm{SL}_2$.

Readers mainly interested in the topology can take a shorter path.
Section~\ref{sec:conv}, together with the first three subsections of
Section~\ref{sec:collision}, gives a self-contained proof of Theorem~\ref{thmA} and
of the groups in Theorem~\ref{thmB}. Section~\ref{sec:quartet}, which proves
Theorem~\ref{thmD} and the $S_\ell$-structure, uses besides Section~\ref{sec:conv}
only the definition of the space of trees in \S\ref{subsec:log} and the theorem of
Robinson and Whitehouse recalled in \S\ref{subsec:whitehouse};
Section~\ref{sec:balanced}, apart from its last two subsections, gives a proof of the
$S_\ell$-structure that bypasses Section~\ref{sec:quartet}.

Part~\ref{part:two} studies the cohomology of the quartet compactification and
proves Theorems~\ref{thmF}--\ref{thmL}: Section~\ref{sec:gram}
proves Theorem~\ref{thmF} by an explicit cell structure; Section~\ref{sec:additive}
constructs the Hopf monoid of retained support and computes the direct images under
the blow-down; Section~\ref{sec:degeneration} proves that its Leray spectral sequence
degenerates, and Theorem~\ref{thmG}; Sections~\ref{sec:betti}, \ref{sec:ring},
and~\ref{sec:generation} prove Theorems~\ref{thmH}, \ref{thmI}, and~\ref{thmJ}, and
also treat even $n$, the homology operad, and the direct limit; and
Section~\ref{sec:ring3} is devoted to the ring for $n=3$, to formality, and to the
open moduli spaces, and proves Theorems~\ref{thmK} and~\ref{thmL}.
Section~\ref{sec:problems} lists some open problems.

\subsection*{Acknowledgments}
The first author was partially supported by Simons collaboration grant 708183.
We thank Yota Maeda for drawing our attention to the relation with Kirwan blow-ups
and Deligne--Mostow varieties, and for the question answered in
\S\ref{subsec:kirwan}.

\subsection*{AI use disclosure}
Parts of this work were carried out with the assistance of Claude (Anthropic),
an AI system, which was used for exact computer checks of
the Euler characteristics, character values, Betti numbers, generating
functions, rank computations, and other identities stated in the text,
for checking citations against the original sources, for drafting and
revising parts of the exposition, and for producing the code of the
figures. All mathematical arguments and computations have been
independently verified by the authors, who take full responsibility
for the contents of this memoir.

\part{Topology of the Moduli Spaces}
\label{part:one}

\section{Preliminaries and the Convex Model}
\label{sec:conv}
\label{sec:model}

Throughout Part~\ref{part:one}, we assume $\ell\ge4$. All cohomology groups are taken with
rational coefficients unless specified otherwise.

\subsection{The moduli space}
Let
\[
\Conf_\ell(S^n)=\{(x_1,\dots,x_\ell)\in(S^n)^\ell:\ x_i\ne x_j\ \text{for}\ i\ne j\}
\]
denote the configuration space of $\ell$ labeled pairwise distinct points on
the sphere $S^n$. The moduli space is defined by
\[
\Mcal_\ell(S^n) \coloneqq  \Conf_\ell(S^n)/\Mob(S^n),
\]
where $\Mob(S^n)\cong\mathrm{PO}(n+1,1)$ denotes the \emph{full} M\"obius group,
including reflections.

Dividing by the full group rather than by its identity component $\Mob^+(S^n)$
matters: for instance, $\Mcal_\ell(S^1)$ has $(\ell-1)!/2$ components, one for each
dihedral order of the labels, whereas the quotient by $\Mob^+(S^1)$ has $(\ell-1)!$,
and $\Mcal_4(S^2)=M_{0,4}(\C)/\mathrm{conj}$ is a closed disk with three boundary
points removed (Figure \ref{fig:four-points}), rather than the thrice-punctured
sphere $M_{0,4}(\C)$.

\subsection{Span stratification}
For any configuration $x\in\Conf_\ell(S^n)$, let $\Sigma(x)\subseteq S^n$ denote
the smallest round subsphere containing all points of $x$. We define the
\emph{span} of $x$ by
\[
\spn(x)\coloneqq \dim\Sigma(x).
\]
Since any $\ell$ points lie on a round subsphere of dimension at most $\ell-2$,
we have $\spn(x)\le\ell-2$ for all $x\in\Conf_\ell(S^n)$. The span is a M\"obius
invariant and descends to the moduli space. We decompose $\Mcal_\ell(S^n)$ into
strata of constant span:
\[
T_j \coloneqq  \{[x]\in\Mcal_\ell(S^n):\ \spn(x)=j\},
\qquad
\Mcal_\ell(S^n)=\coprod_{j\le n}T_j .
\]
Since $\spn(x)\le\ell-2$, the standard inclusion of the spheres
$S^n\subseteq S^{n+1}$ induces a homeomorphism
$\Mcal_\ell(S^n)\to\Mcal_\ell(S^{n+1})$ for all $n\ge\ell-2$ (see
Lemma \ref{lem:stab} below).

\subsection{Dimensions}
The dimensions in the stable range and the critical case are given respectively
by
\[
D_0\coloneqq \dim\Mcal_\ell(S^{\ell-2})=\frac{\ell(\ell-3)}2,
\qquad
D\coloneqq \dim\Mcal_\ell(S^{\ell-3})=\binom{\ell-1}2-2.
\]
We observe the fundamental dimensional relation:
\begin{equation}
\label{eq:dimshift}
D_0=\binom{\ell-1}2-1=D+1.
\end{equation}
By Theorem \ref{thmA}, the stable space $\Mcal_\ell(S^{\ell-2})$ is a
topological manifold with boundary, and its boundary is the critical space
$\Mcal_\ell(S^{\ell-3})$.

\subsection{Linear algebra setup}
We set $d\coloneqq \ell-2$ and consider the Euclidean subspace
\[
W \coloneqq  \Bigl\{t\in\R^{\ell-1}:\ \sum_{i=1}^{\ell-1} t_i=0\Bigr\}\subseteq\R^{\ell-1},
\qquad \dim W=d.
\]
For $1\le i<j\le\ell-1$, we denote by $v_{ij}\coloneqq e_i-e_j\in W$ the root
vectors, which linearly span $W$. We denote by $\Sym^2W^{\vee}$ the real vector
space of quadratic forms on $W$.

\subsection{The body \texorpdfstring{$\Delta_\ell$}{Delta(l)} and the collision locus}
Let $\Sym^2_{+}W^{\vee}\subseteq\Sym^2W^{\vee}$ be the closed convex cone of positive
semidefinite quadratic forms on $W$. For $q\in\Sym^2W^{\vee}$, we define linear
functionals
\[
d_{ij}(q)\coloneqq q(v_{ij}),\qquad 1\le i<j\le\ell-1.
\]
Each $d_{ij}$ is nonnegative on $\Sym^2_{+}W^{\vee}$. Since the vectors $v_{ij}$ span $W$,
the functional $\sigma\coloneqq \sum_{i<j}d_{ij}$ is strictly positive on
$\Sym^2_{+}W^{\vee}\setminus\{0\}$. We define
\begin{equation}
\label{eq:delta}
\Delta_\ell \coloneqq  \{q\in\Sym^2_{+}W^{\vee}:\ \sigma(q)=1\}.
\end{equation}
Then $\Delta_\ell$ is a compact convex body of dimension $\binom{\ell-1}2-1=D_0$.
Its interior $\Int\Delta_\ell$ consists of positive definite forms, while its
relative boundary $\partial\Delta_\ell$ comprises rank-deficient forms; by
\eqref{eq:dimshift}, we have $\partial\Delta_\ell\cong S^{D}$.

For each pair $1\le i<j\le\ell-1$, we define the face
\[
F_{ij}\coloneqq \{q\in\Delta_\ell:\ d_{ij}(q)=0\},
\qquad
C_\ell\coloneqq \bigcup_{1\le i<j\le\ell-1}F_{ij}.
\]
Each $F_{ij}$ is an exposed face of $\Delta_\ell$. If $q(v_{ij})=0$ for $q\succeq0$,
then $v_{ij}\in\ker q$, which forces $q$ to be rank-deficient. Therefore,
$F_{ij}\subseteq\partial\Delta_\ell$, and the collision locus satisfies
$C_\ell\subseteq\partial\Delta_\ell$.

\subsection{Reductions by similarity}

\begin{lemma}
\label{lem:infty}
Sending the puncture $x_\ell$ to infinity induces a homeomorphism
\[
\Mcal_\ell(S^n) \cong \Conf_{\ell-1}(\R^n)/\Sim(n),
\qquad
\Sim(n)=\R^n\rtimes(\R_{>0}\times \O(n)),
\]
which is natural with respect to the $S_{\ell-1}$-action permuting
$x_1,\dots,x_{\ell-1}$. Under this identification, $\spn(x)$ equals the affine
dimension of the configuration in $\R^n$.
\end{lemma}

\begin{proof}
The M\"obius group $\Mob(S^n)$ acts transitively on $S^n$. Under the stereographic
identification $S^n=\R^n\cup\{\infty\}$, the stabilizer of $\infty$ is precisely
the similarity group $\Sim(n)$. Moreover, round subspheres of $S^n$ passing
through $\infty$ correspond under stereographic projection to affine subspaces of
$\R^n$, which verifies the statement regarding the span.
\end{proof}

\begin{lemma}
\label{lem:stab}
Let $n\le N$, and let $\Conf_{\ell-1}(\R^N)_{\le n}$ denote the set of
configurations in $\R^N$ whose affine span has dimension at most $n$. Then the
canonical inclusion $\R^n\subseteq\R^N$ induces a homeomorphism
\[
\Conf_{\ell-1}(\R^{n})/\Sim(n) \longisom
\Conf_{\ell-1}(\R^{N})_{\le n}\big/\Sim(N).
\]
In particular, for $N\ge\ell-2$, we have
\[
\Conf_{\ell-1}(\R^{\ell-2})/\Sim(\ell-2)\cong\Conf_{\ell-1}(\R^{N})/\Sim(N),
\]
and hence $\Mcal_\ell(S^n)\cong\Mcal_\ell(S^{\ell-2})$ for all $n\ge\ell-2$.
\end{lemma}

\begin{proof}
The map is well defined, since the affine span cannot grow, and surjective, since
any affine subspace of $\R^N$ of dimension at most $n$ can be mapped into $\R^n$
by an element of $\Sim(N)$. For injectivity, if $y,y'\in\Conf_{\ell-1}(\R^n)$ and
$y'\in\Sim(N)\cdot y$, then the matrices of mutual distances of $y$ and $y'$ are
proportional; since two configurations in $\R^n$ with the same mutual distances
differ by an isometry of $\R^n$, we get $y'\in\Sim(n)\cdot y$.

For the topology, let $\mathcal S(\R^n)\subseteq(\R^n)^{\ell-1}$ be the compact set
of configurations, coincident points allowed, with $\sum_iy_i=0$ and
$\sum_{i<j}|y_i-y_j|^2=1$, and let $\mathcal S(\R^N)_{\le n}\subseteq\mathcal S(\R^N)$
be the closed subset of those with affine span of dimension at most $n$. The
continuous retraction $y\mapsto(y-\bar y)/\bigl(\sum_{i<j}|y_i-y_j|^2\bigr)^{1/2}$
onto the slice, with $\bar y$ the centroid, identifies $\Conf_{\ell-1}(\R^n)/\Sim(n)$
with the open subset of $\mathcal S(\R^n)/\O(n)$ formed by the classes of
collision-free configurations, and likewise $\Conf_{\ell-1}(\R^N)_{\le n}/\Sim(N)$
with an open subset of $\mathcal S(\R^N)_{\le n}/\O(N)$. The argument above,
applied to centered configurations, shows that the inclusion induces a continuous
bijection $\mathcal S(\R^n)/\O(n)\to\mathcal S(\R^N)_{\le n}/\O(N)$. Its source is compact
and its target is Hausdorff, being the orbit space of a compact group, so it is a
homeomorphism, and it restricts to a homeomorphism between the open subsets of
collision-free configurations. The final statement follows from Lemma
\ref{lem:infty}.
\end{proof}

\subsection{Proof of Theorem A}
\begin{theorem}
\label{thm:model}
For every $1\le n\le\ell-2$, there is an $S_{\ell-1}$-equivariant homeomorphism
\[
\Mcal_\ell(S^n) \cong \{q\in\Delta_\ell : \rank q\le n\}\setminus C_\ell,
\]
under which the locus $\spn=j$ corresponds to $\rank q=j$. In particular,
\[
\Mcal_\ell(S^{\ell-2})\cong\Delta_\ell\setminus C_\ell,
\qquad
T_{\ell-2}\cong\Int\Delta_\ell\cong\R^{D_0},
\qquad
\Mcal_\ell(S^{\ell-3})\cong\partial\Delta_\ell\setminus C_\ell.
\]
\end{theorem}

\begin{proof}
\textbf{Step 1: Construction of the map $\Phi$.} By Lemmas \ref{lem:infty} and
\ref{lem:stab}, it suffices to consider $\Conf_{\ell-1}(\R^{N})/\Sim(N)$ for
$N=\ell-1$. For $y=(y_1,\dots,y_{\ell-1})\in(\R^{N})^{\ell-1}$, we define
$q_y\in\Sym^2W^{\vee}$ by
\[
q_y(t)\coloneqq \Bigl|\sum_{i=1}^{\ell-1} t_iy_i\Bigr|^2,\qquad t\in W.
\]
Then $q_y$ is positive semidefinite, $d_{ij}(q_y)=|y_i-y_j|^2$, and
$\sigma(q_y)=\sum_{i<j}|y_i-y_j|^2$. The linear functionals $d_{ij}$ form a
basis for the dual space $(\Sym^2W^{\vee})^{\vee}$: they are $\dim\Sym^2W^\vee$ in
number, and Step 3 recovers $q$ from the values $d_{ij}(q)$.
When the points $y_i$ are not all coincident, $\sigma(q_y)>0$.
We define $\Phi(y)\coloneqq q_y/\sigma(q_y)$. The map
$\Phi\colon (\R^{N})^{\ell-1} \to \Sym^2W^{\vee}$ is continuous
and invariant under $\Sim(N)$: translations leave differences
$y_i-y_j$ invariant, the group $\O(N)$ preserves the Euclidean norm, and scalings are
canceled by the normalization $\sigma=1$. Since $d_{ij}(\Phi(y))>0$ for all
$i<j$ on distinct configurations, $\Phi$ maps $\Conf_{\ell-1}(\R^N)$ into
$\Delta_\ell\setminus C_\ell$.

\vspace*{2pt}
\textbf{Step 2: Bijectivity.} By classical multidimensional scaling, every
positive semidefinite form on $W$ is of the form $q_y$ for some
$y\in(\R^N)^{\ell-1}$, and $q_y=q_{y'}$ if and only if $y$ and $y'$ differ by a
Euclidean isometry of $\R^N$; Step 3 makes the first statement explicit. Together
with $q_{\lambda y}=\lambda^2q_y$, this shows that $\Phi(y)=\Phi(y')$ if and only
if $y'\in\Sim(N)\cdot y$, so $\Phi$ induces a continuous bijection
\[
\bar\Phi\colon \Conf_{\ell-1}(\R^N)/\Sim(N) \longrightarrow
\Delta_\ell\setminus C_\ell.
\]

\textbf{Step 3: Continuous inverse via multidimensional scaling.} Given
$q\in\Delta_\ell\setminus C_\ell$, let $A(q)\in\Sym^{\ell-1}(\R)$ be the matrix
with entries $A_{ii}=0$ and $A_{ij}=d_{ij}(q)$ for $i\ne j$. Let
$J\coloneqq I-\tfrac1{\ell-1}\bone\bone^{\mathsf T}$ denote the centering matrix of
$\R^{\ell-1}$, and set
\[
B(q)\coloneqq -\tfrac12\,J\,A(q)\,J.
\]
By the classical Young--Householder identity, $B(q)$ is positive semidefinite with
$\rank B(q)=\rank q$, and satisfies $B(q)_{ii}+B(q)_{jj}-2B(q)_{ij}=A_{ij}$. Let
$Y(q)\coloneqq B(q)^{1/2}$ be the unique positive semidefinite square root, which
depends continuously on $B(q)$. Interpreting the rows of $Y(q)$ as a configuration
$y(q)\in(\R^{\ell-1})^{\ell-1}$, we have $|y_i-y_j|^2=A_{ij}>0$, so
$y(q)\in\Conf_{\ell-1}(\R^N)$ with $N=\ell-1$. By construction, $\Phi(y(q))=q$,
yielding a continuous inverse to $\bar\Phi$. Naturality with respect to
$S_{\ell-1}$ is immediate.

\vspace*{2pt}
\textbf{Step 4: Correspondence between rank and span.} The rank $\rank q_y$ is the
dimension of the linear span of $\{y_i-y_j\}$, which equals the affine dimension
of the configuration $y$. By Lemma \ref{lem:infty}, this affine dimension is
precisely $\spn(x)$. In particular, $\spn=\ell-2$ corresponds to $\rank q=d$,
which identifies $T_{\ell-2}$ with $\Int\Delta_\ell\cong\R^{D_0}$, while
$\spn\le\ell-3$ corresponds to $\partial\Delta_\ell\setminus C_\ell$.

\vspace*{2pt}
\textbf{Step 5: Rank truncations.} For $n<\ell-2$, the locus
$\{\rank q\le n\}\setminus C_\ell$ corresponds under $\bar\Phi$ to classes of
configurations in $\Conf_{\ell-1}(\R^{\ell-1})_{\le n}/\Sim(\ell-1)$. By Lemma
\ref{lem:stab}, this is homeomorphic to $\Conf_{\ell-1}(\R^n)/\Sim(n)\cong\Mcal_\ell(S^n)$.
This completes the proof.
\end{proof}

\begin{lemma}
\label{lem:subsphere}
Let $r\le n$. The inclusion of a round subsphere $S^r\subseteq S^n$ induces a
homeomorphism from $\{x\in\Conf_\ell(S^r):\spn(x)=r\}/\Mob(S^r)$ onto
$\{[x]\in\Mcal_\ell(S^n):\spn(x)=r\}$.
\end{lemma}

\begin{proof}
Since $\Mob(S^n)$ acts transitively on round $r$-subspheres, every class with
$\spn=r$ has a representative in $S^r$, so the map is surjective. Let
$\mathrm{Stab}(S^r)\subseteq\Mob(S^n)$ be the setwise stabilizer. The
restriction homomorphism $\mathrm{Stab}(S^r)\to\Mob(S^r)$ is surjective, with
kernel given by the copy of $\O(n-r)$ acting on the normal directions, which acts
trivially on $S^r$. If $g\in\Mob(S^n)$ maps $x\subseteq S^r$ to $x'\subseteq S^r$ with
$\spn(x)=r$, then $g(S^r)=S^r$, so $g\in\mathrm{Stab}(S^r)$. This establishes
injectivity. The map is a homeomorphism because, by Theorem \ref{thm:model}
together with Lemma \ref{lem:stab}, both sides are identified, compatibly with the
map, with $\{q\in\Delta_\ell:\rank q=r\}\setminus C_\ell$; both are empty if
$r>\ell-2$.
\end{proof}

\begin{corollary}[{\cite[Prop.~5.3]{BotI}}]
\label{cor:contractible}
The moduli space $\Mcal_\ell(S^n)$ is contractible for every $n\ge\ell-2$.
\end{corollary}

\begin{proof}
Fix a point $p\in\Int\Delta_\ell$, so that $d_{ij}(p)>0$ for all $i<j$. For any
$q\in\Delta_\ell\setminus C_\ell$, we have $d_{ij}(q)>0$ for all $i<j$. Since
each $d_{ij}$ is linear and nonnegative on $\Delta_\ell$, it remains strictly
positive along the entire line segment $[p,q]$. Thus the straight-line homotopy
retracts $\Delta_\ell\setminus C_\ell$ to $p$ within $\Delta_\ell\setminus C_\ell$.
\end{proof}

\section{The Light-Cone Geometry}
\label{sec:lightcone}

To clarify the relationship between the $S_{\ell-1}$-equivariant convex model
and the full symmetric group $S_\ell$, we examine the configuration space from
the viewpoint of Minkowski space $\R^{1,n+1}$. The section has three parts.
First, the Gram matrix of null lifts of the points to the light cone is a complete
M\"obius invariant (Lemma \ref{lem:gram}), and its rank detects the span
(Proposition \ref{prop:rank}). Second, normalizing the lifts against the last point
recovers the convex model (\S\ref{subsec:root}), while normalizing them
symmetrically gives the mass matrix of \cite{BotI} (\S\ref{subsec:mass}). Third,
in logarithmic mass coordinates the stable-range space becomes a closed region
$R_\ell\subseteq\R^{D_0}$ whose shape at infinity is the tropical moduli space
$\trop M_{0,\ell}$ (Theorem \ref{thm:tropical}); for $\ell=4$, see Figure
\ref{fig:tripod}.

\subsection{Null lifts in Minkowski space}
Equip $\R^{n+2}$ with the Minkowski inner product
\[
\langle u,v\rangle\coloneqq -u_0v_0+u_1v_1+\cdots+u_{n+1}v_{n+1},
\]
and let $\Lcone\coloneqq\{u\ne0:\langle u,u\rangle=0,\ u_0>0\}$ be the future
light cone. The group $\O^+(1,n+1)$ preserving $\Lcone$ is isomorphic to
$\Mob(S^n)$. Sending $p\in S^n\subseteq\R^{n+1}$ to the ray through
$\hat p\coloneqq(1,p)$ identifies $S^n$ with $\Lcone/\R_{>0}$, with chordal inner
product
\begin{equation}
\label{eq:chordal}
\langle\hat p,\hat q\rangle=-1+\langle p,q\rangle=-\tfrac12|p-q|^2.
\end{equation}

\begin{definition}
A \emph{lift} of a configuration $x=(x_1,\dots,x_\ell)\in\Conf_\ell(S^n)$ is a
tuple $u=(u_1,\dots,u_\ell)$ of vectors in $\Lcone$ with $u_i$ lying on the ray
over $x_i$. Its \emph{Gram matrix} is defined by
$G(u)\coloneqq\bigl(\langle u_i,u_j\rangle\bigr)_{i,j}$.
\end{definition}

\begin{lemma}
\label{lem:gram}
Let $x\in\Conf_\ell(S^n)$, and let $u$ be a lift of $x$.
\begin{enumerate}[label=\textup{(\roman*)},leftmargin=*,itemsep=1.5pt]
\item \label{g1}
$G(u)_{ii}=0$, and $G(u)_{ij}<0$ for all $i\ne j$.
\item \label{g2}
Any two lifts of $x$ differ by $u\mapsto\Lambda u$, where $\Lambda$ is a
positive diagonal matrix, transforming the Gram matrix as
$G\mapsto\Lambda G\Lambda$.
\item \label{g3}
For any $g\in\Mob(S^n)$, $gu$ is a lift of $gx$ and $G(gu)=G(u)$.
\item \label{g4}
Conversely, if two configurations $x,x'\in\Conf_\ell(S^n)$ admit lifts
$u,u'$ such that $G(u)=G(u')$, then there exists $g\in\Mob(S^n)$ with $x'=gx$.
\end{enumerate}
Therefore, the congruence class of $G(u)$ modulo positive diagonal scaling is a
complete, $S_\ell$-equivariant M\"obius invariant.
\end{lemma}

\begin{proof}
Part \ref{g1} is \eqref{eq:chordal} together with $x_i\ne x_j$, after rescaling, and
\ref{g2}, \ref{g3} are immediate. For \ref{g4}, let $U=\spn\{u_i\}$. Since $u_1,u_2$ are
non-collinear null vectors with $\langle u_1,u_2\rangle<0$, they span a
hyperbolic plane $H\subseteq U$ of signature $(1,1)$, on which the form is
non-degenerate; hence $U=H\perp(U\cap H^\perp)$. Since the ambient space
$\R^{1,n+1}$ has signature $(1,n+1)$, the orthogonal complement $H^\perp$ is
positive definite, so the inner product restricted to $U$ is non-degenerate; by
the same argument, so is its restriction to $U'=\spn\{u_i'\}$. As $G(u)=G(u')$ and
the form on $U'$ is non-degenerate, every linear relation among the $u_i$ holds
among the $u_i'$, so $u_i\mapsto u_i'$ extends to a linear isometry $U\to U'$. By
Witt's extension theorem, there exists an isometry $g\in\O(1,n+1)$ mapping $u_i$
to $u_i'$ for all $i$. Since $g$ maps the
future null vector $u_1$ to $u_1'$, we have $g\in\O^+(1,n+1)=\Mob(S^n)$, whence
$gx=x'$.
\end{proof}

\subsection{Rank and span in Minkowski space}

\begin{proposition}
\label{prop:rank}
Let $x\in\Conf_\ell(S^n)$ have $\spn(x)=r$, and let $u$ be any lift of $x$. Then
\[
\rank G(u)=r+2,
\]
and the inertia of $G(u)$ is $(r+1,1)$, with $r+1$ positive and one negative
eigenvalue. In particular, $\spn(x)\le\min(\ell-2,n)$.
\end{proposition}

\begin{proof}
With $U=\spn\{u_i\}$ as in the proof of Lemma \ref{lem:gram}, the form restricted
to $U$ is non-degenerate of signature $(\dim U-1,1)$, so $U\cong\R^{1,\dim U-1}$
and $\rank G(u)=\dim U$, with the stated inertia. The projectivized null cone of
$U$ is a round subsphere of $S^n$ of dimension $\dim U-2$ containing every $x_i$;
conversely, a round subsphere containing all the $x_i$ is the projectivized null
cone of a subspace containing every $u_i$, hence containing $U$. So the
projectivized null cone of $U$ is $\Sigma(x)$, and $\dim U=r+2$. The matrix
bounds $\rank G\le\ell$ and $\dim U\le n+2$ yield the span bound.
\end{proof}

\begin{lemma}
\label{lem:free}
Let $\ell\ge3$ and let $x\in\Conf_\ell(S^n)$ have $\spn(x)=n$. Then the
stabilizer of $x$ in $\Mob(S^n)$ is trivial.
\end{lemma}

\begin{proof}
Let $gx=x$ and let $u$ be a lift of $x$. Then $gu_i=\lambda_iu_i$ with
$\lambda_i>0$, and $\langle u_i,u_j\rangle=\lambda_i\lambda_j\langle
u_i,u_j\rangle$ with $\langle u_i,u_j\rangle\ne0$ for $i\ne j$, so
$\lambda_i\lambda_j=1$ for all $i\ne j$. Since $\ell\ge3$, every $\lambda_i=1$.
By Proposition \ref{prop:rank} the $u_i$ span a subspace of dimension $n+2$, that
is, all of $\R^{1,n+1}$, so $g=\id$.
\end{proof}

\subsection{The root-at-\texorpdfstring{$\ell$}{l} chart}
\label{subsec:root}
Fixing the pairing with a designated lift recovers the convex model:

\begin{lemma}
\label{lem:horo}
Fix $e\in\Lcone$, and set $H_e\coloneqq\{v\in\Lcone:\langle v,e\rangle=-1\}$.
Then $H_e$ is isometric to Euclidean space $\R^n$ via
$w\mapsto v(w)\coloneqq\tfrac12|w|^2e+f+w$, where $f\in\Lcone$ satisfies
$\langle e,f\rangle=-1$ and $w\in\{e,f\}^\perp$. Under this map,
\[
\langle v(w),v(w')\rangle=-\tfrac12|w-w'|^2.
\]
A different choice of $f$ changes the bijection by a Euclidean isometry, and
replacing $e$ by $\mu e$, and each $v\in H_e$ by $\mu^{-1}v\in H_{\mu e}$,
multiplies all mutual distances by $\mu^{-1}$.
\end{lemma}

\begin{proof}
Since $\spn(e,f)$ is hyperbolic, its orthogonal complement $E=\{e,f\}^\perp$ is
positive definite. Writing $v=\alpha e+\beta f+w$ with $w\in E$, the condition
$\langle v,e\rangle=-1$ forces $\beta=1$, and $\langle v,v\rangle=0$ yields
$\alpha=\tfrac12|w|^2$. The distance identity is
\[
\langle v(w),v(w')\rangle=-\tfrac12|w|^2-\tfrac12|w'|^2+\langle w,w'\rangle
=-\tfrac12|w-w'|^2 .
\]
Two choices of $f$ give two parametrizations of $H_e$ satisfying the same distance
identity, so the transition map preserves distances and is a Euclidean isometry.
Finally $\langle\mu^{-1}v,\mu^{-1}v'\rangle=\mu^{-2}\langle v,v'\rangle$.
\end{proof}

Choosing $e$ to be a lift of $x_\ell$ and normalizing $u_i\in H_e$ for
$i<\ell$, Lemma \ref{lem:horo} turns $x_1,\dots,x_{\ell-1}$ into a configuration
$w_1,\dots,w_{\ell-1}$ in $\R^n$, well defined up to $\Sim(n)$, and
\begin{equation}
\label{eq:rootedgram}
-2\,G(u)=\begin{pmatrix}A&2\cdot\bone\\2\cdot\bone^{\mathsf T}&0\end{pmatrix},
\qquad A_{ij}=|w_i-w_j|^2 .
\end{equation}
So the principal $(\ell-1)\times(\ell-1)$ submatrix of $-2G(u)$ is the squared-distance
matrix $A$ of Step 3 of Theorem \ref{thm:model}, and $\Delta_\ell$ is what remains
after the further normalization $\sigma=1$. The convex model $\Delta_\ell$ is
therefore the light-cone invariant rooted at the puncture $\ell$: it is convex
because fixing the pairing with $e$ replaces the null cone by the affine
Euclidean space $H_e$.

\subsection{The symmetric mass normalization}
\label{subsec:mass}
Write $\Sym^\ell_0$ for the space of real symmetric $\ell\times\ell$ matrices with
zero diagonal, with the inner product $\langle a,b\rangle=\sum_{i<j}a_{ij}b_{ij}$,
let $\varpi\colon\R^\ell\to\Sym^\ell_0$, $\varpi(a)_{ij}=a_i+a_j$ for $i\ne j$, and
put
\[
\Hh\coloneqq\Bigl\{\nu\in\Sym^\ell_0 : \textstyle\sum_{j}\nu_{ij}=0\ \text{for
every}\ i\Bigr\},\qquad \Lambda_\ell\coloneqq\varpi(\R^\ell).
\]
Let $\ell\ge3$. Since $\langle\nu,\varpi(a)\rangle=\sum_ia_i\sum_j\nu_{ij}$, the space
$\Hh$ is the orthogonal complement of $\Lambda_\ell$ in $\Sym^\ell_0$. The map $\varpi$
is injective, since
$2a_i=\varpi(a)_{ij}+\varpi(a)_{ik}-\varpi(a)_{jk}$ for distinct $i,j,k$, so
$\dim\Hh=\binom\ell2-\ell=D_0$. Let $P$ be the orthogonal
projection of $\Sym^\ell_0$ onto $\Hh$. Congruence of $G(u)$ by the diagonal matrix
with positive entries $\lambda_i$ adds the element $\varpi(\log\lambda)$ of
$\Lambda_\ell$ to the entrywise logarithm of $-2G(u)$.

\begin{proposition}
\label{prop:massnorm}
Let $\ell\ge3$ and $x\in\Conf_\ell(S^n)$. There exists a unique lift $u$ of $x$
such that the matrix $M(x)\coloneqq-2\,G(u)$ satisfies
$\prod_{j\ne i}M(x)_{ij}=1$ for every $i$, and, with $\log$ taken entrywise off the
diagonal,
\begin{equation}
\label{eq:logM}
\log M(x)=P\bigl(\log(-2G(u'))\bigr)\qquad\text{for every lift $u'$ of $x$}.
\end{equation}
The matrix $M(x)$ has zero diagonal, positive off-diagonal entries, rank equal to
$\spn(x)+2$, and inertia $(1,\spn(x)+1)$. The map $x\mapsto M(x)$ is a complete,
$S_\ell$-equivariant M\"obius invariant.
\end{proposition}

\begin{proof}
By Lemma \ref{lem:gram}\ref{g2}, the logarithms of the matrices $-2G(u')$, over all
lifts $u'$ of $x$, form a coset of $\Lambda_\ell$. It meets $\Hh=\Lambda_\ell^\perp$ in
exactly one point, the common image of its elements under $P$. The row-product
condition says that $\log M(x)\in\Hh$, so the matrix $M(x)$ exists, is unique, and
satisfies \eqref{eq:logM}, and the lift is unique because $\varpi$ is injective. The
remaining statements follow from Lemma \ref{lem:gram} and Proposition
\ref{prop:rank}, the inertia being negated because $M=-2G$.
\end{proof}

For $n\ge3$ this normalization is the one of \cite[Lemmas~2.1, 2.4, and~3.3]{BotI}.
There the mass matrix is $\eta=-\tfrac{n-2}2\log M(x)$, and $M(x)$ is its
Gram matrix $M(\eta)=e^{-2\eta/(n-2)}$ \cite[Def.~3.2]{BotI}; since each determines
the other, we call $M(x)$ the mass matrix as well. We work with $M$ and with the
coordinate $\nu=-\tfrac12\log M$ of \S\ref{subsec:log} below, which are defined for
every $n\ge1$, whereas $\eta=(n-2)\nu$ degenerates at $n=2$. Applied to the lift \eqref{eq:rootedgram},
\eqref{eq:logM} expresses $\log M$ through the squared distances of the configuration
rooted at $\ell$. Conversely, rescaling the lift with $-2G(u)=M$ so that
$\langle u_i,u_\ell\rangle=-1$ for $i<\ell$ shows that, if $x$ corresponds to
$q\in\Delta_\ell\setminus C_\ell$ under Theorem \ref{thm:model}, then $d_{ij}(q)$ is
$M_{ij}M_{i\ell}^{-1}M_{j\ell}^{-1}$ divided by the sum of these numbers over
$i<j<\ell$. This is the dictionary between the two normalizations.

\subsection{Logarithmic coordinates and the tropical limit}
\label{subsec:log}
Put $\nu(x)\coloneqq-\tfrac12\log M(x)\in\Hh$, with $\nu_{ii}=0$. By Proposition
\ref{prop:massnorm}, $\nu$ is an injective, $S_\ell$-equivariant map from
$\Mcal_\ell(S^n)$ to $\Hh\cong\R^{D_0}$, where $S_\ell$ acts on $\Hh$ by permuting
indices. Via $\Hh=\Lambda_\ell^\perp$, the space $\Hh$ is canonically
$\Sym^\ell_0/\Lambda_\ell\cong\R^{\binom\ell2}/\R^\ell$, which is the ambient space
of the tropical moduli space $\trop M_{0,\ell}$ of \cite{SpSt}. For
$\nu\in\Sym^\ell_0$ we write $e^{-2\nu}$ for the matrix with entries
$e^{-2\nu_{ij}}$ off the diagonal and zeros on it.

\begin{proposition}
\label{prop:Rell}
Let $\ell\ge4$ and put
\[
R_\ell\coloneqq\bigl\{\nu\in\Hh : e^{-2\nu}\ \text{has exactly one positive
eigenvalue}\bigr\}.
\]
\begin{enumerate}[label=\textup{(\roman*)},leftmargin=*,itemsep=1.5pt]
\item \label{r1}
$R_\ell$ is a closed $S_\ell$-invariant subset of $\Hh$. For every
$n\ge\ell-2$ the map $\nu$ is a homeomorphism of $\Mcal_\ell(S^n)$ onto $R_\ell$,
and for $n<\ell-2$ it is a homeomorphism onto
$\{\nu\in R_\ell:\rank e^{-2\nu}\le n+2\}$.
\item \label{r2}
The frontier of $R_\ell$ in $\Hh$ is
$\nu\bigl(\Mcal_\ell(S^{\ell-3})\bigr)=\{\nu\in R_\ell:\det e^{-2\nu}=0\}$, and its
interior is $\nu(T_{\ell-2})$.
\end{enumerate}
\end{proposition}

For $n\ge3$, part \ref{r1} is \cite[Thm.~3.6]{BotI}, and for $\ell=5$ part \ref{r2} is
\cite[Thm.~5.2]{BotI}.

\begin{proof}
\ref{r1} The matrix $e^{-2\nu}$ has zero trace and positive off-diagonal entries, so
it has at least one positive eigenvalue; hence $R_\ell$ is closed, and it is clearly
$S_\ell$-invariant. If $\nu\in R_\ell$ and $e^{-2\nu}$ has rank $r+2$ with $r\le n$,
which is automatic for $n\ge\ell-2$, then $-\tfrac12e^{-2\nu}$ is the Gram matrix of
null vectors $u_1,\dots,u_\ell$ in a copy of $\R^{1,r+1}\subseteq\R^{1,n+1}$, with
pairwise negative products; after a common sign change they lie on distinct rays of
$\Lcone$, and by the uniqueness in Proposition \ref{prop:massnorm} the resulting
configuration $x$ satisfies $\nu(x)=\nu$. With Proposition \ref{prop:rank}, this
shows that $\nu$ maps $\Mcal_\ell(S^n)$ bijectively onto the stated sets. The
inverse is continuous, since composed with Theorem \ref{thm:model} it is given by
the formula for $d_{ij}(q)$ in terms of $M=e^{-2\nu}$ recalled after Proposition
\ref{prop:massnorm}.

\ref{r2} By \ref{r1} and Theorem \ref{thm:model}, $R_\ell$ is homeomorphic to
$\Delta_\ell\setminus C_\ell$, a topological $D_0$-manifold with boundary
$\partial\Delta_\ell\setminus C_\ell$ and interior $\Int\Delta_\ell$, which
correspond to $\nu(\Mcal_\ell(S^{\ell-3}))$ and $\nu(T_{\ell-2})$. Since
$\dim\Hh=D_0$, invariance of domain shows that points of the manifold interior are
interior points of $R_\ell$ in $\Hh$, while a point of $R_\ell$ that is interior in
$\Hh$ has a Euclidean neighborhood in $R_\ell$ and so is not a manifold boundary
point. Finally $T_{\ell-2}$ is the locus $\rank M=\ell$, that is,
$\det M\ne0$.
\end{proof}

To describe $R_\ell$ at infinity we need the space of trees. A \emph{split} of
$[\ell]$ is an unordered pair $\{A,A^c\}$ with $2\le|A|\le\ell-2$, and two splits
$\{A,A^c\}$, $\{B,B^c\}$ are \emph{compatible} if one of $A\cap B$, $A\cap B^c$,
$A^c\cap B$, $A^c\cap B^c$ is empty. The \emph{space of phylogenetic trees}
$\Delta_{0,\ell}$ is the simplicial complex whose vertices are the splits of
$[\ell]$ and whose simplices are the sets of pairwise compatible splits. It has
dimension $\ell-4$, it is the link of the origin in the space of phylogenetic
trees of \cite{BHV}, and $S_\ell$ acts on it. For a split let
$\delta_A\in\Sym^\ell_0$ be its cut matrix, $(\delta_A)_{ij}=1$ if the split
separates $i$ and $j$ and $0$ otherwise. We say that $d\in\Sym^\ell_0$ satisfies
the \emph{four-point condition} if for all distinct $i,j,k,l$ the largest of the
three numbers $d_{ij}+d_{kl}$, $d_{ik}+d_{jl}$, $d_{il}+d_{jk}$ occurs at least
twice, and we put
\[
\Tcal_\ell\coloneqq\{d\in\Hh: \text{$d$ satisfies the four-point condition}\}.
\]
The four-point condition is invariant under $\Lambda_\ell$, so $\Tcal_\ell$ is the
image in $\Hh\cong\Sym^\ell_0/\Lambda_\ell$ of the set of tree metrics. By
Buneman's theorem \cite{Bun}, it is the union, over the simplices
$\{A_1,\dots,A_r\}$ of $\Delta_{0,\ell}$, of the simplicial cones
$\sum_s\R_{\ge0}P(\delta_{A_s})$, and its link is $S_\ell$-equivariantly
homeomorphic to $\Delta_{0,\ell}$; this is the tropical moduli space
$\trop M_{0,\ell}$ \cite[\S4]{SpSt}, see also \cite[Prop.~3.10]{BotII}.

\begin{lemma}
\label{lem:ptolemy}
Let $x\in\Conf_\ell(S^n)$ and $d=-\nu(x)$. For distinct $i,j,k,l$, the largest of
the three numbers $d_{ij}+d_{kl}$, $d_{ik}+d_{jl}$, $d_{il}+d_{jk}$ exceeds the
second largest by at most $\log2$.
\end{lemma}

\begin{proof}
The normalized lift is $u_a=\lambda_a\hat x_a$ with $\lambda_a>0$, so
$M_{ab}=\lambda_a\lambda_b|x_a-x_b|^2$ by \eqref{eq:chordal}. Since $e^{2d}=M$
off the diagonal,
$e^{d_{ij}+d_{kl}}=(\lambda_i\lambda_j\lambda_k\lambda_l)^{1/2}\,|x_i-x_j|\,|x_k-x_l|$,
and similarly for the other two pairings. By Ptolemy's inequality for four points
of $\R^{n+1}$, each of the three products of distances is at most the sum of the
other two. So if $s_1\ge s_2\ge s_3$ are the three numbers, then
$e^{s_1}\le e^{s_2}+e^{s_3}\le2e^{s_2}$.
\end{proof}

\begin{theorem}
\label{thm:tropical}
Let $\ell\ge4$, and let
$R_\ell^\infty\coloneqq\{\lim_kt_k^{-1}\nu_k : \nu_k\in R_\ell,\ t_k\to\infty\}$
be the asymptotic cone of $R_\ell$. Then $R_\ell^\infty=-\Tcal_\ell$. In
particular, the link of $R_\ell^\infty$ is $S_\ell$-equivariantly homeomorphic to
the space of phylogenetic trees $\Delta_{0,\ell}$.
\end{theorem}

\begin{proof}
For distinct $i,j,k,l$ let $g_{ijkl}(d)$ be the largest of the three numbers of
Lemma \ref{lem:ptolemy} minus the second largest. It is continuous and positively
homogeneous of degree one, and $g_{ijkl}(-\nu)\le\log2$ on $R_\ell$ by Lemma
\ref{lem:ptolemy} and Proposition \ref{prop:Rell}. So if $v=\lim t_k^{-1}\nu_k$
then $g_{ijkl}(-v)=\lim t_k^{-1}g_{ijkl}(-\nu_k)=0$, and $-v\in\Tcal_\ell$.

Conversely, let $-v=\sum_sc_sP(\delta_{A_s})$ with $c_s>0$ and
$\{A_1,\dots,A_r\}$ a simplex of $\Delta_{0,\ell}$; every nonzero point of
$\Tcal_\ell$ has this form for a suitable simplex, and $0\in R_\ell^\infty$
trivially. Choose each $A_s$ so that $\ell\notin A_s$; compatibility then says that
any two of the $A_s$ are nested or disjoint. We let the punctures collide on a line
according to this family, with relative scale $e^{-tc_s}$ for the cluster $A_s$.

Let $\mathcal A=\{A_1,\dots,A_r,[\ell-1]\}$, and for $B\in\mathcal A$ let $h(B)$ be the
sum of the numbers $c_s$ with $A_s\supseteq B$. The \emph{children} of $B$ are the maximal
elements of $\mathcal A$ properly contained in $B$ and the elements of $B$ that lie in
none of these. Number the children of $B$ by $0,1,2,\dots$, and for $i\in B$ let
$p_B(i)$ be the number of the child containing $i$. For $t>0$ put
\[
w_i(t)=\sum_{B\in\mathcal A,\ B\ni i}e^{-t\,h(B)}\,p_B(i),\qquad 1\le i\le\ell-1 .
\]
Let $i\ne j$, and let $B$ be the smallest element of $\mathcal A$ containing both. Then
$p_B(i)\ne p_B(j)$, while $p_{B'}(i)=p_{B'}(j)$ for $B'\supsetneq B$, and $h(B')>h(B)$
for $B'\subsetneq B$. So $|w_i(t)-w_j(t)|=e^{-t\,h(B)}(|p_B(i)-p_B(j)|+o(1))$ as
$t\to\infty$, and $h(B)$ is the sum of the numbers $c_s$ with $i,j\in A_s$. In
particular, for large $t$ the points $w_i(t)$ are distinct, and together with
$x_\ell=\infty$ they define a configuration $x(t)\in\Conf_\ell(S^1)$. By
\eqref{eq:rootedgram} and \eqref{eq:logM},
\[
\nu(x(t))=-\tfrac12P\bigl(\log(-2G(u))\bigr)=t\sum_sc_sP(\chi_{A_s})+O(1),
\]
where $\chi_A\in\Sym^\ell_0$ is the indicator of the pairs contained in $A$. Since
$\delta_A=\varpi(\bone_A)-2\chi_A$, where $\bone_A$ is the indicator vector of $A$, we
have $P(\chi_A)=-\tfrac12P(\delta_A)$, so $t^{-1}\nu(x(t))\to\tfrac12v$, and
$v\in R_\ell^\infty$. The last assertion follows from the description of
$\Tcal_\ell$ above.
\end{proof}

The proof shows that every direction in $R_\ell^\infty$ is already reached by
configurations on a circle. For $n\ge3$, the asymptotic expansion of $\nu$ used here is
contained in \cite[Thm.~A(ii)]{BotII}.

\begin{corollary}
\label{cor:nonconvex}
For $\ell\ge4$ the region $R_\ell$ is not convex.
\end{corollary}

\begin{proof}
If a closed set $R$ is convex, $\nu_0\in R$, and $v=\lim t_k^{-1}\nu_k$ with
$\nu_k\in R$, then $\nu_0+s(\nu_k-\nu_0)/t_k\in R$ for $t_k\ge s$, so
$\nu_0+sv\in R$ for all $s\ge0$; applying this twice shows that the asymptotic cone
of $R$ is closed under addition. But $-P(\delta_A)$ and $-P(\delta_B)$ lie in
$R_\ell^\infty$ for the splits $A=\{1,2\}$ and $B=\{1,3\}$, while their sum does
not: for $d=\delta_A+\delta_B$ the three four-point sums at $(1,2,3,4)$ are
$d_{12}+d_{34}=2$, $d_{13}+d_{24}=2$, and $d_{14}+d_{23}=4$, and subtracting an
element of $\Lambda_\ell$, as $P$ does, shifts the three four-point sums by a
common constant.
\end{proof}

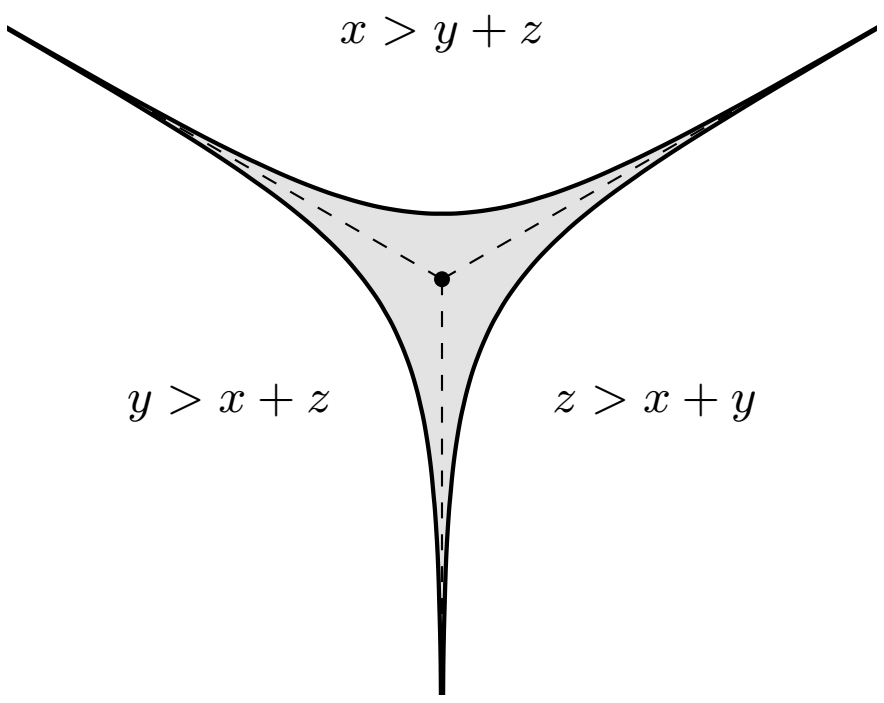
\begin{figure}[ht]
\centering
\begin{tikzpicture}[scale=1.25,font=\footnotesize]
\clip (-2.3,-2.2) rectangle (2.3,2.2);
\fill[gray!22] (-2.3,-2.2) rectangle (2.3,2.2);
\foreach \t in {0,120,240}
  \fill[white,rotate=\t] plot coordinates {(5.196,3.000) (5.053,2.917) (4.909,2.834) (4.766,2.752) (4.623,2.669) (4.479,2.586) (4.336,2.503) (4.193,2.421) (4.049,2.338) (3.906,2.255) (3.763,2.172) (3.619,2.090) (3.476,2.007) (3.333,1.924) (3.189,1.842) (3.046,1.759) (2.903,1.676) (2.759,1.594) (2.616,1.512) (2.473,1.429) (2.329,1.347) (2.186,1.265) (2.043,1.184) (1.899,1.103) (1.756,1.022) (1.613,0.943) (1.469,0.865) (1.326,0.788) (1.183,0.714) (1.039,0.643) (0.987,0.619) (0.935,0.595) (0.883,0.571) (0.831,0.548) (0.779,0.526) (0.727,0.505) (0.675,0.485) (0.624,0.466) (0.572,0.448) (0.520,0.432) (0.468,0.416) (0.416,0.402) (0.364,0.389) (0.312,0.378) (0.260,0.369) (0.208,0.361) (0.156,0.355) (0.104,0.350) (0.052,0.347) (0.000,0.347) (-0.052,0.347) (-0.104,0.350) (-0.156,0.355) (-0.208,0.361) (-0.260,0.369) (-0.312,0.378) (-0.364,0.389) (-0.416,0.402) (-0.468,0.416) (-0.520,0.432) (-0.572,0.448) (-0.624,0.466) (-0.675,0.485) (-0.727,0.505) (-0.779,0.526) (-0.831,0.548) (-0.883,0.571) (-0.935,0.595) (-0.987,0.619) (-1.039,0.643) (-1.183,0.714) (-1.326,0.788) (-1.469,0.865) (-1.613,0.943) (-1.756,1.022) (-1.899,1.103) (-2.043,1.184) (-2.186,1.265) (-2.329,1.347) (-2.473,1.429) (-2.616,1.512) (-2.759,1.594) (-2.903,1.676) (-3.046,1.759) (-3.189,1.842) (-3.333,1.924) (-3.476,2.007) (-3.619,2.090) (-3.763,2.172) (-3.906,2.255) (-4.049,2.338) (-4.193,2.421) (-4.336,2.503) (-4.479,2.586) (-4.623,2.669) (-4.766,2.752) (-4.909,2.834) (-5.053,2.917) (-5.196,3.000)} -- (0,9) -- cycle;
\foreach \t in {0,120,240}
  \draw[thick,rotate=\t] plot[smooth] coordinates {(5.196,3.000) (5.053,2.917) (4.909,2.834) (4.766,2.752) (4.623,2.669) (4.479,2.586) (4.336,2.503) (4.193,2.421) (4.049,2.338) (3.906,2.255) (3.763,2.172) (3.619,2.090) (3.476,2.007) (3.333,1.924) (3.189,1.842) (3.046,1.759) (2.903,1.676) (2.759,1.594) (2.616,1.512) (2.473,1.429) (2.329,1.347) (2.186,1.265) (2.043,1.184) (1.899,1.103) (1.756,1.022) (1.613,0.943) (1.469,0.865) (1.326,0.788) (1.183,0.714) (1.039,0.643) (0.987,0.619) (0.935,0.595) (0.883,0.571) (0.831,0.548) (0.779,0.526) (0.727,0.505) (0.675,0.485) (0.624,0.466) (0.572,0.448) (0.520,0.432) (0.468,0.416) (0.416,0.402) (0.364,0.389) (0.312,0.378) (0.260,0.369) (0.208,0.361) (0.156,0.355) (0.104,0.350) (0.052,0.347) (0.000,0.347) (-0.052,0.347) (-0.104,0.350) (-0.156,0.355) (-0.208,0.361) (-0.260,0.369) (-0.312,0.378) (-0.364,0.389) (-0.416,0.402) (-0.468,0.416) (-0.520,0.432) (-0.572,0.448) (-0.624,0.466) (-0.675,0.485) (-0.727,0.505) (-0.779,0.526) (-0.831,0.548) (-0.883,0.571) (-0.935,0.595) (-0.987,0.619) (-1.039,0.643) (-1.183,0.714) (-1.326,0.788) (-1.469,0.865) (-1.613,0.943) (-1.756,1.022) (-1.899,1.103) (-2.043,1.184) (-2.186,1.265) (-2.329,1.347) (-2.473,1.429) (-2.616,1.512) (-2.759,1.594) (-2.903,1.676) (-3.046,1.759) (-3.189,1.842) (-3.333,1.924) (-3.476,2.007) (-3.619,2.090) (-3.763,2.172) (-3.906,2.255) (-4.049,2.338) (-4.193,2.421) (-4.336,2.503) (-4.479,2.586) (-4.623,2.669) (-4.766,2.752) (-4.909,2.834) (-5.053,2.917) (-5.196,3.000)};
\foreach \t in {30,150,270} \draw[dashed] (0,0) -- (\t:4);
\fill (0,0) circle (1.2pt);
\node at (90:1.3) {$x>y+z$};
\node at (210:1.3) {$y>x+z$};
\node at (330:1.3) {$z>x+y$};
\end{tikzpicture}
\caption{The region $-R_4$ of Example \ref{ex:l4trop} in the plane
$\alpha+\beta+\gamma=0$ (shaded), with $x=e^{2\alpha}$, $y=e^{2\beta}$,
$z=e^{2\gamma}$. It is the complement of the three open convex sets on which one
of the Ptolemy inequalities fails. Its frontier consists of the three arcs of
$\Mcal_4(S^1)$, and it is asymptotic to the tropical line $\trop M_{0,4}$
(dashed). The center is the regular tetrahedron.}
\label{fig:tripod}
\end{figure}

\begin{example}
\label{ex:l4trop}
For $\ell=4$ the row-sum conditions force $\nu_{12}=\nu_{34}$, $\nu_{13}=\nu_{24}$,
$\nu_{14}=\nu_{23}$, so $\mathcal H_4\cong\{(\alpha,\beta,\gamma):\alpha+\beta+\gamma=0\}$
with $d=-\nu$ having entries $\alpha,\beta,\gamma$ on the three pairings. With
$x=e^{2\alpha}$, $y=e^{2\beta}$, $z=e^{2\gamma}$ the eigenvalues of $e^{-2\nu}$ are
$x+y+z$, $x-y-z$, $-x+y-z$, $-x-y+z$, so $-R_4$ is cut out by the Ptolemy
inequalities $x\le y+z$, $y\le x+z$, $z\le x+y$, as in \cite[Prop.~5.1]{BotI}.
Thus $-R_4$ is the plane minus the three pairwise disjoint open sets
$\{e^{2\beta-2\alpha}+e^{2\gamma-2\alpha}<1\}$ and its two images under $S_3$,
each of which is convex, being a sublevel set of a convex function. Its frontier
consists of the three curves of equality, which are the three arcs of
$\Mcal_4(S^1)$ by Proposition \ref{prop:Rell}\ref{r2}. The cone $\Tcal_4$ is the
tripod $\{\max(\alpha,\beta,\gamma)\ \text{attained twice}\}$, the tropical line
$\trop M_{0,4}$, and $\Tcal_4\subseteq-R_4\subseteq\{\text{largest of }
\alpha,\beta,\gamma\ \text{minus the second largest}\le\tfrac12\log2\}$. So $R_4$
is a thickened tripod, and its three ends run along the three rays of
$\trop M_{0,4}$; see Figure \ref{fig:tripod}.
\end{example}

\section{The Collision Locus and the Critical Case: Proof of Theorem B}
\label{sec:collision}
\label{sec:groups}

In this section we determine the homotopy type of the collision locus
$C_\ell\subseteq\partial\Delta_\ell$, construct an explicit basis for its top
non-vanishing homology, and compute the compactly supported cohomology groups
$H^*_c(\Mcal_\ell(S^{\ell-3});\Q)$, establishing the first statement of
Theorem~\ref{thmB}. We then analyze the action of $S_\ell$ on the middle group.

\subsection{The complex of disconnected graphs}
Let $\Ncal_k$ be the abstract simplicial complex whose vertices are the edges of
the complete graph $K_k$, and whose faces are the edge sets $S\subseteq E(K_k)$
for which the subgraph $([k],S)$ is \emph{disconnected}.

\begin{lemma}
\label{lem:Ncomb}
Let $k\ge3$. The facets of $\Ncal_k$ are the subgraphs $K_A\sqcup K_{A^c}$ for
nonempty proper subsets $A\subsetneq[k]$; there are $2^{k-1}-1$ such facets, of
dimension $\binom{|A|}2+\binom{k-|A|}2-1$. Consequently, $\Ncal_k$ has $\binom k2$
vertices, $\dim\Ncal_k=\binom{k-1}2-1$, and $\Ncal_k$ is connected if and only if
$k\ge4$.
\end{lemma}

\begin{proof}
Any disconnected graph on $[k]$ is contained in $K_A\sqcup K_{A^c}$ for some
partition $[k]=A\sqcup A^c$. Adding any edge between $A$ and $A^c$ connects the
two components, so these subgraphs form the maximal faces. The dimension count
follows from the convexity of $a\mapsto\binom a2+\binom{k-a}2$. For connectivity,
when $k\ge5$, any two edges span at most four vertices and thus form a face; for
$k=4$, any pair of edges forms a disconnected subgraph; while for $k=3$,
$\Ncal_3$ consists of three isolated vertices.
\end{proof}

\begin{lemma}
\label{lem:Vass}
For $k\ge3$, the complex $\Ncal_k$ is homotopy equivalent to the order complex of
the proper part $\overline\Pi_k=\Pi_k\setminus\{\hat0,\hat1\}$ of the partition
lattice of $[k]$. Consequently, $\Ncal_k\simeq\bigvee_{(k-1)!}S^{\,k-3}$.
\end{lemma}

\begin{proof}
Let $P$ be the poset of nonempty faces of $\Ncal_k$, ordered by inclusion. Define
an order-preserving map $\phi\colon P\to\overline\Pi_k$ by sending an edge set
$S$ to the partition of $[k]$ into the connected components of $([k],S)$. For any
$\pi\in\overline\Pi_k$ with blocks $B_1,\dots,B_r$, the fiber subposet
$\phi^{-1}((\overline\Pi_k)_{\le\pi})$ consists of all nonempty subsets of
$\bigsqcup_{i}E(K_{B_i})$, which is the face poset of a simplex and therefore
contractible. By Quillen's fiber lemma \cite{Qui}, $\phi$ is a homotopy
equivalence. The order complex $\Delta(\overline\Pi_k)$ has the homotopy type of a
wedge of $|\mu_{\Pi_k}(\hat0,\hat1)|=(k-1)!$ spheres of dimension $k-3$: its
homology is Folkman's theorem \cite{Fol}, and the homotopy type follows from the
shellability of geometric lattices \cite{Bjo80}; see \cite{Wa}.
\end{proof}

The homotopy type of $\Ncal_k$ is classical: it is the case $i=1$ of the complexes
of not $i$-connected graphs of \cite{BBLSW}, and is usually credited to Vassiliev
\cite{Vas}. We have recorded the short derivation because it is the same kind of
argument as the nerve theorem, and because the poset model is what produces the
explicit cycles below.

\begin{theorem}
\label{thm:nerve}
The collision locus $C_\ell$ is homotopy equivalent to $\Ncal_{\ell-1}$. In
particular,
\[
C_\ell \simeq\bigvee_{(\ell-2)!}S^{\,\ell-4},
\qquad
\chi(C_\ell)=1+(-1)^{\ell-4}(\ell-2)!.
\]
\end{theorem}

\begin{proof}
For any subset of edges $S\subseteq E(K_{\ell-1})$, let
$F_S\coloneqq \bigcap_{e\in S}F_e$. A form $q\in\Delta_\ell$ lies in $F_S$ if and
only if it vanishes on $v_e$ for all $e\in S$. The vectors $v_e=e_i-e_j$ for
$e\in S$ span a subspace of $W$ of dimension $(\ell-1)-c(S)$, where $c(S)$ is the
number of connected components of $([\ell-1],S)$. Thus
\[
\dim\bigl(W/\langle v_e:e\in S\rangle\bigr)=c(S)-1.
\]
Hence $F_S\ne\emptyset$ if and only if $c(S)\ge2$, which means precisely that
$S$ is a face of $\Ncal_{\ell-1}$. Each nonempty intersection $F_S$ is compact
and convex, hence contractible. By the nerve theorem for convex coverings
\cite{Bor}, $C_\ell\simeq\Ncal_{\ell-1}$. Applying Lemma \ref{lem:Vass} with
$k=\ell-1$ yields the result.
\end{proof}

\begin{remark}
\label{rem:treespace}
By a theorem of Ardila and Klivans \cite{AK}, the order complex
$\Delta(\overline\Pi_{\ell-1})$ is a subdivision of the space of phylogenetic trees
$\Delta_{0,\ell}$ of \S\ref{subsec:log}, the leaf $\ell$ serving as the root: a
chain of partitions of $[\ell-1]$ is carried into the simplex spanned by the splits
$\{B,B^c\}$ with $B$ a block of size at least $2$ of some member of the chain. The
same subdivision arises in the work of Feichtner \cite{Fei}, who identifies
$\Delta_{0,\ell}$ with the nested set complex of the partition lattice for its minimal
building set, without the cone point, and obtains the order complex from it by stellar
subdivisions; see also \cite{FS}. The
subdivision is $S_{\ell-1}$-equivariant, so Theorem \ref{thm:nerve} and Lemma
\ref{lem:Vass} give $S_{\ell-1}$-equivariant homotopy equivalences
\[
C_\ell\simeq\Ncal_{\ell-1}\simeq\Delta(\overline\Pi_{\ell-1})\cong\Delta_{0,\ell}.
\]
The collision locus of the rooted model and the link at infinity of the symmetric
model (Theorem \ref{thm:tropical}) are therefore the same space, but only the
second carries an action of $S_\ell$. In particular
$\Delta_{0,\ell}\simeq\bigvee_{(\ell-2)!}S^{\ell-4}$, as shown by Robinson and
Whitehouse, who call it the space of fully grown $(\ell-1)$-trees
\cite[Prop.~1.2, Thm.~1.5]{RW}; see also \cite{Vog}.
\end{remark}

\subsection{Explicit cycles}

\begin{lemma}
\label{lem:paths}
Let $P$ be a Hamiltonian path $w_1-w_2-\cdots-w_k$ in $K_k$, with edge set
$E(P)=\{e_1,\dots,e_{k-1}\}$. Then every proper subset of $E(P)$ is a face of
$\Ncal_k$, whereas $E(P)$ is not. Thus the boundary of the simplex on $E(P)$
defines a subcomplex
\[
\Theta_P\coloneqq \partial\Delta^{k-2} \cong S^{\,k-3} \subseteq \Ncal_k.
\]
Under the equivalence of Lemma \ref{lem:Vass}, $\Theta_P$ maps isomorphically
onto the subposet of interval partitions of the word $w$, and $[\Theta_P]$
corresponds to the fundamental cycle $\Pi_w\in\widetilde H_{k-3}(\overline\Pi_k)$.
\end{lemma}

\begin{proof}
Deleting any edge from a spanning path disconnects the graph, while the path
itself is connected. Nonempty proper subsets $S\subsetneq E(P)$ correspond to
cut-sets of $w$, and $\phi(S)$ is the partition into intervals of $w$. This yields
an isomorphism from $\Theta_P$ onto the proper part of the Boolean lattice on the
$k-1$ cuts, whose order complex is $S^{k-3}$.
\end{proof}

\begin{proposition}
\label{prop:basis}
The homology classes $[\Theta_P]$, as $P$ ranges over the $k!/2$ Hamiltonian
paths of $K_k$, span $\widetilde H_{k-3}(\Ncal_k;\Q)$. Furthermore, those paths
having the vertex $1$ as an endpoint form a basis of dimension $(k-1)!$.
\end{proposition}

\begin{proof}
Hamiltonian paths of $K_k$ are words $w_1\cdots w_k$ up to reversal, and
$\Pi_{\bar w}=\pm\Pi_w$ for the reversed word $\bar w$, so Lemma \ref{lem:paths}
identifies the classes $[\Theta_P]$ with the fundamental cycles $\pm\Pi_w$. By
Bj\"orner's basis theorem for geometric lattices \cite{Bjo} (see \cite[\S4]{Wa}),
the cycles $\{\Pi_w:w_1=1\}$ form a basis of $\widetilde H_{k-3}(\overline\Pi_k)$.
A Hamiltonian path has $1$ as an endpoint exactly when it is $\Theta_P$ for a
unique word with $w_1=1$, reversal moving $1$ to the other end.
\end{proof}

\begin{corollary}
\label{cor:circular}
Deleting the puncture $\ell$ defines a natural bijection
\[
S_\ell/\mathrm{Dih}_\ell \longisom \{\text{Hamiltonian paths of }K_{\ell-1}\},
\]
both sets having cardinality $(\ell-1)!/2$. Thus $\widetilde H_{\ell-4}(C_\ell;\Q)$
admits a spanning set indexed by the $(\ell-1)!/2$ connected components of
$T_1=\Mcal_\ell(S^1)$, one for each dihedral order of the $\ell$ labels, and the
$(\ell-2)!$ components in which the punctures $1$ and $\ell$ are adjacent form a
basis.
\end{corollary}

\begin{proof}
A coset in $S_\ell/\mathrm{Dih}_\ell$ is a Hamiltonian cycle in $K_\ell$. Deleting the vertex
$\ell$ produces a Hamiltonian path in $K_{\ell-1}$, and reinserting $\ell$ between
its endpoints inverts the map. The cycles where $1$ and $\ell$ are adjacent
correspond to paths where $1$ is an endpoint, numbering
$\tfrac2{\ell-1}\cdot\tfrac{(\ell-1)!}2=(\ell-2)!$. The statement follows from
Proposition \ref{prop:basis} and Theorem \ref{thm:nerve}.
\end{proof}

\begin{remark}
The cell forms of \cite{BCS}, which span $H^{\ell-3}(M_{0,\ell}(\C);\Q)$, are also
indexed by dihedral orders, and the two $S_\ell$-modules are isomorphic (Remark
\ref{rem:M0l}).
\end{remark}

\subsection{The cohomology groups}
\label{subsec:critical-groups}

\begin{theorem}
\label{thm:H3}
For every $\ell\ge5$,
\[
H^k_c\bigl(\Mcal_\ell(S^{\ell-3});\Q\bigr)=
\begin{cases}
\Q^{(\ell-2)!}, & k=\ell-3,\\
\Q, & k=D,\\
0,&\text{otherwise,}
\end{cases}
\]
where $D=\binom{\ell-1}2-2$. For $\ell=4$, the two degrees coincide
($\ell-3=D=1$), and the group is $\Q^3$.
\end{theorem}

\begin{proof}
By Theorem \ref{thm:model}, we write $\partial\Delta_\ell\cong S^{D}$ as the
disjoint union of the closed subset $C_\ell$ and the open subset
$U=\Mcal_\ell(S^{\ell-3})$. We consider the long exact sequence of the pair with
compact supports:
\[
\begin{tikzcd}[column sep=13pt]
\cdots\ar[r]& H^k_c(U)\ar[r]& H^k(S^{D})\ar[r]&
H^k(C_\ell)\ar[r]&H^{k+1}_c(U)\ar[r]& H^{k+1}(S^{D})
\ar[r]&\cdots
\end{tikzcd}
\]
By Theorem \ref{thm:nerve}, $H^*(C_\ell;\Q)$ is $\Q$ in degree $0$,
$\Q^{(\ell-2)!}$ in degree $\ell-4$, and zero otherwise. For $\ell\ge5$, we have
$\ell-4\le D-2$, so the non-zero degrees of $H^*(C_\ell)$ and $H^*(S^D)$ are
disjoint except at degree $0$.

In degree $0$, since $C_\ell$ is connected for $\ell\ge5$ by Lemma
\ref{lem:Ncomb}, the restriction homomorphism $H^0(S^{D})\to H^0(C_\ell)$ is an
isomorphism. This implies $H^0_c(U)=H^1_c(U)=0$.

For $0<k<D-1$ with $k\ne\ell-4$, both $H^k(C_\ell)$ and $H^{k+1}(S^D)$ vanish,
yielding $H^{k+1}_c(U)=0$. At $k=\ell-4$, the exact sequence reduces to
$0\to H^{\ell-4}(C_\ell)\to H^{\ell-3}_c(U)\to 0$, which yields
$H^{\ell-3}_c(U)\cong\Q^{(\ell-2)!}$.

In top degree, since $H^{D-1}(C_\ell)=H^D(C_\ell)=0$, we obtain
$H^D_c(U)\cong H^D(S^D)=\Q$.

For $\ell=4$, the set $C_4$ consists of three discrete points and is
disconnected, and the homomorphism $H^0(S^1)\to H^0(C_4)=\Q^3$ has a
1-dimensional image, which gives $H^1_c(U)\cong\Q^2\oplus
H^1(S^1)=\Q^3$.
\end{proof}

\begin{corollary}
\label{cor:conj32}
For all $\ell\ge3$ and all $n\ge\ell-2$,
\[
\chi_c\bigl(\Mcal_\ell(S^n)\bigr)=(-1)^{\ell-3}(\ell-2)!.
\]
\end{corollary}

\begin{proof}
For $\ell=3$ the space is a point. For $\ell\ge4$ and $n\ge\ell-2$, Theorem \ref{thm:model} yields
$\Mcal_\ell(S^n)\cong\Delta_\ell\setminus C_\ell$. Since $\Delta_\ell$ and
$C_\ell$ are compact, the additivity of $\chi_c$ and Theorem \ref{thm:nerve}
imply:
\[
\chi_c(\Delta_\ell\setminus C_\ell)=\chi(\Delta_\ell)-\chi(C_\ell)
=1-\bigl(1+(-1)^{\ell-4}(\ell-2)!\bigr)=(-1)^{\ell-3}(\ell-2)!. \qedhere
\]
\end{proof}

\subsection{Fundamental classes}
For the top degree in the free range there is a uniform answer, which shows that
the absence of duality in Theorem \ref{thm:H3} is not an accident.

\begin{proposition}
\label{prop:fundclass}
Let $2\le n\le\ell-3$ and $D(n)\coloneqq n\ell-\binom{n+2}2=\dim\Mcal_\ell(S^n)$.
\begin{enumerate}[label=\textup{(\roman*)},leftmargin=*,itemsep=1.5pt]
\item \label{f1}
$T_n$ is a connected smooth manifold of dimension $D(n)$, open and dense in
$\Mcal_\ell(S^n)$, and its complement $\coprod_{r<n}T_r$ has dimension
$D(n-1)=D(n)-(\ell-n-1)\le D(n)-2$.
\item \label{f2}
$T_n$ is orientable if and only if $\ell+n$ is odd.
\item \label{f3}
$H^k_c(\Mcal_\ell(S^n);\Q)=0$ for $k>D(n)$, and
$H^{D(n)}_c(\Mcal_\ell(S^n);\Q)$ is $\Q$ if $\ell+n$ is odd and $0$ if $\ell+n$ is
even. In the first case $S_\ell$ acts on it by the character $\sgn^n$.
\end{enumerate}
\end{proposition}

\begin{proof}
\ref{f1} The group $\Mob(S^n)$ acts properly on $\Conf_\ell(S^n)$ for $\ell\ge3$, since
it acts transitively on ordered triples of distinct points with compact
stabilizer $\O(n-1)$. Let $\Conf^{(n)}\subseteq\Conf_\ell(S^n)$ be the subset of
configurations of span $n$; it is open, since the span is $\rank G(u)-2$ by
Proposition \ref{prop:rank}. By Lemma \ref{lem:free} the action on $\Conf^{(n)}$
is free, so $T_n=\Conf^{(n)}/\Mob(S^n)$ is a smooth manifold of dimension
$n\ell-\dim\Mob(S^n)=D(n)$. By Lemma \ref{lem:subsphere} and the same argument,
each $T_r$ with $1\le r<n$ is a manifold of dimension $D(r)$, and
$D(r)-D(r-1)=\ell-r-1>0$ for $r\le\ell-2$; this gives the dimension of the
complement. Since orbits have dimension at most $\dim\Mob(S^n)$, the complement of
$\Conf^{(n)}$ in the connected manifold $\Conf_\ell(S^n)$ is a closed semialgebraic
subset of codimension at least $\ell-n-1\ge2$. Hence $\Conf^{(n)}$ is connected
and dense, and so is $T_n$.

\ref{f2} Put $P=\Conf^{(n)}$ and $G=\Mob(S^n)$, orient $P$ as an open subset of
$(S^n)^\ell$, and let $\mathfrak g$ be the Lie algebra of $G$. For $p\in P$ the
orbit map identifies $\mathfrak g$ with $T_p(Gp)$, and
$dg(\xi\cdot p)=(\mathrm{Ad}_g\xi)\cdot gp$. So orientations of $P$ and of
$\mathfrak g$ orient $T_{[p]}T_n\cong T_pP/T_p(Gp)$, and $g\in G$ carries this
orientation at $[p]$ to $w(g)$ times itself, where
$w(g)=\operatorname{sign}\det(dg)\cdot\operatorname{sign}\det(\mathrm{Ad}_g)$.
Since $P$ is connected, $w\colon G\to\{\pm1\}$ is a homomorphism, trivial on the
identity component, and $T_n$ is orientable if and only if $w$ is trivial. Let
$\rho$ be the reflection of $S^n$ in a great $S^{n-1}$, which represents the other
component of $G$. It has degree $-1$ on each factor of $(S^n)^\ell$, so
$\operatorname{sign}\det(d\rho)=(-1)^\ell$. Its lift to $\O(1,n+1)$ is the
reflection in a spacelike vector, and $\mathfrak g\cong\Lambda^2\R^{1,n+1}$, on
which it has eigenvalue $-1$ with multiplicity $n+1$; so
$\operatorname{sign}\det(\mathrm{Ad}_\rho)=(-1)^{n+1}$. Hence
$w(\rho)=(-1)^{\ell+n+1}$.

\ref{f3} Let $Z=\coprod_{r<n}T_r$, a closed subset of dimension at most $D(n)-2$ by
\ref{f1}, so that $H^k_c(Z)=0$ for $k\ge D(n)-1$. The exact sequence
\[
\begin{tikzcd}[column sep=18pt]
H^{k-1}_c(Z)\ar[r]& H^k_c(T_n)\ar[r]& H^k_c(\Mcal_\ell(S^n))\ar[r]& H^k_c(Z)
\end{tikzcd}
\]
gives $H^k_c(\Mcal_\ell(S^n))\cong H^k_c(T_n)$ for $k\ge D(n)$, and $H^{D(n)}_c$
of the connected $D(n)$-manifold $T_n$ is $\Q$ or $0$ according as it is orientable or
not. Finally $\sigma\in S_\ell$ acts on $P$ by permuting the factors, with
$\operatorname{sign}\det(d\sigma)=\sgn(\sigma)^n$, commuting with $G$ and acting
trivially on $\mathfrak g$; so it acts on the orientation of $T_n$, hence on
$H^{D(n)}_c(T_n)$, by $\sgn(\sigma)^n$, and the isomorphism above is
$S_\ell$-equivariant.
\end{proof}

\begin{remark}
\label{rem:noduality}
For $n=2$ everything is explicit. Here
$\Mcal_\ell(S^2)=M_{0,\ell}(\C)/\mathrm{conj}$, so that
\[
H^*_c\bigl(\Mcal_\ell(S^2);\Q\bigr)=H^*_c\bigl(M_{0,\ell}(\C);\Q\bigr)^{\mathrm{conj}}.
\]
Complex
conjugation acts on $H^j(M_{0,\ell}(\C);\Q)$ by $(-1)^j$, the classes of the
forms $d\log(z_i-z_j)$ being anti-invariant, and on $H^{2\ell-6}_c$ by its degree
$(-1)^{\ell-3}$. Poincar\'e duality on the complex manifold $M_{0,\ell}(\C)$, whose
orientation is preserved by $S_\ell$, therefore gives isomorphisms of $S_\ell$-modules
\[
H^k_c\bigl(\Mcal_\ell(S^2);\Q\bigr)\cong
\begin{cases}
H^{2\ell-6-k}\bigl(M_{0,\ell}(\C);\Q\bigr),&k+\ell\ \text{odd},\\
0,&k+\ell\ \text{even},
\end{cases}
\]
where $\sum_j\dim H^j(M_{0,\ell}(\C))\,t^j=\prod_{k=2}^{\ell-2}(1+kt)$
\cite{Arn}.
Near the real locus $T_1$ the space is locally
$\R^{\ell-3}\times\mathrm{cone}(\RP^{\ell-4})$; for even $\ell$ the link
$\RP^{\ell-4}$ is $\Q$-acyclic, so $T_1$ behaves rationally like a boundary, and no
uniform duality argument is available.
\end{remark}

\subsection{The restriction to \texorpdfstring{$S_{\ell-1}$}{S(l-1)}}
\label{sec:symmetry}
Let $X_\ell\coloneqq\Mcal_\ell(S^{\ell-3})$ and
$N_\ell\coloneqq H^{\ell-3}_c(X_\ell;\Q)$. From now on, $\ell\ge5$, so
that $\dim N_\ell=(\ell-2)!$ by Theorem \ref{thm:H3}; for $\ell=4$ the middle and
top degrees coincide, and $N_4$ is computed directly in Section \ref{sec:examples}.
The convex model of Theorem \ref{thm:model} is
equivariant with respect to the subgroup $S_{\ell-1}$ fixing the puncture
$x_\ell$. In the rest of this section, we analyze the restriction of $N_\ell$ to $S_{\ell-1}$
and reduce the full $S_\ell$-module structure to Euler characteristics of fixed
loci; it is determined for every $\ell$ in Section \ref{sec:quartet}, and again in
Section \ref{sec:balanced}.

\begin{proposition}
\label{prop:restriction}
For $\ell\ge5$, there is an isomorphism of $S_{\ell-1}$-modules
\[
\mathrm{Res}^{S_\ell}_{S_{\ell-1}}N_\ell\cong
\widetilde H^{\ell-4}(\Ncal_{\ell-1};\Q) \cong \Lie_{\ell-1}\otimes\sgn,
\]
where $\Lie_k=\Ind_{C_k}^{S_k}\zeta$ denotes the multilinear component of the
free Lie algebra, with $\zeta$ a faithful character of the cyclic group $C_k$
\cite{Kly74}.
\end{proposition}

\begin{proof}
The connecting homomorphism $H^{\ell-4}(C_\ell)\to H^{\ell-3}_c(U)$ in the proof
of Theorem \ref{thm:H3} is natural and therefore $S_{\ell-1}$-equivariant. The
cover of $C_\ell$ by the faces $F_e$ is $S_{\ell-1}$-invariant, so the nerve
equivalence of Theorem \ref{thm:nerve} is $S_{\ell-1}$-equivariant, as is the
homotopy equivalence with $\Delta(\overline\Pi_{\ell-1})$ of Lemma \ref{lem:Vass},
the map $\phi$ there being manifestly equivariant. The
identification $\widetilde H_{k-3}(\overline\Pi_k)\otimes\sgn\cong\Lie_k$ is a
classical result \cite{Sta82,Bar,Wa}, and rational representations of symmetric groups
are self-dual.
\end{proof}

\subsection{Non-rigidity of the \texorpdfstring{$S_\ell$}{S(l)}-extension}
The module $\Lie_{\ell-1}\otimes\sgn$ extends to $S_\ell$, for instance as the
sign-twisted Whitehouse module $\sgn\otimes\Wh_\ell$ of
\S\ref{subsec:whitehouse}. However, the following proposition shows that the
restriction to $S_{\ell-1}$ is not rigid enough to determine the $S_\ell$-module
structure uniquely.

\begin{proposition}
\label{prop:notrigid}
Let $E(\ell)$ denote the number of isomorphism classes of $\Q[S_\ell]$-modules
whose restriction to $S_{\ell-1}$ is isomorphic to $\Lie_{\ell-1}\otimes\sgn$.
Then
\[
E(4)=E(5)=1,\quad E(6)=2,\quad E(7)=1,\quad E(8)=9.
\]
In particular, the isomorphism class of $N_\ell$ is not determined by
Proposition \ref{prop:restriction} alone.
\end{proposition}

\begin{proof}
Since branching from $S_\ell$ to $S_{\ell-1}$ is multiplicity-free, a module
$N=\bigoplus_\lambda m_\lambda S^\lambda$ restricts to
$\bigoplus_\mu\bigl(\sum_{\lambda\gtrdot\mu}m_\lambda\bigr)S^\mu$. Thus the
admissible extensions correspond to non-negative integer solutions of the system
$\sum_{\lambda\gtrdot\mu}m_\lambda=c_\mu$ for $\mu\vdash\ell-1$. The kernel of
the restriction homomorphism on virtual characters has dimension
$p(\ell)-p(\ell-1)$, corresponding to fixed-point-free conjugacy classes. Thus the
system is underdetermined for every $\ell\ge4$. Enumerating the non-negative
integral solutions yields the stated values.
\end{proof}

\begin{remark}
\label{rem:sgnamb}
For $\ell=6$, the two possible extensions are
\[
S^{(4,1,1)}\oplus S^{(3,3)}\oplus S^{(2,2,1,1)}
\qquad\text{and}\qquad
S^{(4,2)}\oplus S^{(3,1,1,1)}\oplus S^{(2,2,2)},
\]
which differ by a tensor product with the sign representation $\sgn$. This occurs
because $\Lie_5$ is self-conjugate. At $\ell=8$ the module $\Lie_7$ is again
self-conjugate, but there are nine extensions, so the ambiguity is no longer
just a sign twist.
\end{remark}

\begin{corollary}
\label{cor:small}
For $\ell=5,7$, the module $N_\ell$ is uniquely determined by Proposition
\ref{prop:restriction}:
\[
N_5=S^{(3,1,1)},\qquad
N_7=S^{(5,2)}\oplus S^{(4,2,1)}\oplus S^{(3,2,2)}\oplus S^{(3,2,1,1)}
\oplus S^{(3,1,1,1,1)}.
\]
\end{corollary}

\subsection{A geometric character formula}
To determine the module structure completely, we use the mass matrix
representation $M(x)$ developed in Section \ref{sec:lightcone}.

\begin{lemma}
\label{lem:semialg}
The space $X_\ell$ is semialgebraic, and the action of $S_\ell$ on $X_\ell$ is
algebraic. For any $\sigma\in S_\ell$, the fixed-point set is given by
\begin{align*}
X_\ell^\sigma \cong \Bigl\{M\in\Sym^\ell(\R) :\ &M_{ii}=0,\quad M_{ij}>0,\quad
{\textstyle\prod_{j\ne i}}M_{ij}=1,\quad
P_\sigma MP_\sigma^{\mathsf T}=M,\\
&\mathrm{inertia}(M)=(1,r+1)\ \text{for some}\ r\le\ell-3\Bigr\}.
\end{align*}
\end{lemma}

\begin{proof}
By Proposition \ref{prop:massnorm}, the map $x\mapsto M(x)$ defines a bijection
onto the specified set of matrices. The defining conditions are polynomial
equations, inequalities, and inertia constraints, which are semialgebraic.
Naturality implies $M(\sigma x)=P_\sigma M(x)P_\sigma^{\mathsf T}$, which makes
the action algebraic.
\end{proof}

\begin{lemma}
\label{lem:orient}
For $\ell\ge5$, the symmetric group $S_\ell$ acts on $H^D_c(X_\ell;\Q)\cong\Q$ via
the character
\[
\epsilon_\ell=\begin{cases}\text{trivial},&\ell\text{ odd},\\ \sgn,&\ell\text{ even}.\end{cases}
\]
\end{lemma}

\begin{proof}
Since any one-dimensional character of $S_\ell$ is either trivial or $\sgn$, it
suffices to evaluate the action on a transposition $\tau\in S_{\ell-1}$. By the
proof of Theorem \ref{thm:H3}, we have an $S_{\ell-1}$-equivariant isomorphism
$H^D_c(X_\ell)\cong H^D(\partial\Delta_\ell)$. The degree of $\tau$ on
$\partial\Delta_\ell\cong S^D$ equals the sign of the determinant of its linear
action on the tangent space to the affine hyperplane $\{\sigma=1\}$. Since $\tau$
acts on $W$ with one eigenvalue $-1$ and $d-1$ eigenvalues $+1$, it acts on
$\Sym^2W^{\vee}$ with $d-1$ eigenvalues equal to $-1$. As $\sigma$ is invariant,
the determinant on the hyperplane is $(-1)^{d-1}=(-1)^{\ell-3}$.
\end{proof}

\begin{theorem}
\label{thm:character}
Let $\ell\ge5$ and $\sigma\in S_\ell$. Then
\[
\chi_{N_\ell}(\sigma) = (-1)^{\ell-3}\Bigl(\chi_c\bigl(X_\ell^\sigma\bigr)
-(-1)^{D}\epsilon_\ell(\sigma)\Bigr).
\]
Furthermore, $\chi_{N_\ell}$ is determined on all elements with fixed points by
Proposition \ref{prop:restriction}. Hence $N_\ell$ is uniquely determined by the
Euler characteristics $\chi_c(X_\ell^\sigma)$ for the $p(\ell)-p(\ell-1)$
fixed-point-free conjugacy classes, which correspond to the partitions of $\ell$
with no part equal to $1$.
\end{theorem}

\begin{proof}
We first prove the Lefschetz formula
\[
\sum_k(-1)^k\tr\bigl(\sigma\mid H^k_c(X_\ell;\Q)\bigr)
=\chi_c\bigl(X_\ell^\sigma\bigr).
\]
Let $G=\langle\sigma\rangle$, which acts semialgebraically on $X_\ell$ by Lemma
\ref{lem:semialg}, and for a subgroup $H\subseteq G$ let $X_H$ be the set of points
with stabilizer $H$. Both sides of the formula are additive over the decomposition of
$X_\ell$ into the $G$-stable, locally closed, semialgebraic sets $X_H$, by the exact
sequences of cohomology with compact supports, and they agree on $X_G=X_\ell^\sigma$.
Let $H\ne G$. The group $G/H$ acts freely on $X_H$, and $X_H/G$ is a semialgebraic set,
hence a finite disjoint union of open cells over which the covering $X_H\to X_H/G$ is
trivial \cite[\S2.3]{BCR}. By additivity, $\sum_k(-1)^kH^k_c(X_H;\Q)$ is a multiple
of the regular representation of $G/H$ in the representation ring, and its character
vanishes at $\sigma H\ne1$. This proves the formula; compare \cite[Ch.~III]{Bre}.

Using Theorem \ref{thm:H3}, the left-hand side reduces to
$(-1)^{\ell-3}\chi_{N_\ell}(\sigma)+(-1)^{D}\epsilon_\ell(\sigma)$, which proves
the formula of the theorem. If $\sigma$ fixes a label, it is conjugate to an element of
$S_{\ell-1}$, and its character value is determined by Proposition
\ref{prop:restriction}.
\end{proof}

\begin{remark}
\label{rem:fixeddim}
Taking $\sigma=1$ returns $\chi_c(X_\ell)=(-1)^{\ell-3}(\ell-2)!+(-1)^{D}$, which
is Theorem \ref{thm:H3}. The fixed sets are small. Writing $o_1(\sigma)$ and
$o_2(\sigma)$ for the numbers of $\sigma$-orbits on labels and on unordered pairs
of labels, the coordinate $\nu$ of \S\ref{subsec:log} identifies $X_\ell^\sigma$
with a subset of the $\sigma$-invariants $\Hh^\sigma$, of dimension
$o_2(\sigma)-o_1(\sigma)$. For $\ell=6$ this is $2,3,3,6$ for the classes
$(6),(4,2),(3,3),(2,2,2)$.
\end{remark}

\subsection{The tree space and the Whitehouse module}
\label{subsec:whitehouse}
Let $\Wh_\ell\coloneqq\Ind_{S_{\ell-1}}^{S_\ell}\Lie_{\ell-1}-\Lie_\ell$. By a
theorem of Whitehouse, proved via the space of trees in \cite[Thm.~3.1]{RW}, this
virtual
module is an honest $S_\ell$-module of dimension $(\ell-2)!$, the
\emph{Whitehouse module}, and
$\mathrm{Res}^{S_\ell}_{S_{\ell-1}}\Wh_\ell\cong\Lie_{\ell-1}$; for other occurrences of
this module see \cite{GK,HS,Su}. Its character on
fixed-point-free classes is explicit: the induced module contributes nothing
there, and from $\Lie_\ell=\Ind_{C_\ell}^{S_\ell}\zeta$ one computes, using that
the primitive $d$-th roots of unity sum to the M\"obius function $\mu(d)$,
\begin{equation}
\label{eq:liechar}
\chi_{\Lie_\ell}(\sigma)=
\begin{cases}
\mu(d)\,(k-1)!\,d^{\,k-1},&\sigma\ \text{of cycle type}\ (d^k),\ dk=\ell,\\
0,&\text{otherwise}.
\end{cases}
\end{equation}
Geometrically, $\Wh_\ell$ is the top cohomology of the space of phylogenetic trees
$\Delta_{0,\ell}$ of \S\ref{subsec:log}, twisted by the sign. Precisely,
$\Delta_{0,\ell}$ is the space of fully grown $(\ell-1)$-trees of \cite{RW},
triangulated by tree shapes \cite[Prop.~1.2]{RW}, and $S_\ell$ acts on
$\widetilde H_{\ell-4}(\Delta_{0,\ell};\Z)$ with character
$\sgn\cdot(\Ind_{S_{\ell-1}}^{S_\ell}\Lie_{\ell-1}-\Lie_\ell)$ \cite[Thm.~3.1]{RW}.
Since rational representations of $S_\ell$ are self-dual,
$\widetilde H^{\ell-4}(\Delta_{0,\ell};\Q)\cong\sgn\otimes\Wh_\ell$.
By Remark \ref{rem:treespace}, $\widetilde H^{\ell-4}(\Delta_{0,\ell};\Q)$ restricts
to $S_{\ell-1}$ as $\widetilde H^{\ell-4}(\Delta(\overline\Pi_{\ell-1}))\cong
\Lie_{\ell-1}\otimes\sgn$, exactly as $N_\ell$ does.

\begin{theorem}
\label{thm:whitehouse}
For $\ell=5,6,7$ there are isomorphisms of $S_\ell$-modules
\[
N_\ell\cong\widetilde H^{\ell-4}(\Delta_{0,\ell};\Q)\cong\sgn\otimes\Wh_\ell .
\]
\end{theorem}

This is the case $\ell\le7$ of Theorem \ref{thm:wh-all} below; the proof given
here is independent of Section \ref{sec:quartet}, and Remark \ref{rem:l8} extends
it to $\ell=8$.

\begin{proof}
All three modules restrict to $\Lie_{\ell-1}\otimes\sgn$ on $S_{\ell-1}$: the first
by Proposition \ref{prop:restriction}, the second by Remark \ref{rem:treespace},
and the third by the restriction property of $\Wh_\ell$; the second and the third
are isomorphic by \cite[Thm.~3.1]{RW}, as recalled above. For $\ell=5,7$ this
determines $N_\ell$, since $E(5)=E(7)=1$. For $\ell=6$ it suffices, by Remark
\ref{rem:sgnamb}, to compare the characters on the $6$-cycle
$\sigma=(1\,2\,3\,4\,5\,6)$. By \eqref{eq:liechar},
$\chi_{\sgn\otimes\Wh_6}(\sigma)=-\sgn(\sigma)\,\chi_{\Lie_6}(\sigma)=\mu(6)=1$, and
$\chi_{N_6}(\sigma)=1$ by Theorem \ref{thm:fixedloci}, whose proof uses neither
Section \ref{sec:quartet} nor the present theorem (\S\ref{subsec:fixedloci}).
\end{proof}

\begin{corollary}
\label{cor:conjformula}
Let $\ell\ge5$. Then $N_\ell\cong\sgn\otimes\Wh_\ell$ if and only if, for every
fixed-point-free $\sigma\in S_\ell$,
\[
\chi_c\bigl(X_\ell^\sigma\bigr)=(-1)^{D}\epsilon_\ell(\sigma)
+(-1)^{\ell}\sgn(\sigma)\,\chi_{\Lie_\ell}(\sigma),
\]
with $\chi_{\Lie_\ell}$ as in \eqref{eq:liechar}. By Theorem \ref{thm:wh-all},
this formula holds for every fixed-point-free $\sigma\in S_\ell$; in particular,
$\chi_c(X_\ell^\sigma)=(-1)^D\epsilon_\ell(\sigma)=\pm1$ unless all cycles of
$\sigma$ have the same squarefree length.
\end{corollary}

\begin{proof}
Both modules restrict to $\Lie_{\ell-1}\otimes\sgn$, so they are isomorphic if and
only if their characters agree on the fixed-point-free classes. There
$\chi_{\sgn\otimes\Wh_\ell}(\sigma)=-\sgn(\sigma)\chi_{\Lie_\ell}(\sigma)$, and
Theorem \ref{thm:character} converts this into the displayed formula.
\end{proof}

\begin{remark}
\label{rem:l8}
The argument extends to $\ell=8$, where Proposition \ref{prop:notrigid} leaves nine
candidates. They agree on all elements with fixed points, and by Theorem
\ref{thm:character} each of them predicts a value of $\chi_c(X_8^\sigma)$ for every
fixed-point-free $\sigma$. For $\sigma$ of cycle type $(4,4)$, the module
$\sgn\otimes\Wh_8$ predicts $-1$, while the other eight predict $-17$, $-13$, $-9$,
$-5$, or $7$. By Theorem \ref{thm:fixedloci}, $\chi_c(X_8^\sigma)=-1$, since
$d_\sigma=6$ and $\mu_\sigma=0$ (\S\ref{subsec:fixedloci}). Hence
$N_8\cong\sgn\otimes\Wh_8$, again independently of Section \ref{sec:quartet}. We have
also obtained the value $-1$ directly from Lemma \ref{lem:semialg}, by splitting a
$\sigma$-invariant matrix into Hermitian $2\times2$ blocks indexed by the characters
of $\Z/4$.
\end{remark}

\begin{remark}
\label{rem:route}
Theorem \ref{thm:tropical} suggests another route to Theorem \ref{thm:wh-all}.
In the symmetric chart, $X_\ell$ is the frontier of the closed region
$R_\ell\subseteq\Hh\cong\R^{D_0}$ (Proposition \ref{prop:Rell}), which is star-shaped
about the origin \cite[Prop.~5.3]{BotI} and asymptotic to the cone $-\Tcal_\ell$
over $\Delta_{0,\ell}$. If the closure of $R_\ell$ in the radial compactification of
$\Hh$ were a closed $D_0$-ball whose boundary sphere is the disjoint union of
$\nu(X_\ell)$ and the link of $-\Tcal_\ell$ at infinity, then the argument of
Theorem \ref{thm:H3}, with $(\partial\Delta_\ell,C_\ell)$ replaced by this sphere
and $\Delta_{0,\ell}$, would give an $S_\ell$-equivariant isomorphism
$N_\ell\cong\widetilde H^{\ell-4}(\Delta_{0,\ell};\Q)$. For $\ell=4$ this holds by
Example \ref{ex:l4trop}; for $\ell\ge5$ we do not know whether the closure of
$R_\ell$ is a ball. The proof in Section \ref{sec:quartet} replaces the radial
compactification by the quartet compactification, of which only the rational
acyclicity is used. For the symmetric convex model of Section \ref{sec:balanced}
the analogous statement does hold (Remark \ref{rem:sinkhorn}).
\end{remark}

\section{The Quartet Compactification: Proofs of Theorems B (Conclusion) and D}
\label{sec:quartet}

In this section we prove Theorem \ref{thmD} and complete the proof of Theorem
\ref{thmB} by establishing the following result.

\begin{theorem}
\label{thm:wh-all}
For every $\ell\ge5$ there are isomorphisms of $S_\ell$-modules
\[
N_\ell\cong\widetilde H^{\ell-4}(\Delta_{0,\ell};\Q)\cong\sgn\otimes\Wh_\ell .
\]
\end{theorem}

The convex model compactifies the stable-range space
$Z_\ell\coloneqq\Mcal_\ell(S^{\ell-2})$ by the convex body $\Delta_\ell$; the
boundary contribution $C_\ell$ is then governed by the partition lattice
$\Pi_{\ell-1}$, and only $S_{\ell-1}$ acts. We replace $\Delta_\ell$ by a
compactification with an action of $S_\ell$, whose boundary is governed by
$\Delta_{0,\ell}$. The argument has four steps.
\begin{enumerate}[label=\textup{(\arabic*)},leftmargin=*,itemsep=1.5pt]
\item \label{step1} The closed strata of the boundary are products of smaller
compactifications of the same kind, indexed by the simplices of
$\Delta_{0,\ell}$ (Proposition \ref{prop:strata}).
\item \label{step2} In the stable range the compactification is contractible (Theorem
\ref{thm:acyclic}). The proof is by induction on $\ell$, using the blow-down map
onto the convex body $\Delta_\ell$ (Proposition \ref{prop:blowdown}).
\item \label{step3} By \ref{step1} and \ref{step2}, all closed strata of the boundary are contractible, so the
boundary is homotopy equivalent to the nerve $\Delta_{0,\ell}$
(Proposition \ref{prop:boundary}). Together with \ref{step2}, this computes
$H^*_c(\Mcal_\ell(S^n);\Q)$ in the stable range (Corollary \ref{cor:stableHc}).
\item \label{step4} The space $X_\ell=\Mcal_\ell(S^{\ell-3})$ is a closed $S_\ell$-invariant subspace
of $\Mcal_\ell(S^{\ell-2})$ whose complement is an open cell (Theorem
\ref{thm:model}). So $N_\ell=H^{\ell-3}_c(X_\ell;\Q)$ agrees with
$H^{\ell-3}_c(\Mcal_\ell(S^{\ell-2});\Q)$, and \ref{step3} gives Theorem \ref{thm:wh-all}.
\end{enumerate}
Throughout this section, $n\ge2$.

\subsection{Quartet coordinates}
\label{subsec:quartet-coords}
Let
\[
\Tri\coloneqq\bigl\{t\in\R^3:\ t_1+t_2+t_3=1,\ 0\le t_a\le\tfrac12\bigr\},
\]
a closed triangle, and let $\Tri^\circ$ be the complement of its three vertices.
Given labels $a<b<c<e$ and distinct points $x_a,x_b,x_c,x_e$ of
$S^n\subseteq\R^{n+1}$, put
\[
P_1=|x_a-x_b|\,|x_c-x_e|,\qquad
P_2=|x_a-x_c|\,|x_b-x_e|,\qquad
P_3=|x_a-x_e|\,|x_b-x_c|,
\]
and $\kappa_{abce}\coloneqq(P_1,P_2,P_3)/(P_1+P_2+P_3)$. A M\"obius transformation
multiplies the chordal distance $|x-y|$ by $\lambda(x)^{1/2}\lambda(y)^{1/2}$,
where $\lambda$ is its conformal factor, so the three products acquire a common
factor and $\kappa_{abce}$ is a M\"obius invariant. By Ptolemy's inequality each $P_i$
is at most the sum of the other two, so $\kappa_{abce}\in\Tri^\circ$. We call the
vertices $(0,\frac12,\frac12)$, $(\frac12,0,\frac12)$, and $(\frac12,\frac12,0)$
of $\Tri$ the \emph{split vertices} $ab|ce$, $ac|be$, and $ae|bc$, respectively.
If $x_e=\infty$ in a stereographic chart, then $\kappa_{abce}$ is the normalized triple
of side lengths $(|x_a-x_b|,|x_a-x_c|,|x_b-x_c|)$ of the triangle $x_ax_bx_c$
in $\R^n$.

Thus $\kappa_{abce}$ records the shape of this triangle up to similarity.
Nondegenerate triangles give interior points of $\Tri$, and triangles with
$x_a,x_b,x_c$ collinear, that is, configurations of four points on a common circle,
give points on its edges. The vertices are not attained, since a vertex would require
a side of length zero, but they are limits: $\kappa_{abce}$ tends to $ab|ce$ when
$x_a$ and $x_b$ come together relative to $x_c$ and $x_e$ or, equivalently after a
M\"obius transformation, when $x_c$ and $x_e$ come together relative to $x_a$ and
$x_b$, which is why the vertex is labeled by the split rather than by a single
colliding pair. In the compactification constructed below, the coordinate
$\kappa_Q$ lies at the split vertex $ab|ce$ exactly when the limiting configuration
separates $Q$ into the pairs $\{a,b\}$ and $\{c,e\}$ (Lemma \ref{lem:tree-recovery}).

Let $\Qcal_\ell$ be the set of four-element subsets of $[\ell]$, each ordered
increasingly, and let
\[
\kappa=(\kappa_Q)_{Q\in\Qcal_\ell}\colon\Mcal_\ell(S^n)\longrightarrow\Tri^{\Qcal_\ell}.
\]
The group $S_\ell$ acts on $\Tri^{\Qcal_\ell}$ by permuting the factors and, within
each factor, the three coordinates according to the induced permutation of the
three pairings; the map $\kappa$ is $S_\ell$-equivariant. For $n=2$, with complex
cross-ratios in place of the invariants $\kappa_Q$, the resulting embedding of
$\Mq_{0,\ell}(\C)$ in a product of projective lines is due to Gerritzen, Herrlich, and
van der Put \cite{GHP}.

\begin{lemma}
\label{lem:quartet-embed}
For $\ell\ge4$, the map $\kappa$ is a topological embedding of $\Mcal_\ell(S^n)$ onto
a closed subset of $(\Tri^\circ)^{\Qcal_\ell}$.
\end{lemma}

\begin{proof}
Send $x_\ell$ to $\infty$, let $y_1,\dots,y_{\ell-1}\in\R^n$ be the remaining
points, and put $\rho_{ij}=|y_i-y_j|/|y_1-y_2|$ for $i\ne j$. The coordinate
$t=\kappa_{\{1,2,j,\ell\}}$ gives $\rho_{1j}=t_2/t_1$ and $\rho_{2j}=t_3/t_1$, and then,
for $1<i<j$, the coordinate $t=\kappa_{\{1,i,j,\ell\}}$ gives $\rho_{ij}=\rho_{1i}t_3/t_1$.
Since $t_1$ vanishes on $\Tri$ only at a split vertex, these formulas define a
continuous map $\Psi\colon(\Tri^\circ)^{\Qcal_\ell}\to\R_{>0}^{\binom{\ell-1}2}$
with $\Psi(\kappa(x))=(\rho_{ij})$. The form $q\in\Sym^2W^\vee$ with
$d_{ij}(q)=\rho_{ij}^2/\sum_{a<b}\rho_{ab}^2$ depends continuously on $(\rho_{ij})$,
and for $(\rho_{ij})=\Psi(\kappa(x))$ it is the image of $x$ under the homeomorphism of
Theorem \ref{thm:model}, combined with Lemma \ref{lem:stab} when $n>\ell-2$. Hence
$\kappa$ has a continuous left inverse on its image, and is an embedding. If
$\kappa(x_k)\to t\in(\Tri^\circ)^{\Qcal_\ell}$, then the corresponding forms converge to
the form $q$ determined by $\Psi(t)$. It lies in $\Delta_\ell$ and has rank at most
$n$, these being closed conditions, and $d_{ij}(q)>0$ for all $i<j$. So $q$
corresponds to a point $x\in\Mcal_\ell(S^n)$, and $\kappa(x)=t$ by continuity.
\end{proof}

\begin{definition}
\label{def:quartet}
For $\ell\ge4$, the \emph{quartet compactification} $\Mqt{\ell}{n}$ is the
closure of $\kappa(\Mcal_\ell(S^n))$ in $\Tri^{\Qcal_\ell}$, and its boundary is
$\partial\Mqt{\ell}{n}\coloneqq\Mqt{\ell}{n}\setminus \kappa(\Mcal_\ell(S^n))$. For
$\ell=3$, we let $\Mqt{3}{n}$ be a point, with empty boundary. For a finite set
$L$ with $|L|\ge3$, we write $\Mqt{L}{n}$ for the same construction with labels in
$L$.
\end{definition}

By Lemma \ref{lem:quartet-embed}, $\Mqt{\ell}{n}$ is a compact metrizable space
containing $\Mcal_\ell(S^n)=\Mqt{\ell}{n}\cap(\Tri^\circ)^{\Qcal_\ell}$ as a dense
open subset, and the action of $S_\ell$ extends to it. The boundary consists of
the points with at least one coordinate at a split vertex. Since
$\kappa(\Mcal_\ell(S^n))$ is the image of the semialgebraic set $\Conf_\ell(S^n)$ under
a semialgebraic map, $\Mqt{\ell}{n}$ and $\partial\Mqt{\ell}{n}$ are compact
semialgebraic sets, and so are the subsets $B_S$ introduced below. They therefore
admit compatible triangulations \cite[Thm.~9.2.1]{BCR}, and singular, \v{C}ech,
and sheaf cohomology agree on them.
By Lemma \ref{lem:stab}, $\Mqt{\ell}{n}$ does not depend on $n\ge\ell-2$. For
$\ell=4$, the map $\kappa$ identifies $\Mcal_4(S^n)$ with $\Tri^\circ$, since every
point of $\Tri^\circ$ is the normalized triple of side lengths of a triangle in
$\R^2$ with distinct vertices; hence $\Mqt{4}{n}=\Tri$ (Figure
\ref{fig:four-points}(b)).

\smallskip\noindent\emph{Example.}
For $\ell=5$, take $x_\varepsilon=(0,\varepsilon,1,2,\infty)$ on a line. As
$\varepsilon\to0$, the three coordinates indexed by quartets containing $1$ and $2$
converge to the split vertices $12|34$, $12|35$, and $12|45$, and the other two,
$\kappa_{1345}$ and $\kappa_{2345}$, converge to
$(\tfrac14,\tfrac12,\tfrac14)$, the shape of the collinear triple $(0,1,2)$
formed by the merged point $x_1=x_2$ and $x_3,x_4$. The limit is a boundary point
of $\Mqt{5}{n}$: it records that $x_1$ and $x_2$ have merged and the shape of
what is left, but not how $x_1$ and $x_2$ approached each other. It is
the stable conformal tree of \S\ref{subsec:trees} with one internal edge separating
$\{1,2\}$ from $\{3,4,5\}$, and it lies on an edge of the triangle $B_{12}$ of
Figure \ref{fig:petersen}(b), since the triple $(0,1,2)$ is collinear. Further
examples are discussed in \S\ref{subsec:qt-examples}.

\subsection{Stable conformal trees}
\label{subsec:trees}
A \emph{stable tree} on $[\ell]$ is a finite tree whose leaves are labeled
bijectively by $[\ell]$ and whose remaining, \emph{internal}, vertices have
valence at least three. For an internal vertex $v$, let $\fl(v)$ be the set of
edges at $v$, and $\val(v)=|\fl(v)|$. Each internal edge determines a split of
$[\ell]$, and the splits of a stable tree are pairwise compatible. By Buneman's
theorem \cite{Bun}, this gives a bijection between stable trees on $[\ell]$, up to
isomorphisms fixing the leaves, and simplices of $\Delta_{0,\ell}$, the empty
simplex corresponding to the star with one internal vertex. We write $\Gamma_S$
for the stable tree whose set of splits is $S$.

A \emph{stable conformal tree} $(\Gamma,x)$ consists of a stable tree $\Gamma$ and
a point $x_v\in\Mcal_{\fl(v)}(S^n)$ for every internal vertex $v$, where
$\Mcal_{\fl(v)}(S^n)$ is the moduli space of configurations on $S^n$ labeled by
$\fl(v)$; for $\val(v)=3$ it is a point. Let $\mathscr T_\ell(S^n)$ be the set of
stable conformal trees; $S_\ell$ acts on it by relabeling the leaves. Stars form a
copy of $\Mcal_\ell(S^n)$ in $\mathscr T_\ell(S^n)$. Figure \ref{fig:bubble} shows a
stable conformal tree with two internal vertices of valence four, and its origin as
a limit of configurations.

Let $(\Gamma,x)\in\mathscr T_\ell(S^n)$ and $Q\in\Qcal_\ell$. Either some edge of
$\Gamma$ separates $Q$ into two pairs, say $\{a,b\}$ and $\{c,e\}$, and we say that
$Q$ is \emph{resolved}; or there is a unique internal vertex $v$ such that the four
leaves in $Q$ lie in distinct components of $\Gamma\setminus v$. In the first case
let $\kappa_Q(\Gamma,x)$ be the split vertex $ab|ce$; in the second, let it be the
quartet invariant of $x_v$ at the four flags of $v$ leading to $Q$. This defines
an $S_\ell$-equivariant map $\kappa\colon\mathscr T_\ell(S^n)\to\Tri^{\Qcal_\ell}$
extending the map $\kappa$ on $\Mcal_\ell(S^n)$.

\begin{lemma}
\label{lem:tree-recovery}
The map $\kappa$ on $\mathscr T_\ell(S^n)$ is injective. Moreover, $\kappa(\Gamma,x)$ has a
coordinate at a split vertex if and only if $\Gamma$ has an internal edge, and a
split $\{A,A^c\}$ is a split of $\Gamma$ if and only if
$\kappa_{\{a,a',b,b'\}}(\Gamma,x)$ is the split vertex $aa'|bb'$ for all distinct
$a,a'\in A$ and $b,b'\in A^c$.
\end{lemma}

\begin{proof}
If $Q$ is not resolved, all three products $P_i$ are positive, so $\kappa_Q(\Gamma,x)$
is a split vertex exactly when $Q$ is resolved; a quartet with two leaves on each
side of an internal edge is resolved. In the criterion for splits, necessity is
clear. Conversely, let $\Gamma_A$ and $\Gamma_{A^c}$ be the subtrees spanned by the
leaves in $A$ and in $A^c$. If they shared a vertex $w$, there would be
$a,a'\in A$ and $b,b'\in A^c$ such that the paths from $a$ to $a'$ and from $b$
to $b'$ both pass through $w$, and $\{a,a',b,b'\}$ would not be resolved as
$aa'|bb'$. So $\Gamma_A\cap\Gamma_{A^c}=\emptyset$. The path joining them is a
single edge: an interior vertex of that path would have a further branch, which
contains a leaf, so that vertex would lie in $\Gamma_A$ or in $\Gamma_{A^c}$. That edge
has split $\{A,A^c\}$. Thus $\kappa(\Gamma,x)$ determines the splits of $\Gamma$, and
hence $\Gamma$. Finally, choose one leaf in each branch at an internal vertex $v$.
The coordinates of $\kappa(\Gamma,x)$ indexed by four of these leaves are the quartet
invariants of $x_v$, which determine $x_v$ by Lemma \ref{lem:quartet-embed} when
$\val(v)\ge4$.
\end{proof}

\subsection{The Fulton--MacPherson space}
Let $m\ge2$. For $x\in\Conf_m(\R^n)$ and distinct $i,j,k\in[m]$, put
\[
\omega_{ij}(x)=\frac{x_i-x_j}{|x_i-x_j|}\in S^{n-1},\qquad
s_{ijk}(x)=\frac{|x_i-x_j|}{|x_i-x_k|}\in[0,\infty],
\]
the maps denoted $\pi_{ij}$ and $s_{ijk}$ in \cite[Def.~1.2]{Sin}. Following
Sinha \cite[Def.~1.3]{Sin}, let $C_m[\R^n]$ be the closure of the image of
$\Conf_m(\R^n)$ under $x\mapsto\bigl(x,(\omega_{ij}(x)),(s_{ijk}(x))\bigr)$ in
$(\R^n)^m\times(S^{n-1})^{m(m-1)}\times[0,\infty]^{m(m-1)(m-2)}$; this is the
Fulton--MacPherson compactification \cite{FM,AS} of $\Conf_m(\R^n)$. Let
$\mathcal S_m\subseteq(\R^n)^m$ be the compact set of configurations, coincident
points allowed, with $\sum_iy_i=0$ and $\sum_{i<j}|y_i-y_j|^2=1$, and let
$\FM_m(\R^n)$ be the set of points of $C_m[\R^n]$ whose first coordinate $y^0$ lies
in $\mathcal S_m$. It is compact, and $\O(n)$ acts on it. Translations and positive
dilations act on $C_m[\R^n]$, trivially on the last two factors, and normalizing a
sequence in $\Conf_m(\R^n)$ that converges to a point of $\FM_m(\R^n)$ does not
change its limit. Hence the part of $\FM_m(\R^n)$ lying over
$\mathcal S_m\cap\Conf_m(\R^n)$, which we call the interior, is dense in
$\FM_m(\R^n)$, and its quotient by $\O(n)$ is $\Mcal_{m+1}(S^n)$, by Lemma
\ref{lem:infty}.

On the interior, let
\[
t_{ijk}=\frac{\bigl(|y_i-y_j|,\,|y_i-y_k|,\,|y_j-y_k|\bigr)}
{|y_i-y_j|+|y_i-y_k|+|y_j-y_k|}\in\Tri
\]
be the normalized triangle of side lengths. The map $\Tri\to[0,\infty]^3$,
$t\mapsto(t_1/t_2,\,t_1/t_3,\,t_2/t_3)$, is defined and injective on $\Tri$, since
at most one coordinate of a point of $\Tri$ vanishes, so it is a homeomorphism onto
its image. It carries $t_{ijk}$ to $(s_{ijk},s_{jik},s_{kij})$, so $t_{ijk}$ extends
continuously to $\FM_m(\R^n)$.

The points of $\FM_m(\R^n)$ are described by Sinha's analysis of the strata of
$C_m[\R^n]$. A point whose positions are not all equal lies in the stratum of a
rooted tree whose root has valence at least two \cite[Def.~3.1]{Sin}. This stratum
is identified with the product of a space of configurations of distinct points,
indexed by the edges at the root, with spaces of configurations modulo
translations and positive dilations, one for each other internal vertex
\cite[Thm.~3.8, Prop.~3.10]{Sin}, and the coordinates of its points are given by
the explicit inverse of this identification \cite[Def.~3.22, Prop.~3.23,
Def.~3.24]{Sin}. Restricting to $\FM_m(\R^n)$, we obtain the following.
\begin{enumerate}[label=\textup{(F\arabic*)},leftmargin=*,itemsep=2pt]
\item \label{F1}
A point $y$ determines a rooted tree $\tau(y)$ with leaves $[m]$, in which every
internal vertex, including the root, has at least two children, together with a
\emph{screen} at each internal vertex $v$: an injective map from the set of
children of $v$ to $\R^n$, modulo translations and positive dilations. The screen
at the root is given by the $\mathcal S_m$-coordinate $y^0$ of $y$, labels in a
common child of the root being sent to the same point. Every rooted tree with
screens arises from a unique point $y$.
\item \label{F2}
Let $i,j,k$ be distinct, and let $v$ be their lowest common ancestor in $\tau(y)$.
If $i,j,k$ lie in distinct children of $v$, then
$s_{ijk}(y)=|X_i-X_j|/|X_i-X_k|$, where $X_i,X_j,X_k$ are the points of the screen
at $v$ assigned to the children containing $i,j,k$. If $i$ and $j$ lie in a common
child of $v$, then $s_{ijk}(y)=0$, $s_{ikj}(y)=\infty$, and $s_{kij}(y)=1$.
\end{enumerate}
In particular, $t_{ijk}(y)$ is the normalized triangle of side lengths of
$X_i,X_j,X_k$ in the first case; otherwise it is the vertex of $\Tri$ whose
coordinate indexed by the pair lying in a common child of $v$ vanishes.

Put $\ell=m+1$. Attaching a leaf labeled $\ell$ to the root of $\tau(y)$ gives a
stable tree $\Gamma(y)$ on $[\ell]$. At each internal vertex $v$, place the flag
leading toward $\ell$ at $\infty$; by Lemma \ref{lem:infty}, the screen at $v$
then defines a point $x_v(y)\in\Mcal_{\fl(v)}(S^n)$. This gives a stable conformal
tree $\gamma(y)=(\Gamma(y),x(y))\in\mathscr T_\ell(S^n)$, invariant under $\O(n)$,
and by \ref{F1} every stable conformal tree is of this form.

\begin{lemma}
\label{lem:quartet-limits}
Let $\ell=m+1\ge4$. For every $Q\in\Qcal_\ell$, the function $\kappa_Q$ on the interior
of $\FM_m(\R^n)$ extends continuously to $\FM_m(\R^n)$, and its value at $y$ is
$\kappa_Q(\gamma(y))$.
\end{lemma}

\begin{proof}
Suppose first that $Q=\{a,b,c,\ell\}$. Then $\kappa_Q=t_{abc}$, which extends
continuously. Let $v$ be the lowest common ancestor of $a,b,c$ in $\tau(y)$. If
$a,b,c$ lie in distinct children of $v$, then the four leaves in $Q$ lie in
distinct branches at $v$ in $\Gamma(y)$, the leaf $\ell$ in the branch of the flag
placed at $\infty$, and \ref{F2} gives $t_{abc}(y)=\kappa_Q(\gamma(y))$. Otherwise $Q$
is resolved, and \ref{F2} again gives $t_{abc}(y)=\kappa_Q(\gamma(y))$.

Now let $Q=\{a,b,c,e\}\subseteq[m]$, fix $y_*\in\FM_m(\R^n)$, and let $w$ be the
lowest common ancestor of $a,b,c,e$ in $\tau(y_*)$. The four labels lie in at
least two children of $w$, so any three of them that do not lie in a common child
of $w$ have $w$ as their lowest common ancestor. For such $i,j,k\in Q$, \ref{F2}
shows that $s_{ijk}(y_*)$ is finite unless $i$ and $k$ lie in a common child of
$w$, and positive unless $i$ and $j$ do; by continuity, the same then holds near
$y_*$. Write $d_{ij}=|y_i-y_j|$ on the interior. Both sides of the asserted
equality transform in the same way under relabeling, so up to relabeling there are
three cases.

(i) The four labels lie in distinct children of $w$. On the interior,
\[
\kappa_Q=\frac{(1,\ s_{acb}s_{ebc},\ s_{aeb}s_{cbe})}{1+s_{acb}s_{ebc}+s_{aeb}s_{cbe}},
\]
since $P_2/P_1=(d_{ac}/d_{ab})(d_{eb}/d_{ec})$ and
$P_3/P_1=(d_{ae}/d_{ab})(d_{cb}/d_{ce})$. The four ratios are finite and positive
near $y_*$, so the right side is continuous there. By \ref{F2}, its value at $y_*$
is the quartet invariant of the four points of the screen at $w$ assigned to the
children containing $a,b,c,e$. Since the four leaves in $Q$ lie in distinct
branches at $w$ in $\Gamma(y_*)$, this is $\kappa_Q(\gamma(y_*))$.

(ii) The labels $a,b$ lie in a common child of $w$, and no three labels of $Q$ do.
On the interior,
\[
\kappa_Q=\frac{(s_{abc}s_{ecb},\ 1,\ s_{aec}s_{bce})}{s_{abc}s_{ecb}+1+s_{aec}s_{bce}},
\]
since $P_1/P_2=(d_{ab}/d_{ac})(d_{ec}/d_{eb})$ and
$P_3/P_2=(d_{ae}/d_{ac})(d_{bc}/d_{be})$. Near $y_*$ the four ratios are finite,
and $s_{aec}$, $s_{bce}$ are positive, so the right side is continuous there. At
$y_*$, \ref{F2} gives $s_{abc}=0$ and $s_{aec}s_{bce}=1$: if $c$ and $e$ lie in a
common child of $w$, both factors equal $1$; otherwise they are ratios of distances
in the screen at $w$, in which $a$ and $b$ are assigned the same point. So
$\kappa_Q(y_*)$ is the split vertex $ab|ce$, which is $\kappa_Q(\gamma(y_*))$, since the
edge above the child of $w$ containing $a$ and $b$ separates them from $c$ and
$e$.

(iii) The labels $a,b,c$ lie in a common child of $w$, and $e$ does not. With
$t=t_{abc}$, we have on the interior
\[
\kappa_Q=\frac{(t_1s_{eca},\ t_2s_{eba},\ t_3)}{t_1s_{eca}+t_2s_{eba}+t_3},
\]
since $d_{ce}/d_{ae}=s_{eca}$ and $d_{be}/d_{ae}=s_{eba}$. By \ref{F2},
$s_{eca}(y_*)=s_{eba}(y_*)=1$, so the right side is continuous near $y_*$, and
$\kappa_Q(y_*)=t_{abc}(y_*)$. This is $\kappa_Q(\gamma(y_*))$ by the argument of the
first paragraph, with $e$ in place of $\ell$: the leaf $e$ lies in the branch at
the lowest common ancestor of $a,b,c$ that leads toward the root.

The local extensions agree on the dense interior, hence on overlaps, and they
define the required continuous extension.
\end{proof}

\begin{proposition}
\label{prop:points}
Let $\ell=m+1\ge4$. The extended quartet coordinates define a continuous
surjection
\[
\FM_m(\R^n)/\O(n)\longrightarrow\Mqt{\ell}{n},\qquad
y\longmapsto \kappa(\gamma(y)),
\]
and $\kappa\colon\mathscr T_\ell(S^n)\to\Mqt{\ell}{n}$ is an $S_\ell$-equivariant
bijection. Under this bijection, $\Mcal_\ell(S^n)$ corresponds to the stars, and
$\partial\Mqt{\ell}{n}$ to the stable conformal trees with at least one internal
edge.
\end{proposition}

\begin{proof}
By Lemma \ref{lem:quartet-limits} the map is continuous, and it is
$\O(n)$-invariant. Its image is contained in the closure of the image of the
dense interior, which is $\Mqt{\ell}{n}$; being compact and containing
$\kappa(\Mcal_\ell(S^n))$, it is all of $\Mqt{\ell}{n}$. Since every stable conformal
tree is of the form $\gamma(y)$, we obtain $\kappa(\mathscr T_\ell(S^n))=\Mqt{\ell}{n}$,
and $\kappa$ is injective by Lemma \ref{lem:tree-recovery}, which also gives the last
assertion.
\end{proof}

From now on we identify $\Mqt{\ell}{n}$ with $\mathscr T_\ell(S^n)$.

\subsection{Closed strata}
For a nonempty simplex $S$ of $\Delta_{0,\ell}$, let $B_S\subseteq\Mqt{\ell}{n}$ be
the set of stable conformal trees whose set of splits contains $S$, and write
$B_s=B_{\{s\}}$ for a split $s$.

\begin{proposition}
\label{prop:strata}
Let $\ell\ge4$.
\begin{enumerate}[label=\textup{(\roman*)},leftmargin=*,itemsep=1.5pt]
\item \label{st1} $\partial\Mqt{\ell}{n}=\bigcup_sB_s$. For a set $S$ of splits,
$\bigcap_{s\in S}B_s$ is $B_S$ if $S$ is a simplex of $\Delta_{0,\ell}$, and is
empty otherwise.
\item \label{st2} Each $B_S$ is closed, and grafting along the internal edges of $\Gamma_S$
defines a homeomorphism
\[
\prod_v\Mqt{\fl(v)}{n}\xrightarrow{\ \cong\ }B_S,
\]
the product being over the internal vertices of $\Gamma_S$.
\item \label{st3} $\sigma(B_S)=B_{\sigma(S)}$ for all $\sigma\in S_\ell$.
\end{enumerate}
\end{proposition}

\begin{proof}
Part \ref{st1} follows from Proposition \ref{prop:points}, since the splits of a stable
tree are pairwise compatible and every simplex $S$ of $\Delta_{0,\ell}$ is the set
of splits of $\Gamma_S$. For \ref{st2}, $B_S$ is the set of points of $\Mqt{\ell}{n}$ at
which certain coordinates are split vertices, by Lemma \ref{lem:tree-recovery},
so it is closed. The stable conformal trees whose splits contain $S$ are exactly
those obtained from $\Gamma_S$ by replacing each internal vertex $v$ by a stable
conformal tree with leaves $\fl(v)$. By Proposition \ref{prop:points}, applied to
each factor, grafting is therefore a bijection onto $B_S$. It is continuous: if
$Q$ is resolved by an edge of $\Gamma_S$, then the coordinate $\kappa_Q$ of the grafted
tree is a constant split vertex; otherwise the four leaves in $Q$ lie in distinct
branches at a unique vertex $v$ of $\Gamma_S$, and $\kappa_Q$ is the coordinate of the
factor at $v$ indexed by the four flags leading to $Q$. A continuous bijection
from a compact space to a Hausdorff space is a homeomorphism. Part \ref{st3} is clear.
\end{proof}

\subsection{The rooted blow-down and contractibility}
Put $\Delta_\ell^{(\le n)}=\{q\in\Delta_\ell:\rank q\le n\}$. For $q\in\Delta_\ell$,
let $\pi(q)$ be the partition of $[\ell-1]$ in which $i$ and $j$ lie in a common
block if and only if $d_{ij}(q)=0$; it has at least two blocks.

\begin{proposition}
\label{prop:blowdown}
Let $\ell\ge4$. There is a continuous surjection
$b\colon\Mqt{\ell}{n}\to\Delta_\ell^{(\le n)}$ extending the homeomorphism
$\Mcal_\ell(S^n)\cong\Delta_\ell^{(\le n)}\setminus C_\ell$ of Theorem
\ref{thm:model}, combined with Lemma \ref{lem:stab} when $n>\ell-2$. For every
$q\in\Delta_\ell^{(\le n)}$, there is a homeomorphism
\[
b^{-1}(q)\cong\prod_{B\in\pi(q),\ |B|\ge2}\Mqt{B\sqcup\{\bullet\}}{n}.
\]
\end{proposition}

\begin{proof}
Let $(\Gamma,x)$ be a stable conformal tree, and let $v_0$ be the internal vertex
adjacent to the leaf $\ell$. The other branches at $v_0$ partition $[\ell-1]$ into
at least two blocks, and by Lemma \ref{lem:infty} the point $x_{v_0}$ is a
configuration of distinct points of $\R^n$ indexed by these blocks, modulo
similarities, the flag of $\ell$ being placed at $\infty$. Placing each label at
the point of its block gives a configuration $y\in(\R^n)^{\ell-1}$, with
coincidences but not all points equal, and we put $b(\Gamma,x)=\Phi(y)$, with
$\Phi$ as in Step 1 of the proof of Theorem \ref{thm:model}. This is well defined,
has rank at most $n$, and agrees with $\Phi$ on stars. For
$y\in\FM_{\ell-1}(\R^n)$ we have $b(\gamma(y))=\Phi(y^0)$, which is continuous in
$y$. The map of Proposition \ref{prop:points} is a continuous surjection from a
compact space to a Hausdorff space, hence a quotient map, so $b$ is continuous.

By the proof of Theorem \ref{thm:model}, $q$ determines such a configuration $y$
up to similarity, and its coincidence partition is $\pi(q)$. Thus
$b(\Gamma,x)=q$ if and only if the blocks at $v_0$ form the partition $\pi(q)$ and
$x_{v_0}$ is the class of the distinct points of $y$. The stable conformal trees
with this property are obtained by grafting, for each block $B$ with $|B|\ge2$, an
arbitrary stable conformal tree with leaves $B\sqcup\{\bullet\}$ at the flag of
$v_0$ corresponding to $B$, the leaf $\bullet$ being attached to $v_0$. In
particular, $b$ is surjective. As in the proof of Proposition \ref{prop:strata},
every coordinate of the grafted tree is either constant or a coordinate of one of
the factors, with $\bullet$ in place of the labels outside $B$. Grafting is
therefore a continuous bijection from the compact product onto $b^{-1}(q)$, and
hence a homeomorphism.
\end{proof}

\begin{theorem}
\label{thm:acyclic}
If $\ell\ge3$ and $n\ge\max(2,\ell-2)$, then $\Mqt{\ell}{n}$ is contractible.
\end{theorem}

\begin{proof}
We argue by induction on $\ell$, the case $\ell=3$ being trivial. Let $\ell\ge4$.
Since $n\ge\ell-2=\dim W$, we have $\Delta_\ell^{(\le n)}=\Delta_\ell$, which is
convex. By Proposition \ref{prop:blowdown}, $b$ is a continuous surjection from
the compact space $\Mqt{\ell}{n}$ onto $\Delta_\ell$, hence proper, and each of its
fibers is homeomorphic to a product of spaces $\Mqt{k}{n}$ with $3\le k\le\ell-1$.
These are contractible by the induction hypothesis, since $n\ge k-2$, and hence so
are the fibers. Moreover, $\Mqt{\ell}{n}$ and the spaces $\Mqt{k}{n}$ are compact
semialgebraic sets, hence compact polyhedra \cite[Thm.~9.2.1]{BCR}, so
$\Mqt{\ell}{n}$ and the fibers of $b$ are locally contractible, and in particular
$LC^r$ for every $r$. By Smale's Vietoris mapping theorem for homotopy
\cite{Sma}, $b$ induces isomorphisms $\pi_r(\Mqt{\ell}{n})\to\pi_r(\Delta_\ell)=0$
for all $r$. Since $\Mqt{\ell}{n}$ is a compact polyhedron, Whitehead's theorem
shows that it is contractible.
\end{proof}

The Vietoris--Begle theorem \cite[Thm.~6.9.15]{Spa}, applied to $b$ in the same
induction, gives only that $\Mqt{\ell}{n}$ is acyclic, with any coefficients; this
leaves open the possibility of a nontrivial perfect fundamental group, which
Smale's theorem rules out. Only rational acyclicity is used in the proof of
Theorem \ref{thm:wh-all}.

\subsection{The boundary and the space of trees}

\begin{proposition}
\label{prop:boundary}
Let $\ell\ge4$ and $n\ge\max(2,\ell-3)$. The boundary $\partial\Mqt{\ell}{n}$ is
homotopy equivalent to $\Delta_{0,\ell}$, and there is an isomorphism of graded
$\Z[S_\ell]$-modules
$H^*(\partial\Mqt{\ell}{n};\Z)\cong H^*(\Delta_{0,\ell};\Z)$.
\end{proposition}

\begin{proof}
Let $S$ be a nonempty simplex of $\Delta_{0,\ell}$. Since $\Gamma_S$ is not a star,
each internal vertex $v$ of $\Gamma_S$ has a branch containing at least two
leaves, so $3\le\val(v)\le\ell-1$ and $n\ge\val(v)-2$. By Proposition
\ref{prop:strata}\ref{st2} and Theorem \ref{thm:acyclic}, $B_S$ is contractible. Choose a
triangulation of $\Mqt{\ell}{n}$ in which all the $B_s$ are subcomplexes. By
Proposition \ref{prop:strata}\ref{st1}, $\{B_s\}$ is a finite closed cover of
$\partial\Mqt{\ell}{n}$ by compact polyhedra, all of whose nonempty intersections are
contractible, with nerve $\Delta_{0,\ell}$; so $\partial\Mqt{\ell}{n}\simeq\Delta_{0,\ell}$
by the nerve theorem \cite{Bor}. For the equivariance, consider the Mayer--Vietoris
spectral sequence of the cover,
\[
E_1^{p,q}=\bigoplus_{|S|=p+1}H^q(B_S;\Z)\otimes\mathrm{or}(S)
\Longrightarrow H^{p+q}(\partial\Mqt{\ell}{n};\Z),
\]
the sum being over the $p$-simplices $S$ of the nerve of the cover, where
$\mathrm{or}(S)$ is the orientation line of $S$. By Proposition
\ref{prop:strata}\ref{st1}, the nerve is $\Delta_{0,\ell}$. All rows with $q>0$ vanish,
and the row $q=0$ is the complex of simplicial cochains of $\Delta_{0,\ell}$, so
the spectral sequence collapses and gives the isomorphism. By Proposition
\ref{prop:strata}\ref{st3}, $S_\ell$ permutes the members of the cover, and it acts on
$E_1$ through its action on the $B_S$ and on the orientation lines. Hence the
isomorphism is $S_\ell$-equivariant, for the natural action on
$H^*(\Delta_{0,\ell};\Z)$.
\end{proof}

\begin{corollary}
\label{cor:stableHc}
For all $\ell\ge4$ and $n\ge\ell-2$, there are isomorphisms of $\Z[S_\ell]$-modules
\[
H^k_c\bigl(\Mcal_\ell(S^n);\Z\bigr)\cong\widetilde H^{k-1}(\Delta_{0,\ell};\Z)
\qquad\text{for all $k$.}
\]
\end{corollary}

\begin{proof}
Write $\Mq=\Mqt{\ell}{n}$ and $\partial\Mq=\partial\Mqt{\ell}{n}$. The
proof uses three facts:
\begin{enumerate}[label=\textup{(\alph*)},leftmargin=*,itemsep=1.5pt]
\item \label{cs1} $\kappa$ identifies $\Mcal_\ell(S^n)$ with the open subset
$\Mq\setminus\partial\Mq$, and $\Mq$ is a compact polyhedron
in which $\partial\Mq$ is a subpolyhedron. This is Lemma
\ref{lem:quartet-embed} and the discussion following Definition
\ref{def:quartet}.
\item \label{cs2} $\Mq$ is contractible, by Theorem \ref{thm:acyclic}, which
applies since $n\ge\max(2,\ell-2)$.
\item \label{cs3} $H^*(\partial\Mq;\Z)\cong H^*(\Delta_{0,\ell};\Z)$ as
$\Z[S_\ell]$-modules, by Proposition \ref{prop:boundary}, which applies since
$n\ge\max(2,\ell-3)$.
\end{enumerate}
By \ref{cs1}, $H^k_c(\Mcal_\ell(S^n))\cong H^k(\Mq,\partial\Mq)$. Since
$\partial\Mq\ne\emptyset$, the reduced long exact sequence of the pair
$(\Mq,\partial\Mq)$ and \ref{cs2} show that the connecting homomorphism
$\widetilde H^{k-1}(\partial\Mq)\to H^k(\Mq,\partial\Mq)$ is an
isomorphism for all $k$. Composing with \ref{cs3} gives
\[
H^k_c\bigl(\Mcal_\ell(S^n)\bigr)\cong
H^k\bigl(\Mq,\partial\Mq\bigr)\cong
\widetilde H^{k-1}\bigl(\partial\Mq\bigr)\cong
\widetilde H^{k-1}(\Delta_{0,\ell}).
\]
The action of $S_\ell$ on $\Mq$ preserves $\partial\Mq$ and extends
that on $\Mcal_\ell(S^n)$. The first two isomorphisms are natural, hence
$S_\ell$-equivariant, and the third is $S_\ell$-equivariant by Proposition
\ref{prop:boundary}.
\end{proof}

Restricted to $S_{\ell-1}$, this is consistent with the description given by the
convex model (Theorem \ref{thm:nerve} and Remark \ref{rem:treespace}); for $\ell=4$
it gives $H^1_c(\Mcal_4(S^2);\Q)\cong S^{(2,2)}$.

\begin{proof}[Proof of Theorem \ref{thm:wh-all}]
Recall that $Z_\ell=\Mcal_\ell(S^{\ell-2})$. By Corollary \ref{cor:stableHc} with
$n=\ell-2$, there are $S_\ell$-equivariant isomorphisms
$H^k_c(Z_\ell)\cong\widetilde H^{k-1}(\Delta_{0,\ell};\Q)$ for all $k$. It remains
to identify $H^{\ell-3}_c(Z_\ell)$ with $N_\ell$. The subspace $X_\ell\subseteq Z_\ell$
of configurations of span at most $\ell-3$ is closed and $S_\ell$-invariant, and
by Theorem \ref{thm:model} its complement is $T_{\ell-2}\cong\R^{D_0}$.
In the $S_\ell$-equivariant exact sequence
\[
H^{\ell-3}_c(T_{\ell-2})\longrightarrow H^{\ell-3}_c(Z_\ell)\longrightarrow
H^{\ell-3}_c(X_\ell)\longrightarrow H^{\ell-2}_c(T_{\ell-2})
\]
the outer terms vanish, since $D_0-(\ell-2)=(\ell-1)(\ell-4)/2>0$ for $\ell\ge5$.
Hence $N_\ell\cong H^{\ell-3}_c(Z_\ell)\cong\widetilde H^{\ell-4}(\Delta_{0,\ell};\Q)$
as $S_\ell$-modules, and the second isomorphism of Theorem \ref{thm:wh-all} is the
theorem of Robinson and Whitehouse \cite[Prop.~1.2, Thm.~3.1]{RW}, as recalled in
\S\ref{subsec:whitehouse}.
\end{proof}

The first isomorphism holds with integer coefficients. Indeed, the group
$N_\ell^\Z\coloneqq H^{\ell-3}_c(X_\ell;\Z)$ is free abelian of rank $(\ell-2)!$, by the
proof of Theorem \ref{thm:H3}, since $C_\ell$ is homotopy equivalent to a wedge of
spheres; and every step of the proof above holds over $\Z$, by Corollary
\ref{cor:stableHc}. So there is an isomorphism of $\Z[S_\ell]$-lattices
$N_\ell^\Z\cong\widetilde H^{\ell-4}(\Delta_{0,\ell};\Z)$, the dual of the
$\Z[S_\ell]$-lattice $\widetilde H_{\ell-4}(\Delta_{0,\ell};\Z)$ studied by Robinson and
Whitehouse \cite{RW}; this determines $N_\ell^\Z$, and not only $N_\ell$.

\begin{proof}[Proof of Theorem \ref{thmD}]
The assertions about $\Mqt{\ell}{n}$, its points, and the action of $S_\ell$ are
Lemma \ref{lem:quartet-embed}, the discussion following Definition
\ref{def:quartet}, and Proposition \ref{prop:points}. Part \ref{D1} is Proposition
\ref{prop:strata}, part \ref{D2} is Proposition \ref{prop:blowdown}, and part \ref{D3} is
Theorem \ref{thm:acyclic} together with Proposition \ref{prop:boundary} and
Corollary \ref{cor:stableHc}.
\end{proof}

\begin{remark}
\label{rem:quartet-mass}
By the proof of Lemma \ref{lem:ptolemy}, in the mass coordinates of
\S\ref{subsec:log} the quartet invariants are normalized exponentials,
\[
\kappa_{ijkl}=\frac{\bigl(e^{-\nu_{ij}-\nu_{kl}},\ e^{-\nu_{ik}-\nu_{jl}},\
e^{-\nu_{il}-\nu_{jk}}\bigr)}
{e^{-\nu_{ij}-\nu_{kl}}+e^{-\nu_{ik}-\nu_{jl}}+e^{-\nu_{il}-\nu_{jk}}}.
\]
Thus $\Mqt{\ell}{n}$ records the limits of these normalized exponentials, which
are the shapes of the components of a limiting bubble tree, whereas Theorem
\ref{thm:tropical} records the asymptotic directions of $\nu$. The relative frames
at the nodes, which the Fulton--MacPherson space retains, and the relative rates
of the degenerations, which determine these directions, are forgotten, and each
component is taken modulo its own full M\"obius group. For $n=2$ this
means that the components of a limiting tree may be reflected independently, so
the natural surjection from $\Mq_{0,\ell}(\C)/\mathrm{conj}$ onto
$\Mqt{\ell}{2}$, induced by the absolute values of cross-ratios (see the proof of
Proposition \ref{prop:real}), is not injective for $\ell\ge6$.
\end{remark}

\subsection{Comparisons}
\label{subsec:comparisons}
For $\ell\ge4$ and $n\ge2$, let $\MDM{\ell}{n}$ be the quotient of
$\FM_{\ell-1}(\R^n)/\O(n)$ by the equivalence relation $y\sim y'$ if and only if
$\gamma(y)=\gamma(y')$, with the quotient topology. By \ref{F1}, a point of
$\MDM{\ell}{n}$ is a rooted tree of screens in which every screen is taken modulo
the full similarity group of $\R^n$, rather than modulo translations and positive
dilations only, so that the rotational position of each screen relative to its
parent is forgotten. This is the Deligne--Mumford form of the bubble-tree
compactification of \cite[\S8.2]{BotII}.

\begin{proposition}
\label{prop:cdm}
Let $\ell\ge4$ and $n\ge2$. The map $y\mapsto\kappa(\gamma(y))$ of Proposition
\ref{prop:points} induces a homeomorphism $\MDM{\ell}{n}\cong\Mqt{\ell}{n}$,
which is the identity on $\Mcal_\ell(S^n)$ and sends the class of $y$ to the
stable conformal tree $\gamma(y)$. In particular, the topology of $\MDM{\ell}{n}$
does not depend on the choice of the puncture $\ell$, and $S_\ell$ acts on it by
homeomorphisms.
\end{proposition}

\begin{proof}
By Proposition \ref{prop:points}, the map
$\Psi\colon\FM_{\ell-1}(\R^n)/\O(n)\to\Mqt{\ell}{n}$, $y\mapsto\kappa(\gamma(y))$, is
a continuous surjection, and since $\kappa$ is injective on $\mathscr T_\ell(S^n)$
(Lemma \ref{lem:tree-recovery}), $\Psi(y)=\Psi(y')$ if and only if $\gamma(y)=\gamma(y')$.
So $\Psi$ factors through a continuous bijection $\MDM{\ell}{n}\to\Mqt{\ell}{n}$. Its source
is compact, being a quotient of a compact space, and its target is Hausdorff, so it
is a homeomorphism. Under it, the class of $y$ corresponds to $\kappa(\gamma(y))$,
that is, to $\gamma(y)$. A different choice of the puncture sent to infinity
gives another quotient topology on $\mathscr T_\ell(S^n)$, which is also carried
homeomorphically onto $\Mqt{\ell}{n}$ by $\kappa$; so the two agree, and the last
assertion follows from the $S_\ell$-equivariance of $\kappa$.
\end{proof}

The equivalence relation defining $\MDM{\ell}{n}$ is the one used in
\cite[Prop.~8.2(1)]{BotII}, whose classes are the points of $\Mcal_\ell(S^n)$ and the
orbits, on each open boundary stratum, of the product of the groups $\O(n)$ acting
independently on the screens. So Proposition \ref{prop:cdm} shows that the
Deligne--Mumford quotient of \cite{BotII} is Hausdorff, indeed compact and
metrizable; this answers the first part of \cite[Question~9.2]{BotII}.

We next compare $\Mqt{\ell}{n}$ with the compactifications of Chen, Gibney, and Krashen
\cite{CGK}. Let $\bK$ be $\R$ or $\C$, let $d\ge1$ and $m\ge2$, and for $S\subseteq[m]$
with $|S|\ge2$ let $V_S=(\bK^d)^S/\bK^d$, the quotient by the diagonal. Let
$\CGK{d}{m}(\bK)$ be the closure of the image of the map
\[
\Conf_m(\bK^d)\longrightarrow\prod_{S\subseteq[m],\ |S|\ge2}\mathbb P(V_S),\qquad
y\longmapsto\bigl([y|_S]\bigr)_S .
\]
This is the projective wonderful model, in the sense of De Concini and Procesi
\cite[\S4.1]{DCP}, of the arrangement of the subspaces $\{y_i=y_j\}$ of
$(\bK^d)^m/\bK^d$. By a theorem of Gallardo and Routis \cite{GaR}, $\CGK{d}{m}(\C)$ is
the variety of \cite{CGK}, and $\CGK{d}{m}(\R)$ is its set of real points. For $d=1$,
$\CGK{1}{m}(\bK)=\Mq_{0,m+1}(\bK)$.

\begin{proposition}
\label{prop:cgk}
Let $n=d\dim_\R\bK\ge2$, and let $m\ge3$. There are continuous surjections
\[
\FM_m(\R^n)\xrightarrow{\ \psi\ }\CGK{d}{m}(\bK)\xrightarrow{\ \varphi\ }\Mqt{m+1}{n}
\]
whose composite is the map $y\mapsto\kappa(\gamma(y))$ of Proposition
\ref{prop:points}. The points of $\CGK{d}{m}(\bK)$ are the rooted trees with leaves
$[m]$, all of whose internal vertices have at least two children, together with a
screen at each internal vertex, taken modulo translations and scalars in
$\bK^\times$; the map $\varphi$ takes each screen modulo all similarities of
$\bK^d=\R^n$.
\end{proposition}

\begin{proof}
On the interior of $\FM_m(\R^n)$ let $\psi(y)=([y|_S])_S$. We extend $\psi$
continuously. Let $y_*\in\FM_m(\R^n)$ and $S\subseteq[m]$, let $v$ be the lowest
common ancestor of $S$ in $\tau(y_*)$, and choose $i,j\in S$ in distinct children of
$v$. By \ref{F2}, $s_{ikj}$ is finite at $y_*$, and hence near $y_*$, for every
$k\in S\setminus\{i,j\}$. On the interior $[y|_S]$ is represented by the vectors
$(y_k-y_i)/|y_i-y_j|=s_{ikj}\,\omega_{ki}$, $k\in S\setminus\{i\}$, where $s_{ijj}=1$,
and these extend continuously to a neighborhood of $y_*$, the one with $k=j$ being a
unit vector. So $\psi$ extends. By the formulas of \cite{Sin} recalled before \ref{F1},
the component of $\psi(y)$ at $S$ is the class of the screen at the lowest common
ancestor of $S$, restricted to $S$, labels in a common child being sent to the same
point. The image of $\psi$ is compact and
contains the image of the interior as a dense subset, so it is $\CGK{d}{m}(\bK)$.

The point $\psi(y)$ determines $\tau(y)$ and its screens modulo $\bK^\times$: the
component at $S=[m]$ is the screen at the root and gives the children of the root, and
then the component at a child $B$ with $|B|\ge2$ is the screen at that vertex, and so
on. This describes the points of $\CGK{d}{m}(\bK)$. Moreover $\psi(y)=\psi(y')$ implies
$\gamma(y)=\gamma(y')$, since scalars in $\bK^\times$ act on $\bK^d=\R^n$ by
similarities. As $\psi$ is a quotient map, being a continuous surjection of compact
Hausdorff spaces, $y\mapsto\kappa(\gamma(y))$ factors through a continuous map
$\varphi$, which is surjective by Proposition \ref{prop:points}.
\end{proof}

For $\bK=\R$ the fibers of $\varphi$ are the orbits of a product of copies of $\O(n)$,
one for each internal vertex, acting on the screens modulo $\pm1$. For $\bK=\C$ and
$d=1$, $\varphi$ is the map of Remark \ref{rem:quartet-mass}. The integral homology of
real wonderful models, and so of $\CGK{d}{m}(\R)$, was determined by Rains
\cite{Rains}.

Recall that the real points $\Mq_{0,\ell}(\R)$ of $\Mq_{0,\ell}$
form a compact smooth manifold of dimension $\ell-3$, which contains
$M_{0,\ell}(\R)=\Mcal_\ell(S^1)$ as a dense open subset and is tiled by the
$(\ell-1)!/2$ associahedra obtained as the closures of the components of
$M_{0,\ell}(\R)$ \cite{Dev}; its rational cohomology is computed in \cite{EHKR}.

\begin{proposition}
\label{prop:real}
Let $\ell\ge4$ and $n\ge2$. The quartet coordinates extend continuously to
$\Mq_{0,\ell}(\R)$, and they define an $S_\ell$-equivariant homeomorphism of
$\Mq_{0,\ell}(\R)$ onto the closure of $\Mcal_\ell(S^1)$ in $\Mqt{\ell}{n}$.
This closure consists of the stable conformal trees all of whose vertex
configurations have span one.
\end{proposition}

\begin{proof}
For $Q=\{a<b<c<e\}$, let $\lambda_Q\colon\Mq_{0,\ell}(\C)\to\mathbb{P}^1$ be the
forgetful map to $\Mq_{0,Q}(\C)$ \cite{Knu}, identified with
$\mathbb{P}^1$ by the cross-ratio, that is, by the image of $z_b$ under the
M\"obius transformation sending $z_a,z_c,z_e$ to $0,1,\infty$. By the computation
of \S\ref{subsec:quartet-coords} with $x_e=\infty$, on $M_{0,\ell}(\C)$ we have
$\kappa_Q=f\circ\lambda_Q$, where
\[
f(\lambda)=\frac{\bigl(|\lambda|,\ 1,\ |\lambda-1|\bigr)}{|\lambda|+1+|\lambda-1|}.
\]
The map $f$ extends continuously to $\mathbb{P}^1$, with $f(0)$, $f(1)$, and
$f(\infty)$ the split vertices $ab|ce$, $ae|bc$, and $ac|be$, so $\kappa$ extends
continuously to $\Mq_{0,\ell}(\C)$; this is the map of Remark
\ref{rem:quartet-mass}. If $C$ is a stable curve with dual tree $\Gamma$, then
$\lambda_Q(C)$ is the boundary point of $\Mq_{0,Q}$ labeled by the split
$ab|ce$ when a node of $C$ separates $\{a,b\}$ from $\{c,e\}$, and otherwise it is
the cross-ratio of the special points, at the four flags leading to $Q$, of the
unique component at which the labels of $Q$ lie in distinct branches. Hence
$\kappa(C)=\kappa(\Gamma,x(C))$, where $x(C)_v$ is the class of the special points
of the component $C_v$.

Let $C$ represent a point of $\Mq_{0,\ell}(\R)$, so that $C$ carries an
antiholomorphic involution fixing the marked points. It induces an automorphism of
$\Gamma$ fixing the leaves, which is the identity, so it preserves each component
$C_v$ and fixes its special points. An antiholomorphic involution of $\mathbb{P}^1$
fixing three points is the reflection in the circle through them, so the special
points of $C_v$ are concyclic, and $x(C)_v$ has span one. Conversely, by Lemma
\ref{lem:subsphere}, a vertex configuration of span one is a point of
$\Mcal_{\fl(v)}(S^1)=M_{0,\fl(v)}(\R)$, and so determines a real pointed curve;
hence a stable conformal tree whose vertex configurations have span one is
$(\Gamma,x(C))$ for a unique real stable curve $C$, obtained by gluing these real
curves at real points. Since $\kappa(C)$ determines $(\Gamma,x(C))$ by Lemma
\ref{lem:tree-recovery}, $\kappa$ is a continuous injection of
$\Mq_{0,\ell}(\R)$ into $\Tri^{\Qcal_\ell}$, with image the set of stable
conformal trees whose vertex configurations have span one.

On the dense subset $M_{0,\ell}(\R)$, identified with $\Mcal_\ell(S^1)$ by a
stereographic projection of $\R\mathbb{P}^1$ onto a round circle of $S^n$, this map
is the quartet map of $\Mcal_\ell(S^1)\subseteq\Mcal_\ell(S^n)$, since the conformal
factors cancel in $\kappa$. Hence its compact image is the closure of
$\kappa(\Mcal_\ell(S^1))$, which lies in $\Mqt{\ell}{n}$. A continuous injection of a
compact space into a Hausdorff space is a homeomorphism onto its image, and
$\kappa$ is $S_\ell$-equivariant.
\end{proof}

For $\ell=5$ the closure is the surface $\#^5\R\mathbb{P}^2$, described in
\S\ref{subsec:qt-examples}. The closures of the other strata of constant span are
described in the same way.

\begin{proposition}
\label{prop:spanclosure}
Let $\ell\ge4$ and $2\le j\le n$. The inclusion of a great $j$-sphere in $S^n$
induces an $S_\ell$-equivariant embedding of $\Mqt{\ell}{j}$ into $\Mqt{\ell}{n}$,
whose image is the closure of the locus $\{\spn\le j\}$ of $\Mcal_\ell(S^n)$ and
consists of the stable conformal trees all of whose vertex configurations have span
at most $j$. These embeddings commute with the maps $f_i$ that forget the label
$i$, namely the projections onto the coordinates indexed by the quartets not
containing $i$, and with the rooted blow-downs, and they form a filtration
\[
\Mq_{0,\ell}(\R)\subseteq\Mqt{\ell}{2}\subseteq\Mqt{\ell}{3}\subseteq\cdots\subseteq
\Mqt{\ell}{\ell-2},
\]
whose last term is $\Mqt{\ell}{n}$ for every $n\ge\ell-2$.
\end{proposition}

\begin{proof}
The quartet invariants are computed from chordal distances, which are the same in
$S^j$ and in $S^n$. So the quartet map of $\Mcal_\ell(S^j)$ is the composite of the
map $\Mcal_\ell(S^j)\to\Mcal_\ell(S^n)$ induced by the inclusion with the quartet map of
$\Mcal_\ell(S^n)$, and by Lemmas \ref{lem:infty} and \ref{lem:stab} the first map is a
homeomorphism onto $\{\spn\le j\}$. Taking closures in $\Tri^{\Qcal_\ell}$ gives the
first assertion. By Proposition \ref{prop:points}, applied to $S^j$ and to $S^n$, the
image consists of the stable conformal trees whose vertex configurations lie in the
images of the spaces $\Mcal_{\fl(v)}(S^j)$, that is, have span at most $j$. The maps
$f_i$ are coordinate projections, and the rooted blow-downs are compatible with the
inclusions $\Delta_\ell^{(\le j)}\subseteq\Delta_\ell^{(\le n)}$, by their construction in
Proposition \ref{prop:blowdown}. The first inclusion of the filtration is
Proposition \ref{prop:real}, and the last assertion follows from Lemma
\ref{lem:stab}.
\end{proof}

\begin{remark}
\label{rem:M0l}
For $\ell\ge5$ the module $\sgn\otimes\Wh_\ell$, and hence $N_\ell$, is also
isomorphic to the top cohomology $H^{\ell-3}(M_{0,\ell}(\C);\Q)$, by a form of
Getzler's description of this cohomology through the cyclic Lie operad
\cite{Get,GK}. So the module spanned by the cell forms of \cite{BCS} and the module
of Theorem \ref{thmB} are isomorphic, although we know of no map between the two
spaces that induces this isomorphism. Theorem \ref{thmL} extends this relation to all
$\ell$ and all even $n$.
\end{remark}

\section{The Free Case: Proofs of Theorems C and E}
\label{sec:strata}
\label{sec:firstline}

We now turn to the free case $n<\ell-3$. The Euler characteristics of the strata of
constant span can be evaluated directly (\S\ref{subsec:span-strata}). Moreover, the
quartet compactification still computes the compactly supported cohomology of
$\Mcal_\ell(S^n)$, through its boundary; we shall use this in \S\ref{sec:open-moduli} to
determine these groups for all $n\ge2$. In the rest of this section we recall the
rational cohomology of the rank-truncated convex bodies, record what the arguments
of Section \ref{sec:quartet} give below the stable range, and compute
$H^*_c(\Mcal_\ell(S^n);\Q)$, with its $S_\ell$-action, on the first line $n=\ell-4$
of the free case.

\subsection{Strata of constant span}
\label{subsec:span-strata}
Recall that $d=\ell-2$. For $1\le j\le d$, we define
\[
\Delta_\ell^{(j)}\coloneqq\{q\in\Delta_\ell: \rank q=j\},
\qquad
T_j=\Delta_\ell^{(j)}\setminus C_\ell.
\]
Under Theorem \ref{thm:model}, $T_j$ corresponds to the locus of span exactly
$j$. We equip $W$ with the standard $S_{\ell-1}$-invariant Euclidean metric. For
any subspace $K\subseteq W$, let $\pi_{K^\perp}$ be the orthogonal projection onto
$K^\perp$, and define
\[
q_K\in\Sym^2_{+}W^{\vee},\qquad q_K(v)\coloneqq|\pi_{K^\perp}v|^2.
\]
Then $\ker q_K=K$, and $K\mapsto q_K/\sigma(q_K)$ defines a continuous
$S_{\ell-1}$-equivariant section of the map $q\mapsto\ker q$.

\begin{proposition}
\label{prop:retract}
The map $q\mapsto\ker q$ exhibits $\Delta_\ell^{(j)}$ as a fiber bundle over $\Gr_{d-j}(W)$
with convex fibers. The map
\[
h_t(q)\coloneqq\frac{(1-t)\,q+t\,q_{\ker q}}{\sigma\bigl((1-t)q+t\,q_{\ker q}\bigr)},
\qquad t\in[0,1],
\]
defines an $S_{\ell-1}$-equivariant strong deformation retraction of $\Delta_\ell^{(j)}$
onto the image of this section. In particular,
$\Delta_\ell^{(j)}\simeq\Gr_{d-j}(W)\cong\Gr_j(\R^d)$. Furthermore, $h_t$ preserves each face
$F_e$ and restricts to a deformation retraction of $T_j$.
\end{proposition}

\begin{proof}
Since the rank is constant on $\Delta_\ell^{(j)}$, the assignment $q\mapsto\ker q$ is
continuous. The fiber over $K\in\Gr_{d-j}(W)$ consists of positive definite
quadratic forms on $W/K$ satisfying $\sigma(q)=1$, which forms a non-empty open
convex set; $\sigma$ is strictly positive on these forms because the vectors $v_{ij}$
span $W$ and so do not all lie in $K$. Local triviality follows from local
triviality of the tautological bundle over $\Gr_{d-j}(W)$.

For the retraction, put $K=\ker q$. Since $\ker q_K=K$, any convex combination
$(1-t)q+tq_K$ has kernel exactly $K$, so $h_t$ is well defined, continuous, and
preserves $\Delta_\ell^{(j)}$. For an edge $e$ of $K_{\ell-1}$, if $d_e(q)=0$, then
$v_e\in K$, which implies $d_e(q_K)=0$ and $d_e(h_t(q))=0$ for all $t$. If
$d_e(q)>0$, then $v_e\notin K$, so $d_e(h_t(q))>0$ for all $t$. Thus $F_e$ and its complement are invariant under
the homotopy.
\end{proof}

\begin{corollary}
\label{cor:Tj}
For each $1\le j\le d$, there is an $S_{\ell-1}$-equivariant homotopy equivalence
\begin{gather*}
T_j \simeq \Gr_j^\circ(W)\coloneqq\bigl\{L\in\Gr_j(W) :
L\not\subseteq H_e\ \text{for every }e\in E(K_{\ell-1})\bigr\},
\\
H_{ij}=\{t\in W :\, t_i=t_j\}.
\end{gather*}
\end{corollary}

\begin{proof}
By Proposition \ref{prop:retract}, $T_j$ deformation retracts onto the set of
subspaces $K\in\Gr_{d-j}(W)$ such that $v_e\notin K$ for all $e$. Setting
$L=K^\perp\in\Gr_j(W)$, we have $v_e\in K$ if and only if
$L\subseteq v_e^\perp\cap W=H_e$.
\end{proof}

\begin{theorem}
\label{thm:chiT}
For $1\le j\le d$,
\[
\chi_c(T_j)=(-1)^{\binom{j+1}2-1}\sum_{c=1}^{\ell-1}s(\ell-1,c)\,
\chi\bigl(\Grass{j}{c-1}\bigr),
\]
where $s(\cdot,\cdot)$ denotes the signed Stirling numbers of the first kind.
Moreover,
$\chi_c(\Mcal_\ell(S^n))=\sum_{j\le n}\chi_c(T_j)$ for every $n$.
\end{theorem}

\begin{proof}
By Proposition \ref{prop:retract}, $T_j$ fibers over the space $\Gr_j^\circ(W)$ of
Corollary \ref{cor:Tj} with contractible open convex fibers of dimension
$\binom{j+1}2-1$. By the multiplicativity of the compactly supported Euler
characteristic,
\[
\chi_c(T_j)=(-1)^{\binom{j+1}2-1}\chi_c\bigl(\Gr_j^\circ(W)\bigr).
\]
For each partition $\pi\in\Pi_{\ell-1}$, let
$W_\pi=\{t\in W:\ t\text{ is constant on the blocks of }\pi\}$, with
$\dim W_\pi=c(\pi)-1$, where $c(\pi)$ is the number of blocks. If $\pi(S)$ denotes
the partition of $[\ell-1]$ into the connected components of the graph
$([\ell-1],S)$, then $\bigcap_{e\in S}H_e=W_{\pi(S)}$; moreover
$W_{\pi'}\cap W_{\pi''}=W_{\pi'\vee\pi''}$, and $W_{\pi'}\subseteq W_\pi$ when
$\pi'\ge\pi$, where $\ge$ means coarser. For $\pi\in\Pi_{\ell-1}$, define
\[
f(\pi)\coloneqq\chi\bigl(\Gr_j(W_\pi)\bigr),
\qquad
g(\pi)\coloneqq\chi_c\bigl(\{L\in\Gr_j(W_\pi):\ L\not\subseteq W_{\pi'}
\ \text{for all}\ \pi'>\pi\}\bigr).
\]
Every $L\in\Gr_j(W_\pi)$ lies in $W_{\pi'}$ for a unique coarsest $\pi'\ge\pi$, so
$\Gr_j(W_\pi)$ decomposes into locally closed pieces indexed by $\pi'\ge\pi$, and
additivity of $\chi_c$, together with $\chi_c=\chi$ on the compact $\Gr_j(W_\pi)$,
gives $f(\pi)=\sum_{\pi'\ge\pi}g(\pi')$. Since $W_{\pi'}\subseteq H_e$ for some $e$
whenever $\pi'>\hat0$, and $H_e=W_{\pi(\{e\})}$, we have
$g(\hat0)=\chi_c(\Gr_j^\circ(W))$.
Applying M\"obius inversion in the partition lattice $\Pi_{\ell-1}$ yields:
\[
\chi_c\bigl(\Gr_j^\circ(W)\bigr)=g(\hat0)=\sum_{\pi\in\Pi_{\ell-1}}\mu(\hat0,\pi)\,
\chi\bigl(\Gr_j(\R^{c(\pi)-1})\bigr).
\]
Using the identity $\sum_{\pi\in\Pi_k,c(\pi)=c}\mu(\hat0,\pi)=s(k,c)$ with
$k=\ell-1$, which is the statement
$\sum_{\pi\in\Pi_k}\mu(\hat0,\pi)z^{c(\pi)}=z(z-1)\cdots(z-k+1)$, gives the desired
formula.
\end{proof}

Theorem \ref{thm:chiT} gives only the Euler characteristics of the strata. By
Corollary \ref{cor:Tj}, $T_j$ is homotopy equivalent to the complement in $\Gr_j(W)$
of the Schubert-type varieties $Z_e=\{L:L\subseteq H_e\}$. For $j=1$ this is the
complement of the projectivized braid arrangement, to which the Orlik--Solomon
theorem \cite{OS} applies; for $2\le j\le d-2$ the conditions are non-linear, and
computing the cohomology of $T_j$ would require an analogue of the
Goresky--MacPherson formula \cite{GMP,DGM} for
arrangements of Schubert subvarieties in Grassmannians. The first such case is
$\ell=6$ and $j=2$, where $\chi_c(T_2)=27$.

\subsection{Kendall shape spaces and rank truncations}
\label{subsec:kendall}
Recall that $\Delta_\ell^{(\le n)}=\{q\in\Delta_\ell:\rank q\le n\}$. Forgetting the
collision locus, $\Delta_\ell^{(\le n)}$ is homeomorphic to the quotient of the unit sphere in
$\R^{n\times d}$ by $\O(n)$, which is Kendall's space of unoriented shapes of $d+1$
landmarks in $\R^n$, denoted $\Sigma^{d+1}_n/\iota_n$ in \cite[\S4.2]{KBCL}. Its
homology was computed by Kendall, Barden, Carne, and Le, by means of an explicit
cell decomposition. In our notation, their result for rational coefficients reads
as follows.

\begin{proposition}[{\cite[Thms.~4.3 and 4.4]{KBCL}}]
\label{prop:kendall}
Let $1\le n\le d$. The reduced rational homology of $\Delta_\ell^{(\le n)}$ has a basis
indexed by the sequences $d\ge j_1>j_2>\dots>j_n\ge2$ such that, when the entries
are grouped in pairs from the right, every pair has the form $(2a+1,2a)$ and, if
$n$ is odd, the remaining entry $j_1$ is equal to $d$ and is even. The generator
indexed by such a sequence has degree $j_1+\dots+j_n-1$. In particular,
$\Delta_\ell^{(\le n)}$ is $\Q$-acyclic if and only if $n=d$, or $n$ and $d$ are both odd.
\end{proposition}

The last assertion holds because a sequence as in the proposition exists if and
only if $d>n$ and, for odd $n$, $d$ is even. In \cite{KBCL} these sequences carry
the infinite cyclic summands of the integral homology, and all other summands have
order two. Up to a rescaling, $\Delta_\ell^{(\le n)}$ is the Gram body $K_{n,d}$ of
Part~\ref{part:two}, where these groups are recovered for every $n$ by a different
method, together with the products, the action of $\O(d)$, and the restrictions to
subspaces (Theorem~\ref{thmF}). By Theorem \ref{thmA}, $\Mcal_\ell(S^n)\cong\Delta_\ell^{(\le n)}\setminus C_\ell$ for $n\le\ell-2$, so $H^*_c(\Mcal_\ell(S^n);\Q)$ is the
cohomology of the pair $(\Delta_\ell^{(\le n)},\Delta_\ell^{(\le n)}\cap C_\ell)$.

We shall use Proposition \ref{prop:kendall} only through the following
consequences. Put
\[
c_n^\crit\coloneqq\tbinom{n+2}2-2=\dim\Mcal_{n+3}(S^n),
\]
which is also the smallest degree of a Gram class in Part~\ref{part:two}. The sequences of
Proposition \ref{prop:kendall} with the smallest sum are $(n+1,n,\dots,3,2)$ for $n$
even, of degree $c_n^\crit$, and $(d,n,n-1,\dots,3,2)$ for $n$ odd and $d$ even, of
degree $d+\binom{n+1}2-2$, which is at least $c_n^\crit$, with equality exactly
when $d=n+1$. Hence the reduced rational cohomology of $\Delta_\ell^{(\le n)}$ vanishes in
degrees less than $c_n^\crit$, for every $d$; for $d=n+1$, $\Delta_\ell^{(\le n)}=\partial\Delta_{n+3}$ is a sphere of dimension $c_n^\crit$; and for $d=n+2$ the
reduced rational cohomology of $\Delta_\ell^{(\le n)}$ is zero if $n$ is odd, and is
one-dimensional, in degree $c_n^\crit$, if $n$ is even, since then there is exactly
one admissible sequence.

\subsection{Low degrees and a spectral sequence}
Let $V_\ell=\ker(\Q^\ell\to\Q)$ be the standard representation of $S_\ell$, so that
$\bigwedge^aV_\ell=S^{(\ell-a,1^a)}$. For $i\in[\ell]$ let
\[
f_i\colon\Mqt{\ell}{n}\longrightarrow\Mqt{[\ell]\setminus\{i\}}{n}
\]
be the restriction of the projection of $\Tri^{\Qcal_\ell}$ onto the factors indexed
by the quartets that do not contain $i$. It maps $\kappa(\Mcal_\ell(S^n))$ onto
$\kappa(\Mcal_{[\ell]\setminus\{i\}}(S^n))$, hence $\Mqt{\ell}{n}$ onto
$\Mqt{[\ell]\setminus\{i\}}{n}$, and by the definition of $\kappa$ on stable
conformal trees and Lemma \ref{lem:tree-recovery}, it deletes the leaf $i$ of a tree
and contracts the vertex adjacent to it if that vertex becomes bivalent. For a split
$s=\{A,A^c\}$ we also write $B_A=B_{A^c}=B_s$.

\begin{lemma}
\label{lem:lowdegree}
Let $n\ge2$, and put $c=c_n^\crit$.
\begin{enumerate}[label=\textup{(\roman*)},leftmargin=*,itemsep=1.5pt]
\item \label{ld1}
$H^k(\Mqt{\ell}{n};\Q)=0$ for $0<k<c$ and every $\ell\ge3$.
\item \label{ld2}
$\Mqt{n+3}{n}$ is homotopy equivalent to $S^c$, and $S_{n+3}$ acts on
$H^c(\Mqt{n+3}{n};\Q)$ by $\sgn^n$.
\item \label{ld3}
The reduced rational cohomology of $\Mqt{n+4}{n}$ is concentrated in degree $c$,
where it has dimension $n+3$ if $n$ is odd and $n+4$ if $n$ is even.
\item \label{ld4}
Let $\ell=n+4$. For $k\in[\ell]$ let $\alpha_k\in H^c(\Mqt{\ell}{n};\Q)$ be the
pullback along $f_k$ of a generator of $H^c(\Mqt{[\ell]\setminus\{k\}}{n};\Q)$. For
a pair $A\subseteq[\ell]$, the restriction of $\alpha_k$ to
$B_A\cong\Mqt{A^c\sqcup\{\bullet\}}{n}$ is a generator of $H^c(B_A;\Q)$ if $k\in A$,
and zero otherwise.
\item \label{ld5}
If $n$ is odd, the classes $\alpha_k$ span $H^c(\Mqt{n+4}{n};\Q)$, which is
isomorphic to $\bigwedge^{n+2}V_{n+4}$. If $n$ is even, they form a basis of it,
and it is the permutation module $\Q^{n+4}$.
\end{enumerate}
\end{lemma}

\begin{proof}
\ref{ld1} We argue by induction on $\ell$, using the Leray spectral sequence of the
rooted blow-down $b\colon\Mqt{\ell}{n}\to\Delta_\ell^{(\le n)}$ of Proposition
\ref{prop:blowdown}. The map $b$ is proper, its fibers are connected, and they are
products of spaces $\Mqt{k}{n}$ with $k<\ell$; so $R^0b_*\Q=\Q$, and
$R^qb_*\Q=0$ for $0<q<c$ by the induction hypothesis and the K\"unneth theorem.
Since $\widetilde H^p(\Delta_\ell^{(\le n)};\Q)=0$ for $p<c$, we get $E_2^{p,q}=0$ for
$0<p+q<c$.

\vspace{2pt}
\ref{ld2} For $\ell=n+3$ the fibers of $b$ are contractible by Theorem
\ref{thm:acyclic}, so $b$ is a homotopy equivalence onto the sphere
$\Delta_\ell^{(\le n)}=\partial\Delta_\ell$, of dimension $c$, by Smale's theorem and
Whitehead's theorem, as in the proof of that theorem.
By Proposition \ref{prop:boundary}, the boundary of $\Mqt{n+3}{n}$ has the
rational cohomology of $\Delta_{0,n+3}$, which vanishes in degrees $c-1$
and $c$, as $\dim\Delta_{0,n+3}=n-1<c-1$. So
$H^{c}(\Mqt{n+3}{n})\cong H^{c}_c(\Mcal_{n+3}(S^n))$ as $S_{n+3}$-modules. Since
$\Mcal_{n+3}(S^n)=X_{n+3}$ and $c$ is its dimension $D$, the action on the latter is
$\epsilon_{n+3}=\sgn^n$, by Lemma \ref{lem:orient}.

\vspace{2pt}
\ref{ld3} Let $\ell=n+4$. By Proposition \ref{prop:blowdown} and Theorem
\ref{thm:acyclic}, the fiber of $b$ over $q$ is rationally acyclic unless the
partition $\pi(q)$ of $[n+3]$ has a block with $n+2$ elements. This happens at
exactly $n+3$ points $q_j$, with $\pi(q_j)=\{[n+3]\setminus\{j\},\{j\}\}$, and
$b^{-1}(q_j)=B_{\{j,\ell\}}\cong\Mqt{n+3}{n}$. So $R^qb_*\Q$ vanishes for $q\ne0,c$,
and $R^{c}b_*\Q$ is a sum of $n+3$ skyscraper sheaves with stalk $\Q$. The $E_2$
term has the groups $H^p(\Delta_\ell^{(\le n)})$ in the row $q=0$ and $\Q^{n+3}$ at $(0,c)$,
and no differential is possible, since $H^{c+1}(\Delta_\ell^{(\le n)})=0$. By the last
paragraph of \S\ref{subsec:kendall}, the reduced cohomology is therefore
concentrated in degree $c$, where it has dimension $n+3$ for $n$ odd and $n+4$ for
$n$ even.

\vspace{2pt}
\ref{ld4} Let $A=\{i,j\}$. The map $f_i$ restricts to a homeomorphism of $B_A$ onto
$\Mqt{[\ell]\setminus\{i\}}{n}$: deleting the leaf $i$ makes the trivalent vertex
carrying $i$ and $j$ bivalent, and contracting it puts $j$ in the place of
$\bullet$. If $k\notin A$, then $f_k$ maps $B_A$ into the stratum of
$\Mqt{[\ell]\setminus\{k\}}{n}$ with the split $\{A,[\ell]\setminus(A\cup\{k\})\}$,
which is homeomorphic to $\Mqt{n+2}{n}$ and rationally acyclic by Theorem
\ref{thm:acyclic}; so $\alpha_k$ restricts to zero on $B_A$.

\vspace{2pt}
\ref{ld5} By \ref{ld4}, applied to the pairs $\{j,\ell\}$, the restriction of
$\alpha_k$ to $b^{-1}(q_j)=B_{\{j,\ell\}}$ is a generator if $k=j$ and zero if
$k\ne j$, for $j,k<\ell$. Hence $\alpha_1,\dots,\alpha_{n+3}$ are linearly
independent. If $n$ is odd, they form a basis by \ref{ld3}; the group $S_\ell$
permutes the lines $\Q\alpha_k$, and the stabilizer of $k$ acts on $\Q\alpha_k$ by
the sign, by \ref{ld2}; so $H^c(\Mqt{\ell}{n})$ is a quotient of
$\Ind_{S_{n+3}}^{S_{n+4}}\sgn=S^{(1^{n+4})}\oplus S^{(2,1^{n+2})}$ of dimension
$n+3$, which is $S^{(2,1^{n+2})}=\bigwedge^{n+2}V_{n+4}$. If $n$ is even, $S_{n+3}$
acts trivially on $H^c(\Mqt{n+3}{n})$ by \ref{ld2}, so a generator for one set of
$n+3$ labels determines generators for all such sets, compatibly with all
bijections between them. With these choices, the restriction of $\alpha_k$ to
$B_A$, for $k\in A$, is the chosen generator of $H^c(B_A)$ for both elements $k$ of
$A$, and the $\alpha_k$ are permuted by $S_\ell$. If $\sum_kc_k\alpha_k=0$, then
restricting to $B_{\{i,j\}}$ gives $c_i+c_j=0$ for all $i\ne j$, and since
$\ell\ge3$ all $c_k$ vanish. So the $n+4$ classes $\alpha_k$ are linearly
independent, and they form a basis by \ref{ld3}.
\end{proof}

\begin{proposition}
\label{prop:treeSS}
Let $n\ge2$ and $\ell\ge4$. There is a spectral sequence of $S_\ell$-modules
\[
E_1^{p,q}=\bigoplus_{|S|=p+1}H^q\bigl(B_S;\Q\bigr)\otimes\mathrm{or}(S)
\ \Longrightarrow\ H^{p+q+1}_c\bigl(\Mcal_\ell(S^n);\Q\bigr),\qquad p\ge-1,
\]
the sum being over the simplices $S$ of $\Delta_{0,\ell}$, with
$B_\emptyset=\Mqt{\ell}{n}$ for the empty simplex and
$B_S\cong\prod_v\Mqt{\fl(v)}{n}$ otherwise. Its differential $d_1$ is the
alternating sum of the restriction maps, its row $q=0$ is the augmented complex of
simplicial cochains of $\Delta_{0,\ell}$, and $E_1^{p,q}=0$ for
$0<q<c_n^\crit$. Consequently, there are isomorphisms of $S_\ell$-modules
\[
H^k_c\bigl(\Mcal_\ell(S^n);\Q\bigr)\cong\widetilde H^{k-1}(\Delta_{0,\ell};\Q)
\qquad\text{for all }k<c_n^\crit .
\]
In particular, if $5\le\ell\le c_n^\crit+2$, then the group
$H^k_c(\Mcal_\ell(S^n);\Q)$ vanishes for $k<\ell-3$, and
$H^{\ell-3}_c(\Mcal_\ell(S^n);\Q)\cong\sgn\otimes\Wh_\ell$.
\end{proposition}

\begin{proof}
This is an instance of the spectral sequences of Petersen \cite{Pet} for stratified
spaces. As in the proof of Proposition \ref{prop:boundary}, the closed cover $\{B_s\}$ of
$\partial\Mqt{\ell}{n}$, whose nerve is $\Delta_{0,\ell}$ by Proposition
\ref{prop:strata}, gives a Mayer--Vietoris spectral sequence converging to
$H^*(\partial\Mqt{\ell}{n})$. Adjoining the column $p=-1$, with the restriction maps
$H^q(\Mqt{\ell}{n})\to\bigoplus_sH^q(B_s)$ as differential, gives the corresponding
spectral sequence for the pair, which converges to
\[
H^{p+q+1}\bigl(\Mqt{\ell}{n},\partial\Mqt{\ell}{n}\bigr)
=H^{p+q+1}_c\bigl(\Mcal_\ell(S^n)\bigr).
\]
The vanishing for $0<q<c_n^\crit$ is Lemma \ref{lem:lowdegree}\ref{ld1} and the
K\"unneth theorem. A differential with target in the row $q=0$ and in total degree
$p+q+1=k$ has its source in a row $q\ge c_n^\crit$ and in total degree $k-1$, and
$E_1^{p,q}$ with $q\ge c_n^\crit$ contributes only to total degrees at least
$c_n^\crit$; so for $k<c_n^\crit$ the row $q=0$ gives the stated isomorphism. The
last assertion follows from $\widetilde H^*(\Delta_{0,\ell};\Q)\cong\sgn\otimes\Wh_\ell$,
concentrated in degree $\ell-4$ (\S\ref{subsec:whitehouse}).
\end{proof}

By the K\"unneth theorem and Lemma \ref{lem:lowdegree}\ref{ld1}, the row
$q=c_n^\crit$ of the spectral sequence is indexed by the stable trees together with
a marked internal vertex of valence at least $n+3$; on the first line $n=\ell-4$
only the star and the trees with one internal edge contribute.

\subsection{The line \texorpdfstring{$n=\ell-4$}{n = l - 4}}
On the first line of the free range the spectral sequence of Proposition
\ref{prop:treeSS} has two rows and can be computed completely.

\begin{theorem}
\label{thm:firstline}
Let $n\ge2$. As $S_{n+4}$-modules,
\[
H^k_c\bigl(\Mcal_{n+4}(S^n);\Q\bigr)\cong
\begin{cases}
\sgn\otimes\Wh_{n+4},& k=n+1,\\[2pt]
\bigwedge^{n+1}V_{n+4}=S^{(3,1^{n+1})},& k=c_n^\crit+1,\ n\ \text{odd},\\[2pt]
S^{(n+2,2)},& k=c_n^\crit+1,\ n\ \text{even},\\[2pt]
0,&\text{otherwise.}
\end{cases}
\]
These modules have dimensions $(n+2)!$, $\binom{n+3}2$, and $\frac12(n+1)(n+4)$.
\end{theorem}

\begin{proof}
Put $\ell=n+4$ and $c=c_n^\crit$. Let $\Gamma$ be a stable tree on $[\ell]$ with
$e\ge1$ internal edges. The valences of its $e+1$ internal vertices add up to
$\ell+2e$, and each of them is at least three, so each of them is at most $\ell-e$.
Hence $\Gamma$ has a vertex of valence at least $n+3$ only if $e=1$ and the split of
its edge is $\{A,A^c\}$ with $|A|=2$; in this case $B_A$ is homeomorphic to
$\Mqt{n+3}{n}$, the other factor being a point. For all other nonempty simplices
$S$ of $\Delta_{0,\ell}$, the space $B_S$ is rationally acyclic by Theorem
\ref{thm:acyclic}. By Lemma \ref{lem:lowdegree}, the spectral sequence of
Proposition \ref{prop:treeSS} therefore has only the rows $q=0$ and $q=c$, and the
row $q=c$ is the map
\[
d_1\colon H^c\bigl(\Mqt{\ell}{n}\bigr)\longrightarrow
\bigoplus_{|A|=2}H^c(B_A)\cong\Q^{\binom\ell2}
\]
from the column $p=-1$ to the column $p=0$. By Lemma \ref{lem:lowdegree}\ref{ld4},
it sends $\alpha_k$ to a sum of generators of the groups $H^c(B_A)$ with $k\in A$.

If $n$ is odd, $d_1$ is a map of $S_\ell$-modules, nonzero by Lemma
\ref{lem:lowdegree}\ref{ld4}, whose source
$\bigwedge^{n+2}V_\ell$ is irreducible, so it is injective. The stabilizer
$S_A\times S_{A^c}$ of $B_A$ acts on $H^c(B_A)$ trivially on the first factor, which
acts trivially on $B_A$, and through the sign on the second, by Lemma
\ref{lem:lowdegree}\ref{ld2}. So the target of $d_1$ is
\[
\Ind_{S_2\times S_{n+2}}^{S_{n+4}}(\bone\boxtimes\sgn)
=S^{(3,1^{n+1})}\oplus S^{(2,1^{n+2})}
\]
by the Pieri rule, and the cokernel of $d_1$ is $S^{(3,1^{n+1})}$. If $n$ is even,
then with the choices of generators in the proof of Lemma
\ref{lem:lowdegree}\ref{ld5}, the map $d_1$ sends $\alpha_k$ to the sum of the
generators of the groups $H^c(B_A)$ with $k\in A$: it is the vertex--edge incidence
map of the complete graph $K_\ell$, from the permutation module on the points to the
permutation module on the pairs. It is injective, by the last step of the proof of Lemma
\ref{lem:lowdegree}\ref{ld5}, and its cokernel is the quotient of
$S^{(n+4)}\oplus S^{(n+3,1)}\oplus S^{(n+2,2)}$ by
$S^{(n+4)}\oplus S^{(n+3,1)}$.

In both cases the row $q=c$ contributes only the cokernel of $d_1$, in total degree
$c+1$. The row $q=0$ contributes
$\widetilde H^{n}(\Delta_{0,n+4};\Q)\cong\sgn\otimes\Wh_{n+4}$ in total degree
$n+1$. A differential from the position $(0,c)$ to the row $q=0$ would have its
target in the column $c+1$, which exceeds $\dim\Delta_{0,\ell}=n$. So the spectral
sequence degenerates at $E_2$, and since the two contributions lie in the different
degrees $n+1<c+1$, there is no extension problem.
\end{proof}

For $n=3$, Theorem \ref{thm:firstline} settles the first case not covered by the
previous sections:
\[
H^*_c\bigl(\Mcal_7(S^3);\Q\bigr)\cong
\underbrace{\sgn\otimes\Wh_7}_{\text{degree }4,\ \dim120}\ \oplus\
\underbrace{\textstyle\bigwedge^4V_7}_{\text{degree }9,\ \dim15}.
\]
The spaces $\Mcal_8(S^3)$ and $\Mcal_9(S^3)$ are treated in Example
\ref{ex:open-small}.

\begin{remark}
\label{rem:free}
Beyond the line $n=\ell-4$ the spectral sequence of Proposition \ref{prop:treeSS} has
more rows and columns, and it needs the cohomology of the spaces $\Mqt{k}{n}$ below the
stable range. With this input, which is provided in Part~\ref{part:two}, it is evaluated
in \S\ref{sec:open-moduli} for all $\ell$ and all $n\ge2$ (Theorem \ref{thmL}). In
particular, the last assertion of Proposition \ref{prop:treeSS} holds for all
$\ell\ge5$ and $n\ge2$.
\end{remark}

\section{Examples in Low Dimensions}
\label{sec:examples}

\subsection{The case \texorpdfstring{$\ell=4$}{l = 4}}
By Theorem \ref{thmA}, $\Mcal_4(S^2)\cong\Delta_4\setminus C_4$ is a closed disk
with three boundary points deleted, and $\Mcal_4(S^1)\cong\partial\Delta_4\setminus C_4$
consists of three disjoint open arcs (Figure \ref{fig:four-points}).
As an $S_4$-module, $H^1_c(\Mcal_4(S^1);\Q)$ is spanned by the three arcs, one for
each dihedral order. The stabilizer of an arc is a dihedral group $\mathrm{Dih}_4$, which acts
on it through $\sgn$: a rotation of the cyclic order, and the reflection fixing two
opposite labels, both exchange the two ends of the arc, which are the two ways of
colliding adjacent pairs. Hence
\[
H^1_c\bigl(\Mcal_4(S^1);\Q\bigr)\cong\Ind_{\mathrm{Dih}_4}^{S_4}\sgn
\cong\sgn\otimes\bigl(S^{(4)}\oplus S^{(2,2)}\bigr)=S^{(2,2)}\oplus S^{(1^4)} .
\]
The summand $S^{(2,2)}=\sgn\otimes\Wh_4$ restricts to $S_3$ as
$\widetilde H^0(C_4)\cong\Lie_3\otimes\sgn$, and $S^{(1^4)}$ accounts for the top
class, as in Lemma \ref{lem:orient}. This is the case $\ell=4$ of Theorem
\ref{thmB}.

\subsection{The case \texorpdfstring{$\ell=5$}{l = 5}}
\label{subsec:l5}
Here $d=3$, $D_0=5$, $D=4$, and $\partial\Delta_5\cong S^4$. The collision locus
$C_5\simeq\Ncal_4$ is a $2$-dimensional complex with $f$-vector $(6,15,4)$: any
two edges of $K_4$ form a disconnected graph, and the disconnected triples are the
four triangles. Its Euler characteristic is $-5$, and its first Betti number is
$(\ell-2)!=6$. Thus $C_5\simeq\bigvee_6S^1$, and Theorem \ref{thm:H3} gives
\[
H^2_c\bigl(\Mcal_5(S^2)\bigr)=\Q^6,\qquad
H^4_c\bigl(\Mcal_5(S^2)\bigr)=\Q,
\]
with all other groups vanishing. By Remark \ref{rem:treespace}, $\Ncal_4$ is
homotopy equivalent to the order complex of $\overline\Pi_4$, a graph with $13$
vertices and $18$ edges, which is the Petersen graph of Figure
\ref{fig:petersen}(a) with its three marked edges subdivided, the new vertices being
the partitions of $\{1,2,3,4\}$ into two pairs; only $S_4$ acts on this picture. By
Theorem \ref{thmC}, the strata have $\chi_c(T_j)=12,-5,-1$ for $j=1,2,3$; the first
is the number $4!/2$ of open $2$-cells of $\Mcal_5(S^1)=M_{0,5}(\R)$.

\subsection{The case \texorpdfstring{$\ell=6$}{l = 6}}
Here $d=4$, $D_0=9$, $D=8$, and $C_6\simeq\Ncal_5\simeq\bigvee_{24}S^2$, so that
\[
H^3_c\bigl(\Mcal_6(S^3)\bigr)=\Q^{24},
\qquad
H^8_c\bigl(\Mcal_6(S^3)\bigr)=\Q,
\]
and by Theorem \ref{thmC} the strata have $\chi_c(T_j)=-60, 27, 10, -1$ for
$j=1,2,3,4$.

\subsection{Quartet compactifications for five and six points}
\label{subsec:qt-examples}
We describe $\Mqt{5}{n}$ for every $n\ge2$, and the first case in which, for
$n=2$, the quartet compactification differs from the Deligne--Mumford
compactification.

\begin{figure}[ht]
\centering
\begin{tikzpicture}[font=\footnotesize]
\begin{scope}
\tikzset{pv/.style={circle,draw,fill=white,inner sep=0pt,minimum size=5.6mm}}
\foreach \k/\l in {0/12,1/34,2/15,3/23,4/45} \coordinate (o\l) at (90+72*\k:2.0);
\foreach \k/\l in {0/35,1/25,2/24,3/14,4/13} \coordinate (i\l) at (90+72*\k:1.0);
\draw (o12)--(o34)--(o15)--(o23)--(o45)--(o12);
\draw (o12)--(i35) (o34)--(i25) (o15)--(i24) (o23)--(i14) (o45)--(i13);
\draw (i35)--(i24)--(i13)--(i25)--(i14)--(i35);
\foreach \a/\b in {o12/o34,o23/i14,i13/i24}
  \node[fill=black,inner sep=1.3pt] at ($(\a)!0.5!(\b)$) {};
\foreach \l in {12,34,15,23,45} \node[pv] at (o\l) {$\l$};
\foreach \l in {35,25,24,14,13} \node[pv] at (i\l) {$\l$};
\node at (0,-2.45) {(a)};
\end{scope}
\begin{scope}[xshift=6.3cm,yshift=-0.1cm]
\def\r{0.85} \def\a{1.3}
\coordinate (T) at (90:\r); \coordinate (L) at (210:\r); \coordinate (Rr) at (330:\r);
\filldraw[fill=gray!35,thick] (T)--(L)--(Rr)--cycle;
\filldraw[fill=gray!15,thick] (T)--++(60:\a) coordinate (T1)--++(180:\a) coordinate (T2)--cycle;
\filldraw[fill=gray!15,thick] (L)--++(180:\a) coordinate (L1)--++(300:\a) coordinate (L2)--cycle;
\filldraw[fill=gray!15,thick] (Rr)--++(300:\a) coordinate (R1)--++(60:\a) coordinate (R2)--cycle;
\node at (0,0) {$B_{12}$};
\node at ($(T)!0.5!(T1)!0.33!(T2)$) {$B_{34}$};
\node at ($(L)!0.5!(L1)!0.33!(L2)$) {$B_{35}$};
\node at ($(Rr)!0.5!(R1)!0.33!(R2)$) {$B_{45}$};
\foreach \p in {T,L,Rr} \fill (\p) circle (1.6pt);
\node[anchor=west,scale=0.9] at ($(T)+(0.12,-0.02)$) {$(12)5(34)$};
\node[anchor=south east,scale=0.9] at ($(L)+(-0.05,0.05)$) {$(12)4(35)$};
\node[anchor=south west,scale=0.9] at ($(Rr)+(0.05,0.05)$) {$(12)3(45)$};
\foreach \p/\q/\ang in {T1/B_{25}/45,T2/B_{15}/135,L1/B_{14}/180,L2/B_{24}/250,R1/B_{23}/290,R2/B_{13}/0}
  \node[gray,scale=0.85] at ($(\p)+(\ang:0.4)$) {$\q$};
\node at (0,-2.35) {(b)};
\end{scope}
\end{tikzpicture}
\caption{The boundary of $\Mqt{5}{n}$. (a) The Petersen graph: its vertices are
the ten pairs $ij\subseteq[5]$, two pairs being adjacent when they are disjoint. It is
the space of trees $\Delta_{0,5}$, and the nerve of the cover of
$\partial\Mqt{5}{n}$ by the ten triangles $B_{ij}$. The three marked edges are
the ones subdivided in the rooted model of the collision locus $C_5$
(\S\ref{subsec:l5}). (b) The triangle $B_{12}\cong\Tri$, which records
the shape of the configuration obtained by merging $x_1$ and $x_2$, and the three
triangles that it meets. Its corner shared with $B_{34}$ is the stable tree with
splits $12|345$ and $34|125$, written $(12)5(34)$. Each outer triangle meets two
further triangles at its free corners.}
\label{fig:petersen}
\end{figure}
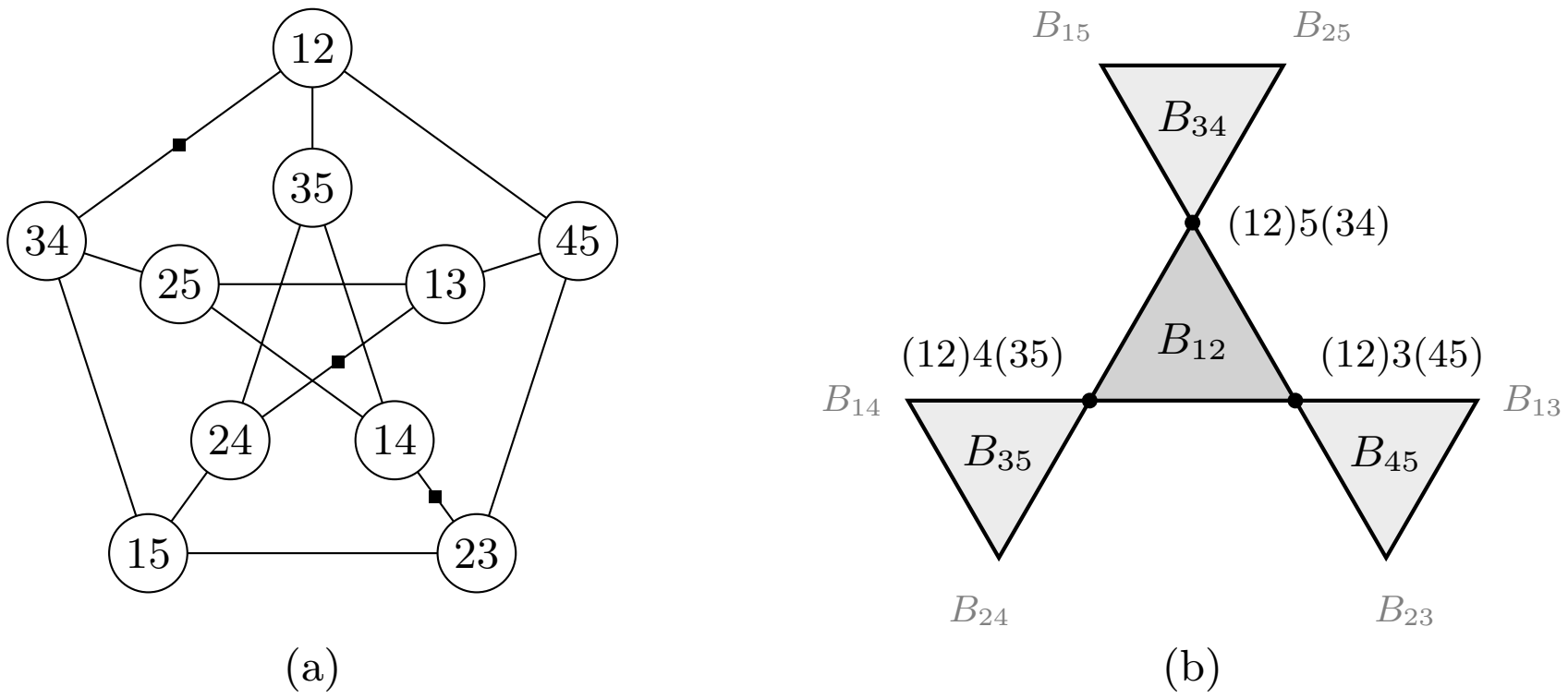

\smallskip\noindent\emph{The boundary of $\Mqt{5}{n}$.}
By Propositions \ref{prop:points} and \ref{prop:strata}, the boundary is the
union of the sets $B_s$ over the ten splits $s=\{A,A^c\}$ of $[5]$ with $|A|=2$;
for $A=\{i,j\}$ we write $B_{ij}=B_s$. The
tree $\Gamma_s$ has one vertex with four flags (the three labels in $A^c$ and the
internal edge) and one vertex with three flags, so
\[
B_s\cong\Mqt{4}{n}\times\Mqt{3}{n}=\Tri,
\]
a closed triangle. The point of $B_s$ records the shape of the configuration
obtained by merging the two points labeled by $A$. Two of these triangles meet
if and only if the two pairs are disjoint, and then in a single point, a tree
with two internal edges and three trivalent vertices; this point is a common
vertex of the two triangles. Thus $\partial\Mqt{5}{n}$ consists of ten closed
triangles glued at fifteen points. Each triangle meets three others, at its
three vertices, and the graph recording which triangles meet is the Petersen
graph (Figure \ref{fig:petersen}). Retracting each triangle onto the three segments
that join its barycenter to its vertices shows that $\partial\Mqt{5}{n}$ is homotopy
equivalent to the Petersen graph, and hence to $\bigvee_6S^1$.

\smallskip\noindent\emph{The Petersen graph.}
The Petersen graph has the ten $2$-element subsets of $[5]$ as vertices, two of
them being adjacent when they are disjoint. Since a split of $[5]$ is determined by
its $2$-element block, and two splits are compatible if and only if these blocks
are disjoint, it is the space of phylogenetic trees $\Delta_{0,5}$ of
\S\ref{subsec:log}, and hence the nerve of the cover of $\partial\Mqt{5}{n}$ by the
triangles $B_{ij}$ (Theorem \ref{thmD}\ref{D1}); the corner shared by $B_{ij}$ and $B_{kl}$ is
the stable tree with splits $ij|klm$ and $kl|ijm$, where
$\{m\}=[5]\setminus\{i,j,k,l\}$. By Theorem \ref{thm:tropical}, it is also the link
of the tropical moduli space $\trop M_{0,5}$, which describes the directions in which
the region $R_5$ of \S\ref{subsec:log} goes to infinity, and for $n=2$ it is the
dual graph of the ten boundary curves of the del Pezzo surface $\Mq_{0,5}(\C)$. Its
first cohomology has dimension $15-10+1=6$, and the Hopf trace formula shows that
$S_5$ acts on it by $S^{(3,1,1)}$. By Theorem \ref{thm:wh-all} and Corollary
\ref{cor:small}, this is the middle cohomology $N_5$ of the critical space
$\Mcal_5(S^2)$, and by Corollary \ref{cor:stableHc} it is also
$H^2_c(\Mcal_5(S^n);\Q)$ for $n\ge3$.

\smallskip\noindent\emph{The real locus.}
By Proposition \ref{prop:real}, the closure of $\Mcal_5(S^1)$ in $\Mqt{5}{n}$ is
$\Mq_{0,5}(\R)$, the non-orientable surface $\#^5\R\mathbb{P}^2$, tiled by
twelve pentagons, the closures of the twelve components of $\Mcal_5(S^1)$
\cite{Dev}. Its intersection with the boundary consists of the trees whose vertex
configurations lie on circles, that is, of the edges of the ten triangles
$B_{ij}$, which are the real loci of the ten boundary curves of
$\Mq_{0,5}(\C)$; these thirty edges and fifteen corners are exactly the edges and
vertices of the tiling.

\smallskip\noindent\emph{The case $n=2$.}
Here $\Mcal_5(S^2)=M_{0,5}(\C)/\mathrm{conj}$: send $x_5$ to $\infty$, $x_1$ to
$0$, and $x_2$ to $1$, so that a configuration is a pair $(x_3,x_4)$ of distinct
complex numbers different from $0$ and $1$, taken up to simultaneous complex
conjugation. The natural surjection $\Mq_{0,5}(\C)/\mathrm{conj}\to\Mqt{5}{2}$
of Remark \ref{rem:quartet-mass} is a bijection. Indeed, a stable tree on five
leaves has at most one vertex of valence at least four, so reflecting the
components of a limiting tree independently is the same as reflecting them
simultaneously. A continuous bijection from a compact space onto a Hausdorff
space is a homeomorphism, so
\[
\Mqt{5}{2}\cong\Mq_{0,5}(\C)/\mathrm{conj},
\]
the quotient of the del Pezzo surface of degree five by complex conjugation.
The ten boundary triangles are the quotients of its ten exceptional curves,
each a copy of $\Mq_{0,4}(\C)=\CP^1$, and
$\CP^1/\mathrm{conj}$ is a closed disk.

The group $H^2(\Mq_{0,5}(\C);\Q)\cong\Q^5$ is spanned by the classes of
the boundary curves. These curves are defined over $\R$, and conjugation
reverses the orientation of each of them while preserving that of the surface,
so it acts on $H^2$ by $-1$ and on $H^4$ by $+1$. Hence $\Mqt{5}{2}$ is a rational
homology $4$-sphere. In the long exact sequence of the pair
$(\Mqt{5}{2},\partial\Mqt{5}{2})$, the connecting map
$H^1(\partial\Mqt{5}{2};\Q)\to H^2_c(\Mcal_5(S^2);\Q)$ is therefore an isomorphism
$\Q^6\cong\Q^6$, and $H^4_c(\Mcal_5(S^2);\Q)\cong H^4(\Mqt{5}{2};\Q)=\Q$.

\smallskip\noindent\emph{Six points on $S^2$.}
For $\ell=6$ the map $\Mq_{0,6}(\C)/\mathrm{conj}\to\Mqt{6}{2}$ is no longer
injective. Consider the boundary stratum in which $x_1,x_2,x_3$ come together,
equivalently $x_4,x_5,x_6$ do. Its tree has two vertices with four flags each,
and each carries a point of $\Mcal_4(S^2)=M_{0,4}(\C)/\mathrm{conj}$, that is, a
complex number $z$ or $w$ up to conjugation. The Deligne--Mumford
compactification records the pair $(z,w)$ up to \emph{simultaneous}
conjugation, whereas the quartet coordinates record $z$ and $w$ up to
\emph{independent} conjugations. Over this stratum the map is generically
two-to-one: $(z,w)$ and $(z,\bar w)$ have the same quartet coordinates.

\section{The Balanced Model}
\label{sec:balanced}

The convex model of Section \ref{sec:model} singles out one puncture, and the
symmetric mass normalization of Section \ref{sec:lightcone} gives a region that is
not convex. In this section we describe a third normalization, which is both
symmetric and convex. It identifies the polygon space of \cite{BotI} with a convex
body, gives a second proof of Theorem \ref{thm:wh-all} that uses neither the
quartet compactification nor the theorem of Robinson and Whitehouse, and computes
the Euler characteristics of all the fixed loci $X_\ell^\sigma$ of Section
\ref{sec:groups}.

\subsection{The body \texorpdfstring{$\Bcal_\ell$}{B(l)}}
A configuration $e=(e_1,\dots,e_\ell)$ of points of the unit sphere
$S^n\subseteq\R^{n+1}$, coincidences allowed, is \emph{balanced} if $\sum_ie_i=0$; it
is then the configuration of the unit edge vectors of a closed equilateral
$\ell$-gon in $\R^{n+1}$. Let
\[
\Bcal_\ell\coloneqq\bigl\{G\in\Sym^\ell(\R) : G\succeq0,\ G_{ii}=1\ \text{for all }i,\
G\bone=0\bigr\}
\]
be the set of Gram matrices of balanced configurations in Euclidean spaces of
arbitrary dimension, with $S_\ell$ acting by simultaneous permutation of rows and
columns, and put
\[
F^{\mathrm{s}}_{ij}\coloneqq\{G\in\Bcal_\ell : G_{ij}=1\},\qquad
C^{\mathrm{s}}_\ell\coloneqq\bigcup_{1\le i<j\le\ell}F^{\mathrm{s}}_{ij}.
\]
The set $\Bcal_\ell$ is compact and convex. It lies in an affine space of dimension
$\binom\ell2-\ell=D_0$, parallel to $\Hh$, and the Gram matrix
$\frac1{\ell-1}(\ell I-\bone\bone^{\mathsf T})$ of the regular simplex, which is
positive definite on $\bone^\perp$, is an interior point; so $\Bcal_\ell$ is a convex
body of dimension $D_0$, its interior consists of the matrices of rank $\ell-1$, and
$\partial\Bcal_\ell\cong S^{D}$. Since
$1-G_{ij}=\tfrac12(\epsilon_i-\epsilon_j)^{\mathsf T}G(\epsilon_i-\epsilon_j)\ge0$ on
$\Bcal_\ell$, where $\epsilon_i$ is the $i$-th basis vector, each $F^{\mathrm{s}}_{ij}$ is
an exposed face, contained in $\partial\Bcal_\ell$; it consists of the balanced
configurations with $e_i=e_j$.

A configuration in $(S^n)^\ell$ is \emph{semistable} if at most $\ell/2$ of its points
coincide at any point of $S^n$, \emph{stable} if fewer than $\ell/2$ do, and
\emph{polystable} if it is stable or consists of two distinct points, each of
multiplicity $\ell/2$. Let $x$ be semistable but not stable, with $x_i=\zeta$ for
$i\in A$ and $|A|=\ell/2$. The M\"obius transformations that fix $\zeta$ and another
point $\zeta'$, and move all points other than $\zeta$ toward $\zeta'$, carry $x$ to
configurations that converge to one of two points, with multiplicity blocks $A$ and
$A^c$. The configurations of two points with these blocks form a single orbit of
$\Mob(S^n)$, which we assign to $x$; to a stable configuration we assign its own orbit.
The \emph{polystable quotient} $\Mps{\ell}{n}$ of \cite[\S4.2]{BotI} is the quotient of
the space of semistable configurations by the relation of having the same assigned
orbit, with the quotient topology. Its points are the orbits of polystable
configurations. In \cite[Thm.~4.10, Cor.~4.11]{BotI} it is shown to be homeomorphic to
the space of closed equilateral $\ell$-gons in hyperbolic space $\mathbb H^{n+1}$ modulo
isometry; we do not use this.

\begin{theorem}
\label{thm:balanced}
Let $\ell\ge4$ and $n\ge1$. Sending a balanced configuration to its Gram matrix
induces $S_\ell$-equivariant homeomorphisms
\begin{gather*}
\Mps{\ell}{n}\cong\{G\in\Bcal_\ell:\ \rank G\le n+1\},\\
\Mcal_\ell(S^n)\cong\{G\in\Bcal_\ell:\ \rank G\le n+1\}\setminus C^{\mathrm{s}}_\ell,
\end{gather*}
under which the locus $\spn=j$ corresponds to $\rank G=j+1$. In particular,
\[
\Mcal_\ell(S^n)\cong\Bcal_\ell\setminus C^{\mathrm{s}}_\ell\quad(n\ge\ell-2),
\qquad
\Mcal_\ell(S^{\ell-3})\cong\partial\Bcal_\ell\setminus C^{\mathrm{s}}_\ell .
\]
\end{theorem}

\begin{proof}
Let $\mathrm{Bal}\subseteq(S^n)^\ell$ be the compact set of balanced configurations.

\textbf{Step 1.} The Gram matrix $G=(\langle e_i,e_j\rangle)$ of $e\in\mathrm{Bal}$
lies in $\Bcal_\ell$ and has rank at most $n+1$; every such matrix arises, since a
positive semidefinite matrix of rank at most $n+1$ with unit diagonal is the Gram
matrix of unit vectors in $\R^{n+1}$, whose sum has squared length
$\bone^{\mathsf T}G\bone=0$; and two configurations have the same Gram matrix if
and only if they differ by an element of $\O(n+1)$. So the Gram matrix induces a
continuous bijection from the compact space $\mathrm{Bal}/\O(n+1)$ onto
$\{G\in\Bcal_\ell:\rank G\le n+1\}$, hence a homeomorphism. If $e$ spans a linear
subspace of dimension $r+1$, it lies on a great $r$-sphere and on no smaller round
sphere: a relation $\langle e_i,w\rangle=c$ for all $i$ gives
$\ell c=\langle\sum_ie_i,w\rangle=0$. So $\spn(e)=\rank G-1$.

\textbf{Step 2.} A balanced configuration is polystable. Indeed, if $k$ of the
points $e_i$ are equal to $\zeta$, then
\[
0=\Bigl\langle\sum_ie_i,\zeta\Bigr\rangle=k+\sum_{e_i\ne\zeta}\langle e_i,\zeta\rangle
\ge k-(\ell-k),
\]
with equality if and only if all the other points are equal to $-\zeta$.

\textbf{Step 3.} Every polystable orbit contains a balanced configuration, which is
unique up to $\O(n+1)$. For a configuration of two points of multiplicity $\ell/2$
this is clear. Let $x=(x_1,\dots,x_\ell)$ be stable. In the notation of Section
\ref{sec:lightcone}, let $\mathbb H^{n+1}=\{y\in\R^{1,n+1}:\langle y,y\rangle=-1,\
y_0>0\}$, on which $\Mob(S^n)=\O^+(1,n+1)$ acts by isometries, and put
\[
\mathcal F(y)\coloneqq\sum_{i=1}^\ell\log\bigl(-\langle y,\hat x_i\rangle\bigr),
\qquad y\in\mathbb H^{n+1},
\]
the sum of the Busemann functions of the points $x_i$. Along a unit speed geodesic
$y(t)=\cosh t\,y+\sinh t\,u$ we have
$-\langle y(t),\hat x_i\rangle=A\cosh t+B\sinh t$ with $A>0$ and $|B|\le A$, and
\[
\frac{d^2}{dt^2}\log(A\cosh t+B\sinh t)=\frac{A^2-B^2}{(A\cosh t+B\sinh t)^2}\ge0,
\]
with equality if and only if $x_i$ is an ideal endpoint of the geodesic. A stable
configuration has at least three distinct points, so $\mathcal F$ is strictly convex
along every geodesic. Along the ray from $o=(1,0)$ in the direction $\zeta\in S^n$,
the $i$-th term equals $-t$ if $x_i=\zeta$ and is $t+O(1)$ otherwise, so
$\mathcal F(y(t))=(\ell-2k_\zeta)t+O(1)$, where $k_\zeta<\ell/2$ is the multiplicity
of $\zeta$. Hence $\mathcal F$ tends to infinity along every ray from $o$, and since
it is convex and the sphere of directions is compact, it is proper. So $\mathcal F$
has a unique critical point $y_0$. The derivative of $\mathcal F$ at $o$ in the
direction $\zeta$ is $-\langle\zeta,\sum_ix_i\rangle$, so $o$ is the critical point
if and only if $x$ is balanced. For $g\in\Mob(S^n)$, the vector $g\hat x_i$ is
a positive multiple of $\widehat{gx_i}$, so the function of $y$ defined by $gx$ in
place of $x$, composed with $g$, differs from $\mathcal F$ by a constant; hence its
critical point is $gy_0$. So $gx$ is balanced if and only if $gy_0=o$, which
determines $g$ up to the stabilizer $\O(n+1)$ of $o$.

\textbf{Step 4.} By Steps 2 and 3, sending a balanced configuration to its orbit is a
bijection of $\mathrm{Bal}/\O(n+1)$ onto $\Mps{\ell}{n}$. It is continuous, being
induced by a restriction of the quotient map from semistable configurations. Let $\mu$
be the map that sends a semistable configuration $x$ to the Gram matrix of the balanced
configurations in the orbit assigned to $x$. By Step 1 and the definition of the
quotient topology, the inverse bijection is continuous if $\mu$ is. So let $x_k\to x$ be
a convergent sequence of semistable configurations; it suffices to show that some
subsequence of $\mu(x_k)$ converges to $\mu(x)$.

Suppose that $x$ is stable. Then so is $x_k$ for large $k$. The functions $\mathcal F$
of Step 3 defined by $x_k$ converge, uniformly on compact sets, to the one defined by
$x$; since they are strictly convex and the limit has a unique minimum, their minima
$y_k$ converge to that minimum $y_0$. Choose $g_k\in\Mob(S^n)$ with $g_ky_k=o$ and
$g_k\to g$. The balanced configurations $g_kx_k$ converge to $gx$, which is balanced,
so $\mu(x_k)\to\mu(x)$.

Suppose now that $x_i=\zeta$ for $i\in A$ with $|A|=\ell/2$. If infinitely many $x_k$
are not stable, then after passing to a subsequence the points of $x_k$ labeled by a
fixed set $A'$ with $|A'|=\ell/2$ coincide, hence so do those of $x$, and $A'$ is $A$ or
$A^c$; so $\mu(x_k)=\mu(x)$. Otherwise let $g_kx_k$ be balanced. After passing to a
subsequence, $g_kx_k$ converges to a balanced configuration $e$. If a subsequence of
$g_k$ converges to $g$, then $e=gx$. If not, write $g_k=\alpha_kb_k\beta_k$ with
$\alpha_k,\beta_k\in\O(n+1)$ and $b_k$ a translation of $\mathbb H^{n+1}$ along a fixed
geodesic, of length tending to infinity; passing to a subsequence for which $\alpha_k$
and $\beta_k$ converge, we find points $\zeta_\pm\in S^n$ such that $g_k\to\zeta_+$
uniformly on compact subsets of $S^n\setminus\{\zeta_-\}$. If $\zeta_-\ne\zeta$, then
$e_i=\zeta_+$ for $i\in A$; if $\zeta_-=\zeta$, then $e_i=\zeta_+$ for $i\in A^c$. In all
cases $\ell/2$ points of $e$ labeled by $A$, or by $A^c$, coincide, and by the equality
case of Step 2 the others lie at the antipodal point. So $\mu(x_k)\to\mu(x)$.

Hence the bijection is a homeomorphism, and it is $S_\ell$-equivariant. The
configurations of distinct points form an open set of stable configurations, which is a
union of orbits, so $\Mcal_\ell(S^n)$ is an open subspace of $\Mps{\ell}{n}$, and
$e_i=e_j$ if and only if $G_{ij}=1$. Together with Step 1,
this proves the theorem; the last assertions hold because $\rank G\le\ell-1$ on
$\Bcal_\ell$, with equality exactly in the interior.
\end{proof}

The point $y_0$ of Step 3 is the conformal barycenter of Douady and Earle
\cite{DE}. For $n=2$, let $\MG{\ell}=(\mathbb{P}^1)^\ell/\!/\mathrm{SL}_2$ be the
quotient of geometric invariant theory for the linearization
$\mathcal{O}(1,\dots,1)$. A configuration in $(\mathbb{P}^1)^\ell$ is stable, or
polystable, in the sense above if and only if it is so in the sense of geometric
invariant theory, and $\Mob(S^2)$ is generated by $\PGL_2(\C)$ and complex
conjugation; so
\[
\Mps{\ell}{2}\cong\MG{\ell}(\C)/\mathrm{conj}.
\]
Thus Theorem \ref{thm:balanced} is, modulo reflections, the theorem of Klyachko
\cite[Thm.~1.4.1]{Kly} and of Kapovich and Millson \cite[Thm.~2.7]{KM} that identifies
$\MG{\ell}(\C)$ with the space of closed
equilateral $\ell$-gons in $\R^3$ modulo rotations, an instance of the Kempf--Ness
theorem; for general $n$ see also \cite{KLM}. The spaces $\MG{\ell}(\C)$ are the
compactified quotients of Deligne and Mostow \cite[\S4]{DM}, for equal weights. For
$\ell=5,6,8$ the stable locus of $\MG{\ell}$ is the quotient of a complex ball by a
lattice \cite[Thms.~10.18.2, 11.4]{DM}, and $\MG{\ell}$ is its Baily--Borel
compactification \cite[\S\S2, 6]{HM}.

For every $n$, Theorem \ref{thm:balanced} shows that the polygon space
of \cite{BotI} is homeomorphic to the space of closed equilateral $\ell$-gons in
$\R^{n+1}$ modulo $\O(n+1)$, compatibly with the action of $S_\ell$, and that in the
stable range it is a convex body. This convexity goes back to Schoenberg. The squared
lengths of the $\ell(\ell-3)/2=D_0$ diagonals of a closed equilateral $\ell$-gon are
affine functions of its Gram matrix, and they determine it; the resulting image of
$\Bcal_\ell$ in $\R^{D_0}$ is the closure of the bounded convex open set attached to
this linkage in \cite[Thm.~1]{Scho}. So the polygon space is a disk for $n\ge\ell-2$
and a sphere for $n=\ell-3$; see also \cite[Thm.~2.9]{Kam}. For smaller $n$, the
quotients by $\SO(n+1)$ in place of $\O(n+1)$ were studied by Kamiyama \cite{Kam} and
Sch\"utz \cite{Schu}; see \S\ref{subsec:betti-two}. For $\ell=4$, the body $\Bcal_4$ is a closed
triangle, $C^{\mathrm{s}}_4$ is its set of vertices, and the quartet invariant
$\kappa_{1234}$ is an affine isomorphism of $\Bcal_4$ onto the triangle $\Tri$ of
Figure \ref{fig:four-points}(b).

\begin{remark}
\label{rem:sinkhorn}
In the language of Section \ref{sec:lightcone}, the balanced model is a third
normalization of the null lifts. If $e$ is balanced, then $u_i=\hat e_i$ is a lift
with $-2G(u)=2(\bone\bone^{\mathsf T}-G)$, $G\in\Bcal_\ell$, all of whose row sums
are equal to $2\ell$. Conversely, if all row sums of $-2G(u)$ are equal to $2\ell$,
then $y=\frac1\ell\sum_ju_j$ lies on $\mathbb H^{n+1}$ and $u_i=y+e_i$ with unit
vectors $e_i\perp y$ satisfying $\sum_ie_i=0$; and by Step 3 such a lift exists and
is unique for every stable configuration. Thus the balanced model fixes the
\emph{row sums} of the matrix of squared chordal distances, up to positive diagonal
scaling, whereas the mass matrix of Proposition \ref{prop:massnorm} fixes its
\emph{row products}; compare \cite[Rem.~2.10]{BotI}. The second normalization is
linear in logarithmic coordinates, but its image $R_\ell$ is not convex. The first
is not linear, but $\Bcal_\ell$ is convex: a closed $D_0$-ball with boundary sphere
$X_\ell\sqcup C^{\mathrm{s}}_\ell$, the analogue of what Remark \ref{rem:route} asks
of the closure of $R_\ell$ in the radial compactification.
\end{remark}

\subsection{The symmetric collision locus}
Let $\Pi_\ell^{\le\ell/2}$ be the poset of partitions of $[\ell]$, other than the
partition into singletons, all of whose blocks have at most $\ell/2$ elements,
ordered by refinement. The group $S_\ell$ acts on it.

\begin{proposition}
\label{prop:symcollision}
Let $\ell\ge4$.
\begin{enumerate}[label=\textup{(\roman*)},leftmargin=*,itemsep=1.5pt]
\item \label{sc1}
For a set $S$ of edges of the complete graph $K_\ell$, the intersection
$\bigcap_{e\in S}F^{\mathrm{s}}_e$ is nonempty if and only if every connected
component of the graph $([\ell],S)$ has at most $\ell/2$ vertices.
\item \label{sc2}
The collision locus $C^{\mathrm{s}}_\ell$ is homotopy equivalent to the order
complex of $\Pi_\ell^{\le\ell/2}$, and the induced isomorphism in cohomology is
$S_\ell$-equivariant.
\item \label{sc3}
For $n\ge\ell-2$ there are isomorphisms of $S_\ell$-modules
$H^k_c(\Mcal_\ell(S^n);\Q)\cong\widetilde H^{k-1}(\Pi_\ell^{\le\ell/2};\Q)$ for all
$k$, and for $\ell\ge5$ there is an isomorphism of $S_\ell$-modules
$N_\ell\cong\widetilde H^{\ell-4}(\Pi_\ell^{\le\ell/2};\Q)$.
\end{enumerate}
\end{proposition}

\begin{proof}
\ref{sc1} Let $k_1,\dots,k_c$ be the numbers of vertices of the components. A point
of the intersection is a balanced configuration in which the points of each
component coincide, that is, a family of unit vectors $u_1,\dots,u_c$ with
$\sum_bk_bu_b=0$. Such a family is a closed polygon with side lengths $k_b$, and it
exists if and only if $\max_bk_b\le\frac12\sum_bk_b=\ell/2$.

\vspace*{2pt}
\ref{sc2} The nonempty intersections are faces of $\Bcal_\ell$, hence compact and
convex. By the nerve theorem \cite{Bor}, $C^{\mathrm{s}}_\ell$ is homotopy equivalent
to the complex of the graphs on $[\ell]$ with at least one edge, all of whose
components have at most $\ell/2$ vertices. Sending such a graph to the partition of
$[\ell]$ into its components is a map of posets onto $\Pi_\ell^{\le\ell/2}$, and the
argument of Lemma \ref{lem:Vass} applies verbatim: the fiber over the set of
elements below $\pi$ is the poset of nonempty subsets of
$\bigsqcup_{B\in\pi}E(K_B)$. All the maps are compatible with the action of
$S_\ell$.

\vspace*{2pt}
\ref{sc3} For $n\ge\ell-2$ this follows from Theorem \ref{thm:balanced} and the
exact sequence of the pair $(\Bcal_\ell,C^{\mathrm{s}}_\ell)$, since $\Bcal_\ell$ is
contractible. For $N_\ell$, repeat the proof of Theorem \ref{thm:H3} with the pair
$(\partial\Bcal_\ell,C^{\mathrm{s}}_\ell)$ in place of $(\partial\Delta_\ell,C_\ell)$;
the connecting homomorphism $H^{\ell-4}(C^{\mathrm{s}}_\ell)\to H^{\ell-3}_c(X_\ell)$
is an isomorphism for $\ell\ge5$, and it is now $S_\ell$-equivariant.
\end{proof}

Posets of partitions with bounded block sizes were studied by Sundaram \cite{Su}.
She shows that for $(\ell-1)/2\le k\le\ell-2$ the poset of partitions of $[\ell]$,
other than the partition into singletons, all of whose blocks have at most $k$
elements, has the homology of a wedge of $(\ell-2)!$ spheres of dimension $\ell-4$,
and that $S_\ell$ acts on its top homology by $\sgn\otimes\Wh_\ell$, with $\Wh_\ell$
as in \S\ref{subsec:whitehouse}. The case $k=\lfloor\ell/2\rfloor$, together with
Proposition \ref{prop:symcollision}\ref{sc3}, gives the following.

\begin{corollary}
\label{cor:second-proof}
For $\ell\ge5$ there are isomorphisms of $S_\ell$-modules
\[
N_\ell\cong\widetilde H^{\ell-4}(\Pi_\ell^{\le\ell/2};\Q)\cong\sgn\otimes\Wh_\ell .
\]
\end{corollary}

This is a second proof of Theorem \ref{thm:wh-all}, which uses Sundaram's theorem
in place of the quartet compactification and the theorem of Robinson and
Whitehouse. Conversely, Proposition \ref{prop:symcollision}\ref{sc3}, Corollary
\ref{cor:stableHc}, and the theorem of Robinson and Whitehouse give a geometric proof
of the case $k=\lfloor\ell/2\rfloor$ of Sundaram's theorem. The three complexes
$\Delta(\overline\Pi_{\ell-1})$, $\Delta(\Pi_\ell^{\le\ell/2})$, and $\Delta_{0,\ell}$
thus describe the boundary of $\Mcal_\ell(S^{\ell-2})$ in the rooted convex body,
the balanced body, and the quartet compactification, and each of them computes
$H^*_c(\Mcal_\ell(S^{\ell-2});\Q)$, the first $S_{\ell-1}$-equivariantly and the
other two $S_\ell$-equivariantly.

\subsection{Fixed loci}
\label{subsec:fixedloci}
The balanced model computes $\chi_c(X_\ell^\sigma)$ directly, for every $\sigma$.
For $\sigma\in S_\ell$ let $Q_\ell^\sigma$ be the poset of $\sigma$-invariant elements
of $\Pi_\ell^{\le\ell/2}$, and put
\[
\mu_\sigma\coloneqq\widetilde\chi\bigl(\Delta(Q_\ell^\sigma)\bigr),
\]
the reduced Euler characteristic of its order complex; this is the value
$\mu(\hat0,\hat1)$ of the M\"obius function of $Q_\ell^\sigma$ with a least and a
greatest element adjoined, and $\mu_\sigma=-1$ if $Q_\ell^\sigma$ is empty. Let
$d_\sigma=o_2(\sigma)-o_1(\sigma)$ be as in Remark \ref{rem:fixeddim}.

\begin{theorem}
\label{thm:fixedloci}
Let $\ell\ge5$ and $\sigma\in S_\ell$. Then $X_\ell^\sigma$ is homeomorphic to the
complement, in a sphere of dimension $d_\sigma-1$, of a compact subset homotopy
equivalent to $\Delta(Q_\ell^\sigma)$. Consequently
\[
\chi_c\bigl(X_\ell^\sigma\bigr)=(-1)^{d_\sigma-1}-\mu_\sigma,
\qquad
\chi_{N_\ell}(\sigma)=(-1)^{\ell}\mu_\sigma .
\]
\end{theorem}

\begin{proof}
By Theorem \ref{thm:balanced}, $X_\ell^\sigma$ is the set of $\sigma$-invariant points
of $\partial\Bcal_\ell\setminus C^{\mathrm{s}}_\ell$. The set $\Bcal_\ell^\sigma$ of
$\sigma$-invariant points of $\Bcal_\ell$ is compact and convex, it contains the
interior point of $\Bcal_\ell$ given by the regular simplex, and it spans an affine
space of dimension $\dim\Hh^\sigma=o_2(\sigma)-o_1(\sigma)$. So its relative
boundary is $\Bcal_\ell^\sigma\cap\partial\Bcal_\ell$, a sphere of dimension
$d_\sigma-1$. A $\sigma$-invariant point of $F^{\mathrm{s}}_e$ lies in
$F^{\mathrm{s}}_{e'}$ for every $e'$ in the $\sigma$-orbit $O$ of $e$, so
$(C^{\mathrm{s}}_\ell)^\sigma$ is the union of the compact convex sets
$F_O^\sigma=\Bcal_\ell^\sigma\cap\bigcap_{e\in O}F^{\mathrm{s}}_e$. An intersection of
such sets is nonempty if and only if the corresponding intersection of faces of
$\Bcal_\ell$ is nonempty, since a nonempty $\sigma$-invariant compact convex set
contains a $\sigma$-invariant point, for instance the average of the
$\langle\sigma\rangle$-orbit of any of its points. By Proposition
\ref{prop:symcollision}\ref{sc1} and the nerve theorem, $(C^{\mathrm{s}}_\ell)^\sigma$
is homotopy equivalent to the complex of the $\sigma$-invariant graphs with at least
one edge, all of whose components have at most $\ell/2$ vertices, with the orbits
of edges as vertices; and, as in the proof of Proposition
\ref{prop:symcollision}\ref{sc2}, this complex is homotopy equivalent to
$\Delta(Q_\ell^\sigma)$. Hence
\[
\chi_c(X_\ell^\sigma)=\chi(S^{d_\sigma-1})-\chi\bigl(\Delta(Q_\ell^\sigma)\bigr)
=(-1)^{d_\sigma-1}-\mu_\sigma .
\]
The action of $\sigma$ on $\partial\Bcal_\ell\cong S^D$ is conjugate, by radial
projection from the regular simplex, to an orthogonal transformation with fixed
sphere of dimension $d_\sigma-1$, so its Lefschetz number is $1+(-1)^{d_\sigma-1}$,
and $\sigma$ acts on $H^D(\partial\Bcal_\ell)\cong H^D_c(X_\ell)$ by
$(-1)^{D+d_\sigma-1}$; this is therefore the value $\epsilon_\ell(\sigma)$ of Lemma
\ref{lem:orient}. The formula for $\chi_{N_\ell}(\sigma)$ now follows from Theorem
\ref{thm:character}.
\end{proof}

The second formula is also the Hopf trace formula for the action of $\sigma$ on the
order complex of $\Pi_\ell^{\le\ell/2}$, as it must be by Proposition
\ref{prop:symcollision}\ref{sc3}. Together with Corollary \ref{cor:conjformula},
Theorem \ref{thm:fixedloci} shows that the $S_\ell$-structure of Theorem \ref{thmB}
is equivalent to the identity $(-1)^\ell\mu_\sigma=-\sgn(\sigma)\chi_{\Lie_\ell}(\sigma)$
for fixed-point-free $\sigma$, which is the character form of Sundaram's theorem.
A direct proof of this identity, by evaluating the M\"obius functions of the posets
$Q_\ell^\sigma$, would give a proof of the $S_\ell$-structure in Theorem \ref{thmB}
that is independent of Section \ref{sec:quartet}, of \cite{RW}, and of \cite{Su}.

For an $\ell$-cycle $\sigma$, the invariant partitions of $[\ell]=\Z/\ell$ are the
partitions into the cosets of a subgroup, so $Q_\ell^\sigma$ is the poset of the
divisors $e$ of $\ell$ with $1<e<\ell$, ordered by divisibility, and
$\mu_\sigma=\mu(\ell)$, the classical M\"obius function. Since
$d_\sigma=\lfloor\ell/2\rfloor-1$, Theorem \ref{thm:fixedloci} gives
$\chi_c(X_\ell^\sigma)=(-1)^{\lfloor\ell/2\rfloor}-\mu(\ell)$, in agreement with
Corollary \ref{cor:conjformula}. For $\ell=6$ the divisors $2$ and $3$ are
incomparable, so $X_6^\sigma$ is the complement in a circle of a compact set with two
contractible components, that is, two open arcs; thus $\chi_c(X_6^\sigma)=-2$ and
$\chi_{N_6}(\sigma)=1$. This value alone decides between the two candidates of
Remark \ref{rem:sgnamb}, and shows that
$N_6\cong S^{(4,1,1)}\oplus S^{(3,3)}\oplus S^{(2,2,1,1)}$ without Sundaram's
theorem. The other fixed-point-free classes of $S_6$, of types $(4,2)$, $(3,3)$, and
$(2,2,2)$, have $d_\sigma=3,3,6$, $\mu_\sigma=0,3,-8$, and
$\chi_c(X_6^\sigma)=1,-2,7$. For the class $(4,4)$ in $S_8$ one finds $d_\sigma=6$,
$|Q_8^\sigma|=14$, and $\mu_\sigma=0$, hence $\chi_c(X_8^\sigma)=-1$, which decides
the case $\ell=8$ (Remark \ref{rem:l8}).

\subsection{The contraction onto the polygon space}
For a stable tree $\Gamma$ on $[\ell]$, call an internal vertex a \emph{centroid} if
every component of its complement contains at most $\ell/2$ leaves. Every stable
tree has exactly one centroid, or exactly two, joined by an edge whose split has two
blocks of size $\ell/2$; compare \cite[Lem.~8.1]{BotII}. Indeed, start at any internal
vertex; as long as some component of the complement contains more than $\ell/2$ leaves,
move to the adjacent vertex in that component. This never reverses a step, so it ends at
a centroid. If $v\ne v'$ are centroids, let $\{A,A^c\}$ and $\{A',A'^c\}$ be the splits
of the first and the last edge of the path from $v$ to $v'$, where $A\subseteq A'$ are
the leaves on the side of $v$. Then $|A^c|\le\ell/2$ and $|A'|\le\ell/2$, so
$\ell\le|A^c|+|A'|\le\ell$ forces $A=A'$ and $|A|=\ell/2$, and the two edges
coincide, since distinct edges have distinct splits.

\begin{proposition}
\label{prop:contraction}
Let $\ell\ge4$ and $n\ge2$. There is a continuous $S_\ell$-equivariant surjection
\[
c\colon\Mqt{\ell}{n}\longrightarrow\Mps{\ell}{n}\cong\{G\in\Bcal_\ell:\ \rank G\le n+1\}
\]
extending the identity of $\Mcal_\ell(S^n)$. It sends a stable conformal tree
$(\Gamma,x)$ to the class of the configuration obtained from $x_v$, for a centroid
$v$, by placing every label at the point of the flag of $v$ leading to it. The fiber
of $c$ over a stable configuration with coincidence partition $\pi$ is homeomorphic
to $\prod_B\Mqt{B\sqcup\{\bullet\}}{n}$, the product over the blocks $B$ of $\pi$ with
$|B|\ge2$, and the fiber over the class of a configuration of two points with
multiplicity blocks $A$ and $A^c$ is the stratum
$B_{\{A,A^c\}}\cong\Mqt{A\sqcup\{\bullet\}}{n}\times\Mqt{A^c\sqcup\{\bullet\}}{n}$.
\end{proposition}

\begin{proof}
If $v$ is a centroid of $\Gamma$, the configuration in the statement has at most $\ell/2$
coinciding points, so it is semistable. If there are two centroids, both give the class
of the configurations of two points with blocks $A$ and $A^c$, where $\{A,A^c\}$ is the
split of the edge that joins them. So $c$ is well defined, it is equivariant, and it is
the identity on $\Mcal_\ell(S^n)$.

\emph{Continuity.} The space $\Mcal_\ell(S^n)$ is dense in $\Mqt{\ell}{n}$, so it
suffices to show that if $x_k\in\Mcal_\ell(S^n)$ converges to $z=(\Gamma,x)$ in
$\Mqt{\ell}{n}$, then a subsequence of $c(x_k)$ converges to $c(z)$. Represent $x_k$ by
a balanced configuration, and pass to a subsequence for which these converge to a
balanced configuration $e$; by Theorem \ref{thm:balanced}, $c(x_k)$ converges to the class
of $e$. The products $P_1,P_2,P_3$ of \S\ref{subsec:quartet-coords} vanish simultaneously
at $e$ only if three of the four points coincide. So if no three labels in
$Q\in\Qcal_\ell$ have the same image under $e$, then $\kappa_Q$ is continuous at $e$, and
$\kappa_Q(z)=\kappa_Q(e)$. Let $\pi$ be the partition of $[\ell]$ into the sets of labels
at which $e$ is constant, and let $B\in\pi$ with $|B|\ge2$ and $|B^c|\ge2$. For distinct
$a,a'\in B$ and $b,b'\in B^c$ the coordinate $\kappa_{\{a,a',b,b'\}}(e)$ is the split
vertex $aa'|bb'$. By Lemma \ref{lem:tree-recovery}, $\{B,B^c\}$ is a split of $\Gamma$.

If $e$ is not stable, then $\pi=\{A,A^c\}$ with $|A|=\ell/2$, the edge of $\Gamma$ with
split $\{A,A^c\}$ joins two centroids, and $c(z)$ is the class of $e$. If $e$ is stable,
then $|\pi|\ge3$ and every block has fewer than $\ell/2$ elements. Cut $\Gamma$ at the
edges with splits $\{B,B^c\}$, $B\in\pi$, $|B|\ge2$, and let $\Gamma'$ be the piece whose
leaves are the blocks of $\pi$. If $|\pi|\ge4$, four labels in distinct blocks have
distinct images under $e$, so $\kappa_Q(z)=\kappa_Q(e)$ is not a split vertex; hence
$\Gamma'$ has no internal edge, which is clear if $|\pi|=3$. So $\Gamma'$ has a single
internal vertex $v$, which is the centroid of $\Gamma$, and $x_v$ has the same quartet
invariants as the configuration of the distinct points of $e$. By Lemma
\ref{lem:quartet-embed} the two agree, and $c(z)$ is the class of $e$.

\emph{Surjectivity and fibers.} The image of $c$ is compact and contains the dense subset
$\Mcal_\ell(S^n)$, so $c$ is surjective. The fibers are described as in the proof of
Proposition \ref{prop:blowdown}: the trees over a stable configuration are obtained by
grafting an arbitrary stable conformal tree with leaves $B\sqcup\{\bullet\}$ at each flag
of the centroid that carries a block $B$ with at least two elements, and the trees over a
configuration of two points with blocks $A$ and $A^c$ are those having the split
$\{A,A^c\}$.
\end{proof}

\begin{figure}[ht]
\centering
\begin{tikzcd}[column sep=3.2em,row sep=2.8em]
& \FM_{\ell-1}(\R^n)/\O(n) \arrow[d,two heads,"\text{forget frames}"] & \\
\Mq_{0,\ell}(\C)/\mathrm{conj} \arrow[r,two heads,"(n=2)"] &
\Mqt{\ell}{n}=\MDM{\ell}{n} \arrow[d,two heads,"b"] \arrow[r,two heads,"c"] &
\text{polygon space}\\
\Mq_{0,\ell}(\R) \arrow[ur,hook] &
\{q\in\Delta_\ell:\rank q\le n\} &
\overline{R_\ell}^{\,\mathrm{rad}} \arrow[ul,dashed,no head,"?"']
\end{tikzcd}
\caption{Compactifications of $\Mcal_\ell(S^n)$, $n\ge2$, and related spaces. Solid
arrows are proved here: the surjection of Proposition \ref{prop:points}, which
forgets the frames and identifies $\Mqt{\ell}{n}$ with $\MDM{\ell}{n}$ (Proposition
\ref{prop:cdm}); the rooted blow-down $b$ of Proposition \ref{prop:blowdown}; the
contraction $c$ onto the polygon space of \cite{BotI} (Proposition
\ref{prop:contraction}); the surjection onto $\Mqt{\ell}{2}$ of Remark
\ref{rem:quartet-mass}, defined for $n=2$ and injective exactly for $\ell\le5$; and
the embedding of Proposition \ref{prop:real}, whose image is the closure of
$\Mcal_\ell(S^1)$. The dashed arrow is an open comparison question, in the stable
range, with the radial compactification of the region $R_\ell$ of
\S\ref{subsec:log}: its points at infinity record asymptotic directions in mass
coordinates and form the space of trees $\Delta_{0,\ell}$ (Theorem
\ref{thm:tropical}), whereas the boundary of $\Mqt{\ell}{n}$ records limiting shapes
of components (Remark \ref{rem:quartet-mass}); see also Remark \ref{rem:route}. The
two spaces at the top and bottom
of the middle column carry only the action of $S_{\ell-1}$; all the others carry an
action of $S_\ell$.}
\label{fig:tower}
\end{figure}
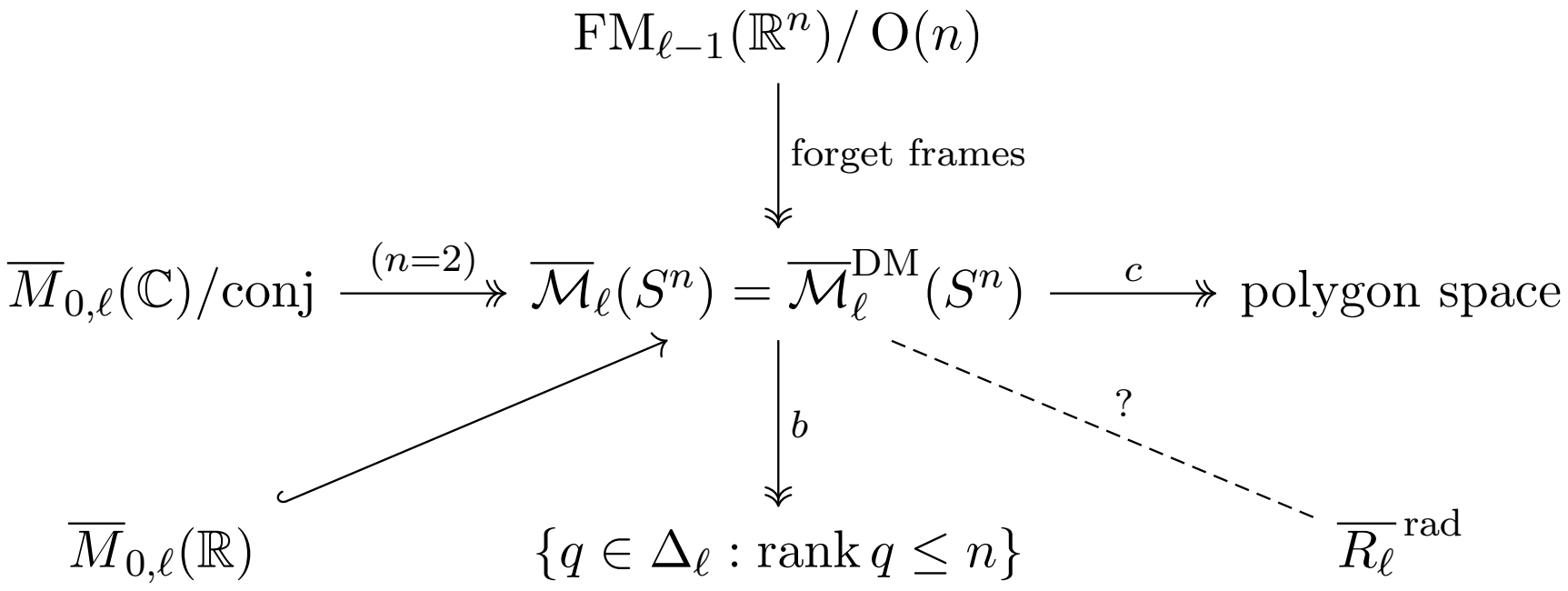

Thus the polygon space of \cite{BotI} is a blow-down of the quartet
compactification, symmetric in the labels, and Proposition \ref{prop:contraction}
supplies the arrow from $\Mqt{\ell}{n}$ to the polygon space in Figure
\ref{fig:tower}. The two spaces have the same homotopy type well beyond the stable
range.

\begin{proposition}
\label{prop:polygon-range}
Let $n\ge2$ and $4\le\ell\le2n+3$. Then the contraction
$c\colon\Mqt{\ell}{n}\to\Mps{\ell}{n}$ is a homotopy equivalence. For $\ell=2n+4$
it is not: its fibers are contractible except over the
$\frac12\binom{2n+4}{n+2}$ points of $\Mps{\ell}{n}$ that are not stable, where
they are homotopy equivalent to $S^q\times S^q$, with $q=c_n^\crit=\binom{n+2}2-2$.
\end{proposition}

\begin{proof}
By Proposition \ref{prop:contraction}, every fiber of $c$ is a product of spaces
$\Mqt{|B|+1}{n}$, where $|B|<\ell/2$ over a stable configuration and $|B|=\ell/2$
over the others. If $\ell\le2n+3$, then $|B|+1\le n+2$ in all cases, and the
fibers are contractible by Theorem \ref{thm:acyclic}. The space $\Mqt{\ell}{n}$ is
connected, since it contains the quotient $\Mcal_\ell(S^n)$ of the connected space
$\Conf_\ell(S^n)$ as a dense subset, and it is a compact polyhedron. By Theorem
\ref{thm:balanced}, $\Mps{\ell}{n}$ is homeomorphic to the compact semialgebraic set
$\{G\in\Bcal_\ell:\rank G\le n+1\}$, hence also to a compact polyhedron. The map $c$ is
proper and onto, and its fibers are products of compact polyhedra, hence locally
contractible. So $c$ induces isomorphisms of all homotopy groups by Smale's theorem
\cite{Sma}, and it is a homotopy equivalence by Whitehead's theorem, as in the proof of
Theorem \ref{thm:acyclic}.

Let $\ell=2n+4$, and let $P$ be the finite set of points of $\Mps{\ell}{n}$ that are
not stable. The fibers over the other points are contractible for the same reason,
and the fiber over each point of $P$ is $\Mqt{n+3}{n}\times\Mqt{n+3}{n}$, with
$\Mqt{n+3}{n}\simeq S^q$ by Lemma \ref{lem:lowdegree}\ref{ld2}. All the fibers of the
map $\Mqt{\ell}{n}/c^{-1}(P)\to\Mps{\ell}{n}/P$ induced by $c$ are contractible, so
$H^*(\Mqt{\ell}{n},c^{-1}(P))\cong H^*(\Mps{\ell}{n},P)$ by the Vietoris--Begle theorem
\cite[Thm.~6.9.15]{Spa}. Hence
\[
\chi(\Mqt{\ell}{n})-\chi(\Mps{\ell}{n})=\chi(c^{-1}(P))-\chi(P)
=\tfrac12\tbinom{2n+4}{n+2}\bigl(\chi(S^q)^2-1\bigr)\ne0,
\]
and $c$ is not a homotopy equivalence.
\end{proof}

In the stable range $\Mps{\ell}{n}$ is the convex body $\Bcal_\ell$. The induction in
the proof of Theorem \ref{thm:acyclic} works with $c$ in place of the rooted
blow-down $b$, and gives a second, symmetric proof of that theorem.

The compactifications of $\Mcal_\ell(S^n)$ considered in this memoir, and the maps
between them, are summarized in Figure \ref{fig:tower}. The Fulton--MacPherson
space retains the frames at the nodes, the quartet compactification forgets them
(Proposition \ref{prop:cdm}), the rank-truncated convex body records only the
configuration at the vertex adjacent to one chosen puncture, and the polygon space only
the configuration at a centroid. The closures of the strata of constant span in
$\Mqt{\ell}{n}$ are the quartet compactifications of the lower spheres
(Propositions \ref{prop:real} and \ref{prop:spanclosure}).

\subsection{The case \texorpdfstring{$n=2$}{n = 2} and the Kirwan blow-up}
\label{subsec:kirwan}
For $n=2$ the maps of Figure \ref{fig:tower} can be compared with maps between
algebraic varieties. Let $\MG{\ell}$ be the variety introduced after Theorem
\ref{thm:balanced}, and write $h_1$ and $h_2$ for the hyperplane classes of the two
factors of a product of projective spaces.

If $\ell$ is odd, every semistable configuration is stable, $\MG{\ell}$ is smooth, and
we put $\MK{\ell}=\MG{\ell}$. If $\ell=2m\ge6$, the points of $\MG{\ell}$ that are not
stable correspond to the set $\Xi_\ell$ of the $\frac12\binom{2m}m$ splits of $[\ell]$
into two blocks of size $m$, and we let $\MK{\ell}\to\MG{\ell}$ be the blow-up at these
points. This is Kirwan's partial desingularization \cite[Prop.~6.9]{Kir}. In both
cases $\MK{\ell}$ is the moduli space of pointed curves of genus zero that are stable,
in the sense of Hassett, for the weights $\frac2\ell+\varepsilon$ with
$\varepsilon>0$ small, by \cite[Thm.~8.2]{Has} for odd $\ell$ and by a theorem of Kiem
and Moon \cite[Thm.~1.1(ii)]{KiM} for even $\ell$. So it is a smooth projective
variety. For $\ell=2m$ its complex points are of two kinds:
\begin{enumerate}[label=\textup{(\alph*)},leftmargin=*,itemsep=1.5pt]
\item \label{ka} a projective line with $\ell$ marked points, no $m$ of which coincide;
\item \label{kb} for a split $s=\{A,A^c\}\in\Xi_\ell$, two projective lines joined at
a node, carrying the points marked by $A$ and by $A^c$, respectively, such that on
each line the marked points are different from the node and not all equal.
\end{enumerate}
Sending the node to infinity on both lines identifies the set of curves \ref{kb} with
given $s$ with the exceptional divisor
$E_s\cong\mathbb{P}^{m-2}\times\mathbb{P}^{m-2}$ over the corresponding point. Near this
point, $\MG{\ell}$ is the cone over the Segre variety
$\mathbb{P}^{m-2}\times\mathbb{P}^{m-2}$ (see \cite[(4.5)]{DM} and
\cite[Thm.~2.6]{KM}), so $E_s$ has normal bundle $\mathcal{O}(-1,-1)$. For $\ell=6$ we
have $\MK{6}=\Mq_{0,6}$, and for $\ell=6$ and $\ell=8$, $\MK{\ell}$ is also the toroidal
compactification of a ball quotient \cite[Thm.~1.1]{GKS}.

Complex conjugation acts on $\MK{\ell}(\C)$, and on each divisor $E_s$ the two lines
can also be conjugated independently. Let $\MKc{\ell}$ be the quotient of
$\MK{\ell}(\C)$ by the equivalence relation generated by all these conjugations; for
odd $\ell$ it is $\MG{\ell}(\C)/\mathrm{conj}$. The relation is closed, so $\MKc{\ell}$
is a compact Hausdorff space. It is obtained from $\MK{\ell}(\C)/\mathrm{conj}$ by
replacing each quotient $E_s(\C)/\mathrm{conj}$ by
$(\CP^{m-2}/\mathrm{conj})\times(\CP^{m-2}/\mathrm{conj})$.

\begin{proposition}
\label{prop:kirwan}
Let $\ell\ge5$.
\begin{enumerate}[label=\textup{(\roman*)},leftmargin=*,itemsep=1.5pt]
\item \label{kw1}
There is a commutative diagram of $S_\ell$-equivariant continuous surjections
\[
\begin{tikzcd}[column sep=2.2em,row sep=2.2em]
\Mq_{0,\ell}(\C)/\mathrm{conj} \arrow[r] \arrow[d] &
\MK{\ell}(\C)/\mathrm{conj} \arrow[r] \arrow[d,"p"] &
\MG{\ell}(\C)/\mathrm{conj} \arrow[d,"\cong"]\\
\Mqt{\ell}{2} \arrow[r,"r"] & \MKc{\ell} \arrow[r] & \Mps{\ell}{2}
\end{tikzcd}
\]
in which the bottom row composes to the contraction $c$ of Proposition
\ref{prop:contraction}, and the left vertical arrow is the map of Remark
\ref{rem:quartet-mass}.
\item \label{kw2}
The fibers of $r$ are products of spaces $\Mqt{k}{2}$ with
$3\le k\le\lceil\ell/2\rceil$. So $r$ is a homeomorphism for $\ell\le6$, and for
$\ell\le8$ it induces isomorphisms in \v{C}ech cohomology with any coefficients.
\item \label{kw3}
Let $\ell=6$ or $\ell=8$. There is an exact sequence of $S_\ell$-modules
\[
0\longrightarrow H^4(\Mqt{\ell}{2};\Q)\longrightarrow
H^4(\MK{\ell}(\C);\Q)\longrightarrow\Q[\Xi_\ell]\longrightarrow0,
\]
in which the first map is induced by $p$ and $r$, the second sends a class to the
coefficients of $h_1h_2$ in its restrictions to the divisors $E_s$, and
$\Q[\Xi_\ell]$ is the permutation module. Moreover,
$H^k(\Mqt{\ell}{2};\Q)\cong H^k(\MK{\ell}(\C);\Q)$ if $4\mid k$ and $k\ne4$, and
$H^k(\Mqt{\ell}{2};\Q)=0$ if $4\nmid k$.
\end{enumerate}
\end{proposition}

\begin{proof}
\ref{kw1} The reduction map $\rho\colon\Mq_{0,\ell}\to\MK{\ell}$ of
\cite[Thm.~4.1]{Has} contracts every branch of a stable curve that carries fewer than
$\ell/2$ labels at a centroid of its dual tree, and places these labels at the point
where the branch was attached. Indeed, for the weights $\frac2\ell+\varepsilon$ a tail
carrying $k$ labels has weight at most $1$ if and only if $k<\ell/2$; contracting such
tails successively leaves the component of the centroid, or the two components of the
two centroids. By the proof of Proposition \ref{prop:real} and Lemma
\ref{lem:tree-recovery}, two points of $\Mq_{0,\ell}(\C)$ have the same image in
$\Mqt{\ell}{2}$ if and only if their dual trees agree and corresponding components are
equal or complex conjugate. Their images under $\rho$ then have the same image in
$\MKc{\ell}$. The map $\Mq_{0,\ell}(\C)\to\Mqt{\ell}{2}$ is a quotient map, being a
continuous surjection from a compact space onto a Hausdorff space, so $\rho$ induces
the continuous map $r$. The map $\MK{\ell}\to\MG{\ell}$ commutes with conjugation and is
constant on each $E_s$, so it induces the map $\MKc{\ell}\to\Mps{\ell}{2}$. The
composite of the bottom row agrees with $c$ on the dense subset $\Mcal_\ell(S^2)$,
hence everywhere.

\ref{kw2} Let $y\in\MKc{\ell}$ be represented by a curve $D$, and let $\pi$ be the
partition of $[\ell]$ into the sets of labels that coincide on $D$; its blocks have
fewer than $\ell/2$ elements. Let $(\Gamma_y,x_y)$ be the following conformal tree with
leaves the blocks of $\pi$. If $D$ is irreducible, $\Gamma_y$ has one internal vertex,
which carries the class of the distinct marked points of $D$. If $D$ has two components,
$\Gamma_y$ has two internal vertices joined by an edge, and each carries the class of
the node and the distinct marked points of its component. Since the components of $D$
are conjugated independently in $\MKc{\ell}$, the tree $(\Gamma_y,x_y)$ depends only on
$y$, and it determines $y$. By the description of $\rho$ in the proof of \ref{kw1}, a
stable conformal tree is mapped to $y$ by $r$ if and only if it is obtained from
$(\Gamma_y,x_y)$ by grafting, for each block $B$ with $|B|\ge2$, a stable conformal tree
with leaves $B\sqcup\{\bullet\}$ at the leaf $B$; the internal vertices of $\Gamma_y$ are
then its centroids. As in the proof of Proposition \ref{prop:blowdown}, grafting is a
continuous bijection of the compact space $\prod_B\Mqt{B\sqcup\{\bullet\}}{2}$ onto
$r^{-1}(y)$, hence a homeomorphism, and $|B|+1\le\lceil\ell/2\rceil$. For
$\ell\le6$ the fibers are points, and a continuous bijection from a compact space onto
a Hausdorff space is a homeomorphism. For $\ell\le8$ the fibers are products of
points and copies of the triangle $\Mqt{4}{2}=\Tri$, and the Vietoris--Begle theorem
applies.

\ref{kw3} Let $\ell=2m$ with $m\in\{3,4\}$. By \ref{kw2} we may replace $\Mqt{\ell}{2}$
by $\MKc{\ell}$. All cohomology groups in this proof are \v{C}ech cohomology groups with
rational coefficients. Conjugation acts on $H^{2k}(\MK{\ell}(\C))$ by $(-1)^k$, and the
odd cohomology is zero: the map $\rho^*$ is injective, since $\rho$ is a birational
morphism of smooth projective varieties; the ring $H^*(\Mq_{0,\ell}(\C))$ is generated by
the classes of the boundary divisors \cite{Keel}, which are defined over $\Q$; and
conjugation acts by $-1$ on the first Chern class of a line bundle defined over $\R$. So
$H^k(\MK{\ell}(\C)/\mathrm{conj})$ is $H^k(\MK{\ell}(\C))$ if $4\mid k$, and zero
otherwise.

The map $p$ restricts to a homeomorphism outside the divisors $E_s$. Writing
$\overline E_s=E_s(\C)/\mathrm{conj}$ and $E'_s=(\CP^{m-2}/\mathrm{conj})^2$, we therefore
have a long exact sequence, the Mayer--Vietoris sequence of the relative homeomorphism
$p\colon(\MK{\ell}(\C)/\mathrm{conj},\bigsqcup_s\overline E_s)\to(\MKc{\ell},\bigsqcup_sE'_s)$,
\begin{multline*}
\cdots\longrightarrow H^k(\MKc{\ell})\longrightarrow
H^k(\MK{\ell}(\C)/\mathrm{conj})\oplus\bigoplus_sH^k(E'_s)\\
\longrightarrow\bigoplus_sH^k(\overline E_s)\longrightarrow
H^{k+1}(\MKc{\ell})\longrightarrow\cdots.
\end{multline*}
The group $H^*(\overline E_s)$ has as a basis the monomials $h_1^ih_2^j$ with
$0\le i,j\le m-2$ and $i+j$ even, and $H^*(E'_s)$ is the subspace spanned by those with
$i$ and $j$ both even. Since $m-2\le2$, the injective map
$\iota\colon H^*(E'_s)\to H^*(\overline E_s)$ has cokernel spanned by the class of
$h_1h_2$, in degree four. Hence $H^k(\MKc{\ell})\cong H^k(\MK{\ell}(\C)/\mathrm{conj})$ for
$k\ne4,5$, while $H^4(\MKc{\ell})$ and $H^5(\MKc{\ell})$ are the kernel and the cokernel of
the map from $H^4(\MK{\ell}(\C)/\mathrm{conj})$ to the sum of the cokernels of $\iota$;
here we use that $H^3(\overline E_s)$, $H^5(E'_s)$, and
$H^5(\MK{\ell}(\C)/\mathrm{conj})$ are zero. This map is surjective. Indeed, let
$e_s\in H^2(\MK{\ell}(\C))$ be the class of $E_s$. It restricts to $-(h_1+h_2)$ on
$E_s$ and to zero on the other exceptional divisors, which are disjoint from $E_s$. So
$e_s^2$, which is invariant under conjugation, restricts to $h_1^2+2h_1h_2+h_2^2$ on
$E_s$ and to zero on the others. The group $S_\ell$ permutes the
divisors $E_s$, and it carries the classes $h_1h_2$ to one another.
\end{proof}

\begin{remark}
\label{rem:maeda}
Part \ref{kw3} answers a question of Y.~Maeda. The Betti numbers of $\MK{\ell}$ for
even $\ell$ were computed by Kirwan \cite[(9.1)]{Kir}. For $\ell=8$ the even ones are
$1,43,99,99,43,1$, as in \cite[Thm.~1.2]{HM}, so that
$b_4(\MK{8}(\C)/\mathrm{conj})=99$, whereas $b_4(\Mqt{8}{2})=64$ by Theorem
\ref{thmH}, or by \ref{kw3}. The difference is the number $|\Xi_8|=35$ of the
exceptional divisors $\mathbb{P}^2\times\mathbb{P}^2$, and it is caused by the
independent conjugations: the class $h_1h_2$ is invariant under simultaneous
conjugation of the two factors, but not under conjugation of one of them. For $\ell=6$
the even Betti numbers are $1,16,16,1$, and $b_4(\Mqt{6}{2})=16-10=6$; here the
independent conjugations are those described at the end of Section
\ref{sec:examples}. For $\ell\ge9$ some fibers of $r$ have a factor
$\Mqt{5}{2}\simeq S^4$ (Lemma \ref{lem:lowdegree}\ref{ld2}), and $r$ need not induce
isomorphisms in cohomology; for instance, $b_4(\MKc{9})=b_4(\MG{9}(\C))=37$ by
\cite[Prop.~2.2.6]{Kly}, and $b_4(\Mqt{9}{2})=163$.
\end{remark}

\part{Cohomology of the Quartet Compactifications}
\label{part:two}

\section{Gram Bodies}
\label{sec:gram}

Throughout Part~\ref{part:two}, unless stated otherwise, cohomology has rational
coefficients, and $n\ge2$. The spaces $\Mqt{L}{n}$ are compact semialgebraic,
hence triangulable \cite[Thm.~9.2.1]{BCR}, so singular, \v{C}ech, and sheaf
cohomology agree on them. Rational representations of finite groups are
semisimple, so every finite filtration by representations splits equivariantly,
although not canonically. We write $\binom ab=0$ when $b>a$ or $b<0$.

Throughout this section $n\ge1$ and $d\ge1$. For $n\ge d$, $K_{n,d}$ is the
compact convex set of all positive semidefinite forms of trace one on $\R^d$,
hence contractible; for $n\le d$ it has dimension $nd-\binom n2-1$. Put
\[
 N_r=\tbinom{r+1}2-1=\dim\Sym_0\R^r,
\]
the dimension of the space of traceless symmetric forms on $\R^r$. A linear
subspace $\R^{d'}\subseteq\R^d$ induces the \emph{normalized Gram embedding}
$K_{n,d'}\to K_{n,d}$, extension by zero. We write $H^+$ for cohomology in positive
degrees. Theorem~\ref{thmF} consists of the following two theorems.

\begin{theorem}
\label{thm:gram-groups}
Parts \ref{tF1} and \ref{tF2} of Theorem~\ref{thmF} hold. The class
$\chi_S$ is dual to the cell $e_{J(S)}$ of \eqref{eq:cell} below, where
\[
 J(S)=D_S\ \ (n\text{ even}),\qquad J(S)=D_S\cup\{d\}\ \ (n\text{ odd}),
\]
and in both cases $\deg\chi_S=\sum_{j\in J(S)}j-1$.
\end{theorem}

\begin{theorem}
\label{thm:gram-structure}
Parts \ref{tF3}, \ref{tF4}, and \ref{tF5} of Theorem~\ref{thmF} hold.
More precisely, for $n\ge2$ every positive class of $K_{n,d}$ is the image of a
class in $H^*(K_{n,d},K_{n-1,d})$, which is a Thom class times a class of
$\Gr(n,\R^d)$ with coefficients in the orientation system of
\textup{\S\ref{subsec:rank-strata}}.
\end{theorem}

For $n=1$, $K_{1,d}=\RP^{d-1}$ and $\chi_\varnothing$ is its fundamental class, for
$d$ even. For $n=2$, $K_{2,d}=\CP^{d-1}/\mathrm{conj}$ and $\chi_{\{k\}}=u^k$, with
$|u|=4$; here products do not vanish. For $n=3$ and $d$ even, the class
$\chi_{\{j+1\}}$, $0\le j\le(d-4)/2$, has degree $d+4+4j$, and
$J(\{j+1\})=\{2j+2,2j+3,d\}$. In the notation of \cite{KBCL}, the
sets $J(S)$ are the patterns of the infinite cyclic summands of the integral
homology (\cite[Thm.~4.3]{KBCL} and Proposition~\ref{prop:kendall}).

\subsection{Rank strata}
\label{subsec:rank-strata}
For $1\le r\le d$ let $G_r=\Gr(r,\R^d)$, let $\gamma_r$ be the tautological bundle,
and let $\xi_r=\Sym_0\gamma_r$, of rank $N_r$. A form of rank exactly $r$ is a
positive definite form of trace one on its image $V\in G_r$, and radial projection
from $\frac1r\id_V$ identifies these forms with the open unit disk of $\Sym_0V$, the
boundary sphere consisting of the forms of rank less than $r$ supported in $V$.
Hence
\begin{equation}
\label{eq:thom}
 K_{r,d}\setminus K_{r-1,d}\cong \mathring D\xi_r,\qquad
 K_{r,d}/K_{r-1,d}\cong\Th(\xi_r).
\end{equation}
Since $\det\Sym^2(g)=(\det g)^{r+1}$ for $g\in\GL(V)$, the orientation local
system of $\xi_r$ is
\begin{equation}
\label{eq:orientation}
 o(\xi_r)=(\det\gamma_r)^{\otimes(r+1)}=
 \begin{cases}\Q,& r\text{ odd},\\ \det\gamma_r,& r\text{ even}.\end{cases}
\end{equation}
For $r$ odd the fibers carry a canonical orientation preserved by every linear
isomorphism, so the Thom class $U_r\in H^{N_r}(D\xi_r,S\xi_r)$ is
$\O(d)$-invariant; for $r$ even the Thom class with coefficients in $o(\xi_r)$ is
canonical and $\O(d)$-invariant for the same reason. The Thom isomorphism reads
\begin{equation}
\label{eq:thom-iso}
 H^q(K_{r,d},K_{r-1,d})\cong H^{q-N_r}\bigl(G_r;o(\xi_r)\bigr),
\end{equation}
and $H^*(G_r;\det\gamma_r)$ is the $(-1)$-eigenspace of the deck transformation on
the cohomology of the oriented Grassmannian $\widetilde\Gr(r,\R^d)$.

\subsection{Pivots and cells}
Let $\R^j=\langle e_1,\ldots,e_j\rangle\subseteq\R^d$. For $V\in G_r$ the \emph{pivot
set} is
\[
 J(V)=\{\,j:\ V\cap\R^j\ne V\cap\R^{j-1}\,\},\qquad |J(V)|=r .
\]
If $J(V)=\{j_1<\cdots<j_r\}$, then $V$ has a unique \emph{echelon basis}
$(v_1,\ldots,v_r)$ with $v_k\in\R^{j_k}$, $\langle v_k,e_{j_k}\rangle=1$, and
$\langle v_k,e_{j_l}\rangle=0$ for $l\ne k$. The Schubert cell
$\Sigma_J=\{V:J(V)=J\}$ is a Euclidean space with coordinates
$x_{km}=\langle v_k,e_m\rangle$ for $m<j_k$, $m\notin J$, so
$\dim\Sigma_J=\sum_k(j_k-k)$, and $\overline{\Sigma_J}=\bigcup_{J'\le J}\Sigma_{J'}$,
where $\le$ is the componentwise order. If $W\subseteq V$, then
\begin{equation}
\label{eq:pivot-mono}
 J(W)\subseteq J(V),
\end{equation}
since a vector of $W\cap\R^j\setminus\R^{j-1}$ is a vector of
$V\cap\R^j\setminus\R^{j-1}$.

For a nonempty $J\subseteq[d]$ with $|J|=r\le n$ put
\begin{equation}
\label{eq:cell}
 \begin{gathered}
 e_J=\{Q\in K_{n,d}:\ J(\im Q)=J\}\cong\Sigma_J\times\mathring D^{N_r},\\
 \dim e_J=\sum_{k}(j_k-k)+N_r=\sum_{j\in J}j-1 .
 \end{gathered}
\end{equation}
The closure of $e_J$ is the set of forms whose image lies in some
$V\in\overline{\Sigma_J}$, that is, the image of the closed disk bundle
$D\xi_r|_{\overline{\Sigma_J}}$. Pulled back along a characteristic map
$D^{\dim\Sigma_J}\to\overline{\Sigma_J}$ the disk bundle is trivial, which gives a
characteristic map $D^{\dim\Sigma_J}\times D^{N_r}\to\overline{e_J}$. Thus the
rank-$r$ cells of $K_{n,d}$ are the cells of the CW structure on $\Th(\xi_r)$
induced by the Schubert decomposition of $G_r$, and the cellular chain complex of
the pair $(K_{r,d},K_{r-1,d})$ is the Schubert chain complex of $G_r$ with
coefficients in $o(\xi_r)$, shifted by $N_r$. These are the cells of
\cite[\S\S2.5 and 4.2]{KBCL}, written in terms of forms rather than preshapes.

\begin{lemma}
\label{lem:incidence}
Let $J=\{j_1<\cdots<j_r\}$ with $1\le r\le n$. The cells of codimension one in the
boundary of $e_J$ are the $e_{J-\epsilon_i}$ for those $i$ with $j_i\ge2$ and
$j_i-1\notin J$, and $e_{J\setminus\{1\}}$ if $1\in J$. The incidence numbers are
\[
 [e_J:e_{J-\epsilon_i}]=\pm\bigl(1-(-1)^{j_i}\bigr),\qquad
 [e_J:e_{J\setminus\{1\}}]=\pm1 .
\]
\end{lemma}

In words, the rational cellular differential moves an odd pivot down by one, with
coefficient $\pm2$, whenever the slot below it is free, and it deletes the pivot
$1$ with coefficient $\pm1$. Adjoining $e_\varnothing$ in degree $-1$, with
$\partial e_{\{1\}}=\pm e_\varnothing$, gives the augmented complex, which computes
$\widetilde H_*(K_{n,d})$.

\begin{proof}
\emph{Which cells.} A point of $\overline{e_J}$ is a form $Q$ with
$\im Q\subseteq V$ for some $V\in\overline{\Sigma_J}$. If $Q\in e_{J'}$ with
$|J'|=r$, then $\im Q=V$, $J'\le J$, and $\dim e_{J'}=\dim e_J-1$ means
$\sum J'=\sum J-1$, so $J'=J-\epsilon_i$ for some $i$, which is a pivot set only if
$j_i-1\notin J$. If $|J'|=s<r$, then by \eqref{eq:pivot-mono} $J'\subseteq J(V)$
and $J(V)\le J$; removing $r-s$ distinct positive integers from $J(V)$ gives
$\sum J'\le\sum J(V)-\binom{r-s+1}{2}\le\sum J-\binom{r-s+1}{2}$, so
$\sum J'=\sum J-1$ forces $s=r-1$, $J(V)=J$, and $J'=J\setminus\{1\}$ with
$1\in J$.

\emph{Within a rank.} Let $j_i\ge2$, $j_i-1\notin J$, $J'=J-\epsilon_i$, and put
$a=j_i-1-i$ and $b=r-i$. For $V'\in\Sigma_{J'}$ with echelon basis $(v'_k)$ and
$t\ne0$, let $\Phi(V',t)$ be the span of
\[
 v_i=t^{-1}v'_i+e_{j_i},\qquad
 v_k=v'_k-\langle v'_k,e_{j_i}\rangle\,v_i\quad(k\ne i).
\]
Then $(v_k)$ is the echelon basis of $\Phi(V',t)$, $\Phi(V',t)\in\Sigma_J$ with
$x_{i,j_i-1}=t^{-1}$, and $\Phi\colon\Sigma_{J'}\times\R^\times\to
\{x_{i,j_i-1}\ne0\}\subseteq\Sigma_J$ is a diffeomorphism, with $\Phi(V',t)\to V'$
in $G_r$ as $t\to0$. In the coordinates $(t;\,x'_{im};\,x'_{k,j_i};\,\text{rest})$
of the source, where $m$ runs over the $a$ free columns of row $i$ and $k$ over the
$b$ rows below $i$, and $(x_{i,j_i-1};\,x_{im};\,x_{k,j_i-1};\,\text{rest})$ of the
target,
\[
 x_{i,j_i-1}=t^{-1},\qquad x_{im}=t^{-1}x'_{im},\qquad
 x_{k,j_i-1}=-t^{-1}x'_{k,j_i},
\]
and the remaining coordinates of the target are those of the source plus terms
involving only earlier ones. So the Jacobian of $\Phi$ is block triangular with
diagonal blocks $-t^{-2}$, $t^{-1}I_a$, $-t^{-1}I_b$, and $I$, and $\det d\Phi$ has
sign $-(-1)^b$ for $t>0$ and $-(-1)^a$ for $t<0$. Hence the involution
$\sigma=\Phi\circ(t\mapsto-t)\circ\Phi^{-1}$ of $\{x_{i,j_i-1}\ne0\}$ satisfies
$\operatorname{sign}\det d\sigma=-(-1)^{a+b}=(-1)^{j_i+r}$.

Conversely, every $V\in\Sigma_J$ close to $V'$ is of the form $\Phi(V'',t)$ with $V''$
close to $V'$ and $t$ close to $0$. Let $(v_k)$ be the echelon basis of $V$. First,
$x_{i,j_i-1}\ne0$: otherwise $v_1,\ldots,v_i$ lie in $H=\R^{j_i}\cap e_{j_i-1}^\perp$, so that
$\dim(V\cap H)\ge i$; this is a closed condition,
and it fails for $V'$, since $V'\cap\R^{j_i}$ is spanned by $v'_1,\ldots,v'_i$ and only $v'_i$
has a nonzero entry at $j_i-1$. Second, $t$ is the entry at $j_i$ of the vector $tv_i$ of
$V\cap\R^{j_i}$ with entry $1$ at $j_i-1$ and entry $0$ at $j_1,\ldots,j_{i-1}$; as $V\to V'$
this vector tends to $v'_i$, so $t\to0$; and $V''$, which is spanned by
$V\cap e_{j_i-1}^\perp$ and $tv_i-te_{j_i}$, tends to $V'$.

The characteristic map $\chi\colon D\to\overline{\Sigma_J}$ therefore sends exactly two
boundary points $p_\pm$ to $V'$, the ends $t\to0^\pm$ of $t\mapsto\Phi(V',t)$, and
$\Phi$ identifies neighborhoods of $p_\pm$ in $\partial D$ with neighborhoods of
$V'$ in $\Sigma_{J'}$. The incidence number with trivial coefficients is
$\deg_{p_+}\chi+\deg_{p_-}\chi$. Since $\sigma$ extends over these neighborhoods,
swaps $p_+$ and $p_-$, and satisfies $\chi\circ\sigma=\chi$ there,
$\deg_{p_-}\chi=(-1)^{j_i+r}\deg_{p_+}\chi$, and
$[\Sigma_J:\Sigma_{J'}]=\pm\bigl(1+(-1)^{j_i+r}\bigr)$ with trivial coefficients.
With coefficients in $\det\gamma_r$, trivialize $\det\gamma_r$ over each Schubert
cell by the wedge of the echelon basis. Along $\Phi(V',t)$ we have
$v_1\wedge\cdots\wedge v_r=t^{-1}\,v'_1\wedge\cdots\wedge v'_r+O(1)$, so the echelon
orientation of $\Phi(V',t)$ converges to that of $V'$ for $t\to0^+$ and to its
opposite for $t\to0^-$. The local system therefore contributes an extra sign at
$p_-$, and $[\Sigma_J:\Sigma_{J'}]_{\det\gamma_r}=\pm\bigl(1-(-1)^{j_i+r}\bigr)$. By
\eqref{eq:orientation}, the rank-$r$ cells of $K_{n,d}$ use trivial coefficients
for $r$ odd and $\det\gamma_r$ for $r$ even; in both cases the coefficient is
$\pm(1-(-1)^{j_i})$.

\emph{Rank drop.} Let $1\in J$ and $J'=J\setminus\{1\}$. By the first step, a point
$Q\in\overline{e_J}\cap e_{J'}$ has $\im Q=W\subseteq V$ with $V\in\Sigma_J$, $e_1\in
V$ since $1\in J$, and $e_1\notin W$ since $1\notin J'$. So $V=W\oplus\R e_1$ is
determined by $W$, and conversely $W\oplus\R e_1\in\Sigma_J$ for every
$W\in\Sigma_{J'}$. The part of the boundary of the characteristic disk of $e_J$
lying over $e_{J'}$ is
\[
 \{(V,Q):\ V\in\Sigma_J,\ Q\in\partial D(\Sym_0V),\ \rank Q=r-1,\ e_1\notin\im Q\},
\]
an open subset of $\Sigma_J\times\partial D^{N_r}$, and the attaching map sends it
bijectively onto $e_{J'}$, with continuous inverse $Q\mapsto(\im Q\oplus\R e_1,Q)$.
A homeomorphism from an open subset of the boundary sphere onto a cell has
incidence number $\pm1$.
\end{proof}

With trivial coefficients this is the classical computation of the incidence
numbers of real Schubert cells; the twist by $\det\gamma_r$ for even $r$ makes the
rule the same in every rank.

\subsection{Proof of Theorem~\(\text{\ref{thm:gram-groups}}\)}
Write $C_*$ for the augmented rational cellular complex of $K_{n,d}$, with basis
$e_J$ for all $J\subseteq[d]$ with $|J|\le n$, including $e_\varnothing$ in degree
$-1$. Partition
\[
 [d]=\{1\}\ \sqcup\ D_1\sqcup D_2\sqcup\cdots\sqcup D_{\lfloor(d-1)/2\rfloor}
 \ \sqcup\ (\{d\}\text{ if $d$ is even}),
\]
so that an even $d$ sits alone and every other label $j\ge2$ belongs to the domino
$D_{\lfloor j/2\rfloor}$. The \emph{type} of $J$ is
\[
 \tau(J)=\bigl((s_k)_k,\ a_d\bigr),\qquad s_k=|J\cap D_k|\in\{0,1,2\},\quad
 a_d=[\,d\in J\,]\ \ (d\text{ even}),
\]
and we put $a_1(J)=[1\in J]$ and $|\tau|=\sum_ks_k+a_d$, so that $|J|=a_1+|\tau|$.
By Lemma~\ref{lem:incidence} the differential preserves the type: moving the odd
pivot $2k+1$ down to $2k$ stays inside $D_k$, the even label $d$ never moves, and
deleting the pivot $1$ changes only $a_1$. Hence $C_*=\bigoplus_\tau C(\tau)$, the
sum over all types with $|\tau|\le n$, where $C(\tau)$ is spanned by the $e_J$ of
type $\tau$: a choice of $a_1\in\{0,1\}$ subject to $a_1+|\tau|\le n$, and for each
$k$ with $s_k=1$ a choice of $2k$ or $2k+1$. Again by Lemma~\ref{lem:incidence},
the differential of $C(\tau)$ has a nonzero coefficient along every \emph{edge},
namely $a_1\colon1\to0$, with coefficient $\pm1$, and $2k+1\to2k$ for each $k$
with $s_k=1$, with coefficient $\pm2$, and no other terms.

\begin{lemma}
\label{lem:cube}
Let $C$ be a chain complex with basis $\{v_\alpha:\alpha\in\{0,1\}^p\}$, $p\ge1$,
with $\deg v_\alpha=\deg v_0+|\alpha|$ and
$\partial v_\alpha=\sum_{i:\alpha_i=1}c_{\alpha,i}\,v_{\alpha-\epsilon_i}$, all
$c_{\alpha,i}\ne0$. Then $C$ is acyclic.
\end{lemma}

\begin{proof}
Split $C=C^0\oplus C^1$ according to $\alpha_p\in\{0,1\}$. Then
$\partial=\begin{pmatrix}\partial^0&f\\0&\partial^1\end{pmatrix}$, and
$\partial^2=0$ says that $(C^0,\partial^0)$ and $(C^1,\partial^1)$ are complexes and
$\partial^0f+f\partial^1=0$. The map $f$ is diagonal in the given bases, with
entries $c_{\alpha,p}\ne0$, hence bijective, and $C$ is, up to signs, the mapping
cone of $f$. The cone of an isomorphism is acyclic.
\end{proof}

A summand $C(\tau)$ has an edge direction if and only if $|\tau|\le n-1$, so that
$a_1$ is free, or some $s_k=1$. By Lemma~\ref{lem:cube}, $\widetilde H_*(K_{n,d})$
therefore has a basis consisting of the cells $e_J$ of the types with
\[
 |\tau|=n,\qquad s_k\in\{0,2\}\ \text{for all $k$},\qquad a_1=0 ,
\]
each of which is a cycle, its summand being one-dimensional. Such a $J$ is
$D_S\cup\{d\}^{a_d}$ with $2|S|+a_d=n$. For $n$ even, $a_d=0$ and $|S|=n/2$; for $n$
odd, $a_d=1$, which requires $d$ even, and $|S|=(n-1)/2$ with
$D_S\subseteq\{2,\ldots,d-1\}$. The degrees are
$\sum_{j\in J(S)}j-1=\sum_{k\in S}(4k+1)+a_d\,d-1$, which are the degrees in
Theorem~\ref{thmF}, and the dual basis of $\widetilde H^*(K_{n,d})$ is $\{\chi_S\}$.
Finally, $S$ exists if and only if $\lfloor(d-1)/2\rfloor\ge n/2$ for $n$ even,
respectively $(d-2)/2\ge(n-1)/2$ for $n$ odd, and both conditions say $d\ge n+1$.
For $d=n+1$ there is exactly one class, in the top degree $\dim K_{n,n+1}$, and
$K_{n,n+1}$ is the boundary sphere of the convex body $K_{n+1,n+1}$.
\qed

The answer is symmetric: for $1\le n\le d-2$ the sets $J(S)$ for $K_{n,d}$ are the
complements in $\{2,\ldots,d\}$ of the sets $J(S')$ for $K_{d-n-1,d}$. This is an instance of
Alexander duality in the sphere $K_{d-1,d}$, of dimension $N_d-1$. Let
$U=K_{d-1,d}\setminus K_{n,d}$ be the set of the forms whose rank lies between $n+1$ and
$d-1$, and let $\lambda_1\ge\cdots\ge\lambda_d$ be the eigenvalues of $Q\in U$. Then
$\lambda_{n+1}>0=\lambda_d$, so the positive part of $\lambda_{n+1}\,\id-Q$ is nonzero of rank
at most $d-n-1$; dividing it by its trace gives a map $f\colon U\to K_{d-n-1,d}$. For
$P\in K_{d-n-1,d}$ with largest eigenvalue $\mu$, the form $\mu\,\id-P$ is singular of rank
at least $n+1$; dividing it by its trace gives a map $g\colon K_{d-n-1,d}\to U$. These maps
are continuous and $\O(d)$-equivariant, $f\circ g=\id$, and $g(f(Q))$ is obtained from $Q$
by replacing the eigenvalues larger than $\lambda_{n+1}$ by $\lambda_{n+1}$ and dividing by
the trace. It has the same kernel as $Q$, so the segment from $Q$ to $g(f(Q))$ lies in $U$,
and $g\circ f$ is homotopic to the identity. Hence $U\simeq K_{d-n-1,d}$, a result of
Agrachev \cite[\S3]{Agr}, and
\[
 \widetilde H_i(K_{n,d};\Q)\cong\widetilde H^{N_d-2-i}(K_{d-n-1,d};\Q).
\]
Conjugation by a reflection of $\R^d$ has degree $(-1)^{d-1}$ on the sphere $K_{d-1,d}$, so
the actions of $\O(d)$ on the two sides differ by $\det^{d-1}$, in agreement with
Theorem~\ref{thmF}\ref{tF4}.

\begin{remark}
\label{rem:thom}
For $1\le n\le d-1$ the space $K_{n,d}$ is homotopy equivalent to the Thom space of the
bundle $\gamma_n\oplus\Sym_0\gamma_n$ over $\Gr(n,\R^{d-1})$, by a theorem of Agrachev
\cite[Thm.~1]{Agr}. In our setting this can be shown as follows. The forms $Q\in K_{n,d}$
with $\dim(\im Q+\R e_1)\le n$ form a closed subset $A$ that is star-shaped about the form
$\langle\,\cdot\,,e_1\rangle^2$, hence contractible. For every other $Q$ the image $V$ has
dimension $n$ and does not contain $e_1$, so $V$ is the graph of a linear function on an
$n$-plane in $e_1^\perp=\R^{d-1}$. Together with \eqref{eq:thom}, this identifies
$K_{n,d}\setminus A$ with the total space of $\gamma_n\oplus\Sym_0\gamma_n$, so that
\[
 K_{n,d}\simeq K_{n,d}/A\cong\Th\bigl(\gamma_n\oplus\Sym_0\gamma_n\bigr).
\]
The bundle has rank $c_n^\crit$ and orientation system $(\det\gamma_n)^{\otimes n}$. So the
duality above also follows from Poincar\'e duality on
$\Gr(n,\R^{d-1})\cong\Gr(d-n-1,\R^{d-1})$. For $d$ odd this manifold is orientable, and
Poincar\'e duality gives the duality within the integral homology of $K_{n,d}$ that is
observed in \cite[\S5.9]{KBCL}, where a topological explanation is asked for.

Agrachev also proves the analogue of Theorem~\ref{thmF}\ref{tF3} with coefficients in $\Z_2$:
for $n\ge2$, the restriction of every positive class to $K_{n-1,d}$ and all products of
positive classes are zero \cite[Lem.~4 and Cor.~1]{Agr}. With rational coefficients the
second assertion fails for $n=2$ and $d\ge5$.
\end{remark}

\subsection{Proof of Theorem~\(\text{\ref{thm:gram-structure}}\)}

\begin{proposition}
\label{prop:relative}
Let $n\ge2$. The map $H_+(K_{n-1,d})\to H_+(K_{n,d})$ induced by inclusion is
zero. Dually, the map $j^*\colon H^*(K_{n,d},K_{n-1,d})\to H^*(K_{n,d})$ is
surjective in positive degrees.
\end{proposition}

\begin{proof}
By the proof of Theorem~\ref{thm:gram-groups}, $\widetilde H_*(K_{n-1,d})$ has a
basis of cycles $e_J$ with $|J|=n-1$, $1\notin J$, and $s_k\in\{0,2\}$ for all $k$.
In $K_{n,d}$ the cell $e_{J\cup\{1\}}$ has rank $n$, its type has no $s_k=1$, and
its only boundary term is the deletion of $1$, so $\partial e_{J\cup\{1\}}=\pm e_J$.
\end{proof}

Together with \eqref{eq:thom-iso} this proves the last assertion of
Theorem~\ref{thm:gram-structure} and the first part of Theorem~\ref{thmF}\ref{tF3}.

\begin{lemma}
\label{lem:euler}
For $n\ge3$ the Euler class $e(\xi_n)\in H^{N_n}(G_n;o(\xi_n))$ vanishes
rationally.
\end{lemma}

\begin{proof}
The class $e(\xi_n)$ is pulled back from the Euler class of the bundle over $B\O(n)$
associated with the representation $\Sym_0\R^n$, which has coefficients in $\det$ when $n$
is even. Along the double cover $B\SO(n)\to B\O(n)$ this class pulls back to the Euler
class $e(\Sym_0\R^n)$ of the representation of $\SO(n)$, and $H^*(G_n;o(\xi_n))$ injects into
$H^*(\widetilde\Gr(n,\R^d))$. So it suffices to show that $e(\Sym_0\R^n)=0$ in
$H^*(B\SO(n);\Q)$. Restriction to a maximal torus $T\subseteq\SO(n)$ is injective on
rational cohomology, and the Euler class of a real representation of $T$ with a
nonzero fixed vector vanishes. Let the weights of $\R^n\otimes\C$ be
$\pm x_1,\ldots,\pm x_p$, together with $0$ if $n=2p+1$. The weights of
$\Sym^2(\R^n)\otimes\C$ are the sums of two weights with repetition, so the zero
weight occurs $p$ times as $x_i+(-x_i)$, and once more as $0+0$ if $n$ is odd; the
summand $\R\cdot\id$ removes one zero weight. Hence $\Sym_0\R^n$ has a nonzero
fixed vector for $p\ge2$, and for $p\ge1$ with $n$ odd, that is, for every $n\ge3$.
\end{proof}

For $n=2$, $\Sym_0\R^2$ is the plane on which $\SO(2)$ acts by rotation through
twice the angle, so $e(\xi_2)=2e(\gamma_2)\ne0$ for $d\ge3$; this is why
$u^2\ne0$ in $\CP^{d-1}/\mathrm{conj}$.

\begin{proof}[Proof of Theorem~\ref{thmF}\ref{tF3}]
Let $x,y\in H^+(K_{n,d})$ with $n\ge3$. By Proposition~\ref{prop:relative} and
\eqref{eq:thom-iso}, $x=j^*(\alpha U_n)$ and $y=j^*(\beta U_n)$ with
$\alpha,\beta\in H^*(G_n;o(\xi_n))$, so $xy=\pm j^*(\alpha\beta\,U_n^2)$, the product
of two classes with coefficients in $o(\xi_n)$ being an ordinary class. Under the
relative homeomorphism $(D\xi_n,S\xi_n)\to(K_{n,d},K_{n-1,d})$ we have
$U_n^2=\pi^*e(\xi_n)\,U_n$, which is zero by Lemma~\ref{lem:euler}.
\end{proof}

Since $\SO(d)$ is connected, $\O(d)$ acts on $H^*(K_{n,d})$ through its component
group, and it suffices to consider the reflection
$R=\operatorname{diag}(1,\ldots,1,-1)$.

\begin{proposition}
\label{prop:reflection}
$R$ maps every cell $e_J$ onto itself, and on cellular chains
\[
 R_*e_J=\begin{cases}
 e_J,& d\notin J,\\
 (-1)^{d-r}\,e_J,& d\in J,\ r=|J|\ \text{odd},\\
 (-1)^{d-r+1}\,e_J,& d\in J,\ r=|J|\ \text{even}.
 \end{cases}
\]
\end{proposition}

\begin{proof}
$R$ preserves the flag $(\R^j)$, hence every pivot set and every Schubert cell, and
it maps rank-$r$ forms to rank-$r$ forms. If $d\notin J$, then
$V\subseteq\R^{d-1}$ for every $V\in\Sigma_J$, so $R$ fixes $V$ and acts on
$\Sym_0V$ as the identity. If $d=j_r\in J$, the echelon basis of $RV$ is
$(v_1,\ldots,v_{r-1},-Rv_r)$, because $Rv_r$ has entry $-1$ at the pivot $d$. So
in the coordinates of $\Sigma_J$ the map $R$ negates the $d-r$ free entries
$x_{rm}$ of the last row and fixes all others, which has degree $(-1)^{d-r}$ on
$\Sigma_J$. On the fiber, $R\colon\Sym_0V\to\Sym_0RV$ preserves the canonical
orientations when $r$ is odd. When $r$ is even the cell carries the orientation of
$\det\gamma_r$ given by the echelon basis, and $R$ sends the orientation
$[v_1\wedge\cdots\wedge v_r]$ of $V$ to $[v_1\wedge\cdots\wedge v_{r-1}\wedge Rv_r]$,
the negative of the echelon orientation of $RV$, which contributes a further sign.
\end{proof}

\begin{proof}[Proof of Theorem~\ref{thmF}\ref{tF4}]
The basis cycles $e_{J(S)}$ have rank $n$. If $n$ is odd, they contain $d$, which
is even, so $d-n$ is odd and $R_*e_{J(S)}=-e_{J(S)}$. If $n$ is even and $d\in
J(S)$, then $d$ is odd, being the larger element of a domino, and $d-n+1$ is even;
so $R_*e_{J(S)}=e_{J(S)}$ in all cases. Dually, $R^*\chi_S=\mp\chi_S$.
\end{proof}

For example, on the sphere $K_{n,n+1}=\partial K_{n+1,n+1}$ conjugation by $R$
negates the $n$ off-diagonal entries in the last row of a traceless symmetric form
and fixes the rest, so it acts on the fundamental class by $(-1)^n$.

\begin{proof}[Proof of Theorem~\ref{thmF}\ref{tF5}]
Since the space of isometric embeddings $\R^{d'}\to\R^d$ is connected for $d'<d$,
we may take $\R^{d'}=\langle e_1,\ldots,e_{d'}\rangle$. The normalized Gram
embedding $K_{n,d'}\to K_{n,d}$ is then the inclusion of the subcomplex spanned by
the cells $e_J$ with $J\subseteq[d']$, since a form on $\R^d$ has image in
$\R^{d'}$ if and only if its pivots are at most $d'$. If $n$ is even, the basis
cycles $e_{D_S}$ of $K_{n,d'}$ are basis cycles of $K_{n,d}$, so
$H_*(K_{n,d'})\to H_*(K_{n,d})$ is injective, and the pullback on cohomology is the
stated surjection. If $n$ is odd and $d'$ is even, a basis cycle
$e_{D_S\cup\{d'\}}$ of $K_{n,d'}$ contains $d'<d$, which in $K_{n,d}$ lies in the
domino $D_{d'/2}=\{d',d'+1\}$ with $s_{d'/2}=1$; indeed
$e_{D_S\cup\{d'\}}=\pm\frac12\partial e_{D_S\cup\{d'+1\}}$. So
$H_+(K_{n,d'})\to H_+(K_{n,d})$ is zero. For $n$ and $d'$ odd there is nothing to
prove.
\end{proof}

For odd $n$ there is also a direct argument: a reflection fixing $\R^{d'}$
pointwise acts trivially on the source and, by part \ref{tF4}, by $-1$ on the target,
so the pullback of positive classes is zero over $\Q$. This vanishing is
essential in the calculation below.

\subsection{The open moduli space and formality}
In part \ref{of1} of the next proposition, and in \S\ref{subsec:gram-classes}, we use the
notation of \S\ref{sec:geometry}: $I$ is a set of $m$ inputs,
$\Pcal(I)=\Mqt{I\sqcup\{o\}}{n}$, and $b_I\colon\Pcal(I)\to K_{n,m-1}$ is the rooted
blow-down of Proposition~\ref{prop:blowdown}.

\begin{proposition}
\label{prop:open-formal}
\begin{enumerate}[label=\textup{(\alph*)},leftmargin=*]
\item \label{of1} For every nonzero vector $v\in\R^d$, the set of forms $Q\in K_{n,d}$ with
$Q(v)\ne0$ is contractible. Consequently, if $n\ge2$ and $m\ge3$, every positive Gram
class on $I$ restricts to zero on the open moduli space
$\Mcal_{I\sqcup\{o\}}(S^n)\subseteq\Pcal(I)$.
\item \label{of2} $K_{n,d}$ is rationally formal if $n\le3$ or $n\equiv0,1\pmod4$.
\end{enumerate}
\end{proposition}

\begin{proof}
\ref{of1} Write $Q=|g(\cdot)|^2$ with a linear map $g\colon\R^d\to\R^n$, which is unique up
to $\O(n)$, and for $0\le s\le1$ put $g_s=(1-s)g+s\,g\circ\pr_v$, where $\pr_v$ is the
orthogonal projection onto $\R v$. Then $g_s(v)=g(v)\ne0$. So the forms
$|g_s(\cdot)|^2$, divided by their traces, lie in the set in question. They depend only on
$Q$ and $s$, and continuously so, and for $s=1$ we obtain the normalized square of
$t\mapsto\langle t,v\rangle$, which does not depend on $Q$. For the second assertion let
$i,j\in I$ be distinct. The map $b_I$ sends the open moduli space into the set of forms
that do not vanish on $e_i-e_j$, on which positive classes restrict to zero.

\ref{of2} A rationally acyclic space is formal, so we may assume
$\widetilde H^*(K_{n,d};\Q)\ne0$. For $n=1$, $K_{1,d}=\RP^{d-1}$ is then rationally a
sphere. For $n=2$,
$H^*(K_{2,d};\Q)$ is a truncated polynomial algebra on one class $u$ of degree
four, and every CDGA with this cohomology is formal: a cocycle representing $u$
and a primitive of its $(k+1)$st power, where $u^{k+1}=0$, define a
quasi-isomorphism from the minimal model $(\Lambda(u,w),\,dw=u^{k+1})$ of the
cohomology. For $n\ge3$, products of positive classes vanish, so by
\cite{Kad} it suffices to show that all operations $m_r$, $r\ge3$, of a minimal
strictly unital $C_\infty$-structure on $H^*(K_{n,d};\Q)$ vanish on positive
classes; such an operation has degree $2-r$. For $n\equiv0,1\pmod4$ all positive
classes have odd degree by \eqref{eq:parity}, so $m_r$ of $r$ of them has even
degree $\sum_i|x_i|+2-r\equiv0\pmod2$, and it vanishes. For $n=3$, so that $d$ is
even,
positive classes lie in degrees between $d+4$ and $\dim K_{3,d}=3d-4$, and $m_r$
of $r\ge3$ of them has degree at least $r(d+4)+2-r\ge3d+11$, so it vanishes.
\end{proof}

For $n\equiv2,3\pmod4$ and $n\ge6$, a count of degrees modulo four still allows
nonzero operations $m_4$ or $m_6$ on $K_{n,d}$ for large $d$, and we do not know
whether these spaces are formal. By Proposition~\ref{prop:open-formal}\ref{of1} and
Theorem~\ref{thm:boundary}, for odd $n\ge3$ a positive Gram class restricts to
zero on the open moduli space and on every closed boundary stratum,
although it is nonzero.

\subsection{Gram classes}
\label{subsec:gram-classes}
For a set $I$ of $a$ inputs, let
\[
 \Gamma^q(I)=b_I^*\widetilde H^q(K_{n,a-1}),
\]
the space of \emph{Gram classes}. The symmetric group $S_I$ acts on $W_I=\{x\in\R^I:\sum_ix_i=0\}$ through
permutation matrices, whose determinant is the sign. By Theorem~\ref{thmF}\ref{tF4} and
the injectivity of $b_I^*$ (Theorem~\ref{thm:degeneration} below),
\begin{equation}
\label{eq:Gamma}
 \Gamma^*([a])=\bigoplus_{S}\Q\,\sigma_a\ \text{ in degree }q(a,S),\qquad
 \sigma_a=\begin{cases}\sgn_a,&n\text{ odd},\\ \mathbf 1_a,&n\text{ even},\end{cases}
\end{equation}
the sum over the Gram types $(a,S)$ of \eqref{eq:gram-degree}. There are
$\binom{(a-3)/2}{(n-1)/2}$ types on $a$ inputs for odd $n$ and odd $a$, and
$\binom{\lfloor(a-2)/2\rfloor}{n/2}$ for even $n$. The type
$(n+2,S_{\min})$ with $S_{\min}=\{1,\ldots,\lfloor n/2\rfloor\}$ is the
\emph{critical type}, and its class, the pullback of the fundamental class of the
sphere $K_{n,n+1}$, is the \emph{critical class}; its degree is $c_n^\crit$.
We call the generators of the lines in \eqref{eq:Gamma} \emph{Gram seeds}. For
$n=3$, a Gram type is $(a,\{j+1\})$ with $a\ge5$ odd and $0\le j\le(a-5)/2$, which
we write $(a,j)$; its degree is $a+3+4j$, and the critical class has degree eight
on five inputs, or six total labels. For
$n\ge5$ distinct types can have the same number of inputs and the same degree;
for $n=5$, the types $(11,\{1,4\})$ and $(11,\{2,3\})$ both have degree $31$.

The degrees \eqref{eq:gram-degree} have a fixed residue modulo $4$ on a fixed
number of inputs. For odd $n$ they have the parity of $\frac{n-1}2+1$, since $a$ is
odd, and for even $n$ the parity of $\frac n2-1$. Hence
\begin{equation}
\label{eq:parity}
 \text{all Gram degrees are even if } n\equiv2,3\pmod4,
 \text{ and odd if } n\equiv0,1\pmod4.
\end{equation}

\section{The Hopf Monoid and the Coefficient Sheaves}
\label{sec:additive}

In this section and the next we prove Theorem~\ref{thmG}. In \S\ref{sec:geometry} we
collect the facts about the quartet compactification that we use in
Part~\ref{part:two}; they rest only on the description of $\Mqt{\ell}{n}$ by stable
conformal trees in Section~\ref{sec:quartet}. In \S\ref{sec:hopf} we construct the Hopf
monoid of retained support and decompose the cohomology into products of its
primitives, and in \S\ref{sec:leray} we compute the direct images of the constant sheaf
under the blow-down. The degeneration of the Leray spectral sequence is proved in
Section~\ref{sec:degeneration}. Everything holds for every $n\ge2$.

\subsection{Forgetful maps, gluing maps, and the rooted blow-down}
\label{sec:geometry}

For a finite set $L$ with $|L|\ge3$, let $\Mqt{L}{n}$ be the quartet
compactification of $\Mcal_L(S^n)$ (Definition~\ref{def:quartet}). By Proposition~\ref{prop:points} we identify $\Mqt{L}{n}$ with
the set of stable conformal trees on $L$: stable trees with leaves labeled by
$L$, together with a point of $\Mcal_{\fl(v)}(S^n)$ for every internal vertex
$v$, where $\fl(v)$ is the set of edges at $v$. It is a compact connected
semialgebraic set with an action of $S_L$.

Choose an output label $o\in L$, put $I=L\setminus\{o\}$, and write
\[
\Pcal(I)=\Mqt{I\sqcup\{o\}}{n},\qquad m=|I|=\ell-1,\qquad
H(I)=H^*(\Pcal(I);\Q).
\]
If $|I|=2$, then $\Pcal(I)$ is a point; if $|I|\le1$, we put $H(I)=\Q$ in
degree zero. The output is a computational choice: rooted constructions are
$S_I$-equivariant, while the full group $S_L$ acts on $\Pcal(I)$ but may move
the output.

Set $W_I=\{(x_i)\in\R^I:\sum_ix_i=0\}$, of dimension $m-1$, and let $K_{n,d}$
be as in the introduction, $Q$ being a symmetric form on a Euclidean $d$-space.
Sending the output to infinity (Lemma~\ref{lem:infty}), centering the remaining
configuration, and normalizing its squared size gives a form on $W_I$ of rank at
most $n$, well defined after quotient by $\O(n)$. Up to a linear rescaling,
$K_{n,m-1}$ is the rank-truncated body $\{q\in\Delta_\ell:\rank q\le n\}$ of
Theorem~\ref{thmA}, and the \emph{rooted blow-down}
\[
b_I\colon\Pcal(I)\longrightarrow K_{n,m-1}
\]
is the map of Proposition~\ref{prop:blowdown}: it records the configuration at the vertex
adjacent to the output, all labels of a branch at that vertex being placed at
the same point. On the stars it is the homeomorphism of $\Mcal_\ell(S^n)$ onto an
open dense subset of $K_{n,m-1}$ given by Theorem~\ref{thm:model}, so that
\begin{equation}
\label{eq:dim}
 \dim \Mqt{\ell}{n}=\dim K_{n,\ell-2}=
 \begin{cases} n\ell-\binom{n+2}2,& \ell\ge n+2,\\[2pt]
 \binom{\ell-1}2-1,& 3\le\ell\le n+2.\end{cases}
\end{equation}

For $Q\in K_{n,m-1}$, define its coincidence partition $\rho(Q)$ of $I$ by
\[
i\sim_Q j\quad\Longleftrightarrow\quad Q(e_i-e_j)=0.
\]
There are at least two blocks, because the total centered size is one.

For disjoint subsets $\Fcal=\{S_1,\ldots,S_h\}$ of $I$ with $|S_v|\ge2$, put
$t=\sum_v|S_v|$ and $a=m-t+h$. When $a\ge2$, the closed coincidence flat and
the full gluing product are
\begin{align}
 X_{\Fcal}&\cong K_{n,a-1},\label{eq:flat}\\
 Z_{\Fcal}&=
 \Pcal((I\setminus\textstyle\bigcup_v S_v)\sqcup\{\bullet_1,\ldots,\bullet_h\})
 \times\prod_v\Pcal(S_v).\label{eq:piece}
\end{align}
Here $X_\Fcal$ consists of the forms vanishing on the span $N_\Fcal$ of the
vectors $e_i-e_j$ with $i,j$ in a common $S_v$, and it is the image of
$K_n(N_\Fcal^\perp)\cong K_{n,a-1}$ under extension by zero. The first factor of
$Z_\Fcal$ is the \emph{parent} and the others are the \emph{children}. For
$\Fcal=\{A\}$, with $2\le|A|\le m-1$, we write $h_A$ for the gluing map $h_\Fcal$
described below. For $T\subseteq I$, let $f_T:\Pcal(I)\to\Pcal(T)$ be the
restriction of the coordinate projection $\Tri^{\Qcal_L}\to\Tri^{\Qcal_{T\sqcup\{o\}}}$,
where $\Qcal_L$ is the set of four-element subsets of $L$, and write
$f_i=f_{I\setminus\{i\}}$.

\begin{proposition}
\label{prop:inputs}
\begin{enumerate}[label=\textup{(\roman*)},leftmargin=*]
\item \label{in1} The map $f_T$ takes values in $\Pcal(T)$, and it is continuous and
$S_T$-equivariant. On stable conformal trees, it deletes the leaves outside
$T\sqcup\{o\}$ and contracts the vertices that become unstable.
\item \label{in2} Grafting along the new edges defines a continuous map
$h_\Fcal:Z_\Fcal\to\Pcal(I)$ on the entire product, which is a homeomorphism
onto a closed boundary stratum. Gluing is associative and equivariant, and it
commutes with forgetting: for $T\subseteq I$,
\[
f_T\circ h_A=
\begin{cases}
h_{A\cap T}\circ\bigl(f_{(T\setminus A)\sqcup\{\bullet\}}\times f_{A\cap T}\bigr),
& |A\cap T|\ge2,\ T\not\subseteq A,\\
f_T\circ\pr_2, & T\subseteq A,\\
f_{T[A\to\bullet]}\circ\pr_1, & |A\cap T|\le1,
\end{cases}
\]
where $T[A\to\bullet]$ is obtained from $T$ by renaming its element in $A$, if
any, as $\bullet$.
\item \label{in3} The map $b_I$ is a continuous, $S_I$-equivariant surjection. For
$Q\in K_{n,m-1}$, let $\Fcal_Q$ be the set of blocks of $\rho(Q)$ of size at
least two, and let $\pi_Q$ be the point of the parent factor of $Z_{\Fcal_Q}$
given by the configuration of distinct points determined by $Q$. Then
$h_{\Fcal_Q}(\pi_Q,\cdot)$ is a homeomorphism
\begin{equation}
\label{eq:fiber}
 \prod_{\substack{B\in\rho(Q)\\|B|\ge2}}\Pcal(B)
 \xrightarrow{\ \cong\ } b_I^{-1}(Q).
\end{equation}
\item \label{in4} For every $\Fcal$ with $a\ge2$, we have
$b_I\circ h_\Fcal=\iota_\Fcal\circ b_{\mathrm{par}}\circ\pr_1$, where
$b_{\mathrm{par}}$ is the rooted blow-down of the parent and
$\iota_\Fcal\colon K_{n,a-1}\to X_\Fcal$ is the homeomorphism that places
all labels of $S_v$ at the point of $\bullet_v$.
\end{enumerate}
\end{proposition}

\begin{proof}
\ref{in1} The projection maps the image of $\Mcal_L(S^n)$ onto that of
$\Mcal_{T\sqcup\{o\}}(S^n)$, hence $\Mqt{L}{n}$ into $\Mqt{T\sqcup\{o\}}{n}$. For a
quartet $Q\subseteq T\sqcup\{o\}$, the coordinate $\kappa_Q$ of a stable conformal
tree is determined either by the edge that resolves $Q$, or by the vertex that
separates its four leaves and the configuration at that vertex; neither changes
when the other leaves are deleted and the unstable vertices are contracted. By
Lemma~\ref{lem:tree-recovery}, this identifies $f_T$ on trees.

\ref{in2} The splits $\{S_v,L\setminus S_v\}$ are pairwise compatible, and $Z_\Fcal$
is the product over the internal vertices of the corresponding stable tree. So
$h_\Fcal$ is the grafting homeomorphism onto the closed stratum of
Proposition~\ref{prop:strata}\ref{st2}. Associativity and equivariance are clear on trees,
and the formulas for $f_T\circ h_A$ follow from \ref{in1}: deleting leaves from a
grafted tree and contracting unstable vertices gives a grafted tree of the
stated form, and in the last two cases one of the two vertices of the new edge
becomes unstable.

\ref{in3} This is Proposition~\ref{prop:blowdown} and its proof; equivariance is clear.

\ref{in4} On trees, $b_I$ depends only on the vertex $v_0$ adjacent to the output and
on the configuration of its branches. Grafting at the leaf $\bullet_v$ of the
parent replaces $\bullet_v$ by a subtree with leaves $S_v$, and it does not
change $v_0$ or its configuration. Thus $b_I(h_\Fcal(x,y))$ is obtained from
$b_{\mathrm{par}}(x)$ by placing the labels of $S_v$ at the point of
$\bullet_v$. The map $\iota_\Fcal$ so defined is a continuous bijection from
$K_{n,a-1}$ onto $X_\Fcal$, since both parametrize the configurations of $a$
points of $\R^n$, not all equal, modulo similarities. As $K_{n,a-1}$ is compact,
$\iota_\Fcal$ is a homeomorphism.
\end{proof}

Every factor in \eqref{eq:fiber} has strictly fewer inputs than $\Pcal(I)$. This
is the induction principle used throughout.

\begin{lemma}
\label{lem:HP}
If two maps into $\Pcal(I)$ are obtained from a gluing map $h_\Fcal$ by fixing
some of its factors at points $\pi_0$, respectively $\pi_1$, of the same
factors, then they are homotopic. Every space $\Pcal(I)$ with $|I|=3$ is
contractible.
\end{lemma}

\begin{proof}
Each factor is the closure of the connected set $\Mcal_J(S^n)$, hence connected,
and a connected semialgebraic set is semialgebraically connected, hence path
connected \cite[Prop.~2.5.13]{BCR}. The
first assertion follows, since $h_\Fcal$ is continuous on the entire product.
If $|I|=3$, then every fiber of $b_I$ is a product of spaces $\Pcal$ of two
inputs, which are points, so $b_I$ is a continuous bijection onto $K_{n,2}$,
hence a homeomorphism; and for $n\ge2$, $K_{n,2}$ is the disk of positive
semidefinite forms of trace one on $\R^2$.
\end{proof}

Here $n\ge2$ is needed: $K_{1,2}=\RP^1$.

Every instance below of moving a parent, or a fixed child, within its factor is
an application of Lemma~\ref{lem:HP} together with associativity.

\subsection{Retained support and Hopf primitives}
\label{sec:hopf}

Let $\kappa_i=h_{I\setminus\{i\}}(\ast,\cdot)\colon\Pcal(I\setminus\{i\})\to\Pcal(I)$
attach the trivalent parent, which is a point, at the output, with $i$ as its
other external input. Then $f_i\kappa_i=\id$ by
Proposition~\ref{prop:inputs}\ref{in2}. This requires $|I|\ge3$; for $|I|\le2$, where
$H(I)=\Q$, we let $\kappa_i^*$ and $f_i^*$ be the identity of $\Q$. Put
\[
 p_i=f_i^*\kappa_i^*,\qquad
 \Pi_I=\prod_{i\in I}(1-p_i),\qquad
 \Dcal(I)=\im\Pi_I.
\]

\begin{lemma}
\label{lem:commute}
The idempotents $p_i$, $i\in I$, commute, and
$\Dcal(I)=\bigcap_{i\in I}\ker\kappa_i^*$.
\end{lemma}

\begin{proof}
Since $\kappa_i^*f_i^*=\id$, each $p_i$ is idempotent and $f_i^*$ is injective,
so $\im(1-p_i)=\ker p_i=\ker\kappa_i^*$. For $m\le3$ there is nothing to prove,
since $H(I)=\Q$. Let $m\ge4$ and $i\ne j$, and use primes for the
corresponding maps one arity lower. By Proposition~\ref{prop:inputs}\ref{in2},
$f_j\kappa_i=\kappa_i'f_j'$, so $\kappa_i^*f_j^*=f_j'^*\kappa_i'^*$ and
\[
 p_ip_j=(f_j'f_i)^*(\kappa_j\kappa_i')^*,\qquad
 p_jp_i=(f_i'f_j)^*(\kappa_i\kappa_j')^*.
\]
The two forgetful composites agree. By associativity, $\kappa_j\kappa_i'$ and
$\kappa_i\kappa_j'$ are the gluings of $\Pcal(I\setminus\{i,j\})$ at the two
boundary points of the three-input space $\Pcal(\{i,j,\bullet\})$ at which
$\{i,\bullet\}$, respectively $\{j,\bullet\}$, collide, so they are homotopic
by Lemma~\ref{lem:HP}. Finally, for commuting idempotents the image of the
product of the $1-p_i$ is the intersection of their images.
\end{proof}

These commuting idempotents give the canonical support decomposition
\begin{equation}
\label{eq:support}
H(I)=\bigoplus_{S\subseteq I}f_S^*\Dcal(S).
\end{equation}
Here $f_S$ retains $S$ and the output. Indeed, iterating the computation in the
proof of Lemma~\ref{lem:commute} gives $\prod_{i\notin S}p_i=f_S^*\kappa_{I\setminus S}^*$
for a composite $\kappa_{I\setminus S}$ of caps with
$f_S\kappa_{I\setminus S}=\id$. Moreover, $f_S^*$ is injective and intertwines
$p_i$ on $H(S)$ with $p_i$ on $H(I)$ for $i\in S$, because
$f_S\kappa_i=\kappa_if_{S\setminus\{i\}}$. Hence
$\prod_{i\notin S}p_i\prod_{i\in S}(1-p_i)$ projects onto $f_S^*\Dcal(S)$, and
these projectors sum to the identity.
For bookkeeping only, arities zero and one carry the degree-zero constant
line; positive summands never require unstable spaces.

For disjoint $A,B$, put $\mu_{A,B}(x\otimes y)=f_A^*x\cdot f_B^*y$, a cup product
in $H(A\sqcup B)$ of disjoint-support pullbacks, and let
\[
g_{A,B}=h_{\{A,B\}}(\ast,\cdot)\colon\Pcal(A)\times\Pcal(B)\longrightarrow
\Pcal(A\sqcup B)
\]
glue two varying children to the trivalent root, which is a point. For $|A|=1$
we read $g_{A,B}$ as the cap at the element of $A$. By the K\"unneth theorem,
$\Delta_{A,B}=g_{A,B}^*$ takes values in $H(A)\otimes H(B)$.

\begin{lemma}
\label{lem:hopf}
For every $n\ge2$, these maps make $\Dcal$ a connected commutative and
cocommutative Hopf monoid in species of graded vector spaces with the Koszul sign
rule, with $\Dcal(\varnothing)=\Q$ and $\Dcal(\{i\})=0$.
\end{lemma}

\begin{proof}
For $i\in A$, Proposition~\ref{prop:inputs}\ref{in2} gives
$\kappa_i^*f_A^*x=f^*\kappa_i^*x$, which vanishes for $x\in \Dcal(A)$; since
$\kappa_i^*$ is a ring map, $\mu_{A,B}$ maps $\Dcal(A)\otimes \Dcal(B)$ into
$\Dcal(A\sqcup B)$. For $a\in A$, the maps $g_{A,B}\circ(\kappa_a\times1)$ and
$\kappa_a\circ g_{A\setminus\{a\},B}$ are gluings at two boundary points of the
three-input space $\Pcal(\{a,\bullet_{A\setminus\{a\}},\bullet_B\})$, so they are
homotopic by Lemma~\ref{lem:HP}; hence $\Delta_{A,B}$ maps $\Dcal(A\sqcup B)$ into
$\Dcal(A)\otimes \Dcal(B)$. The two iterated coproducts on three blocks are pullbacks
along gluings at two boundary points of $\Pcal(\{\bullet_A,\bullet_B,\bullet_C\})$,
which gives coassociativity; more generally, the iterated coproduct
$\Delta_\pi$ for a partition $\pi$ with at least three blocks is the pullback
along gluing at any point of $\Pcal(\pi)$. Cocommutativity holds because the
trivalent root is a point, and associativity and commutativity of $\mu$ are
those of the cup product. For the bimonoid axiom, Proposition~\ref{prop:inputs}\ref{in2}
gives $f_A\circ g_{C,C'}=g_{A\cap C,A\cap C'}\circ(f_{A\cap C}\times f_{A\cap C'})$,
where a factor with empty intersection is forgotten, and the cup product is
natural. Finally, $\Dcal(\varnothing)=H(\varnothing)=\Q$, and
$\Dcal(\{i\})=\ker(\kappa_i^*\colon\Q\to\Q)=0$.
\end{proof}

The primitives of $\Dcal$ are
\[
 \Ecal(I)=\Dcal(I)\cap\bigcap_{\substack{I=A\sqcup B\\A,B\ne\varnothing}}\ker\Delta_{A,B}.
\]
Hopf primitivity is different from ordinary cup indecomposability on
overlapping supports.

The decomposition of $\Dcal$ into products of primitives can be read off from a family
of self-maps of $\Pcal(I)$. Let $|I|\ge2$, and let $\Pi(I)$ be the lattice of partitions
of $I$, ordered by refinement, with greatest element $\hat1=\{I\}$. For
$\pi\ne\hat1$ let $\Fcal_\pi$ be the set of blocks of $\pi$ with at least two
elements, choose a point $\ast$ of the parent factor of $Z_{\Fcal_\pi}$, and put
\[
 \rho_\pi=h_{\Fcal_\pi}\bigl(\ast,(f_B)_{B\in\Fcal_\pi}\bigr)\colon
 \Pcal(I)\longrightarrow\Pcal(I),\qquad
 E_\pi=\rho_\pi^*\colon H(I)\longrightarrow H(I).
\]
So $\rho_\pi$ retains only the restrictions to the blocks of $\pi$, and puts the blocks in a
fixed position. By Lemma~\ref{lem:HP}, its homotopy class does not depend on $\ast$. We
also put $\rho_{\hat1}=\id$ and $E_{\hat1}=\id$. If $\pi$ consists of $\{i\}$ and
$I\setminus\{i\}$, then $\rho_\pi=\kappa_if_i$ and $E_\pi=p_i$.

\begin{lemma}
\label{lem:partition-ops}
For all $\pi,\sigma\in\Pi(I)$ we have $E_\pi E_\sigma=E_{\pi\wedge\sigma}$, where
$\pi\wedge\sigma$ is the common refinement.
\end{lemma}

\begin{proof}
We may assume $\pi,\sigma\ne\hat1$. Let $C$ be a block of $\sigma$ with $|C|\ge2$. By
Proposition~\ref{prop:inputs}\ref{in2}, applied to each new edge, $f_C\circ\rho_\pi$ is
$f_C$ if $C$ is contained in a block of $\pi$, and otherwise it is the gluing, at a
fixed point of the parent, of the maps $f_{B\cap C}$ over the blocks $B$ of $\pi$ with
$|B\cap C|\ge2$. By associativity of gluing, $\rho_\sigma\circ\rho_\pi$ is the gluing,
at a fixed point of the parent, of the maps $f_{B\cap C}$ over all $B\in\pi$ and
$C\in\sigma$ with $|B\cap C|\ge2$. So it is homotopic to $\rho_{\pi\wedge\sigma}$, by
Lemma~\ref{lem:HP}, and $E_\pi E_\sigma=(\rho_\sigma\circ\rho_\pi)^*$.
\end{proof}

\begin{proposition}
\label{prop:forest}
Let $n\ge2$ and $|I|\ge2$. For $\pi\in\Pi(I)$ put
$\varepsilon_\pi=\sum_{\sigma\le\pi}\mu(\sigma,\pi)\,E_\sigma$, where $\mu$ is the
M\"obius function of $\Pi(I)$.
\begin{enumerate}[label=\textup{(\alph*)},leftmargin=*]
\item \label{fo1} The $\varepsilon_\pi$ are pairwise orthogonal idempotents with
$\sum_\pi\varepsilon_\pi=\id$, and $E_\sigma\varepsilon_\pi$ is $\varepsilon_\pi$ if
$\pi\le\sigma$, and zero otherwise.
\item \label{fo2} The operator
\[
 P_I\coloneqq\varepsilon_{\hat1}
 =\sum_{\sigma\in\Pi(I)}(-1)^{|\sigma|-1}(|\sigma|-1)!\,E_\sigma
\]
is a projection of $H(I)$ onto $\Ecal(I)$.
\item \label{fo3} The map $\bigotimes_{B}x_B\mapsto\prod_Bf_B^*x_B$ is an
isomorphism of $\bigotimes_{B\in\Fcal_\pi}\Ecal(B)$ onto $\varepsilon_\pi H(I)$.
\end{enumerate}
Consequently
\begin{equation}
\label{eq:normalized-forest}
 \Dcal(I)=\bigoplus_{\pi\vdash I}\bigotimes_{B\in\pi}\Ecal(B),
\end{equation}
and in positive degree
\begin{equation}
\label{eq:forest}
 H^k(I)=\bigoplus_{\substack{\Fcal=\{S_v\}\text{ disjoint subsets of }I\\
 q_v>0,\ \sum_vq_v=k}}\ \bigotimes_v\Ecal^{q_v}(S_v),
\end{equation}
the isomorphisms being the products of pulled-back primitives.
\end{proposition}

\begin{proof}
\ref{fo1} By Lemma~\ref{lem:partition-ops}, the algebra with basis $\Pi(I)$ and product
$\wedge$ acts on $H(I)$ through the operators $E_\pi$. For $\tau\in\Pi(I)$ the linear
map $\chi_\tau$ to $\Q$ with $\chi_\tau(\pi)=1$ if $\tau\le\pi$, and $\chi_\tau(\pi)=0$
otherwise, is multiplicative. These maps are linearly independent, by triangularity, so
they identify the algebra with a product of copies of $\Q$. By M\"obius inversion,
$\chi_\tau$ takes the value $\delta_{\tau\pi}$ on
$\sum_{\sigma\le\pi}\mu(\sigma,\pi)\,\sigma$. So these elements are the coordinate
idempotents, and \ref{fo1} follows.

\ref{fo2} By \ref{fo1}, $\varepsilon_{\hat1}$ is the projection onto the common kernel
of the operators $E_\sigma$ with $\sigma\ne\hat1$. Every such $\sigma$ refines a
partition $\tau$ with two blocks, and $E_\sigma=E_\sigma E_\tau$, so it suffices to
consider partitions with two blocks. If $\tau=\{A,B\}$ with $|A|,|B|\ge2$, then
$\rho_\tau=g_{A,B}\circ(f_A,f_B)$ and $(f_A,f_B)\circ g_{A,B}=\id$; so $(f_A,f_B)^*$ is
injective, and $\ker E_\tau=\ker\Delta_{A,B}$. In the same way,
$\ker E_\tau=\ker\kappa_i^*$ if $\{i\}$ is a block of $\tau$. Hence the common kernel is
$\Ecal(I)$. The interval above $\sigma$ is the lattice of partitions of the set of
blocks of $\sigma$, whose M\"obius number is $(-1)^{|\sigma|-1}(|\sigma|-1)!$.

\ref{fo3} This is clear for $\pi=\hat1$. Let $\pi\ne\hat1$, and put
$q_\pi=(f_B)_{B\in\Fcal_\pi}\colon\Pcal(I)\to\prod_{B\in\Fcal_\pi}\Pcal(B)$ and
$g_\pi=h_{\Fcal_\pi}(\ast,\cdot)$. Then $\rho_\pi=g_\pi q_\pi$, and $q_\pi g_\pi=\id$ by
Proposition~\ref{prop:inputs}\ref{in2}. So $q_\pi^*$ is an isomorphism of
$\bigotimes_{B\in\Fcal_\pi}H(B)$ onto $E_\pi H(I)$. For $\sigma\le\pi$ the argument of
Lemma~\ref{lem:partition-ops} shows that $f_B\circ\rho_\sigma$ is homotopic to
$\rho_{\sigma|B}\circ f_B$ for every $B\in\Fcal_\pi$, where $\sigma|B$ is the partition
of $B$ into blocks of $\sigma$; hence
$E_\sigma q_\pi^*=q_\pi^*\circ\bigotimes_BE_{\sigma|B}$. The interval below $\pi$ is the
product of the lattices $\Pi(B)$, and M\"obius functions are multiplicative. Therefore
$\varepsilon_\pi q_\pi^*=q_\pi^*\circ\bigotimes_BP_B$. Since
$\varepsilon_\pi=\varepsilon_\pi E_\pi$, it follows from \ref{fo2} that
$\varepsilon_\pi H(I)=\varepsilon_\pi q_\pi^*\bigl(\bigotimes_BH(B)\bigr)
=q_\pi^*\bigl(\bigotimes_B\Ecal(B)\bigr)$.

For $|B|\ge2$ the space $\Ecal(B)$ is zero in degree zero, where $\kappa_i^*$ is an
isomorphism. A partition $\pi$ is determined by the family $\Fcal_\pi$ of disjoint
subsets, so $\sum_\pi\varepsilon_\pi=\id$ and \ref{fo3} give \eqref{eq:forest}; the
partition into singletons accounts for the constants. By \ref{fo1},
$p_i\varepsilon_\pi$ is $\varepsilon_\pi$ if $\{i\}$ is a block of $\pi$, and zero
otherwise. So $\Pi_I=\prod_i(1-p_i)$ is the sum of the $\varepsilon_\pi$ over the
partitions $\pi$ without singletons, which gives \eqref{eq:normalized-forest}, since
$\Ecal(\{i\})=0$.
\end{proof}

Unused labels carry no positive factor in \eqref{eq:forest}, and the empty family
is the unit. The decomposition \eqref{eq:forest} proves the independence of
products of classes with disjoint supports; overlapping products may be
primitive, may vanish, and may satisfy relations.

\begin{remark}
\label{rem:koszul}
On $\Dcal(I)$ the operator $E_\pi$ is $\mu_\pi\Delta_\pi$, the iterated coproduct followed
by the product, if $\pi$ has no singletons, and zero otherwise. So $P_I$ is the first
Eulerian idempotent of the Hopf monoid $\Dcal$, and \eqref{eq:normalized-forest} says that
$\Dcal$ is the free commutative monoid on its primitives. For connected commutative and
cocommutative Hopf monoids in species of vector spaces, these are theorems of Aguiar and
Mahajan \cite[Cor.~101 and Thm.~118]{AguiarMahajan}. Here $\Dcal$ is graded, and for
$n\equiv0,1\pmod4$ it has classes of odd degree, beginning with the critical class, so
that the Koszul sign rule enters. The proof above needs no discussion of signs, because
the operators $E_\pi$ are induced by maps of spaces. The signs appear only when the
factors of $\bigotimes_{B\in\pi}\Ecal(B)$ are permuted: this unordered tensor product is
formed with the Koszul sign rule, like the cup products that it parametrizes. No exterior
powers occur, since the blocks of a partition are pairwise distinct.
\end{remark}

\subsection{Direct images under the blow-down}
\label{sec:leray}

We begin with the restriction of a primitive class along a gluing with a fixed
parent.

\begin{lemma}
\label{lem:fixed-parent}
Let $\Fcal=\{C_c\}$ be a family of disjoint subsets of $I$ with $|C_c|\ge2$, let
$\pi$ be a point of the parent factor of $Z_\Fcal$, and put
$\psi=h_\Fcal(\pi,\cdot)\colon\prod_c\Pcal(C_c)\to\Pcal(I)$. Let $T\subseteq I$ and
$y\in \Ecal(T)$. Then $\psi^*f_T^*y=\pr_c^*f_T^*y$ if $T\subseteq C_c$ for some $c$, and
$\psi^*f_T^*y=0$ otherwise.
\end{lemma}

\begin{proof}
By Proposition~\ref{prop:inputs}\ref{in2}, applied to each new edge, $f_T\circ\psi$
is the gluing, at a fixed point $\pi_T$ obtained from $\pi$ by forgetting, of the
children $\Pcal(T\cap C_c)$ with $|T\cap C_c|\ge2$, composed with the forgetful
maps of these children. The inputs of the parent of this gluing are one node
for each such child, and the remaining labels of $T$, which we call external; a
label that is alone in its child $C_c$ renames the node of $C_c$ and is
external. If $T\subseteq C_c$, the parent is unstable and
$f_T\circ\psi=f_T\circ\pr_c$. Otherwise the parent has at least two inputs, and
by Lemma~\ref{lem:HP} we may move $\pi_T$ to a binary root. If there is an
external label $i$, we move $\pi_T$ to the point at which everything except $i$
collides; then $f_T\circ\psi$ factors up to homotopy through $\kappa_i$. If
not, there are at least two children, and we move $\pi_T$ to a point splitting
them into two nonempty groups; then $f_T\circ\psi$ factors up to homotopy
through $g_{T_1,T_2}$ with $T=T_1\sqcup T_2$ and $T_1,T_2\ne\varnothing$. In
both cases the pullback of $y$ vanishes.
\end{proof}

\begin{theorem}
\label{thm:coeff}
Let $n\ge2$, let $I$ be a rooted input set, and let $q>0$. There is an isomorphism of
sheaves
\begin{equation}
\label{eq:sheaf}
 R^qb_{I*}\Q\cong
 \bigoplus_{\substack{\Fcal=\{S_v\}\ne\varnothing\text{ disjoint}\\m-t+h\ge2}}
 \Q_{X_\Fcal}\otimes V_\Fcal^q,\qquad
 V_\Fcal^q=\bigoplus_{\substack{q_v>0\\\sum q_v=q}}\bigotimes_v\Ecal^{q_v}(S_v),
\end{equation}
the constant sheaf on each closed flat being extended by zero.
\begin{enumerate}[label=\textup{(\alph*)},leftmargin=*]
\item \label{co1} The edge map $H^q(\Pcal(I))\to H^0(K_{n,m-1};R^qb_{I*}\Q)$ sends a forest
product $\prod_vf_{S_v}^*y_v$ to the section $1\otimes\bigotimes_vy_v$ of the
$\Fcal$-summand. In particular, every global section of $R^qb_{I*}\Q$ lifts to
$H^q(\Pcal(I))$.
\item \label{co2} The projection onto the $\Fcal$-summand is the composite $\Phi_\Fcal$ of
pullback along $h_\Fcal$, the proper K\"unneth isomorphism, projection to the component
of fiber degree zero along the parent, and $\bigotimes_vP_{S_v}$.
\end{enumerate}
\end{theorem}

\begin{proof}
Put $K=K_{n,m-1}$ and $b=b_I$.

\emph{Step 1: Sections.} For $\Fcal$ as in \eqref{eq:sheaf} and $y=\bigotimes_vy_v$ in
$V_\Fcal^q$, let $y_\Fcal=\prod_vf_{S_v}^*y_v\in H^q(\Pcal(I))$ be the forest product, and
let $s_y\in H^0(K;R^qb_*\Q)$ be its image under the edge map. By proper base change, the
stalk of $R^qb_*\Q$ at $Q\in K$ is $H^q(b^{-1}(Q))$, and the value of $s_y$ at $Q$ is the
restriction of $y_\Fcal$ to $b^{-1}(Q)$.

\emph{Step 2: Supports.} Let $Q\in K$. By \eqref{eq:fiber}, $b^{-1}(Q)$ is the image of
$\prod_B\Pcal(B)$, the product over the blocks $B$ of $\rho(Q)$ with $|B|\ge2$, under a
gluing map $\psi$ with a fixed parent. We apply Lemma~\ref{lem:fixed-parent} to each
factor of $y_\Fcal$. If $Q\in X_\Fcal$, that is, if every $S_v$ is contained in a block
$B(v)$ of $\rho(Q)$, then $\psi^*y_\Fcal=\prod_v\pr_{B(v)}^*f_{S_v}^*y_v$. If
$Q\notin X_\Fcal$, then $\psi^*y_\Fcal=0$. So the section $s_y$ vanishes outside the
closed flat $X_\Fcal$, and it defines a morphism of sheaves $\Q_{X_\Fcal}\to R^qb_*\Q$.
These morphisms depend linearly on $y$, and together they give a morphism
\[
\Psi\colon\bigoplus_\Fcal\Q_{X_\Fcal}\otimes V_\Fcal^q\longrightarrow R^qb_*\Q .
\]

\emph{Step 3: Stalks.} By the K\"unneth theorem and \eqref{eq:forest}, applied to the
blocks of $\rho(Q)$, the stalk $H^q\bigl(\prod_B\Pcal(B)\bigr)$ is the direct sum of the
spaces $V_\Fcal^q$ over the nonempty families $\Fcal$ of disjoint subsets that are each
contained in a block of $\rho(Q)$, that is, over the families with $Q\in X_\Fcal$, and
$V_\Fcal^q$ is embedded by $y\mapsto\prod_v\pr_{B(v)}^*f_{S_v}^*y_v$. By Step 2, this is
the map induced by $\Psi$ on stalks at $Q$. So $\Psi$ is an isomorphism on every stalk.

\emph{Step 4: Conclusion.} Hence $\Psi$ is an isomorphism of sheaves. Since the flats
$X_\Fcal\cong K_{n,a-1}$ are connected, the global sections of the $\Fcal$-summand are the
sections $s_y$, which proves \ref{co1}. For \ref{co2}, recall that $h_\Fcal$ lies over
$\iota_\Fcal$, by Proposition~\ref{prop:inputs}\ref{in4}, so that pullback along it is a
morphism from $R^qb_*\Q$ to $\iota_{\Fcal*}R^q(b_{\mathrm{par}}\circ\pr_1)_*\Q$. By the
proper K\"unneth isomorphism \cite{Bredon}, the latter is the direct sum over
$q'+q''=q$ of the sheaves $\iota_{\Fcal*}R^{q'}b_{\mathrm{par}*}\Q\otimes
H^{q''}\bigl(\prod_v\Pcal(S_v)\bigr)$, and $R^0b_{\mathrm{par}*}\Q=\Q$ since the fibers are
connected. So $\Phi_\Fcal$ is a morphism of sheaves to $\Q_{X_\Fcal}\otimes V_\Fcal^q$. On
stalks at $Q\in X_\Fcal$ it is $x\mapsto\bigl(\bigotimes_vP_{S_v}\bigr)\psi_\Fcal^*x$, where
$\psi_\Fcal=h_\Fcal(\pi,\cdot)$ and $\pi$ is any point of the parent fiber over $Q$. Let
$\Fcal'=\{T_w\}$ be a family with $Q\in X_{\Fcal'}$, and let $y=\bigotimes_wy_w$ be in
$V_{\Fcal'}^q$. By Lemma~\ref{lem:fixed-parent}, $\psi_\Fcal^*y_{\Fcal'}$ is zero unless
every $T_w$ is contained in some $S_v$, and then it is
$\bigotimes_v\prod_{T_w\subseteq S_v}f_{T_w}^*y_w$. By
Proposition~\ref{prop:forest}\ref{fo1},\,\ref{fo3}, the projector $P_{S_v}$ annihilates
the factor at $v$ unless $S_v$ itself is the only $T_w$ contained in $S_v$. So
$\Phi_\Fcal(y_{\Fcal'})$ is $y$ if $\Fcal'=\Fcal$, and zero otherwise.
\end{proof}

By \eqref{eq:sheaf} and \eqref{eq:flat}, the $E_2$ term of the Leray spectral
sequence of $b_I$ is
\begin{equation}
\label{eq:E2}
 E_2^{p,0}=H^p(K_{n,m-1}),\qquad
 E_2^{p,q}=\bigoplus_{\Fcal\ne\varnothing}H^p(K_{n,a-1})\otimes V_\Fcal^q\quad(q>0),
\end{equation}
with $a=m-t+h$ as in \eqref{eq:flat}.

\section{Degeneration: Proof of Theorem G}
\label{sec:degeneration}

By \eqref{eq:E2}, the additive structure of $H(I)$ is known once the differentials of
the Leray spectral sequence of $b_I$ are. In this section we show that they all vanish.

\begin{theorem}
\label{thm:degeneration}
Let $n\ge2$. For every rooted input set $I$, the Leray spectral sequence of
$b_I\colon\Pcal(I)\to K_{n,|I|-1}$ degenerates at $E_2$, and
$b_I^*\colon\widetilde H^*(K_{n,|I|-1})\to H^*(\Pcal(I))$ is injective.
\end{theorem}

In \S\ref{subsec:reduction} we reduce degeneration to the injectivity of the maps
$b_I^*$. For even $n$ the theorem is proved in \S\ref{subsec:even-degeneration},
using that the Gram classes restrict surjectively to the coincidence flats. For odd
$n$ the positive classes restrict to zero on every proper flat, and a different
argument is needed; it is given in \S\ref{subsec:odd-degeneration}. In
\S\ref{subsec:primitive-trees} we deduce Theorem~\ref{thmG}.

\begin{remark}
\label{rem:parity}
For $n\equiv2,3\pmod4$ there is a shorter proof. All Gram degrees are then even by
\eqref{eq:parity}. By induction on $|I|$, the spaces $\Ecal(S)$ with $S\subsetneq I$ are
concentrated in even degrees, so $E_2^{p,q}=0$ unless $p$ and $q$ are both even, by
Theorem~\ref{thmF} and \eqref{eq:E2}. A differential $d_r$ changes the column by $r$ and
the row by $1-r$, one of which is odd; so all differentials vanish, and $H(I)$ is
concentrated in even degrees.
\end{remark}

\subsection{Reduction to injectivity}
\label{subsec:reduction}

\begin{proposition}
\label{prop:reduction}
Let $n\ge2$, let $I$ be a rooted input set with $m=|I|$, and suppose that the Leray
spectral sequences of the blow-downs $b_J$ degenerate at $E_2$ for all $J$ with $|J|<m$.
\begin{enumerate}[label=\textup{(\alph*)},leftmargin=*]
\item \label{rd1} No differential of the Leray spectral sequence of $b_I$ leaves column zero.
\item \label{rd2} Every differential whose target lies in a positive row vanishes.
\item \label{rd3} The spectral sequence degenerates at $E_2$ if and only if
$b_I^*\colon\widetilde H^*(K_{n,m-1})\to H^*(\Pcal(I))$ is injective.
\end{enumerate}
\end{proposition}

\begin{proof}
\ref{rd1} By Theorem~\ref{thm:coeff}\ref{co1}, the edge map $H^q(\Pcal(I))\to E_2^{0,q}$
is surjective, so $E_\infty^{0,q}=E_2^{0,q}$.

\ref{rd2} We argue by induction on the page $r\ge2$, and assume that the assertion holds
on the earlier pages. Then nothing has been divided out in the positive rows, so that
$E_r^{p,q}\subseteq E_2^{p,q}$ for $q>0$. Let $x\in E_r^{p,q}$ with $q-r+1>0$, so that
$d_rx\in E_r^{p+r,q-r+1}\subseteq E_2^{p+r,q-r+1}$. Fix a family $\Fcal_0$
as in \eqref{eq:sheaf}, with $a_0=m-t_0+h_0<m$, and put
$b''=b_{\mathrm{par}}\circ\pr_1\colon Z_{\Fcal_0}\to K_{n,a_0-1}$. The commutative
square $b_I\circ h_{\Fcal_0}=\iota_{\Fcal_0}\circ b''$ of
Proposition~\ref{prop:inputs}\ref{in4} induces a morphism of Leray spectral sequences
$\Theta_r\colon E_r(b_I)\to E_r(b'')$, and on $E_2$ the map induced by
$\Phi_{\Fcal_0}$ is $\lambda\circ\Theta_2$, by Theorem~\ref{thm:coeff}\ref{co2}, where
$\lambda$ is induced by
projection to the K\"unneth component of fiber degree zero along the parent,
followed by $\bigotimes_vP_{S_v}$. The spectral sequence of $b''$ is that of
$b_{\mathrm{par}}$ tensored with $H^*\bigl(\prod_v\Pcal(S_v)\bigr)$, which
degenerates by hypothesis. Hence $E_r(b'')=E_2(b'')$, the map $\Theta_r$ is the
restriction of $\Theta_2$ on the positive rows of $E_r(b_I)$, and
\[
 \Phi_{\Fcal_0}(d_rx)=\lambda\,\Theta_r(d_rx)=\lambda\,d_r^{b''}\Theta_r(x)=0 .
\]
Since $\bigoplus_{\Fcal_0}\Phi_{\Fcal_0}$ is injective on the positive rows by
Theorem~\ref{thm:coeff}, $d_rx=0$.

\ref{rd3} By \ref{rd1} and \ref{rd2}, only differentials from a positive column and a
positive row to the bottom row remain. The bottom row $E_2^{*,0}=H^*(K_{n,m-1})$ consists
of permanent cycles and $E_\infty^{*,0}$ is the image of $b_I^*$, so these
differentials vanish if and only if $b_I^*$ is injective.
\end{proof}

\subsection{Even \texorpdfstring{$n$}{n}}
\label{subsec:even-degeneration}
We use that the Leray spectral sequence is multiplicative: the product on
$E_2^{p,q}=H^p(X;R^qf_*\Q)$ is induced by the cup product and by the
multiplication of $R^*f_*\Q$, and the differentials are derivations
\cite{Bredon}.

\begin{lemma}
\label{lem:criterion}
Let $f\colon Y\to X$ be a continuous map of compact spaces with
$R^0f_*\Q=\Q_X$, and suppose that for every $q>0$ there is an isomorphism of
sheaves
\[
 R^qf_*\Q\cong\bigoplus_\lambda(i_\lambda)_*\Q_{Z_\lambda}\otimes V_\lambda^q,
\]
a finite sum, where each $i_\lambda\colon Z_\lambda\hookrightarrow X$ is the
inclusion of a connected closed subspace and each $V_\lambda^q$ is a
finite-dimensional vector space. Assume that every restriction
$i_\lambda^*\colon H^*(X)\to H^*(Z_\lambda)$ is surjective, and that every edge
map $H^q(Y)\to H^0(X;R^qf_*\Q)$ is surjective. Then the Leray spectral sequence
of $f$ degenerates at $E_2$, every class of $E_2=E_\infty$ is a sum of products
of a class of the bottom row and a class of column zero, and
$f^*\colon H^*(X)\to H^*(Y)$ is injective.
\end{lemma}

\begin{proof}
The bottom row is $E_2^{*,0}=H^*(X)$, and for $q>0$,
$E_2^{p,q}\cong\bigoplus_\lambda H^p(Z_\lambda)\otimes V_\lambda^q$. The product of
$\alpha\in E_2^{p,0}$ with a class of $E_2^{0,q}$ is the cup product
$H^p(X;\Q)\otimes H^0(X;R^qf_*\Q)\to H^p(X;R^qf_*\Q)$, which is natural in the
coefficient sheaf, and every isomorphism of sheaves of $\Q$-vector spaces is
compatible with it. On a summand $(i_\lambda)_*\Q_{Z_\lambda}\otimes V_\lambda^q$
it is restriction to $Z_\lambda$ followed by cup product:
\[
 \alpha\cdot(\eta\otimes v)=(i_\lambda^*\alpha\smile\eta)\otimes v .
\]
Let $s_{\lambda,v}\in E_2^{0,q}$ be the section $1\otimes v$ of the
$\lambda$-summand, extended by zero; here we use that $Z_\lambda$ is connected.
For $\eta\in H^p(Z_\lambda)$, choose $\alpha\in H^p(X)$ with
$i_\lambda^*\alpha=\eta$; then $\eta\otimes v=\alpha\cdot s_{\lambda,v}$. So every
class of $E_2$ is a sum of products of a bottom-row class and a column-zero class.
A bottom-row class is a cycle for every $d_r$, since $d_r$ maps $E_r^{p,0}$ to
$E_r^{p+r,1-r}=0$. A column-zero class is a permanent cycle, since
$E_\infty^{0,q}$ is the image of the edge map, which is all of $E_2^{0,q}$ by
assumption. As the differentials are derivations, $d_2=0$; then $E_3=E_2$ as
algebras, the same argument gives $d_3=0$, and inductively all differentials
vanish. Finally, $f^*$ is the edge homomorphism
$H^*(X)=E_2^{*,0}\to E_\infty^{*,0}\subseteq H^*(Y)$, which is injective since no
differential reaches the bottom row.
\end{proof}

\begin{proof}[Proof of Theorem~\ref{thm:degeneration} for even $n$]
We apply Lemma~\ref{lem:criterion} to $b_I$. We have $R^0b_{I*}\Q=\Q$, the fibers being
connected. By Theorem~\ref{thm:coeff}, $R^qb_{I*}\Q$ is, for $q>0$, a finite sum of
constant sheaves on the closed flats $X_\Fcal\cong K_{n,a-1}$, which are connected,
tensored with finite-dimensional vector spaces, and the edge maps are surjective. For
$\Fcal\ne\varnothing$, the flat $X_\Fcal$ is the image of the normalized Gram embedding
from the proper subspace $N_\Fcal^\perp$, so the restriction
$H^*(K_{n,m-1})\to H^*(X_\Fcal)$ is surjective by Theorem~\ref{thmF}\ref{tF5}, since $n$
is even.
\end{proof}

\begin{corollary}
\label{cor:gram-generation}
Let $n\ge2$ be even. For every rooted input set $I$, the algebra
$H^*(\Pcal(I);\Q)$ is generated by the classes
\[
 f_T^*b_T^*\gamma,\qquad T\subseteq I,\quad |T|\ge2,\quad
 \gamma\in\widetilde H^*(K_{n,|T|-1}),
\]
where $f_I=\id$.
\end{corollary}

\begin{proof}
We argue by induction on $|I|$, the case $|I|=2$ being clear. By the proof above and
Lemma~\ref{lem:criterion}, every class
of $E_\infty^{p,q}=E_2^{p,q}$ with $q>0$ is a sum of products $\alpha\cdot s$, with
$\alpha\in H^p(K_{n,m-1})$ and $s\in E_2^{0,q}$ a section supported on a flat
$X_\Fcal$, $\Fcal=\{S_v\}$. By Theorem~\ref{thm:coeff}\ref{co1}, such a section lifts to a
forest product $y=\prod_vf_{S_v}^*y_v$ with $y_v\in \Ecal(S_v)$ and $S_v\subsetneq I$.
By induction, each $y_v$ lies in the subalgebra of $H(S_v)$ generated by the
classes $f_T^*b_T^*\gamma$ with $T\subseteq S_v$, and since forgetful maps
compose, $f_{S_v}^*y_v$ lies in the corresponding subalgebra of $H(I)$. The class
$b_I^*\alpha\cdot y$ lies in the $p$th step of the Leray filtration and represents
$\alpha\cdot s$ in $E_\infty^{p,q}$, and the bottom row is represented by the
Gram classes $b_I^*\alpha$. So the subalgebra generated by the classes in question
maps onto every graded piece of the Leray filtration, which is finite in each
degree, and it is therefore all of $H(I)$.
\end{proof}

For even $n$, Corollary~\ref{cor:gram-generation} shows that the restriction
$H^{>0}(\Mqt{\ell}{n};\Q)\to H^*(\Mqt{\ell}{n-1};\Q)$ along the embedding of
Proposition~\ref{prop:spanclosure} is zero, where for $n=2$ the target is
$H^*(\Mq_{0,\ell}(\R);\Q)$. Indeed, these embeddings commute with the forgetful
maps and with the rooted blow-downs, which for the smaller space take values in
$K_{n-1,\ell-2}\subseteq K_{n,\ell-2}$, so every generator $f_T^*b_T^*\gamma$
restricts to zero by Theorem~\ref{thmF}\ref{tF3}. For odd $n$ the same argument applies to
the subalgebra generated by the classes $f_T^*b_T^*\gamma$, but in general this subalgebra
is smaller than $H(I)$: for $n=3$ it does not contain the class $\nu$ of
Proposition~\ref{prop:nu}.

\subsection{Odd \texorpdfstring{$n$}{n}}
\label{subsec:odd-degeneration}
For odd $n$, Lemma~\ref{lem:criterion} does not apply to $b_I$, since positive classes of
$K_{n,m-1}$ restrict to zero on every proper flat, by Theorem~\ref{thmF}\ref{tF5}. It does
apply to the restriction of $b_I$ to the forms of rank at most $n-1$, because $n-1$ is
even. Over the forms of rank $n$ we use instead a push-forward in cohomology, which exists
because $b_I$ is a homeomorphism away from subsets of codimension at least two.

\begin{lemma}
\label{lem:pushforward}
Let $f\colon Y\to X$ be a proper map from a finite-dimensional, locally compact,
metrizable space to a topological manifold of dimension $N$. Let $X^\circ\subseteq X$ be an
open subset such that $f$ restricts to a homeomorphism $f^{-1}(X^\circ)\to X^\circ$, and
such that $X\setminus X^\circ$ and $f^{-1}(X\setminus X^\circ)$ have dimension at most
$N-2$. Then there is a unique morphism $\epsilon_f\colon Rf_*\Q_Y\to\Q_X$ in the derived
category of sheaves on $X$ whose restriction to $X^\circ$ is inverse to the canonical
isomorphism $\Q_{X^\circ}\to Rf_*\Q_Y|_{X^\circ}$. It is a left inverse of the canonical
morphism $\Q_X\to Rf_*\Q_Y$.
\end{lemma}

\begin{proof}
Let $o$ be the orientation local system of $X$, so that $\Q_X\cong\omega_X\otimes o[-N]$,
where $\omega$ denotes dualizing complexes. Since $f$ is proper, Verdier duality gives
\[
 \Hom(Rf_*\Q_Y,\Q_X)\cong\Hom(\Q_Y,f^!\Q_X)\cong H^{-N}(Y;\omega_Y\otimes f^*o)
 \cong H^N_c(Y;f^*o)^\vee ,
\]
and these isomorphisms are compatible with restriction to open subsets of $X$. By the
hypothesis on dimensions and the exact sequence of the closed subset
$f^{-1}(X\setminus X^\circ)$, extension by zero is an isomorphism
$H^N_c(f^{-1}(X^\circ);f^*o)\cong H^N_c(Y;f^*o)$. So restriction to $X^\circ$ is a bijection
between these groups of morphisms, which gives existence and uniqueness. The same
argument for the identity map of $X$ shows that an endomorphism of $\Q_X$ is the identity
if its restriction to $X^\circ$ is; this gives the last assertion.
\end{proof}

For $y\in H^q(Y)=H^q(X;Rf_*\Q)$, let $f_!y\in H^q(X)$ be the image of $y$ under
$\epsilon_f$, and define $f_!\colon H^*_c(Y)\to H^*_c(X)$ in the same way. A class $y$ of
degree $q$ is a morphism $\Q_X\to Rf_*\Q_Y[q]$, and composing it with
$\epsilon_f$ gives cup product with $f_!y$; hence
\begin{equation}
\label{eq:projection}
 f_!(f^*\alpha\cdot y)=\alpha\cdot f_!y\qquad(\alpha\in H^*_c(X)),\qquad f_!f^*=\id .
\end{equation}
By uniqueness, $f_!$ commutes with restriction to open subsets of $X$ and with pullback
along locally trivial bundles $X_1\to X$ whose fibers are manifolds, and over $X^\circ$ it
is the inverse of $f^*$.

\begin{proposition}
\label{prop:pushforward-zero}
Let $n\ge3$ be odd, and let $I$ be a rooted input set with $m=|I|\ge n+1$. Let
$R=K_{n,m-1}\setminus K_{n-1,m-1}$ be the set of forms of rank $n$, let $U=b_I^{-1}(R)$,
and let $b_U\colon U\to R$ be the restriction of $b_I$. Then $b_U$ satisfies the
hypotheses of Lemma~\ref{lem:pushforward}, with $R^\circ$ the set of forms in $R$ without
coincidences, and
\[
 b_{U!}(y|_U)=0\qquad\text{for every }y\in H^q(\Pcal(I)),\ q>0 .
\]
\end{proposition}

\begin{proof}
Let $\mathcal S$ be the unit sphere of the Euclidean space $\Hom(W_I,\R^n)$, of dimension
$n(m-1)-1$. A point $g\in\mathcal S$ is a centered configuration $(y_i)_{i\in I}$ in $\R^n$,
with $g(e_i-e_j)=y_i-y_j$, and $g\mapsto|g(\cdot)|^2$ induces a homeomorphism
$\mathcal S/\O(n)\cong K_{n,m-1}$. The group $\O(n)$ acts freely on the open subset
$\mathcal S^{(n)}$ of surjective maps, so $R=\mathcal S^{(n)}/\O(n)$ is a smooth manifold.

\emph{Dimensions.} By \eqref{eq:dim}, $\dim\Pcal(S)\le n(|S|-2)$ for $|S|\ge2$, since the
dimension is zero for $|S|=2$ and grows by at most $n$ with each input. Let
$\Fcal=\{S_v\}$ be nonempty, with $a=m-t+h\ge2$ as in \eqref{eq:flat}. The configurations
in $\mathcal S$ whose sets of coinciding points are the $S_v$ form a subset of dimension
$n(a-1)-1=\dim\mathcal S-n(t-h)$, and by \eqref{eq:fiber} the fibers of $b_I$ over the
corresponding forms have dimension at most $\sum_vn(|S_v|-2)=n(t-2h)$. Over these forms
$b_I$ is a product projection: by Proposition~\ref{prop:inputs}\ref{in2}--\ref{in4}, their
preimage is the image under $h_\Fcal$ of the product of the set of stars of the parent, on
which $b_{\mathrm{par}}$ is a homeomorphism, with $\prod_v\Pcal(S_v)$. So the pullback
\[
 \widetilde b\colon\widetilde{\Pcal}\coloneqq\mathcal S\times_{K_{n,m-1}}\Pcal(I)
 \longrightarrow\mathcal S
\]
of $b_I$ is a homeomorphism over the configurations of distinct points, and the closed
subsets of $\mathcal S$ and of $\widetilde{\Pcal}$ that lie over the other configurations have
dimension at most $\dim\mathcal S-n$. The same holds for $b_U$, which is the quotient of
$\widetilde b|_{\mathcal S^{(n)}}$ by a free action of $\O(n)$. This proves the first
assertion.

\emph{Borel construction.} Fix a large integer $M$, and let $E$ be the Stiefel manifold of
orthonormal $n$-frames in $\R^M$. It is a closed manifold, highly connected for large $M$,
on which $\O(n)$ acts freely with quotient $\Gr(n,\R^M)$. Put
\[
 X=\mathcal S\times_{\O(n)}E,\qquad Y=\widetilde{\Pcal}\times_{\O(n)}E,\qquad
 f\colon Y\to X,
\]
where $f$ is induced by $\widetilde b$. These are bundles over $\Gr(n,\R^M)$ with fibers
$\mathcal S$ and $\widetilde{\Pcal}$. So $X$ is a closed manifold, and by the dimension count
$f$ satisfies the hypotheses of Lemma~\ref{lem:pushforward}, with $X^\circ$ the set of
points without coincidences. Let $\pr\colon Y\to\Pcal(I)$ be the projection, and put
$z=f_!(\pr^*y)\in H^q(X)$.

The open subset $X^{(n)}=\mathcal S^{(n)}\times_{\O(n)}E$ of $X$ is a bundle
$\theta\colon X^{(n)}\to R$ with fiber $E$, and over it $f$ is the pullback of $b_U$ along
$\theta$. Hence $z|_{X^{(n)}}=\theta^*b_{U!}(y|_U)$. Since $\theta^*$ is injective in
degrees at most $\dim R$ for large $M$, it suffices to show that $z=0$.

We may assume that $q\le\dim R=\dim\mathcal S-\binom n2$. The bundle
$\chi\colon X\to\Gr(n,\R^M)$ has the sphere $\mathcal S$ as its fiber, so $\chi^*$ is an
isomorphism in degree $q<\dim\mathcal S$, and $z=\chi^*\varphi$ with
$\varphi\in H^q(\Gr(n,\R^M))$; for large $M$ this group is $H^q(B\O(n))$. Since $n$ is
odd, a maximal torus $T$ of $\SO(n)$ fixes a line in $\R^n$. Let $g_0\in\mathcal S$ be a
configuration of $m$ distinct points on this line. It has rank one and no coincidences,
so that $[g_0,e]\in X^\circ\setminus X^{(n)}$ for every $e$. Then $[e]\mapsto[g_0,e]$ is a
well-defined map $\tau\colon E/T\to X^\circ$, and $\chi\tau\colon E/T\to E/\O(n)$ is the
projection. For large $M$ it induces in degree $q$ the restriction
$H^q(B\O(n))\to H^q(BT)$, which is injective \cite[\S15]{MS}. Over $X^\circ$ the map $f$ is a
homeomorphism and $f_!$ is the inverse of $f^*$, so
$\tau^*z=(\pr\circ f^{-1}\circ\tau)^*y$. The map $\pr\circ f^{-1}\circ\tau$ is constant:
its value is the star given by $g_0$. As $q>0$, we get $\tau^*\chi^*\varphi=\tau^*z=0$.
Hence $\varphi=0$, and $z=0$.
\end{proof}

\begin{proof}[Proof of Theorem~\ref{thm:degeneration} for odd $n$]
By Proposition~\ref{prop:reduction}\ref{rd3} and induction on $m=|I|$, it suffices to show
that $b=b_I$ induces an injective map on $\widetilde H^*(K_{n,m-1})$. For $m\le n+1$ the
space $K_{n,m-1}$ is contractible. Let $m\ge n+2$, and put $K=K_{n,m-1}$ and
$K'=K_{n-1,m-1}$. Let $R$, $U$, and $b_U$ be as in
Proposition~\ref{prop:pushforward-zero}, and let $b'\colon\Pcal'\to K'$ be the
restriction of $b$ to $\Pcal'=b^{-1}(K')$.

\emph{Step 1. The group $H^*(\Pcal')$ is spanned by the products
$b'^*\gamma\cdot y|_{\Pcal'}$, with $\gamma\in H^*(K')$ and $y\in H^*(\Pcal(I))$.} By
proper base change, $R^qb'_*\Q$ is the restriction of $R^qb_*\Q$ to $K'$. By
Theorem~\ref{thm:coeff} it is, for $q>0$, the sum of the sheaves
$\Q_{X_\Fcal\cap K'}\otimes V_\Fcal^q$. The space $X_\Fcal\cap K'$ is the image of the
normalized Gram embedding $K_{n-1,a-1}\to K_{n-1,m-1}$. So it is connected and, since
$n-1\ge2$ is even, the restriction $H^*(K')\to H^*(X_\Fcal\cap K')$ is surjective, by
Theorem~\ref{thmF}\ref{tF5}. A global section of $R^qb'_*\Q$ is the restriction of a
global section of $R^qb_*\Q$, so it lifts to the restriction of a class
$y\in H^q(\Pcal(I))$, by Theorem~\ref{thm:coeff}\ref{co1}. By Lemma~\ref{lem:criterion},
applied to $b'$, the Leray spectral sequence of $b'$ degenerates, and every class in it is
a sum of products of a class $\gamma$ of the bottom row and a section $s$. If $y$ lifts
$s$, then $b'^*\gamma\cdot y|_{\Pcal'}$ represents $\gamma\cdot s$. The claim follows by
induction on the Leray filtration.

\emph{Step 2. Injectivity.} We have $H^*(K,K')=H^*_c(R)$ and
$H^*(\Pcal(I),\Pcal')=H^*_c(U)$. Let $\delta$ denote the connecting homomorphisms of the
two pairs, and let $j^*\colon H^*_c(R)\to H^*(K)$ be the canonical map. Let $x\in H^k(K)$
with $k>0$ and $b^*x=0$. By Theorem~\ref{thmF}\ref{tF3}, $x$ restricts to zero on $K'$, so
$x=j^*\alpha$ for some $\alpha\in H^k_c(R)$. The image of $b_U^*\alpha\in H^k_c(U)$ in
$H^k(\Pcal(I))$ is $b^*x=0$. So $b_U^*\alpha=\delta\beta$ with
$\beta\in H^{k-1}(\Pcal')$, and by Step 1
$\beta=\sum_ib'^*\gamma_i\cdot y_i|_{\Pcal'}$ with homogeneous classes $y_i$. Since
$\delta$ is natural, and linear over $H^*(\Pcal(I))$,
\[
 b_U^*\alpha=\sum_i\delta(b'^*\gamma_i)\cdot y_i=\sum_ib_U^*(\delta\gamma_i)\cdot y_i|_U .
\]
We apply $b_{U!}$. By \eqref{eq:projection}, the left side becomes $\alpha$, and the right
side becomes $\sum_i\delta\gamma_i\cdot b_{U!}(y_i|_U)$, in which the terms with
$\deg y_i>0$ vanish by Proposition~\ref{prop:pushforward-zero}. The remaining $y_i$ are
constants, since $\Pcal(I)$ is connected. So $\alpha=\delta\gamma$ for some
$\gamma\in H^{k-1}(K')$, and $x=j^*\delta\gamma=0$.
\end{proof}

The proof uses twice that $n$ is odd: in Step 1, where $n-1$ must be even, and in
Proposition~\ref{prop:pushforward-zero}, where the torus must fix a line. For $n=1$, with
$\Mq_{0,\ell}(\R)$ in place of $\Pcal(I)$, the theorem fails: $\Mq_{0,\ell}(\R)$ is not
orientable for $\ell\ge5$ \cite{Dev}, so for even $\ell\ge6$ the fundamental class of
$K_{1,\ell-2}=\RP^{\ell-3}$ pulls back to zero. There the exceptional set of the
blow-down has codimension one.

\subsection{Primitives and trees}
\label{subsec:primitive-trees}

\begin{theorem}
\label{thm:tree}
Let $n\ge2$ and let $I$ be a rooted input set with $m=|I|$.
\begin{enumerate}[label=\textup{(\arabic*)},leftmargin=*]
\item \label{tr2} The primitives are exactly the classes that vanish on every fiber of $b_I$.
For the Leray filtration $L$ of $H(I)$, $\Ecal^k(I)=L^1H^k(I)$, and
\begin{equation}
\label{eq:primitive-gr}
 \gr^L\Ecal^k(I)=\widetilde H^k(K_{n,m-1})\oplus
 \bigoplus_{\substack{\Fcal=\{S_v\}\ne\varnothing,\ p>0\\p+\sum q_v=k}}
 \widetilde H^p(K_{n,m-t+h-1})\otimes\bigotimes_v\Ecal^{q_v}(S_v).
\end{equation}
\item \label{tr3} Refining this filtration gives Gram-decorated rooted trees: every vertex $v$
has a Gram type $(a_v,S'_v)$, where $a_v\ge n+2$ is its number of inputs, odd if $n$
is odd, and it contributes the degree $q(a_v,S'_v)$ and the representation
$\sigma_{a_v}$ of its input flags.
\end{enumerate}
\end{theorem}

\begin{proof}
\ref{tr2} Let $Q_i$, for $i\in I$, be the point of $K_{n,m-1}$ with blocks $\{i\}$ and
$I\setminus\{i\}$, and for $I=A\sqcup B$ with $|A|,|B|\ge2$, let $Q_{A,B}$ be the
point with blocks $A$ and $B$; the two-block flats are points for every $n$,
since $K_{n,1}$ is a point. By \eqref{eq:fiber},
\[
b_I^{-1}(Q_i)=\kappa_i\bigl(\Pcal(I\setminus\{i\})\bigr),\qquad
b_I^{-1}(Q_{A,B})=g_{A,B}\bigl(\Pcal(A)\times\Pcal(B)\bigr).
\]
Hence a class that vanishes on every fiber lies in $\Ecal^k(I)$. Conversely,
Lemma~\ref{lem:fixed-parent} with $T=I$ shows that every element of $\Ecal^k(I)$
vanishes on every fiber, because no block of $\rho(Q)$ contains $I$. Since
$E_\infty^{0,k}\subseteq E_2^{0,k}=H^0(K_{n,m-1};R^kb_{I*}\Q)$ embeds in the
product of the stalks, and the composite of the edge map with this embedding is
restriction to fibers, the kernel of the edge map is exactly
$L^1H^k(I)=\Ecal^k(I)$. By Theorem~\ref{thm:degeneration}, $\gr^LH(I)$ is given by
\eqref{eq:E2}, and its terms in positive columns are those of
\eqref{eq:primitive-gr}.

\ref{tr3} A permutation preserving every block of $\Fcal$ fixes the block
indicator vectors, hence acts trivially on $X_\Fcal$, while a permutation of the blocks
acts on $N_\Fcal^\perp$ with determinant equal to its sign. By
Theorem~\ref{thmF}\ref{tF4}, the Gram factor in \eqref{eq:primitive-gr} therefore
carries the representation $\sigma_a$ of its input flags. Iterating on the positive
child factors gives the tree filtration.
\end{proof}

Splitting the tree filtration equivariantly, with $X$ the singleton species in
degree zero and $\Gamma_n$ the species of Gram classes \eqref{eq:Gamma}, we obtain,
as species of graded representations with the Koszul sign rule,
\begin{equation}
\label{eq:species}
 \Ecal\cong\Gamma_n\circ(X+\Ecal).
\end{equation}
The splitting is noncanonical: tree coordinates are associated graded
coordinates, not a canonical set of cocycles.

\begin{proof}[Proof of Theorem~\ref{thmG}]
Part \ref{tG1} is \eqref{eq:support} together with Lemma~\ref{lem:hopf}. Part \ref{tG2} is
Theorem~\ref{thm:tree}\ref{tr2} together with \eqref{eq:forest}. Part \ref{tG3} is
\eqref{eq:species}.
\end{proof}

\section{Betti Numbers}
\label{sec:betti}

\subsection{Degrees and supports}
\label{subsec:degrees}
A Gram-decorated tree with $r$ vertices of types $(a_v,S_v)$ has support
$a=1+\sum_v(a_v-1)$ and degree $k=\sum_vq(a_v,S_v)$.

\emph{Odd $n$.} Put $S_{\min}=\{1,\ldots,\frac{n-1}2\}$ and
$\delta_v=\|S_v\|-\|S_{\min}\|\ge0$. Since $q(a,S_{\min})-a=c_n$ for every odd
$a\ge n+2$, with $c_n=\frac12(n-2)(n+3)$, we have $q(a_v,S_v)=a_v+c_n+4\delta_v$, and
\begin{equation}
\label{eq:tree-bounds}
 k-a=r(c_n+1)-1+4\textstyle\sum_v\delta_v .
\end{equation}
Consequently, for odd $n$,
\begin{equation}
\label{eq:E-bounds}
 \Ecal^k([a])=0\ \text{ unless }\ a\text{ is odd},\quad a\ge n+2,\quad a\le k-c_n,
 \quad k\le n(a-1)-\tbinom n2-1 .
\end{equation}
The support $a=k-c_n$ is attained exactly by the one-vertex tree of type
$(k-c_n,S_{\min})$; every other one-vertex tree has support at most $k-c_n-4$,
every tree with $r\ge2$ vertices has support at most $k-2c_n-1$, and a forest with
$h\ge2$ components has support at most $k-2c_n$. The last bound in
\eqref{eq:E-bounds} holds because $q(a_v,S_v)\le\dim K_{n,a_v-1}$ and
\[
 \textstyle\sum_v\dim K_{n,a_v-1}=n(a-1)-r\bigl(\binom n2+1\bigr)\le\dim K_{n,a-1}.
\]
For $n=3$ we have $c_3=3$ and $\delta_v=j_v$ in the notation $(a,j)$ of
\S\ref{subsec:gram-classes}, so that \eqref{eq:tree-bounds} and
\eqref{eq:E-bounds} become
\begin{equation}
\label{eq:E-bounds-3}
\begin{gathered}
 k-a=4r-1+4\textstyle\sum_vj_v,\\
 \Ecal^k([a])=0\ \text{ unless }\ a\text{ is odd},\ \ k-a\equiv3\pmod4,\ \
 a+3\le k\le3a-7 .
\end{gathered}
\end{equation}
Maximal support $a=k-3$ is attained exactly by the Gram line of type $(k-3,0)$,
all other primitive supports have $a\le k-7$, a forest with $h$ components has
support at most $k-3h$, and positive cohomology vanishes in degrees $k>3m-7$.

\emph{Even $n$.} Then $k=r(\frac n2-1)+4\sum_v\|S_v\|$ does not involve the
arities. A vertex of type $(a_v,S_v)$ may be replaced by one of type $(a_v+1,S_v)$
without changing the degree, so a primitive or forest of degree $k$ and support
$a$ gives one of degree $k$ and support $a'$ for every $a'\ge a$. The bound
$k\le n(a-1)-\binom n2-1$ holds as for odd $n$.

\subsection{Generating functions}
Define exponential series
\[
 G_n(z,t)=\sum_{(a,S)}t^{q(a,S)}\frac{z^a}{a!},\qquad
 e(z,t)=\sum_{a,k}\dim \Ecal^k([a])\,t^k\frac{z^a}{a!},
\]
the first sum over all Gram types \eqref{eq:gram-degree}.

\begin{theorem}
\label{thm:master}
Let $n\ge2$. Then
\begin{equation}
\label{eq:master}
 e=G_n(z+e,t),\qquad
 \sum_{m,k}b_k(\Mqt{m+1}{n})\,t^k\frac{z^m}{m!}=\exp(z+e),
\end{equation}
the terms with $m\le1$ following the conventions of Section~\ref{sec:geometry}.
The solution $e$ without constant term is unique; in degree $k$ at most
$\lfloor k/c_n^\crit\rfloor$ vertices occur, and Lagrange inversion gives
\begin{equation}
\label{eq:Lagrange}
 \dim \Ecal^k([a])=\sum_{r\ge1}\frac{(a+r-1)!}{r!}\,[z^{a+r-1}t^k]\,G_n(z,t)^r .
\end{equation}
With $d_{k,a}=\dim \Dcal^k([a])$,
\begin{equation}
\label{eq:binomial}
 \sum_{a,k}d_{k,a}\,t^k\frac{z^a}{a!}=\exp(e),\qquad
 b_k(\Mqt{\ell}{n})=\sum_ad_{k,a}\binom{\ell-1}{a}.
\end{equation}
\end{theorem}

\begin{proof}
The identities \eqref{eq:species} and \eqref{eq:normalized-forest} give
\eqref{eq:master} and the first identity of \eqref{eq:binomial} by the
composition formula for exponential generating functions of species
\cite[Thm.~1.4.2]{BLL}, since the Koszul signs do not affect dimensions, and
\eqref{eq:support} gives the second. Lagrange inversion is \cite[Sect.~5.4]{Sta}.
\end{proof}

\begin{proof}[Proof of Theorem~\ref{thmH}]
\ref{tH1} Every positive class is a forest product of tree classes, whose degrees are
sums of Gram degrees. So positive cohomology vanishes below $c_n^\crit$ and, by
\eqref{eq:parity}, in odd degrees if $n\equiv2,3\pmod4$. For $\ell\le n+2$ there are no
Gram types on at most $\ell-1$ inputs, in agreement with Theorem~\ref{thm:acyclic}. \ref{tH2}
is Theorem~\ref{thm:master}.
\end{proof}

These are exact formulas for every $\ell$, with no stable-range assumption. For
$n\equiv0,1\pmod4$ the degree of the class of a forest has the parity of its number of
vertices, by \eqref{eq:parity}; the first class with two vertices occurs for
$\ell=12$, in degree $26=13+13$, if $n=4$, and for $\ell=14$, in degree $38=19+19$, if
$n=5$. The growth of $b_k(\Mqt{\ell}{n})$ in $\ell$ is treated in
Section~\ref{sec:generation}.

For total Betti numbers put $t=1$. For $n=3$, if $y=z+e(z,1)$, summing the Gram
decorations gives
\[
 2z=3\sinh y-y\cosh y,\qquad \sum_m\dim H(\Mqt{m+1}{3})\,\frac{z^m}{m!}=e^y.
\]
For $n\equiv2,3\pmod4$ all degrees are even, and the total Betti number of
$\Mqt{\ell}{n}$ is its Euler characteristic.

\subsection{Examples}
\label{subsec:examples}
The following Poincar\'e polynomials $P_\ell(t)=\sum_kb_k(\Mqt{\ell}{3})t^k$ are
given by \eqref{eq:master}.

\smallskip\noindent
$n=3$, $\dim \Mqt{\ell}{3}=3\ell-10$:
\begin{center}
\begin{tabular}{@{}rl@{}}
\toprule
\(\ell\) & \(P_\ell(t)\)\\
\midrule
\(3,4,5\)& \(1\)\\
\(6\)& \(1+t^8\)\\
\(7\)& \(1+6t^8\)\\
\(8\)& \(1+21t^8+t^{10}+t^{14}\)\\
\(9\)& \(1+56t^8+8t^{10}+8t^{14}\)\\
\(10\)& \(1+126t^8+36t^{10}+t^{12}+36t^{14}+127t^{16}+t^{20}\)\\
\(11\)& \(1+252t^8+120t^{10}+10t^{12}+120t^{14}+1396t^{16}+10t^{20}\)\\
\bottomrule
\end{tabular}
\end{center}
For $\ell=12$,
\begin{align*}
 P_{12}(t)={}&1+462t^8+330t^{10}+55t^{12}+331t^{14}
       +8371t^{16}\\
       &+793t^{18}+55t^{20}+793t^{22}+t^{26}.
\end{align*}

In low degrees, \eqref{eq:binomial} gives the following formulas, valid for
every $\ell\ge3$, where $B_a=\binom{\ell-1}{a}$:
\begin{align*}
 b_8&=B_5,\qquad b_{10}=B_7,\qquad b_{12}=B_9,\\
 b_{14}&=B_7+B_{11},\\
 b_{16}&=127B_9+126B_{10}+B_{13},\\
 b_{18}&=793B_{11}+792B_{12}+B_{15},\\
 b_{20}&=B_9+3719B_{13}+3718B_{14}+B_{17},\\
 b_{22}&=793B_{11}+792B_{12}+15809B_{15}+15808B_{16}+B_{19},\\
 b_{24}&=131561B_{13}+257686B_{14}+126126B_{15}\\
       &\hspace{1.5em}+64703B_{17}+64702B_{18}+B_{21},\\
 b_{26}&=B_{11}+2477697B_{15}+4928144B_{16}+2450448B_{17}\\
       &\hspace{1.5em}+260985B_{19}+260984B_{20}+B_{23}.
\end{align*}
The total dimensions $\dim H(\Mqt{m+1}{3})$ for $0\le m\le15$ are
\[
 1,1,1,1,1,2,7,24,73,328,1909,11192,59713,416448,3326563,27613312.
\]

\subsection{The equivariant count}
\label{subsec:equivariant}
Let $\Lambda$ be the ring of symmetric functions over $\Q$, with power sums $p_j$,
complete symmetric functions $h_j$, and elementary symmetric functions $e_j$, and
adjoin a grading variable $t$. For a graded representation $V=\bigoplus_qV^q$ of a
symmetric group, let
\[
 \ch V=\sum_q(-t)^q\ch(V^q)\in\Lambda[[t]]
\]
be its graded Frobenius characteristic, with the sign $(-1)^q$ in degree $q$. Write
$\psi_k$ for the $\Q$-linear operation $p_j\mapsto p_{jk}$, $t\mapsto t^k$, and
$f\mapsto f[g]$ for the plethysm with $p_k[g]=\psi_k(g)$ \cite[\S I.8]{Mac}.

\begin{theorem}
\label{thm:equivariant}
Let $n\ge2$, and let
\[
 \gamma_n=\sum_{(a,S)}(-t)^{q(a,S)}e_a\ \ (n\text{ odd}),\qquad
 \gamma_n=\sum_{(a,S)}(-t)^{q(a,S)}h_a\ \ (n\text{ even}),
\]
the sums over all Gram types. Let $\varepsilon\in\Lambda[[t]]$ be the unique
solution without constant term of the plethystic equation
$\varepsilon=\gamma_n[h_1+\varepsilon]$. Then
\[
 \sum_{m\ge0}\ch H^*(\Mqt{m+1}{n};\Q)
 =\Bigl(\sum_{j\ge0}h_j\Bigr)\cdot
   \exp\Bigl(\sum_{k\ge1}\tfrac1k\,\psi_k(\varepsilon)\Bigr),
\]
the term of symmetric-function degree $m$ being $\ch H^*(\Mqt{m+1}{n};\Q)$ as a graded
$S_m$-representation.
\end{theorem}

\begin{proof}
By \eqref{eq:Gamma}, the species $\Gamma_n$ of Gram classes has
$\Gamma_n([a])=\sigma_a$ in degree $q(a,S)$ for every Gram type $(a,S)$, so
$\ch\Gamma_n=\gamma_n$. By \eqref{eq:species}, $\Ecal\cong\Gamma_n\circ(X+\Ecal)$ as
species of graded representations, and Frobenius characteristic turns composition of
species into plethysm (\cite[Thm.~1.4.2]{BLL}; the proof applies to
linear species, with traces in place of numbers of fixed points). The signs in the
definition of $\ch$ account for the Koszul sign rule: if $g$ acts on $V^q$, then the
cyclic permutation of the factors of $(V^q)^{\otimes k}$ composed with
$g\otimes1\otimes\cdots\otimes1$ has trace $(-1)^{(k-1)q}\tr(g)$, and in degree $kq$ it is
counted with the sign $(-1)^{kq}$, which gives $(-1)^q\tr(g)$ in total, as prescribed by
$\psi_k$. So $\ch\Ecal=\varepsilon$; the equation has a unique solution without constant
term because, in each degree, at most $\lfloor k/c_n^\crit\rfloor$ vertices occur, so
that each coefficient is determined by finitely many iterations. By
\eqref{eq:normalized-forest}, $\Dcal$ is the species of sets of $\Ecal$-structures, whose
characteristic is the displayed exponential, and by \eqref{eq:support}, $H$ is the
product of $\Dcal$ with the species of sets.
\end{proof}

For $n\equiv2,3\pmod4$ all degrees are even and the signs disappear. Setting $p_1=z$ and
$p_k=0$ for $k\ge2$ recovers \eqref{eq:master}, with $-t$ in place of $t$.

For instance, by \eqref{eq:support} and the Pieri rule, the critical group of
$\Mqt{\ell}{n}$, for $\ell\ge n+3$, is
\[
 H^{c_n^\crit}(\Mqt{\ell}{n})=
 \begin{cases}
 \ind_{S_{n+2}\times S_{\ell-n-3}}^{S_{\ell-1}}(\sgn\boxtimes\mathbf1)&\\
 \quad=S^{(\ell-n-2,1^{n+1})}\oplus S^{(\ell-n-3,1^{n+2})},& n\text{ odd},\\[4pt]
 \bigoplus_{a=n+2}^{\ell-1}\ind_{S_a\times S_{\ell-1-a}}^{S_{\ell-1}}
 (\mathbf1\boxtimes\mathbf1),& n\text{ even},
 \end{cases}
\]
with the convention $S^{(0,1^{n+2})}=0$ for $\ell=n+3$. For even $n$ it is a sum
of permutation modules, and its $S_{\ell-1}$-invariants have dimension $\ell-n-2$.
For $n=3$, $H^8(\Mqt{\ell}{3})=S^{(\ell-5,1^4)}+S^{(\ell-6,1^5)}$, and the top class
in degree $3\ell-10$, when it is nonzero, is the sign representation of $S_\ell$,
by the following proposition.

\subsection{The top degree}
The top group of $\Mqt{\ell}{n}$ can be read off from the orientation character of
$\Mcal_\ell(S^n)$, for every $n\ge2$.

\begin{proposition}
\label{prop:top}
Let $n\ge2$, $\ell\ge n+3$, and $N=\dim \Mqt{\ell}{n}=n\ell-\binom{n+2}2$. Then
$H^N(\Mqt{\ell}{n};\Q)\cong\Q$ if $\ell\equiv n+1\pmod2$, and $H^N(\Mqt{\ell}{n};\Q)=0$
otherwise. In the first case $S_\ell$ acts on it by $\sgn^n$. For every choice of
output, the rooted blow-down $b\colon \Mqt{\ell}{n}\to K_{n,\ell-2}$ induces an
isomorphism $b^*\colon H^N(K_{n,\ell-2};\Q)\to H^N(\Mqt{\ell}{n};\Q)$, so that this
group is spanned by the Gram class of the unique type $(\ell-1,S)$ of degree $N$.
\end{proposition}

\begin{proof}
Let $\partial \Mqt{\ell}{n}=\Mqt{\ell}{n}\setminus\Mcal_\ell(S^n)$ be the boundary. A
boundary stratum of $\Mqt{\ell}{n}$ is a product $\prod_v\Mcal_{\fl(v)}(S^n)$ over the
internal vertices of a stable tree with at least one internal edge
(Propositions~\ref{prop:points} and~\ref{prop:strata}). Put $\delta(k)=\dim\Mcal_k(S^n)$; by
\eqref{eq:dim} its increments $\delta(k+1)-\delta(k)=\min(k-1,n)$ are
nondecreasing in $k$. For a tree with one internal edge, whose vertices have
$a+1$ and $b+1$ flags with $a+b=\ell$ and $a,b\ge2$, this gives
$\delta(\ell)-\delta(b+1)\ge\delta(a+2)\ge\delta(a+1)+2$, so every stratum with one
edge has codimension at least two, and the strata with more edges lie in the
closures of these. So $\partial \Mqt{\ell}{n}$ is a compact semialgebraic set of
dimension at most $N-2$, and the exact sequence of the pair
$(\Mqt{\ell}{n},\partial \Mqt{\ell}{n})$ gives $S_\ell$-equivariant isomorphisms
\[
 H^N(\Mqt{\ell}{n})\cong H^N(\Mqt{\ell}{n},\partial \Mqt{\ell}{n})
 \cong H^N_c(\Mcal_\ell(S^n)).
\]
By Proposition~\ref{prop:fundclass}, $H^N_c(\Mcal_\ell(S^n);\Q)$ is $\Q$ if $\ell+n$ is odd and
zero otherwise, and in the first case $S_\ell$ acts on it by $\sgn^n$.

For the blow-down, let $U\subseteq K_{n,\ell-2}$ be the complement of the flats
$X_\Fcal$ with $\Fcal\ne\varnothing$, that is, the set of forms without
coincidences. By \eqref{eq:fiber}, $b^{-1}(U)=\Mcal_\ell(S^n)$, and $b$ restricts
to the homeomorphism $\Mcal_\ell(S^n)\to U$ of Theorem~\ref{thm:model}. The flats have
dimension at most $\dim K_{n,\ell-3}$, and $\dim K_{n,d}-\dim K_{n,d-1}=\min(d,n)\ge2$
for $d\ge2$, so $K_{n,\ell-2}\setminus U$ has dimension at most $N-2$. Hence
extension by zero gives isomorphisms $H^N_c(U)\cong H^N(K_{n,\ell-2})$ and
$H^N_c(\Mcal_\ell(S^n))\cong H^N(\Mqt{\ell}{n})$, and these commute with $b^*$, since
$b$ is proper and $b^{-1}(U)=\Mcal_\ell(S^n)$. So $b^*$ is an isomorphism in
degree $N$.

The top cell of $K_{n,\ell-2}$ is $e_J$ with $J=\{\ell-n-1,\ldots,\ell-2\}$. By
Theorem~\ref{thm:gram-groups} it gives a class $\chi_S$ exactly when $\ell-2$ is even for
odd $n$ and odd for even $n$, that is, when $\ell\equiv n+1\pmod2$, in agreement with the
first assertion.
\end{proof}

For $n=3$ and even $\ell\ge6$, the top group $H^{3\ell-10}(\Mqt{\ell}{3})$ is
therefore the Gram line of type $(\ell-1,(\ell-6)/2)$, on which $S_\ell$ acts by
the sign; for odd $\ell$ it vanishes.

\subsection{The two-sphere and polygon spaces}
\label{subsec:betti-two}
For $n=2$ we have $\dim\Mqt{\ell}{2}=2\ell-6$, and \eqref{eq:master} gives the
following Poincar\'e polynomials.
\begin{center}
\begin{tabular}{@{}rl@{}}
\toprule
\(\ell\) & \(P_\ell(t)=\sum_kb_k(\Mqt{\ell}{2})\,t^k\)\\
\midrule
\(3,4\)& \(1\)\\
\(5\)& \(1+t^4\)\\
\(6\)& \(1+6t^4\)\\
\(7\)& \(1+22t^4+t^8\)\\
\(8\)& \(1+64t^4+43t^8\)\\
\(9\)& \(1+163t^4+478t^8+t^{12}\)\\
\(10\)& \(1+382t^4+3301t^8+220t^{12}\)\\
\bottomrule
\end{tabular}
\end{center}
For $5\le\ell\le8$ these agree with the values given by algebraic geometry. If $\ell$
is odd, conjugation acts on $H^{2k}(\MG{\ell}(\C);\Q)$ by $(-1)^k$, as in the proof of
Proposition \ref{prop:kirwan}\ref{kw3}; so for $\ell=5$ and $\ell=7$, Proposition
\ref{prop:kirwan}\ref{kw2} gives $b_{4k}(\Mqt{\ell}{2})=b_{4k}(\MG{\ell}(\C))$. By
Klyachko \cite[Prop.~2.2.6]{Kly}, the even Betti numbers of
$\MG{5}(\C)$ and $\MG{7}(\C)$ are $1,5,1$ and $1,7,22,7,1$. He also determined the action
of $S_\ell$ for odd $\ell$ \cite[Thm.~2.3.1]{Kly}; for instance, $H^4(\MG{7}(\C);\Q)$ is the
sum of the permutation module on the pairs of labels and of the trivial module, and its
restriction to $S_6$ agrees with Theorem~\ref{thm:equivariant}. For $\ell=6$ and $\ell=8$
the values are those of Remark \ref{rem:maeda}.

In the range of Proposition \ref{prop:polygon-range}, the results of this memoir
compute the cohomology of polygon spaces.

\begin{corollary}
\label{cor:polygon-betti}
Let $n\ge2$ and $4\le\ell\le2n+3$. The space of closed equilateral $\ell$-gons in
$\R^{n+1}$ modulo $\O(n+1)$ has rational Poincar\'e polynomial
\[
1+\sum_{(a,S)}\binom{\ell-1}{a}\,t^{q(a,S)},
\]
the sum being over the Gram types $(a,S)$ with $a\le\ell-1$.
\end{corollary}

\begin{proof}
By Theorem \ref{thm:balanced} and Proposition \ref{prop:polygon-range}, this is the
Poincar\'e polynomial of $\Mqt{\ell}{n}$. By \eqref{eq:binomial}, its Betti numbers
are $\sum_ad_{k,a}\binom{\ell-1}a$, where $d_{k,a}$ is the number of Gram-decorated
forests of degree $k$ on $a$ given labels. By \S\ref{subsec:degrees}, a tree with
$r\ge2$ vertices has at least $1+2(n+1)=2n+3$ inputs, and a forest with two or more
components has at least $2(n+2)$. Since $a\le\ell-1\le2n+2$, only the empty forest and
the trees with one vertex contribute.
\end{proof}

In this range the degeneration of the Leray spectral sequence is elementary: for
$|I|\le2n+2$ the sum in \eqref{eq:E2} involves only families with one member, whose
parent has $a\le n+1$ inputs, so that $K_{n,a-1}$ is contractible and there are no terms in
a positive column and a positive row.

For example, the polynomials for $n=3$ and $\ell\le9$ in \S\ref{subsec:examples} are
those of the spaces of equilateral $\ell$-gons in $\R^4$ modulo $\O(4)$. The literature
on polygon spaces usually considers the quotients by $\SO(n+1)$. The map from the
quotient by $\SO(n+1)$ to the quotient by $\O(n+1)$ is two-to-one over the polygons that
span $\R^{n+1}$ and injective over the others, so the Euler characteristic of the former
is $2\chi(\Mps{\ell}{n})-\chi(\Mps{\ell}{n-1})$. Theorem \ref{thmC} determines these
numbers for all $\ell$ and $n$, by summation over the coincidence partitions. We have
checked that the resulting values agree with the formula of Kamiyama
\cite[Thm.~A]{Kam} for $n=3$ and
$4\le\ell\le24$ and, for odd $\ell$ with $7\le\ell\le23$, with those of Sch\"utz
\cite[Thm.~9.4, Cor.~10.5]{Schu} for $n=4$ and $n=5$. For $n=\ell-3\ge3$, Theorem
\ref{thm:balanced}, Proposition \ref{prop:polygon-range}, and Lemma
\ref{lem:lowdegree}\ref{ld3} recover \cite[Thm.~B]{Kam}.

\section{Products for Odd \texorpdfstring{$n$}{n}}
\label{sec:ring}

In this section $n\ge3$ is odd, except in Lemma~\ref{lem:detect},
Lemma~\ref{lem:connected-primitive}, \S\ref{subsec:even}, and \S\ref{subsec:operad}, where
$n\ge2$ is arbitrary. Let $\res_I$ be
simultaneous restriction to all proper one-edge products $h_A$, whose images are
the closed boundary strata of $\Pcal(I)$.

\subsection{Full boundary detection}

\begin{lemma}
\label{lem:detect}
Let $n\ge2$. If $k>0$ and $x\in H^k(I)$ does not lie in $\Gamma^k(I)$,
then $h_A^*x\ne0$ for some one-edge product $h_A$.
\end{lemma}

\begin{proof}
The last step of the Leray filtration is $L^kH^k(I)=E_\infty^{k,0}=\Gamma^k(I)$. Let $p$ be
maximal with $x\in L^p$. Then $p<k$, and the symbol of $x$ in $E_2^{p,k-p}$,
given by \eqref{eq:E2}, has a nonzero component at some
$\Fcal\ne\varnothing$. The square formed by $h_\Fcal$ and
$\iota_\Fcal$ induces a filtered map of Leray spectral sequences. On $E_2$,
followed by the last two maps in the definition of $\Phi_\Fcal$, it is the projection onto
the $\Fcal$-summand, by Theorem~\ref{thm:coeff}\ref{co2}. The
spectral sequence of $b_{\mathrm{par}}\circ\pr_1$ is that of $b_{\mathrm{par}}$
tensored with $H^*(\prod_v\Pcal(S_v))$, so it degenerates by
Theorem~\ref{thm:degeneration}. Hence $h_\Fcal^*x$ has nonzero image
in $\gr^p$, and $h_\Fcal^*x\ne0$. By associativity, $h_\Fcal$ factors through
$h_{S_1}$.
\end{proof}

\begin{theorem}
\label{thm:boundary}
Let $n\ge3$ be odd and $k>0$. The kernel of $\res_I$ in degree $k$ is exactly
$\Gamma^k(I)$. It is a representation of $S_{I\sqcup\{o\}}$, isomorphic to a sum
of copies of the sign, one for each Gram type of degree $k$ on $|I|$ inputs.
Furthermore,
\begin{equation}
\label{eq:annihilator-finite}
 H^{>0}(I)^{S_I}=0,\qquad \Gamma^{>0}(I)\,H^{>0}(I)=0 .
\end{equation}
\end{theorem}

\begin{proof}
By Proposition~\ref{prop:inputs}\ref{in4}, $b_I\circ h_A$ factors through the flat
$X_{\{A\}}$, which is the image of a normalized Gram embedding from a proper
subspace, so positive Gram classes restrict to zero on every one-edge product by
Theorem~\ref{thmF}\ref{tF5}. Conversely, $\ker\res_I\subseteq\Gamma^k(I)$ by
Lemma~\ref{lem:detect}. The one-edge products are permuted by all label
permutations (Proposition~\ref{prop:strata}\ref{st3}), so $\Gamma^k(I)$ is a representation of
$S_{I\sqcup\{o\}}$, whose restriction to $S_I$ is a sum of copies of the sign by
\eqref{eq:Gamma}. An irreducible representation of $S_{m+1}$ whose restriction to
$S_m$ contains only the sign is the sign, since the only other irreducible
representation containing it, $(2,1^{m-1})$, restricts to
$(1^m)\oplus(2,1^{m-2})$.

For the invariant statement we use the tree filtration. A one-vertex term is a
sum of nontrivial signs, a term with a positive child has a stabilizer containing that
child's input group, which has no invariants inductively, and Frobenius
reciprocity and exactness of finite-group invariants pass this to trees,
forests, and \eqref{eq:support}, where $S_{I\setminus S}$ acts trivially on
$f_S^*\Dcal(S)$. A product $\gamma x$ with $\gamma\in\Gamma^{>0}(I)$ and
$x\in H^{>0}(I)$ lies in $\ker\res_I=\Gamma(I)$, since restriction is a ring map, and
multiplication is an $S_I$-equivariant map $\Gamma(I)\otimes H^{>0}(I)\to\Gamma(I)$.
Both $\Gamma(I)$ and its target are sums of signs, so such a map factors through
the invariants of $H^{>0}(I)$, which vanish.
\end{proof}

With $R_I=\im\res_I$, there is therefore an exact sequence of graded
$H(I)$-modules $0\to\Gamma(I)\to H(I)\to R_I\to0$, in which
$\Gamma(I)=\Gamma^{>0}(I)$ is a square-zero ideal, by Theorem~\ref{thmF}\ref{tF3}, that
annihilates $H^{>0}(I)$. So $R_I$ is an algebra, and $H(I)$ is an extension of
$R_I$ by a square-zero ideal; every boundary factor has smaller arity, which gives
an arity induction. Boundary values determine a product up to a possible Gram
component. We do not know whether compatibility on intersections suffices to
describe $R_I$, or whether this extension splits as algebras.

\begin{corollary}
\label{cor:unordered}
Let $n\ge3$ be odd. For every $\ell\ge3$ and every $o\in[\ell]$, the quotients
$\Mqt{\ell}{n}/S_\ell$ and $\Mqt{\ell}{n}/S_{[\ell]\setminus\{o\}}$ are rationally acyclic.
\end{corollary}

\begin{proof}
For a finite group $G$ acting on a compact Hausdorff space $X$,
$H^*(X/G;\Q)\cong H^*(X;\Q)^G$ \cite[II, Thm.~19.2]{Bredon}, and
$H^{>0}(\Mqt{\ell}{n})^{S_{[\ell]\setminus\{o\}}}=0$ by Theorem~\ref{thm:boundary}.
\end{proof}

\subsection{Gram families and their linear relations}
A Gram type $\lambda=(a,S)$ has degree $q_\lambda=q(a,S)$; fix a generator
$\beta_\lambda$ of the corresponding line of $\Gamma^{q_\lambda}([a])$. By
Theorem~\ref{thm:boundary}, all label permutations act on it by the sign, so for
an oriented flag set $T$ of size $a+1$ there is a well-defined class
$\beta_{\lambda,T}$ on $\Mqt{T}{n}$, which changes sign with the orientation; we use
the same notation for its forgetful pullback to $\Mqt{L}{n}$. Put
$V_L=\ker(\Q^L\to\Q)$, the kernel of the sum of the coordinates.

\begin{proposition}
\label{prop:hook}
Let $n\ge3$ be odd. The span $\Gcal_\lambda(L)$ of all forgetful pullbacks of
one Gram type $\lambda=(a,S)$ is naturally
\begin{equation}
\label{eq:hook}
 \Gcal_\lambda(L)\cong\bigwedge^aV_L.
\end{equation}
Its linear relations are generated by
\begin{equation}
\label{eq:alt}
 \sum_{r=0}^{a+1}(-1)^r\beta_{\lambda,L_0\setminus\{i_r\}}=0,\qquad
 L_0=(i_0,\ldots,i_{a+1}),
\end{equation}
and their pullbacks. The rooted copies on the $a$-subsets $A\subseteq I$, using
$T=A\cup\{o\}$, form a basis of size $\binom ma$, and the rooted spans of distinct
types are independent.
\end{proposition}

\begin{proof}
We first show that the alternating sum $\sigma$ in \eqref{eq:alt}, a class on
$\Mqt{L_0}{n}$, restricts to zero on every boundary divisor $D_{P|P'}$,
$L_0=P\sqcup P'$, $|P|,|P'|\ge2$. Put $T_r=L_0\setminus\{i_r\}$. If
$|T_r\cap P|,|T_r\cap P'|\ge2$, then $f_{T_r}$ maps $D_{P|P'}$ into a boundary
divisor of $\Mqt{T_r}{n}$, where the seed vanishes by Theorem~\ref{thm:boundary}.
Since $|T_r\cap P|\ge|P|-1$, the only remaining case is, up to symmetry,
$P=\{i_r,i_s\}$ with $r<s$, and then only the terms $r$ and $s$ survive.
Forgetting $i_r$ collapses the bubble and renames its node $i_s$, by
Proposition~\ref{prop:inputs}\ref{in2}, so both terms are pullbacks of the seed on the
flag set $(L_0\setminus P)\cup\{\bullet\}$. Their orderings differ by moving
$\bullet$ across $s-r-1$ entries, so the sum of the two terms is
$\bigl((-1)^r(-1)^{s-r-1}+(-1)^s\bigr)\pr^*\beta=0$. Moreover, $\Mqt{L_0}{n}$ has
$a+1$ rooted inputs, an even number, so its Gram space is zero by
\eqref{eq:Gamma}, since $n$ is odd, and Theorem~\ref{thm:boundary} gives
$\sigma=0$.

The oriented copies start in $\bigwedge^{a+1}\Q^L$, and the relations
\eqref{eq:alt} are the image of contraction by $\varepsilon$ from
$\bigwedge^{a+2}\Q^L$. Exactness of the augmented exterior complex identifies
the quotient with $\bigwedge^aV_L$, of dimension $\binom{m}{a}$. The rooted
copies lie in the distinct summands $f_A^*\Dcal(A)$ of \eqref{eq:support}, so they
are independent, and they attain this dimension. The rooted copies of the
distinct types on a fixed $A$ lie in $\Gamma(A)\subseteq \Dcal(A)$, where they
are distinct basis elements by Theorem~\ref{thm:degeneration}.
\end{proof}

\subsection{Connected overlaps and quadratic relations}

\begin{lemma}
\label{lem:connected-primitive}
Let $n\ge2$. Let $x_v\in \Ecal^{q_v}(S_v)$ for a family of subsets
$S_v\subseteq I$ whose overlap graph is connected, and put $U=\bigcup_vS_v$. Then
$\prod_vf_{S_v}^*x_v\in f_U^*\Ecal(U)$.
\end{lemma}

\begin{proof}
The product is pulled back from $\Pcal(U)$. Every $i\in U$ lies in some $S_v$,
and $\kappa_i^*f_{S_v}^*x_v=0$, so the product lies in $\Dcal(U)$. For
$U=A\sqcup B$ with $A,B\ne\varnothing$, connectivity gives some $S_v$ meeting
both $A$ and $B$; then
$f_{S_v}g_{A,B}=g_{S_v\cap A,S_v\cap B}\circ(f\times f)$ by
Proposition~\ref{prop:inputs}\ref{in2}, and $\Delta_{S_v\cap A,S_v\cap B}x_v=0$.
\end{proof}

For a connected family of Gram classes $\beta_{\lambda_v,S_v}$, put $h=\#\{S_v\}$,
$K=\sum_vq_{\lambda_v}$, $u=|U|$, and $\omega=\sum_v|S_v|-u$. Since
$q_{\lambda_v}-|S_v|=c_n+4\delta_v$, a nonzero product lies in $f_U^*\Ecal^K(U)$, and
\eqref{eq:tree-bounds} and \eqref{eq:E-bounds} show that it requires
\[
 u\le K-c_n,\qquad K\le\dim K_{n,u-1},\qquad \omega\equiv h-1\pmod2,
\]
the last condition expressing that $u$ is odd. If moreover $n\equiv3\pmod8$, then
$c_n\equiv3$ and $c_n+1\equiv0\pmod4$, so every tree has $k-a\equiv3\pmod4$ and a
nonzero product requires $\omega\equiv h-1\pmod4$. For two factors, a nonempty
intersection must therefore have odd size, and size $1\pmod4$ if $n\equiv3\pmod8$.

From now on $\beta_{\lambda,A}$ denotes a rooted Gram class, pulled back from
$\Pcal(A)$ with $A\subseteq I$ and oriented by a fixed total order of $I$ with the
output first. To compute a product supported on $U$ we work in $\Pcal(U)$, which
is harmless since $f_U^*$ is injective.

\begin{lemma}
\label{lem:gram-restriction}
Let $M=\prod_v\beta_{\lambda_v,S_v}$ with $U=\bigcup_vS_v$, and let $C\subsetneq U$
with $|C|\ge2$.
\begin{enumerate}[label=\textup{(\alph*)},leftmargin=*]
\item \label{gr1} If some $S_v$ satisfies $|S_v\cap C|\ge2$ and $S_v\not\subseteq C$, then
$h_C^*M=0$.
\item \label{gr2} Otherwise $h_C^*M=\pm\pr_1^*M_{\mathrm{par}}\cdot\pr_2^*M_{\mathrm{ch}}$,
where
\[
 M_{\mathrm{ch}}=\prod_{S_v\subseteq C}\beta_{\lambda_v,S_v},\qquad
 M_{\mathrm{par}}=\prod_{S_v\not\subseteq C}\beta_{\lambda_v,S_v[C\to\bullet]},
\]
and $S[C\to\bullet]$ is $S$ if $S\cap C=\varnothing$, and is $S$ with its unique
element of $C$ replaced by $\bullet$, in the same position of the orientation, if
$|S\cap C|=1$.
\end{enumerate}
\end{lemma}

\begin{proof}
Apply Proposition~\ref{prop:inputs}\ref{in2} to each factor. If $|S\cap C|\ge2$ and
$S\not\subseteq C$, then $f_S\circ h_C$ factors through the boundary gluing
$h_{S\cap C}$ of $\Pcal(S)$, where the seed vanishes by
Theorem~\ref{thm:boundary}. If $S\subseteq C$, then
$f_S\circ h_C=f_S\circ\pr_2$. If $|S\cap C|\le1$, the bubble retains at most one
label of $S$ and collapses onto its node, so
$f_S\circ h_C=f_{S[C\to\bullet]}\circ\pr_1$. The sign comes from reordering the
factors, and it is $+1$ if $n\equiv3\pmod4$, when all degrees are even.
\end{proof}

\begin{proposition}
\label{prop:two-factor}
Let $n\ge3$ be odd. If $|A\cap B|\ge2$, then $\beta_{\lambda,A}\beta_{\mu,B}=0$.
\end{proposition}

\begin{proof}
We use strong induction on $|A\cup B|$. In case \ref{gr2} of
Lemma~\ref{lem:gram-restriction}, neither factor lies in $C$: if $A\subseteq C$,
then $|B\cap C|\ge|A\cap B|\ge2$, while $B\not\subseteq C$ since $C\ne U$, which is
case \ref{gr1}. So both factors meet $C$ in at most one label, and the parent product
has intersection of size at least $|A\cap B|$. Indeed, if
$x\in A\cap B\cap C$, then $A\cap C=B\cap C=\{x\}$ and the parent intersection
is $(A\cap B\setminus\{x\})\cup\{\bullet\}$; otherwise $A\cap B$ lies outside
$C$ and survives. The parent union is smaller, so the parent product vanishes
by induction. Thus all one-edge restrictions vanish, and
Theorem~\ref{thm:boundary} gives $\beta_{\lambda,A}\beta_{\mu,B}\in\Gamma(U)$.
A transposition of two labels of $A\cap B$ fixes the product, since it acts by
$-1$ on each factor, and it acts by $-1$ on $\Gamma(U)$ by
Theorem~\ref{thm:boundary}.
Hence the product is zero.
\end{proof}

For intersection one, fix $U=A\cup B$ with $|U|=a+b-1$. The vertices of the
\emph{incidence graph} are the $a$-subsets of $U$ marked by $\lambda$ and the
$b$-subsets marked by $\mu$, and an edge is a pair with union $U$ and intersection
of size one; for equal types we identify the two sorts and take unordered edges.
For an $a$-subset $A$ of $U$, let
\[
 \mathbf e_{\lambda,A}=\pr_1^*\beta_{\mu,(\bullet,\,U\setminus A)}\cdot
 \pr_2^*\beta_{\lambda,A}\in
 H\bigl(\Pcal((U\setminus A)\sqcup\{\bullet\})\times\Pcal(A)\bigr),
\]
the parent flag set being oriented with the output first, then $\bullet$, then
$U\setminus A$ in increasing order; define $\mathbf e_{\mu,B}$ in the same way.
Let $\Sigma(S)$ be the sum of the positions of the elements of $S$ in $U$, and put
$\mathbf e'_S=(-1)^{\Sigma(S)}\mathbf e_S$. Also put $\eta=1$ if $n\equiv3\pmod4$ and
$\eta=-1$ if $n\equiv1\pmod4$; by \eqref{eq:parity}, two Gram classes commute up to the
sign $\eta$.

\begin{lemma}
\label{lem:hook-sign}
Let $|L|=s+1$ and $V=V_L$. Then
$\langle\bigwedge^pV\otimes\bigwedge^qV,\sgn_L\rangle=\delta_{p+q,s}$ for
$0\le p,q\le s$. Consequently, for two families of classes on $\Mqt{L}{n}$, indexed by
the oriented flag sets of sizes $p+1$ and $q+1$ and each changing sign with the
orientation, the span of all their products contains no copy of $\sgn_L$ unless
$s\in\{p+q,\,p+q+1,\,p+q+2\}$.
\end{lemma}

\begin{proof}
The representation $\bigwedge^pV$ is irreducible \cite[Prop.~3.12]{FH}, and
it is the hook $(s+1-p,1^p)$ \cite[Ex.~4.6]{FH}; tensoring with the sign
transposes it to the hook of $\bigwedge^{s-p}V$. The span of the
products is an equivariant image of
$\bigwedge^{p+1}\Q^L\otimes\bigwedge^{q+1}\Q^L$, and
$\bigwedge^r\Q^L\cong\bigwedge^rV\oplus\bigwedge^{r-1}V$.
\end{proof}

\begin{proposition}
\label{prop:intersection-one}
Let $n\ge3$ be odd, and consider the products $\beta_{\lambda,A}\beta_{\mu,B}$
with $A\cup B=U$ and $|A\cap B|=1$.
\begin{enumerate}[label=\textup{(\alph*)},leftmargin=*]
\item \label{io1} Boundary restriction is injective on their span.
\item \label{io2} If $A\cap B=\{x\}$, then $\res_U(\beta_{\lambda,A}\beta_{\mu,B})
=\eta\,\epsilon_B(x)\,\mathbf e_{\lambda,A}+\epsilon_A(x)\,\mathbf e_{\mu,B}$, with
$\epsilon_S(x)=(-1)^{\#\{y\in S:\,y<x\}}$. Hence the boundary column of each
product is a nonzero multiple of
\begin{equation}
\label{eq:incidence}
 \mathbf e'_{\lambda,A}+c\,\mathbf e'_{\mu,B},\qquad c=-\eta\,(-1)^{\binom{a+b}2},
\end{equation}
and $c=\eta$ for equal types.
\end{enumerate}
Consequently, after rescaling the products and coordinates, the linear relations
among these products are exactly the kernel of the incidence matrix of the incidence
graph, unsigned if $n\equiv3\pmod4$ and oriented if $n\equiv1\pmod4$.
\end{proposition}

\begin{proof}
\ref{io1} An element of the span with zero restriction lies in $\Gamma(U)$, which is a
sum of signs of $S_{U\sqcup\{o\}}$ by Theorem~\ref{thm:boundary}. The span is
contained in the span of the products of the forgetful copies of the two Gram
classes, with flag sets of sizes $a+1$ and $b+1$, and since $|U\sqcup\{o\}|=a+b$,
Lemma~\ref{lem:hook-sign} with $s=a+b-1$ shows that this span contains no sign.

\ref{io2} By Lemma~\ref{lem:gram-restriction}, only $C=A$, $C=B$, and $C=\{y,z\}$
with $y\in A\setminus B$ and $z\in B\setminus A$ contribute; the last case vanishes by
Proposition~\ref{prop:two-factor}, since the parent intersection is
$\{x,\bullet\}$, and in the first two moving $\bullet$ to the first input position
of the parent costs $\#\{y\in B:y<x\}$, respectively $\#\{y\in A:y<x\}$,
transpositions; for $C=A$ the parent factor $\beta_{\mu,B}$ is also moved past
$\beta_{\lambda,A}$. This gives the formula for the restriction. Then
$\epsilon_A(x)\epsilon_B(x)=(-1)^{\pos(x)-1}$, where $\pos(x)$
is the position of $x$ in $U$, and $\Sigma(A)+\Sigma(B)=\Sigma(U)+\pos(x)$ with
$\Sigma(U)=\binom{a+b}2$, so the ratio of the two coefficients in the primed
coordinates is $c$. For equal types $a=b$ is odd, so $\binom{2a}2$ is odd and $c=\eta$.
For distinct types the graph is bipartite, and replacing $\mathbf e'_{\mu,B}$ by
$\pm\mathbf e'_{\mu,B}$ gives either incidence matrix. Together with \ref{io1},
this proves the last assertion.
\end{proof}

The unsigned incidence matrix of a connected graph with $v$ vertices has rank $v$ if
the graph is not bipartite, and rank $v-1$ if it is; the oriented one has rank $v-1$
\cite[Thms.~8.2.1 and~8.3.1]{GR}. For equal types the incidence graph is the odd
graph $KG(2a-1,a-1)$, which is connected and not bipartite \cite{GR}: the
complements of two adjacent $a$-subsets are disjoint $(a-1)$-subsets. With
$v=\binom{2a-1}a$ there are $av/2$ products; for $n\equiv3\pmod4$ they have rank
$v$, with $(\frac a2-1)v$ relations, and for $n\equiv1\pmod4$ rank $v-1$, with one
more relation. For distinct types, including distinct decorations of the same arity,
the graph is bipartite and connected: two $a$-subsets $A$ and
$A\setminus\{x\}\cup\{x'\}$, with $x\in A$ and $x'\notin A$, have the common
neighbor $(U\setminus A)\cup\{x\}$, and the Johnson graph is connected. With
$v_a=\binom{a+b-1}a$ and $v_b=\binom{a+b-1}b$ there are $av_a=bv_b$ products, of
rank $v_a+v_b-1$, with $av_a-v_a-v_b+1$ relations. The missing boundary direction is
detected by $\sum_Ay'_{\lambda,A}-c\sum_By'_{\mu,B}$ in the coordinates dual to
$\mathbf e'$; it is different from the pure Gram direction. For the critical type,
$a=n+2$, the \emph{critical square} on $2n+3$ inputs has
$\frac{n+2}2\binom{2n+3}{n+2}$ products, of rank $\binom{2n+3}{n+2}$ if
$n\equiv3\pmod4$ and $\binom{2n+3}{n+2}-1$ if $n\equiv1\pmod4$; for $n=3$, $5$, and
$7$ there are $315$, $6006$, and $109395$ products, of rank $126$, $1715$, and
$24310$.

\subsection{Higher monomials}
\label{subsec:monomials}
For a Gram monomial, the bipartite incidence graph has one vertex for each label
and one for each factor, each factor being joined to the labels of its support.
The graph on factors alone does not give the criteria below: three factors
sharing one label give a triangle in the factor graph but can give a tree in the
bipartite graph. A connected incidence graph has cycle rank $\rho=\omega-h+1$,
and a connected incidence tree has union size $1+\sum_v(a_v-1)$.

\begin{proposition}
\label{prop:forest-if}
Let $n\ge3$ be odd. If the incidence graph of a Gram monomial is a forest, the
monomial is nonzero.
\end{proposition}

\begin{proof}
A forest monomial is the forest product of its connected components, which are
independent by \eqref{eq:forest}, so we may assume that the graph is a tree.
We induct on the number of factors, the case of one factor being clear. Choose
a leaf factor $F$, which meets the other factors only in one label $x$. Every
other factor meets $F$ in at most one label, so by
Lemma~\ref{lem:gram-restriction}\ref{gr2},
$h_F^*M=\pm\pr_1^*M_{\mathrm{par}}\cdot\pr_2^*\beta_F$, where $M_{\mathrm{par}}$ is a
tree monomial with one factor fewer, with $x$ renamed $\bullet$. It is nonzero
by induction, and the K\"unneth theorem gives $h_F^*M\ne0$.
\end{proof}

\begin{lemma}
\label{lem:cycles}
In case \ref{gr2} of Lemma~\ref{lem:gram-restriction}, if the incidence graph of $M$
contains a cycle, then so does the incidence graph of $M_{\mathrm{par}}$ or of
$M_{\mathrm{ch}}$.
\end{lemma}

\begin{proof}
Let $Z$ be a cycle. If $Z$ contains no label of $C$, it maps isomorphically into
the graph of $M_{\mathrm{par}}$. Otherwise cut $Z$ at its labels in $C$ into arcs
whose interior labels lie outside $C$. If every arc has a single factor, each
such factor has two labels in $C$, hence lies in $C$, and $Z$ lies in the graph
of $M_{\mathrm{ch}}$. Otherwise consider an arc $c_1-G_1-\cdots-G_s-c_2$ with
$s\ge2$. Each $G_i$ has a label outside $C$, so it is not a child factor, and
the image $\bullet-G_1'-\cdots-G_s'-\bullet$ is a cycle in the graph of
$M_{\mathrm{par}}$.
\end{proof}

\begin{proposition}
\label{prop:cycle}
Let $n\ge3$ be odd, let $M$ be a connected Gram monomial on $U$, of degree $K$,
whose incidence graph contains a cycle, and assume that every such monomial on
fewer than $|U|$ inputs vanishes. Then $M\in\Gamma^K(U)$. Moreover $M=0$ if two
factors share at least two labels, or if $\Gamma^K(U)=0$, which holds in
particular if $|U|$ is even, if $K>\dim K_{n,|U|-1}$, or if
$\rho\not\equiv(h-1)\frac{3-n}2\pmod4$.
\end{proposition}

\begin{proof}
By Lemmas~\ref{lem:gram-restriction} and~\ref{lem:cycles} and the hypothesis,
all one-edge restrictions of $M$ vanish, so $M\in\Gamma^K(U)$ by
Theorem~\ref{thm:boundary}. If two factors share two labels, the transposition
argument in the proof of Proposition~\ref{prop:two-factor} applies. Finally,
$\Gamma^K(U)\ne0$ requires a Gram type of degree $K$ on $u=|U|$ inputs, so $u$ is odd,
$K\le\dim K_{n,u-1}$, and $K\equiv u-2+\frac{n-1}2\pmod4$. Since
$K\equiv\sum_v(a_v-2+\frac{n-1}2)$ and $u=\sum_va_v-\omega$, the last congruence
says $\omega\equiv(h-1)\frac{5-n}2$, that is, $\rho\equiv(h-1)\frac{3-n}2\pmod4$.
\end{proof}

For $n=3$ the congruence says that the cycle rank is divisible by four; this is
used in Section~\ref{sec:ring3}.

\begin{proof}[Proof of Theorem~\ref{thmI}]
Part \ref{tI1} is Theorem~\ref{thm:boundary}, with the square-zero property from
Theorem~\ref{thmF}\ref{tF3}, and Corollary~\ref{cor:unordered} gives the statement
about quotients. Part \ref{tI2} is Proposition~\ref{prop:hook}. In part \ref{tI3}, products
with $|A\cap B|\ge2$ vanish by Proposition~\ref{prop:two-factor}, products with
$|A\cap B|\le1$ are nonzero by Proposition~\ref{prop:forest-if}, and the relations
for $|A\cap B|=1$ are given by Proposition~\ref{prop:intersection-one}. Part \ref{tI4} is
Proposition~\ref{prop:forest-if}.
\end{proof}

\subsection{Even \texorpdfstring{$n$}{n}}
\label{subsec:even}
For even $n$ the Gram classes are invariant, almost all of them restrict nontrivially to
the boundary, and most of the above fails. What survives is the following.

\begin{proposition}
\label{prop:even-boundary}
Let $n\ge2$ be even, let $m=|I|$, and let $k>0$.
\begin{enumerate}[label=\textup{(\alph*)},leftmargin=*]
\item \label{eb1} For $A\subseteq I$ with $2\le|A|\le m-1$ and a Gram type $(m,S)$,
$h_A^*\beta_{(m,S)}\ne0$ if and only if $D_S\subseteq\{2,\ldots,m-|A|\}$. The kernel
of $\res_I$ in degree $k$ is spanned by the Gram classes of the types $(m,S)$ of
degree $k$ with $D_{(m-2)/2}=\{m-2,m-1\}\subseteq D_S$, and $S_{I\sqcup\{o\}}$
acts trivially on it. It is zero if $m$ is odd.
\item \label{eb2} The group $S_I$ acts trivially on $\Gamma(I)$. Hence
$H^{>0}(\Mqt{\ell}{n})^{S_{\ell-1}}\ne0$ for $\ell\ge n+3$, and
$H^{>0}(\Mqt{\ell}{n})^{S_\ell}\ne0$ for odd $\ell\ge n+3$, so that $\Mqt{\ell}{n}/S_{\ell-1}$
and, for odd $\ell$, $\Mqt{\ell}{n}/S_\ell$ are not rationally acyclic.
\item \label{eb3} If $n\ge4$, then $\Gamma^{>0}(I)\cdot\Gamma^{>0}(I)=0$. However, if $|A|=n+2$
and $m\ge2n+3$, then $\beta_{(m,S_{\min})}\cdot f_A^*\beta_{(n+2,S_{\min})}\ne0$.
\end{enumerate}
\end{proposition}

\begin{proof}
\ref{eb1} By Proposition~\ref{prop:inputs}\ref{in4}, $h_A^*b_I^*\chi_S=\pr_1^*b_{\mathrm{par}}^*
(\chi_S|_{X_{\{A\}}})$, where $X_{\{A\}}\cong K_{n,m-|A|}$, $b_{\mathrm{par}}^*$ is
injective by Theorem~\ref{thm:degeneration}, and the restriction is $\chi_S$ or $0$
according as $D_S\subseteq\{2,\ldots,m-|A|\}$ or not, by Theorem~\ref{thmF}\ref{tF5}.
The condition is weakest for $|A|=2$. Together with Lemma~\ref{lem:detect}, this
identifies $\ker\res_I$ with the span of the $\chi_S$ with
$D_S\not\subseteq\{2,\ldots,m-2\}$, that is, with $m-1\in D_S$; since
$D_S\subseteq\{2,\ldots,m-1\}$, this means $\{m-2,m-1\}\subseteq D_S$, which
requires $m$ even. This space is a representation of $S_{I\sqcup\{o\}}$, on which
$S_I$ acts trivially by \eqref{eq:Gamma}, and an irreducible representation of
$S_{m+1}$ whose restriction to $S_m$ is trivial is trivial.

\ref{eb2} The first assertion is \eqref{eq:Gamma}. For $\ell\ge n+3$ there are Gram classes
on $m=\ell-1\ge n+2$ inputs, and for odd $\ell$ the type $(m,S)$ with
$S=\{\frac{m-2}2-\frac n2+1,\ldots,\frac{m-2}2\}$ lies in $\ker\res_I$ by \ref{eb1}. The
quotients are treated as in Corollary~\ref{cor:unordered}.

\ref{eb3} The first assertion is Theorem~\ref{thmF}\ref{tF3}. For the second,
$f_A\circ h_A=f_A\circ\pr_2$ by Proposition~\ref{prop:inputs}\ref{in2}, so
$h_A^*(\beta_{(m,S_{\min})}\cdot f_A^*\beta_{(n+2,S_{\min})})=
\pr_1^*x\cdot\pr_2^*\beta_{(n+2,S_{\min})}$ with $x\ne0$ by \ref{eb1}, since
$D_{S_{\min}}=\{2,\ldots,n+1\}\subseteq\{2,\ldots,m-n-2\}$. The K\"unneth theorem
gives the claim.
\end{proof}

Thus for even $n$ the boundary detects almost all Gram classes, there is no Gram
ideal that annihilates positive classes, and the transposition argument of
Proposition~\ref{prop:two-factor} is not available. On the other hand, the ring is
generated by forgetful pullbacks of Gram classes
(Corollary~\ref{cor:gram-generation}), whose products and relations remain to be
determined; for $n=2$ products of positive classes do not even vanish on
$K_{2,d}=\CP^{d-1}/\mathrm{conj}$.

\subsection{The homology operad and related operads}
\label{subsec:operad}
By Proposition~\ref{prop:inputs}\ref{in2}, the gluing maps make the spaces
$\Mqt{k+1}{n}$, $k\ge2$, into a topological operad, in the same way as the
Deligne--Mumford spaces $\overline{M}_{0,k+1}$. By Proposition~\ref{prop:cdm},
$\Mqt{k+1}{n}$ is the quotient of the Fulton--MacPherson space $\FM_k(\R^n)$ in which
every screen is taken modulo its own copy of $\O(n)$; in this sense
$\Mqt{\bullet+1}{n}$ is the Deligne--Mumford form of the Fulton--MacPherson operad
$\FM_n$, a model of the little $n$-disks operad \cite{Sin,Fre}, and the quotient maps
$\FM_k(\R^n)\to \Mqt{k+1}{n}$ are compatible with compositions and forgetful maps. In
cohomology such a map factors through the restriction to the open moduli space, since
$\FM_k(\R^n)$ deformation retracts onto its interior, so it kills every positive Gram
class, by Proposition~\ref{prop:open-formal}\ref{of1}: the cohomology of
$\Mqt{\bullet+1}{n}$ is carried by the compactification, that of $\FM_n$ by the open
configuration space.

\smallskip\noindent\emph{Generators.}
The identity $\Ecal\cong\Gamma_n\circ(X+\Ecal)$ of \eqref{eq:species} says that $X+\Ecal$
is, as a species, the free operad generated by the Gram species $\Gamma_n$, and by
Theorem~\ref{thmG} the whole cohomology is $\Com\circ(X+\Ecal)$ as a species. In the
homology operad $\mathsf P(k)=H_*(\Mqt{k+1}{n};\Q)$ the decomposable elements of arity $k$
are the sums of images of the gluing maps $h_A$, whose annihilator in cohomology is
$\ker\res_I$. So the indecomposables of $\mathsf P$ in arity $k\ge3$ are dual to
$\ker\res_{[k]}$. For odd $n$ this is $\Gamma([k])$, by Theorem~\ref{thm:boundary}, and
$\mathsf P$ is generated, as an operad, by the class of a point in $\mathsf P(2)$ and
by one class of degree $q(a,S)$ in $\mathsf P(a)$, spanning a sign representation of
$S_a$, for each Gram type $(a,S)$. For even $n$, Proposition
\ref{prop:even-boundary}\ref{eb1} gives instead one generator for each set $S$ of $n/2$
dominoes, in arity $2\max S+2$, spanning a trivial representation; for $n=2$ these
are the fundamental classes of the spaces $\Mqt{2k+3}{2}$, $k\ge1$. The same generators
index the summands of $H^*_c(\Mcal_\ell(S^n);\Q)$ in Theorem~\ref{thmL}. We do not know
the relations among them, beyond those of an operad.

\smallskip\noindent\emph{Homotopy quotients.} By Proposition~\ref{prop:cgk}, the
spaces $\CGK{d}{k}(\bK)$ also map to $\Mqt{k+1}{n}$, where $n=d\dim_\R\bK$; they
form topological operads under gluing \cite{CGK,Wes}, and the maps $\varphi$ are
maps of operads. For $\bK=\C$ and $d=1$ this is the operad of the spaces
$\Mq_{0,k+1}(\C)$, whose homology operad is the hypercommutative operad, Koszul dual
to that of the open spaces $M_{0,k+1}(\C)$ \cite{Get}, and which represents the
homotopy quotient of the framed little disks operad by the circle \cite{DC,OV}. For
all $d$, the homology operads of the spaces $\CGK{d}{k}(\C)$ and of their open parts
are determined in \cite{Wes,DHSS}, and the former again represents a homotopy
quotient by the circle, for an operad of little $2d$-disks framed by $S^1$. The
spaces $\Mqt{k+1}{n}$ are strict quotients by the groups $\O(n)$, which do not act
freely; Drummond-Cole remarks in \cite[Sect.~1]{DC} that for this reason the strict
and the homotopy quotient of the framed little $n$-disks are unlikely to agree for
$n>2$. For the action of $\O(n)$ on the little disks operads see \cite{KW}. The
following proposition shows how different the two kinds of quotients are.

\begin{proposition}
\label{prop:cgk-zero}
Let $d\ge2$ and $m\ge3$. The map $\varphi\colon\CGK{d}{m}(\C)\to\Mqt{m+1}{2d}$ induces
the zero map on rational cohomology in positive degrees.
\end{proposition}

\begin{proof}
Put $n=2d$. The maps $\varphi$ commute with forgetful maps, so by
Corollary~\ref{cor:gram-generation} it suffices to show that $\varphi^*b^*\chi_S=0$ for the
rooted blow-down $b$ of $\Mqt{m+1}{n}$ and every class $\chi_S\in H^q(K_{n,m-1})$, $q>0$.
The composite $b\varphi$ is the projection of $\CGK{d}{m}(\C)$ to the projective space
$\mathbb P(V_m)$ of $V_m=(\C^d)^m/\C^d$, followed by the map
$\eta_m\colon\mathbb P(V_m)\to K_{n,m-1}$ that sends a configuration to its normalized Gram
form. So $\eta_m^*\chi_S$ is a multiple $c_m\,x^{q/2}$ of a power of the hyperplane class
$x$, and it is zero if $q$ is odd.

Let $m'>m$. Repeating the last point of a configuration defines a linear embedding
$V_m\to V_{m'}$ over the inclusion $K_{n,m-1}\to K_{n,m'-1}$ of a flat. Since $n$ is even,
$\chi_S$ is the restriction of the class $\chi_S$ of $K_{n,m'-1}$, by
Theorem~\ref{thmF}\ref{tF5}. So $\eta_m^*\chi_S=0$ if $c_{m'}=0$ for some $m'>m$. Choose $m'$
with $q\le2(m'-2)$. The configurations contained in a complex line of $\C^d$ form a
subspace $\mathbb P^{m'-2}\subseteq\mathbb P(V_{m'})$, on which $x^{q/2}\ne0$. The map
$\eta_{m'}$ sends it to forms of rank at most $2\le n-1$, where $\chi_S$ restricts to zero
by Theorem~\ref{thmF}\ref{tF3}. Hence $c_{m'}=0$.
\end{proof}

For $d=1$ the corresponding map is injective in some positive degrees; for instance,
$\Mqt{5}{2}\cong\Mq_{0,5}(\C)/\mathrm{conj}$ by \S\ref{subsec:qt-examples}, so
$H^4(\Mqt{5}{2};\Q)\to H^4(\Mq_{0,5}(\C);\Q)$ is an isomorphism.

\section{FI-Modules and Fixed-Degree Growth}
\label{sec:generation}

Fix a degree $k>0$. The groups $H^k(I)$, with the forgetful pullbacks $f_T^*$
along inclusions of input sets and relabeling along bijections, form an
FI-module \cite{CEF}. In this section we determine its structure for every
$n\ge2$, and prove Theorem~\ref{thmJ}. By the support decomposition
\eqref{eq:support}, which holds for every $n$, it is the free FI-module on the
species $\Dcal^k$ (Proposition~\ref{prop:fi-free}); so it is finitely generated if and
only if the supports $a$ with $\Dcal^k([a])\ne0$ are bounded, and in any case the Betti
numbers are given by an exact binomial expansion in $\ell$.

The parity of $n$ decides which case occurs. For odd $n$ a Gram class of type
$(a,S)$ has degree $a+c_n+4\delta$ with $\delta\ge0$, so in a fixed degree the
number of inputs of a Gram vertex is bounded. So the FI-module is generated in arity
at most $k-c_n$, with leading term a hook spanned by Gram classes of a single type
(Theorem~\ref{thm:leading}). For even $n$ the degree $\frac n2-1+4\|S\|$ of a Gram
class does not depend on its number of inputs, so external inputs can be added to
any vertex of a Gram-decorated forest without changing the degree; the FI-module
is then not finitely generated, and the Betti numbers grow exponentially, at a rate
determined by the largest number of Gram vertices in degree $k$
(Proposition~\ref{prop:even-FI}).

\subsection{The free FI-module on the normalized classes}
For a species $F$ of vector spaces, let $M(F)$ be the FI-module with
$M(F)(I)=\bigoplus_{S\subseteq I}F(S)$, an injection $\iota\colon I\to J$ acting by
$F(\iota|_S)\colon F(S)\to F(\iota(S))$; in the notation of \cite{CEF},
$M(F)=\bigoplus_aM(F([a]))$.

\begin{proposition}
\label{prop:fi-free}
For every $n\ge2$ and $k\ge0$, the support decomposition \eqref{eq:support} is an
isomorphism of FI-modules $M(\Dcal^k)\cong H^k$. Consequently:
\begin{enumerate}[label=\textup{(\alph*)},leftmargin=*]
\item \label{ff1} $b_k(\Mqt{\ell}{n})=\sum_ad_{k,a}\binom{\ell-1}{a}$ for every $\ell\ge3$, where
$d_{k,a}=\dim \Dcal^k([a])$;
\item \label{ff2} the quotient of $H^k(I)$ by the span of the pullbacks from proper subsets
of $I$ is isomorphic to $\Dcal^k(I)$, as a representation of $S_I$;
\item \label{ff3} the FI-module $H^k$ is generated by its values on at most $N$ inputs if
and only if $d_{k,a}=0$ for every $a>N$; in particular, it is finitely generated
if and only if $d_{k,a}=0$ for all large $a$.
\end{enumerate}
\end{proposition}

\begin{proof}
For $S\subseteq T\subseteq I$, the pullback $f_T^*\colon H(T)\to H(I)$ maps the
summand $f_S^*\Dcal(S)$ of $H(T)$ onto the summand $f_S^*\Dcal(S)$ of $H(I)$, since
forgetful maps compose, and the maps $f_S^*$ are injective. Relabelings act
compatibly, by equivariance. So \eqref{eq:support} is an isomorphism of
FI-modules, and \ref{ff1} follows by counting subsets. The span of the pullbacks from
the proper subsets of $I$ is $\bigoplus_{S\subsetneq I}f_S^*\Dcal^k(S)$, which gives \ref{ff2},
and \ref{ff3} follows from \ref{ff2} by induction on $|I|$.
\end{proof}

In the terminology of \cite{CEF}, $H^k$ is therefore an FI\#-module, the
partial inverses being given by the caps $\kappa_i$. Part \ref{ff1} is the second identity
of \eqref{eq:binomial}.

\subsection{Odd \texorpdfstring{$n$}{n}}
For odd $n$, by Theorem~\ref{thmF}\ref{tF2}, the positive degrees of $K_{n,d}$ are
\begin{equation}
\label{eq:odd-degrees}
 d-1+\tfrac{n-1}2+4\|S\|=d+1+c_n+4\bigl(\|S\|-\|S_{\min}\|\bigr),
\end{equation}
with $d$ even, so that every positive class has degree at least $d+1+c_n$, with
equality exactly for $S=S_{\min}=\{1,\ldots,\frac{n-1}2\}$. On a rooted input set
with $m$ elements, the Gram classes therefore have degree at least $m+c_n$.

\begin{proposition}
\label{prop:odd-support}
Let $n\ge3$ be odd, let $I$ be a rooted input set with $m=|I|$, and let $k>0$.
\begin{enumerate}[label=\textup{(\alph*)},leftmargin=*]
\item \label{os1} If $\Dcal^k(I)\ne0$, then $k\ge m+c_n$.
\item \label{os2} If $k<m+2c_n$, then $\Dcal^k(I)=b_I^*\widetilde H^k(K_{n,m-1})$.
\end{enumerate}
\end{proposition}

\begin{proof}
By \eqref{eq:normalized-forest} and Theorem~\ref{thm:tree}, $\Dcal(I)$ has a filtration
whose graded pieces are indexed by the forests of $h\ge1$ Gram-decorated trees with leaf set
$I$. If such a forest has $r$ vertices, of types $(a_v,S_v)$, then
$m=h+\sum_v(a_v-1)$, and by \eqref{eq:odd-degrees} its degree is
\[
 k=\sum_v(a_v+c_n+4\delta_v)=m-h+r(c_n+1)+4\sum_v\delta_v\ge m+rc_n,
\]
since $h\le r$. This proves \ref{os1}. If $k<m+2c_n$, then $r=1$, so that $\Dcal^k(I)$ has the
dimension of $\widetilde H^k(K_{n,m-1})$. It contains $b_I^*\widetilde H^k(K_{n,m-1})$, since
$b_I\circ\kappa_i$ is constant, and $b_I^*$ is injective by Theorem~\ref{thm:degeneration}.
\end{proof}

The identification of the leading term as a representation of the full label
group uses the following consequence of the branching rule.

\begin{lemma}
\label{lem:hook-branching}
Let $5\le a\le m$, let $L$ be a set with $m+1$ elements, and let $o\in L$. If $V$ is
a representation of $S_L$ whose restriction to $S_{L\setminus\{o\}}$ is isomorphic
to $\ind_{S_a\times S_{m-a}}^{S_m}(\sgn\boxtimes\mathbf1)$, then
$V\cong\bigwedge^aV_L$.
\end{lemma}

\begin{proof}
By the Pieri rule, the restriction of $V$ is $S^{\mu_1}\oplus S^{\mu_2}$ with
$\mu_1=(m-a+1,1^{a-1})$ and $\mu_2=(m-a,1^a)$, the second term being absent if
$a=m$. By the branching rule \cite{FH}, the restriction of an irreducible
representation $S^\lambda$ of $S_{m+1}$ is the multiplicity-free sum of the $S^\mu$
with $\mu$ obtained from $\lambda$ by removing a corner; it is irreducible only if
$\lambda$ is a rectangle, and removing the corner of a rectangle gives a hook with
at least four rows of length one only if the rectangle is a column. If $a=m$, then
$\mu_1=(1^m)$, and $V$ is the sign representation, which is $\bigwedge^mV_L$. If
$a<m$, then $\mu_1$ has a first row of length at least two and at least four rows
of length one, so an irreducible constituent $S^\lambda$ of $V$ whose restriction
contains $S^{\mu_1}$ has at least two corners, and its restriction is
$S^{\mu_1}\oplus S^{\mu_2}$. Hence $\lambda=(m-a+1,1^a)$, and
$V\cong S^\lambda$, which is $\bigwedge^aV_L$
\cite[Prop.~3.12 and Ex.~4.6]{FH}.
\end{proof}

\begin{theorem}
\label{thm:leading}
Let $n\ge3$ be odd and $k>0$. Then $d_{k,a}=0$ for $a>k-c_n$, so the FI-module
$H^k$ is generated by its values on at most $k-c_n$ inputs, and $b_k(\Mqt{\ell}{n})$ is
a polynomial in $\ell$ of degree at most $k-c_n$. Suppose moreover that $k-c_n$ is
odd and $k\ge c_n^\crit$, put $a_k=k-c_n$ and $L=I\sqcup\{o\}$, and let
$J^k(I)\subseteq H^k(I)$ be the sum of the support summands $f_S^*\Dcal^k(S)$ with
$|S|\le a_k-3$.
\begin{enumerate}[label=\textup{(\alph*)},leftmargin=*]
\item \label{lead1} $\Dcal^k([a_k])$ is spanned by the Gram class of type $(a_k,S_{\min})$,
and $d_{k,a}=0$ for $a_k-3<a<a_k$. Hence
\[
 b_k(\Mqt{\ell}{n})=\binom{\ell-1}{a_k}+\sum_{a\le a_k-3}d_{k,a}\binom{\ell-1}{a},
\]
and the FI-module $H^k$ is not generated by its values on fewer than $a_k$ inputs.
\item \label{lead2} $J^k(I)$ is stable under $S_L$, it contains every product of classes of
positive degree, and $\dim J^k(I)=O(\ell^{a_k-3})$ for fixed $k$.
\item \label{lead3} There is an isomorphism of $S_L$-modules
$H^k(\Mqt{L}{n};\Q)/J^k(I)\cong\bigwedge^{a_k}V_L$, and the quotient is spanned by the
images of the rooted copies of the Gram class of type $(a_k,S_{\min})$.
\item \label{lead4} The span $G^k(L)$ of the forgetful copies of this Gram
class is an $S_L$-stable complement of $J^k(I)$, so that
$H^k(\Mqt{L}{n};\Q)=G^k(L)\oplus J^k(I)$ with $G^k(L)\cong\bigwedge^{a_k}V_L$.
\end{enumerate}
\end{theorem}

\begin{proof}
The first assertions follow from Proposition~\ref{prop:odd-support}\ref{os1} and
Proposition~\ref{prop:fi-free}. Now let $a_k$ be odd with $a_k\ge n+2$.

\ref{lead1} Let $|S|=a$ with $a_k-3<a\le a_k$. Then $k-a<c_n+3\le2c_n$, since $c_n\ge3$, so
by Proposition~\ref{prop:odd-support}\ref{os2}, $\Dcal^k(S)=b_S^*\widetilde H^k(K_{n,a-1})$.
By \eqref{eq:odd-degrees} the positive degrees
of $K_{n,a-1}$ are $a+c_n+4\delta$, $\delta\ge0$, the value $\delta=0$ being attained
only by $S_{\min}$ and only for $a$ odd. So $\Dcal^k(S)$ is the Gram line of type
$(a_k,S_{\min})$ if $a=a_k$, and zero if $a_k-3<a<a_k$. The formula for $b_k$
follows from Proposition~\ref{prop:fi-free}\ref{ff1}, and the last assertion from
Proposition~\ref{prop:fi-free}\ref{ff3}.

\ref{lead2} Since no summand of \eqref{eq:support} in degree $k$ has support of size $a_k-1$
or $a_k-2$,
\[
 H^k(I)=\bigoplus_{|S|=a_k}f_S^*\Dcal^k(S)\oplus J^k(I).
\]
The input group preserves support sizes. A class in $f_S^*\Dcal^k(S)$ with
$|S|\le a_k-3$ is pulled back from $\Mqt{S\sqcup\{o\}}{n}$, so its image under any
$\sigma\in S_L$ is pulled back from $\Mqt{T}{n}$ with $T=\sigma(S\sqcup\{o\})$. Hence it is
pulled back from $\Mqt{T\cup\{o\}}{n}$, and it lies in the sum of the support summands
of size at most $|T\setminus\{o\}|\le a_k-2$. Since there are none of size $a_k-1$ or
$a_k-2$, it lies in $J^k(I)$. A product of classes of degrees $p,q>0$ with supports
$S,T$ is pulled back from $\Pcal(S\cup T)$, and
$|S\cup T|\le(p-c_n)+(q-c_n)\le a_k-3$. Finally,
$\dim J^k(I)=\sum_{a\le a_k-3}d_{k,a}\binom{\ell-1}{a}$.

\ref{lead3} Put $m=|I|$. If $m<a_k$, the quotient $H^k(I)/J^k(I)$ is zero by \ref{lead1} and
the support bound, and $\bigwedge^{a_k}V_L=0$ since $\dim V_L=m$. Suppose now that
$m\ge a_k$. By \ref{lead1} and \ref{lead2}, $H^k(I)/J^k(I)$ is spanned by the images of the rooted
copies of the Gram class, and as a representation of $S_I$ it is
$\ind_{S_{a_k}\times S_{m-a_k}}^{S_m}(\sgn\boxtimes\mathbf1)$, since $S_S$ acts on the
Gram line of $S$ by the sign, by Theorem~\ref{thmF}\ref{tF4}. As $J^k(I)$ is
$S_L$-stable and $a_k\ge n+2\ge5$, Lemma~\ref{lem:hook-branching} gives the
isomorphism.

\ref{lead4} By Proposition~\ref{prop:hook}, the rooted copies form a basis of
$G^k(L)\cong\bigwedge^{a_k}V_L$, so $G^k(L)$ is the first summand in \ref{lead2}, and it is
$S_L$-stable by construction.
\end{proof}

For odd $n$ the homology carries a second structure. For a surjection
$s\colon I\twoheadrightarrow J$, inserting fixed children on the fibers of $s$ with at
least two elements into the varying parent $\Pcal(J)$ defines
$g_s\colon\Pcal(J)\to\Pcal(I)$. By Lemma~\ref{lem:HP} and associativity, its
homotopy class does not depend on the fixed children, and
$g_{t\circ u}\simeq g_u\circ g_t$.

\begin{theorem}
\label{thm:growth}
Let $n\ge3$ be odd and let $k\ge c_n^\crit$. The homology
$I\mapsto H_k(\Pcal(I);\Q)$, as a right $\Com$-module under the substitutions
$g_s$, is generated by its values on at most $k-c_n+1$ inputs. If $k-c_n$ is odd,
it is not generated by its values on fewer inputs.
\end{theorem}

\begin{proof}
Put $A=k-c_n$ and filter the cohomology by support size:
\[
 F_rH^k(I)=\bigoplus_{\substack{S\subseteq I\\|S|\le r}}f_S^*\Dcal^k(S).
\]
Since $k>0$, $F_0H^k(I)=0$, and Theorem~\ref{thm:leading} gives
$F_AH^k(I)=H^k(I)$. Let $s\colon I\twoheadrightarrow J$ be a surjection.
By the compatibility of forgetting and gluing in
Proposition~\ref{prop:inputs}\ref{in2}, the pullback $g_s^*f_S^*x$ of a class
$x\in \Dcal^k(S)$ factors through $\Pcal(s(S))$. If $s|_S$ is injective, this
pullback is exactly the relabeled copy of $x$ on $s(S)$. Otherwise it has
support of size at most $|s(S)|<|S|$; when $s(S)$ is a singleton the map is
constant and the pullback is zero. Thus $g_s^*$ preserves $F_r$, and on
$F_r/F_{r-1}$ it transports an $r$-element support on which $s$ is injective
and kills every collided support.

Use the evaluation pairing to put the dual decreasing filtration on homology:
\begin{align*}
 R_r(I)&=\bigl(F_{r-1}H^k(I)\bigr)^\perp\subseteq H_k(\Pcal(I);\Q),\\
 R_r(I)/R_{r+1}(I)&\cong\bigoplus_{\substack{S\subseteq I\\|S|=r}}\Dcal^k(S)^\vee.
\end{align*}
Here $R_1(I)=H_k(\Pcal(I);\Q)$ and $R_{A+1}(I)=0$. The maps $g_{s*}$ preserve
this filtration. On its $r$th quotient they send a functional on the summand
indexed by $T\subseteq J$ to the sum of its relabeled copies on the subsets
$S\subseteq I$ for which $s|_S\colon S\to T$ is a bijection.

Fix an $r$-element subset $S\subseteq I$. If $I=S$, its dual summand already
occurs on $r$ inputs. Otherwise take the surjection
$s\colon I\twoheadrightarrow S\sqcup\{\ast\}$ whose fibers over $S$ are the
individual singletons and whose fiber over $\ast$ is $I\setminus S$. A
functional on the $S$-summand on these $r+1$ inputs maps to precisely the
chosen $S$-summand on $I$. Consequently $R_r/R_{r+1}$ is generated on at most
$r+1$ inputs.

Choose representatives in $R_r$ for these quotient generators at the same
arities. Given a class in $R_r(I)$, subtract substitutions of these
representatives to obtain a class in $R_{r+1}(I)$. Repeating for
$r=1,\ldots,A$ terminates because $R_{A+1}(I)=0$, and expresses every homology
class using values on at most $A+1=k-c_n+1$ inputs. This proves the upper bound.

For sharpness suppose that $a=k-c_n$ is odd; then $a\ge n+2$, since
$k\ge c_n^\crit$. On $a+1$ inputs the maximal-support summand is
$\ind_{S_a\times S_1}^{S_{a+1}}\sgn_a$, by Theorem~\ref{thm:leading}\ref{lead1} and
Theorem~\ref{thmF}\ref{tF4}, and it contains the sign of $S_{a+1}$ once. By
Theorem~\ref{thm:leading}\ref{lead1}, every other summand in degree $k$ has support
$b\le a-3$. The sum of the summands of support $b$ is induced from
$S_b\times S_{a+1-b}$, the second factor acting trivially, so it contains no sign
since $a+1-b\ge2$. A proper substitution has a fiber containing two labels; the
transposition of these labels changes the sign, while leaving the substitution
homotopic to itself by Lemma~\ref{lem:HP}, so every proper substitution kills
this line, and its dual cannot be generated from smaller arities.
\end{proof}

\subsection{Even \texorpdfstring{$n$}{n}}
For even $n$, by \eqref{eq:gram-degree}, the degree of a Gram vertex of type
$(a,S)$ is $\frac n2-1+4\|S\|$, independently of $a$. As $S$ runs over the sets of
$\frac n2$ positive integers, $\|S\|$ takes every value at least $\|S_{\min}\|$,
so the degrees of Gram vertices are exactly the integers $q\ge c_n^\crit$ with
$q\equiv c_n^\crit\pmod4$, and for a given $S$ the type $(a,S)$ exists for every
$a\ge2\max S+2$.

\begin{proposition}
\label{prop:even-FI}
Let $n\ge2$ be even and $k>0$. Then $H^k(\Mqt{\ell}{n};\Q)\ne0$ for some $\ell$ if and
only if there is an integer $r\ge1$ with $rc_n^\crit\le k$ and
$rc_n^\crit\equiv k\pmod4$. Let $r_k$ be the largest such $r$.
\begin{enumerate}[label=\textup{(\alph*)},leftmargin=*,itemsep=1pt]
\item \label{ef1} If $d_{k,a}\ne0$, then $d_{k,a'}\ne0$ for every $a'\ge a$. So the FI-module
$H^k$ is not finitely generated: for all large $a$ it has elements on $a$ inputs
that are not combinations of pullbacks from fewer inputs.
\item \label{ef2} $\lim_{\ell\to\infty}b_k(\Mqt{\ell}{n})^{1/\ell}=1+r_k$, and the generating
function $\sum_\ell b_k(\Mqt{\ell}{n})z^\ell$ is rational, with all its poles among the
numbers $1/j$, $1\le j\le1+r_k$.
\item \label{ef3} $b_{c_n^\crit}(\Mqt{\ell}{n})=\sum_{a=n+2}^{\ell-1}\binom{\ell-1}{a}$.
\end{enumerate}
\end{proposition}

\begin{proof}
By Theorem~\ref{thm:master}, $d_{k,a}$ is the number of Gram-decorated forests of degree
$k$ with leaf set $[a]$, in the sense of Theorem~\ref{thm:tree}\ref{tr3}: finite sets of
rooted trees, each vertex $v$ carrying a Gram type $(a_v,S_v)$, where $a_v$ is the number
of its inputs, external labels or roots of other trees. The degree of a forest is
$\sum_v(\frac n2-1+4\|S_v\|)$, which gives the first assertion. Attaching a new
external label to a vertex keeps its type admissible and does not change the
degree, which gives \ref{ef1}, together with Proposition~\ref{prop:fi-free}\ref{ff2},\ref{ff3}.

\ref{ef2} By Proposition~\ref{prop:fi-free}\ref{ff1}, $b_k(\Mqt{\ell}{n})$ is the number
of Gram-decorated forests of degree $k$ whose leaves form a subset of $[\ell-1]$.
Deleting the external labels, each vertex keeping its decoration, leaves one of
finitely many \emph{shapes}, each with at most $r_k$ vertices, and a forest is
determined by its shape and by the map that sends each label to the vertex at which
it is attached, or to a point $\ast$ if it is unused. This gives
$b_k(\Mqt{\ell}{n})\le N_k(1+r_k)^{\ell-1}$, where $N_k$ is the number of shapes.
Conversely, for a shape $\sigma$ with $r_k$ vertices, every such map that attaches
at least $2\max S_v+2$ labels to each vertex $v$ defines a forest, each forest
arises from at most $|\operatorname{Aut}\sigma|$ maps, and all but
$o\bigl((1+r_k)^\ell\bigr)$ of the $(1+r_k)^{\ell-1}$ maps are of this kind. Hence
$b_k(\Mqt{\ell}{n})^{1/\ell}\to1+r_k$. More precisely, the forests of shape $\sigma$
correspond to the orbits of $\operatorname{Aut}\sigma$ on the maps for which every vertex $v$
receives at least a certain number of labels, determined by $\sigma$, and
$\operatorname{Aut}\sigma$ acts freely on them, since every childless vertex receives a
label. By inclusion and exclusion, the number of these maps is a sum of terms
$p_j(\ell)\,j^\ell$ with polynomials $p_j$ and $1\le j\le1+r_k$, and the last assertion
follows.

\ref{ef3} In degree $c_n^\crit$ a forest has a single vertex, of type $(a,S_{\min})$
with $a\ge n+2$, since $S_{\min}=\{1,\ldots,\frac n2\}$ is the only set of $\frac n2$
positive integers with $\frac n2-1+4\|S\|=c_n^\crit$. So $d_{c_n^\crit,a}=1$ for
$a\ge n+2$ and zero otherwise.
\end{proof}

For example, for $n=2$ the Gram vertices have degrees $4j$, $j\ge1$, so that
$r_k=k/4$ for $k>0$ with $k\equiv0\pmod4$, and $b_k(\Mqt{\ell}{2})$ has exponential
rate $1+k/4$; for $n=4$, $r_{13}=r_{17}=1$ and $r_{26}=2$.

\begin{proof}[Proof of Theorem~\ref{thmJ}]
Part \ref{tJ1} is Proposition~\ref{prop:fi-free}. Part \ref{tJ2} is
Theorem~\ref{thm:leading}, the last assertion with $J$ the image of $J^k(I)$ and the
exterior power an $S_\ell$-stable complement, which exists by semisimplicity.
Part \ref{tJ3} is Proposition~\ref{prop:even-FI}.
\end{proof}

\subsection{The labeled direct limit}
\label{sec:stable}
Fix an output and a countable set $\Omega$ of inputs, and let
\begin{equation}
\label{eq:colimit}
 A_\infty=\varinjlim_{I\subseteq\Omega,\ |I|<\infty}H(I)
\end{equation}
be the algebraic direct limit of the cohomology rings under forgetful pullbacks.
For finite $S,T\subseteq\Omega$ with $S\cap T\ne\varnothing$, write
$\mu_{S,T}\colon \Ecal^p(S)\otimes \Ecal^q(T)\to \Ecal^{p+q}(S\cup T)$ for the overlap products,
which take values in $\Ecal(S\cup T)$ by Lemma~\ref{lem:connected-primitive}.

\begin{theorem}
\label{thm:persistence}
Every transition map in \eqref{eq:colimit} is split injective, so finite classes and
finite relations persist in the limit, and a class that is cup indecomposable at
its birth arity remains so. In positive degree
\begin{equation}
\label{eq:stable-support}
 A_\infty^k=\bigoplus_{\substack{S\subseteq\Omega\\S\text{ finite}}}\Dcal^k(S),
\end{equation}
and $\Dcal(S)\cdot \Dcal(T)\subseteq \Dcal(S\cup T)$. Let
$B=\Sym\bigl(\bigoplus_S\Ecal(S)\bigr)$ be the free graded-commutative algebra with
generators $\mathbf g_S(x)$ for $x\in \Ecal(S)$, and let $\mathcal R$ be the ideal generated by
$\mathbf g_S(x)\mathbf g_T(y)-\mathbf g_{S\cup T}(\mu_{S,T}(x\otimes y))$ for
$S\cap T\ne\varnothing$. Then evaluation induces an isomorphism
$B/\mathcal R\cong A_\infty$, and for finite $I\subseteq\Omega$
\[
 H^*(\Mqt{I\sqcup\{o\}}{n};\Q)\cong A_\infty/\mathfrak a_I,\qquad
 \mathfrak a_I=\bigoplus_{S\not\subseteq I}\Dcal(S).
\]
\end{theorem}

\begin{proof}
The cap maps are cohomological retractions of the forgetful pullbacks, and
retraction is an algebra map that preserves positive degrees; this gives the first
assertions, and \eqref{eq:stable-support} follows from \eqref{eq:support}. A product
of classes with supports $S$ and $T$ is pulled back from $\Pcal(S\cup T)$ and killed
by the cap of every label of $S\cup T$, so it lies in $\Dcal(S\cup T)$. Evaluation kills
$\mathcal R$, and it is onto by \eqref{eq:stable-support} and \eqref{eq:forest}. In
$B/\mathcal R$ a monomial whose factors have intersecting supports can be shortened,
so $B/\mathcal R$ is spanned by constants and products of primitives with disjoint
supports, whose images are linearly independent; so evaluation is injective.
Finally, $\mathfrak a_I$ is an ideal, since $S\not\subseteq I$ implies
$S\cup T\not\subseteq I$, and capping the labels outside $I$ is the projection along
$\mathfrak a_I$.
\end{proof}

So $A_\infty$ and all the finite cohomology rings are determined by the overlap
products. For odd $n$ these are constrained by degrees.

\begin{proposition}
\label{prop:bounded-overlaps}
Let $n\ge3$ be odd. If $\mu_{S,T}\ne0$ in degrees $p,q$, then
$|S\cup T|\le p+q-2c_n-1$ and $|S\cap T|$ is odd. If moreover $n\equiv3\pmod8$, then
$|S\cap T|\equiv1\pmod4$.
\end{proposition}

\begin{proof}
By \eqref{eq:E-bounds}, $|S|\le p-c_n$ and $|T|\le q-c_n$, the intersection is
nonempty, and $|S|$, $|T|$, $|S\cup T|$ are odd. If $n\equiv3\pmod8$, every tree has
$k-a\equiv3\pmod4$, so $|S|\equiv p-3$, $|T|\equiv q-3$, and $|S\cup T|\equiv p+q-3$
modulo $4$, whence $|S\cap T|\equiv1\pmod4$.
\end{proof}

For $n=3$, Theorem~\ref{thm:ring13} determines the overlap products through
thirteen labels. Every element of $A_\infty^{>0}$ is
nilpotent, but the augmentation ideal is not: if $B_1,B_2,\ldots$ are disjoint sets
of $n+2$ inputs, then each critical class $\alpha_{B_i}$ has square zero, being
pulled back from the sphere $K_{n,n+1}$, while products on distinct blocks are
independent by \eqref{eq:stable-support}. So the $\alpha_{B_i}$ generate
$\Q[t_1,t_2,\ldots]/(t_i^2)$ if $n\equiv2,3\pmod4$, and an exterior algebra if
$n\equiv0,1\pmod4$.

\section{The Three-Sphere and the Open Moduli Spaces}
\label{sec:ring3}

In this section, except in its last two subsections, $n=3$. Theorems~\ref{thmG}
and~\ref{thmH} give the rational cohomology groups of $\Mqt{\ell}{3}$, and
Section~\ref{sec:ring} gives the products of two Gram classes and the vanishing of
Gram monomials with repeated overlaps. Here we go further and study the rational
cohomology ring $H^*(\Mqt{\ell}{3};\Q)$: higher Gram monomials, products of three
critical classes, indecomposable classes that are not Gram classes, and, through
thirteen labels, a complete description of the ring by generators and products
(Theorem~\ref{thm:ring13}). A Gram type is $\lambda=(a,j)$, with $a\ge5$ odd and
$0\le j\le(a-5)/2$, of degree $a+3+4j$ (\S\ref{subsec:gram-classes});
$\beta_{\lambda,A}$ denotes the rooted Gram class of type $\lambda$ on $A\subseteq
I$, as in Section~\ref{sec:ring}, and $\alpha_A$ denotes the critical class on a
five-element input set $A$, of type $(5,0)$ and degree eight. All the results of
Section~\ref{sec:ring} apply; for instance, the products $\alpha_A\alpha_B$ with
$|A\cap B|=1$ on nine inputs span a space of dimension $\binom95=126$
(Proposition~\ref{prop:intersection-one}).

\subsection{Higher monomials and the first additional primitive}
\label{subsec:monomials3}
A connected Gram monomial with $h$ factors of types $(a_v,j_v)$ on a union of $u$
labels has degree $K$ with $K-u=(\omega-h+1)+4h-1+4\sum_vj_v$, where
$\omega=\sum_va_v-u$. A nonzero product lies in $f_U^*\Ecal^K(U)$ by
Lemma~\ref{lem:connected-primitive}, so by \eqref{eq:E-bounds-3} it requires
$K\le3u-7$, and the cycle rank $\omega-h+1$ must be divisible by four.

\begin{corollary}
\label{cor:sixteen}
A Gram monomial whose incidence graph contains a cycle vanishes whenever its
support has at most sixteen inputs.
\end{corollary}

\begin{proof}
A monomial is the forest product of its connected components, so we may
assume that it is connected. By Proposition~\ref{prop:cycle} with $n=3$, where
$\dim K_{3,u-1}=3u-7$, and by induction on the support, it suffices to show that
the following three conditions cannot all fail when $u\le16$: two factors share
at least two labels; the cycle rank is not divisible by four; $K>3u-7$. If they
all fail,
every two factors meet in at most one label, so
$\omega\le\sum_x\binom{\deg x}2\le\binom h2$, the first sum being over the
labels $x$; and the cycle rank $\rho=\omega-h+1$ is at least four. This forces
$h\ge5$. We have $u=\sum_va_v-\rho-h+1$. The bound $a_v\ge5$ gives
$u\ge4h-\rho+1$, and $K\le3u-7$ gives $2\sum_va_v\ge3\rho+6h+4$, hence
$u\ge\rho/2+2h+3$. For $h=5$ we have $\rho\le6$, hence $\rho=4$ and $u\ge17$; for
$h\ge6$ we get $u\ge(8h+7)/3>18$.
\end{proof}

The Gram-generated subalgebra is already too small in degree eighteen. On
eleven inputs, $\dim \Ecal^{18}([11])=793$, $\dim\Gamma^{18}([11])=1$, and the
positive products in $\Ecal^{18}([11])$ are the products $\alpha_A\beta_B$ of the
degree-eight and degree-ten Gram classes with $|A\cap B|=1$, the nested ones
being zero by Theorem~\ref{thm:boundary}; by
Proposition~\ref{prop:intersection-one} they span a space of dimension
$\binom{11}5+\binom{11}7-1=791$. The remaining boundary quotient is a line:
\begin{equation}
\label{eq:nu}
 \Ecal^{18}([11])/(\Gamma^{18}+\text{positive products})\cong\Q.
\end{equation}

\begin{proposition}
\label{prop:nu}
\begin{enumerate}[label=\textup{(\alph*)},leftmargin=*]
\item \label{nu1} The group $S_{12}$ acts on the line \eqref{eq:nu} by the sign. There is a
class $\nu\in \Ecal^{18}([11])$ spanning a sign representation of $S_{12}$ and
mapping to a generator of \eqref{eq:nu}; it is unique up to adding a Gram class
once its image in \eqref{eq:nu} is fixed.
\item \label{nu2} The class $\nu$ is primitive and cup indecomposable, whereas the $126$
quadratic critical directions in $\Ecal^{16}([9])$ are primitive but decomposable.
\item \label{nu3} Let $|A|=5$ and $|B|=11$. If $A\subseteq B$, then $\alpha_A\nu_B=0$. On a
fixed union of fifteen inputs, boundary restriction is injective on the span of
the products $\alpha_A\nu_B$ with $|A\cap B|=1$.
\end{enumerate}
\end{proposition}

\begin{proof}
\ref{nu1} Since $\binom{11}{12}=0$, the uniform formula for $b_{18}$ gives
$H^{18}(\Mqt{12}{3})=\Ecal^{18}([11])$. The product span and $\Gamma^{18}$ are
$S_{12}$-stable, the former because it is spanned by products of all forgetful
copies (Proposition~\ref{prop:hook}), so \eqref{eq:nu} is a character of
$S_{12}$. Its restriction to $S_{11}$ is not trivial, since
$H^{18}(\Mqt{12}{3})^{S_{11}}=0$ by Theorem~\ref{thm:boundary}; hence it is the sign.
By Lemma~\ref{lem:hook-sign}, with flag sets of sizes $6$ and $8$ and $s=11$, the
product span contains no sign. So the sign-isotypic part of $H^{18}(\Mqt{12}{3})$
is $\Gamma^{18}\oplus\Q\nu$ for a suitable $\nu$, which gives existence and
uniqueness.

\ref{nu2} The class $\nu$ lies in $\Ecal^{18}([11])$. Positive degrees start at eight, so
the decomposable classes in $H^{18}(\Mqt{12}{3})$ are the products of degrees
$8+10$, which do not contain $\nu$. The critical directions are products by
Proposition~\ref{prop:intersection-one}.

\ref{nu3} If $A\subseteq B$, then $\alpha_A\nu_B$ lies in $H^{26}(\Pcal(B))$, which is the
Gram line $\Gamma^{26}(B)$ by the uniform formula for $b_{26}$. A transposition of
two labels of $A$ fixes $\alpha_A\nu_B$, since it acts by the sign on both
factors, and it negates $\Gamma^{26}(B)$; so $\alpha_A\nu_B=0$. For the second
assertion, argue as in Proposition~\ref{prop:intersection-one}\ref{io1}, using
Lemma~\ref{lem:hook-sign} with flag sets of sizes $6$ and $12$ and $s=15$.
\end{proof}

The first products involving $\nu$ are therefore the products $\alpha_A\nu_B$ with
$|A|=5$, $|B|=11$, and $|A\cap B|=1$, which lie in $\Ecal^{26}(A\cup B)$ on fifteen
inputs; the other support-allowed intersection, of size five, is nested. By
Proposition~\ref{prop:nu}\ref{nu3}, they are detected on the boundary. They depend
on the choice of $\nu$: replacing $\nu$ by $\nu+c\gamma$ with
$\gamma\in\Gamma^{18}$ adds $c\,\alpha_A\gamma_B$, a product of two Gram classes
with intersection one, which is governed by
Proposition~\ref{prop:intersection-one}.

\subsection{The cohomology ring through thirteen labels}
\label{subsec:ring13}

The results above determine the whole cohomology ring as long as no product
of three positive classes and no product into a top Gram line survives. We
show that this is the case through thirteen labels. One more indecomposable
class appears.

\begin{proposition}
\label{prop:nu-prime}
On eleven inputs, $\dim \Ecal^{22}([11])=793$ and $\dim\Gamma^{22}([11])=1$, and the
positive products in $\Ecal^{22}([11])$, which are the products $\alpha_A\delta_B$
of the critical class with the Gram class $\delta$ of type $(7,1)$ with
$|A\cap B|=1$, span a space of dimension $791$. The quotient
\[
\Ecal^{22}([11])/(\Gamma^{22}+\text{positive products})\cong\Q
\]
is a line on which $S_{12}$ acts by the sign, and there is a primitive,
cup-indecomposable class $\nu'\in \Ecal^{22}([11])$ spanning a sign representation
of $S_{12}$ and mapping to a generator of this line, unique up to adding a Gram
class once its image is fixed.
\end{proposition}

\begin{proof}
By the polynomial $P_{12}(t)$ of \S\ref{subsec:examples},
$\dim H^{22}(\Mqt{12}{3})=793$. By \eqref{eq:forest} and \eqref{eq:E-bounds-3},
$H^{22}(\Mqt{12}{3})=\Ecal^{22}([11])$: a primitive of
degree $22$ needs at least eleven inputs, and two primitives with disjoint supports
in eleven inputs have degree $16$. By \eqref{eq:Gamma}, $\dim\Gamma^{22}([11])=1$.
A positive product in degree $22$ has factors of degrees $8+14$ or $10+12$. Products
$\beta_D\gamma_C$ with $\gamma$ of type $(9,0)$, and products of $\alpha_A$
with the Gram class of type $(11,0)$, have supports meeting in at least two
labels on eleven inputs, so they vanish by Proposition~\ref{prop:two-factor}.
The remaining products $\alpha_A\delta_B$ with $|A\cap B|=1$ span a
space of dimension $\binom{11}5+\binom{11}7-1=791$ by
Proposition~\ref{prop:intersection-one}. The rest of the argument is that of
Proposition~\ref{prop:nu}\ref{nu1},\ref{nu2}: the product span and $\Gamma^{22}$
are $S_{12}$-stable, the quotient character
is nontrivial on $S_{11}$ because $H^{22}(\Mqt{12}{3})^{S_{11}}=0$, the product
span contains no sign by Lemma~\ref{lem:hook-sign} with flag sets of sizes $6$
and $8$ and $s=11$, and the decomposable classes in degree $22$ are the
$791$-dimensional product span.
\end{proof}

For $\ell\ge12$ we write $\nu_U$ and $\nu'_U$ for the rooted copies of $\nu$
and $\nu'$ on an eleven-element subset $U$ of the inputs.

\begin{theorem}
\label{thm:ring13}
Let $3\le\ell\le13$, fix an output, and let $I$ be the set of inputs.
\begin{enumerate}[label=\textup{(\alph*)},leftmargin=*,itemsep=1.5pt]
\item \label{rg1} The algebra $H(I)$ is generated by the rooted Gram classes and, for
$\ell\ge12$, by the classes $\nu_U$ and $\nu'_U$, $U\subseteq I$, $|U|=11$, and
these generators are linearly independent.
\item \label{rg2} A product of two generators of positive degree is nonzero only in the
following two cases:
\begin{enumerate}[label=\textup{(\roman*)},leftmargin=*]
\item \label{rgi} the supports are disjoint, and the product is a forest product;
\item \label{rgii} the product is $\alpha_A\beta_{\mu,B}$ of the critical class with a Gram
class of type $\mu\in\{(5,0),(7,0),(7,1)\}$, with $|A\cap B|=1$, in degree
$16$, $18$, or $22$.
\end{enumerate}
\item \label{rg3} The forest products are linearly independent of each other and of the
products in \ref{rgii}; the linear relations among the products in \ref{rgii} on a fixed
union are exactly the incidence relations of
Proposition~\ref{prop:intersection-one}, with no Gram component.
\item \label{rg4} Every product of three generators of positive degree vanishes.
\end{enumerate}
\end{theorem}

\begin{proof}
Throughout, $m=\ell-1\le12$. By \eqref{eq:E-bounds-3}, a primitive on $a\le12$
inputs in degree $k$ has $a$ odd, $k-a\equiv3\pmod4$, and $a+3\le k\le3a-7$, so
the only nonzero groups $\Ecal^k([a])$ are
\begin{gather*}
 \Ecal^8([5]),\quad \Ecal^{10}([7]),\quad \Ecal^{14}([7]),\quad \Ecal^{12}([9]),\quad
 \Ecal^{16}([9]),\\
 \Ecal^{20}([9]),\quad \Ecal^{14}([11]),\quad \Ecal^{18}([11]),\quad \Ecal^{22}([11]),\quad
 \Ecal^{26}([11]),
\end{gather*}
of dimensions $1,1,1,1,127,1,1,793,793,1$ by \S\ref{subsec:examples}. All of
them are Gram lines except three. $\Ecal^{16}([9])$ is $\Gamma^{16}$ plus the
$126$-dimensional span of the critical products, by
Proposition~\ref{prop:intersection-one}. $\Ecal^{18}([11])$ and $\Ecal^{22}([11])$ are
spanned by their Gram line, the $791$-dimensional product span, and $\nu$,
respectively $\nu'$, by Propositions~\ref{prop:nu} and \ref{prop:nu-prime}. A
forest with $h\ge2$ components has $k\le3m-7h\le22$, and its components have
disjoint supports of sizes at least five, so $h\le2$. By \eqref{eq:forest},
$H(I)$ is therefore spanned by products of at most two primitives, and each
primitive is a combination of generators and of products of two generators;
this proves the generation statement in \ref{rg1}. Moreover $H^{24}=0$ and $H^k=0$
for $k\ge27$:
in degree $24$ a primitive would need $a\equiv1\pmod4$ and $3a-7\ge24$, hence
$a\ge13$, and a forest has degree at most $22$; and $3\ell-10\le29$, with no
nonzero odd groups. The generators lie in distinct support summands of
\eqref{eq:support} or in distinct degrees, except $\nu_U$ and $\nu'_U$, which
are independent of the Gram line and of the products in their primitive
summands by construction; this proves the independence in \ref{rg1}.

For \ref{rg2}, the product of two generators lies in degree $16$, $18$, $20$, $22$,
or $26$, the other even degrees being zero groups or not sums of two degrees
at least eight. The generators of degree at most $14$ are Gram classes of
types $(5,0)$, $(7,0)$, $(9,0)$, $(7,1)$, and $(11,0)$, of degrees $8$, $10$,
$12$, $14$, and $14$. A product of two Gram classes vanishes if their supports
meet in at least two labels (Proposition~\ref{prop:two-factor}). Since the
union of the supports has at most $12$ elements, this kills every product in
degrees $20$ and $22$ except $\alpha_A\delta_B$ with $|A\cap B|\le1$, where
$\delta$ has type $(7,1)$, and every product in degrees $16$ and $18$ except
$\alpha_A\alpha_B$ and $\alpha_A\beta_B$ with $|A\cap B|\le1$. The surviving
products with $|A\cap B|=1$ are those in \ref{rgii}, and those with $A\cap B=\varnothing$
are forest products.

It remains to treat degree $26$. Here $\Dcal^{26}([a])$ vanishes unless $a=11$, and
$\Dcal^{26}([11])=\Gamma^{26}([11])$, so a product of positive classes of degree
$26$ is zero unless its support has eleven elements. The products of two
generators of degree $26$ are of the following forms.
\begin{itemize}[leftmargin=*]
\item $\alpha_A$ times the Gram class of type $(11,1)$, $\beta_D$ times the Gram
class of type $(9,1)$, and the Gram class of type $(9,0)$ times one of type
$(7,1)$ or $(11,0)$. In each case the supports meet in at least two labels, so
the product vanishes.
\item $\alpha_A\nu_U$. If the support is eleven, then $A\subseteq U$, and the
product vanishes by Proposition~\ref{prop:nu}\ref{nu3}.
\end{itemize}
This proves \ref{rg2}. The products in \ref{rgii} and the forest products lie in distinct
support summands of \eqref{eq:support} unless they have the same support, and
Proposition~\ref{prop:intersection-one} gives \ref{rg3}.

For \ref{rg4}, a product of three positive generators has degree at least $24$, so it
can be nonzero only in degree $26$, with factors $\alpha_A,\alpha_B,\beta_D$
and support of size eleven. The supports have total size $17$, so if every two
of them met in at most one label the union would have at least $14$ elements.
Hence two of them meet in at least two labels, and the product vanishes by
Proposition~\ref{prop:two-factor}.
\end{proof}

\subsection{Rational formality in a range}
\label{sec:formality}

Call a space $X$ \emph{rationally formal} if $A_{\mathrm{PL}}(X;\Q)$ is
connected to $(H^*(X;\Q),0)$ by a zigzag of quasi-isomorphisms of commutative
differential graded algebras \cite{Sullivan,BG}; as in the introduction, we assume
no simple connectivity or nilpotence. Over $\Q$, homotopy
transfer identifies formality with the vanishing, after a change of
coordinates, of the higher operations $m_r$, $r\ge3$, of a minimal strictly
unital $C_\infty$-structure on $H^*(X;\Q)$ \cite{Kad,DCH}. Kadeishvili states
his results for simply connected spaces, but the algebraic statements we use
require only $H^1(X;\Q)=0$, which holds for the spaces $\Mqt{\ell}{n}$, $n\ge2$, whose
positive cohomology begins in degree $c_n^\crit\ge4$.

\begin{proof}[Proof of Theorem~\ref{thmK}]
The operation $m_r$ has degree $2-r$, and strict unitality excludes unit
inputs. Put $c=c_n^\crit$. By Theorem~\ref{thmH}\ref{tH1} there are no positive classes if
$\ell\le n+2$; otherwise they have degree at least $c$ and at most
$\dim\Mqt{\ell}{n}=n\ell-\binom{n+2}2=n\ell-c-2$. So for $r\ge3$ the output of $m_r$ lies in
degree at least $rc+2-r\ge3c-1$, which exceeds the dimension if $n\ell\le4c$. If
$n\equiv2,3\pmod4$, all classes have even degree. Then $m_r=0$ for odd $r$, and for even
$r\ge4$ the output of $m_r$ lies in degree at least $4c-2$, which exceeds the dimension
if $n\ell<5c$. In both cases $m_r=0$ for every $r\ge3$, the transferred
$C_\infty$-structure is the cohomology algebra itself, and rectification in
characteristic zero gives the zigzag.
\end{proof}

The argument is similar to that of Miller \cite{Mil}, who showed that a compact
$(k-1)$-connected manifold of dimension at most $4k-2$ is formal, for $k\ge2$.

\begin{corollary}
\label{cor:model13}
For $3\le\ell\le13$, the cochain algebra $A_{\mathrm{PL}}(\Mqt{\ell}{3};\Q)$ is
connected by quasi-isomorphisms to the algebra described in
Theorem~\ref{thm:ring13}, with zero differential.
\end{corollary}

\begin{proof}
Combine Theorem~\ref{thmK}, for $n=3$ and $c=8$, with Theorem~\ref{thm:ring13}.
\end{proof}

\subsection{The open moduli spaces}
\label{sec:open-moduli}

We now compute the compactly supported cohomology of $\Mcal_\ell(S^n)$, for all $n\ge2$
and $\ell\ge4$, and prove Theorem~\ref{thmL}. Put $m=\ell-1$, take the label $\ell$ as
output, so that $I=[m]$, and let $b\colon\Mqt{\ell}{n}\to K=K_{n,m-1}$ be the rooted
blow-down. We denote simplices of $\Delta_{0,\ell}$ by $T$ here, and write $r$ for the
number of splits in $T$. For $q\ge0$ let
\[
C_q^r=\bigoplus_{|T|=r}H^q(B_T)\otimes\mathrm{or}(T),\qquad r\ge0,
\]
with $B_\emptyset=\Mqt{\ell}{n}$. With the alternating sums of the restriction maps as
differentials, $C_q^\bullet$ is a complex of $S_\ell$-modules, and the spectral sequence of
Proposition~\ref{prop:treeSS}, with $r=p+1$, reads
\begin{equation}
\label{eq:openSS}
 E_2=H^r(C_q^\bullet)\ \Longrightarrow\ H^{r+q}_c\bigl(\Mcal_\ell(S^n);\Q\bigr).
\end{equation}

\smallskip\noindent\emph{Reduction to the vertex at the output.}
Let $v_0$ be the vertex of $\Gamma_T$ adjacent to the leaf $\ell$, let $\pi(T)$ be the
partition of $I$ given by the other branches at $v_0$, and let $b_T=b|_{B_T}$. For a
partition $\pi$ of $I$ with at least two blocks, let $X_\pi\cong K_{n,|\pi|-1}$ be the flat
of the forms that vanish on $e_i-e_j$ whenever $i$ and $j$ lie in one block of $\pi$. By
Proposition~\ref{prop:inputs}\ref{in4}, $b_T$ is the projection of
$B_T\cong\prod_v\Mqt{\fl(v)}{n}$ onto the factor at $v_0$, followed by the rooted
blow-down of this factor onto $X_{\pi(T)}$. By Theorem~\ref{thm:degeneration}, $b_T^*$ is
injective on $H^*(X_{\pi(T)})$, and the Leray spectral sequence of $b_T$ degenerates at
$E_2$. Restriction from $B_T$ to $B_{T'}$, for $T\subseteq T'$, is compatible with $b$, so
the groups
\[
G_q^r=\bigoplus_{|T|=r}b_T^*H^q(X_{\pi(T)})\otimes\mathrm{or}(T)\subseteq C_q^r
\]
form a subcomplex.

\begin{lemma}
\label{lem:root-vertex}
For every $q\ge0$, the inclusion $G_q^\bullet\to C_q^\bullet$ induces an isomorphism in
cohomology.
\end{lemma}

\begin{proof}
The Leray filtrations of the groups $H^q(B_T)$, for the maps $b_T$, are compatible with
restriction, and their last steps are the groups $b_T^*H^q(X_{\pi(T)})$. Since the Leray
spectral sequences degenerate, $C_q^\bullet/G_q^\bullet$ is filtered by subcomplexes, with
graded pieces the complexes $H^s(K;\mathcal R_t^\bullet)$ for $s+t=q$ and $t>0$, where
\[
\mathcal R_t^r=\bigoplus_{|T|=r}R^tb_{T*}\Q\otimes\mathrm{or}(T).
\]
We show that $H^s(K;\mathcal R_t^\bullet)$ is exact for all $s$ and all $t>0$.

First, $\mathcal R_t^\bullet$ is an exact complex of sheaves. The stalk of $R^tb_{T*}\Q$ at
$Q\in K$ is $H^t(B_T\cap b^{-1}(Q))$. If $Q$ has no coincidences, then $b^{-1}(Q)$ is a
point, and the stalks vanish. Otherwise let $B$ be a block of $\rho(Q)$ with $|B|\ge2$. By
\eqref{eq:fiber}, every tree in $b^{-1}(Q)$ has the split $s_B=\{B,[\ell]\setminus B\}$. So
for every $T$ not containing $s_B$, either $B_T\cap b^{-1}(Q)$ is empty, or
$T\cup\{s_B\}$ is a simplex and $B_{T\cup\{s_B\}}\cap b^{-1}(Q)=B_T\cap b^{-1}(Q)$. Hence
the complex of stalks is the cone of an isomorphism, and it is exact.

Second, by Theorem~\ref{thm:coeff}, applied to the factor of $B_T$ at $v_0$, every sheaf
$R^tb_{T*}\Q$ is a finite direct sum of sheaves $\Q_{X_\pi}$. Since $X_{\pi'}$ is connected,
a morphism $\Q_{X_\pi}\to\Q_{X_{\pi'}}$ is zero unless $X_{\pi'}\subseteq X_\pi$, that is,
$\pi\le\pi'$. So $\mathcal R_t^\bullet$ is filtered by the partitions $\pi$, with graded
pieces $\Q_{X_\pi}\otimes V_\pi^\bullet$, where the $V_\pi^\bullet$ are complexes of vector
spaces. At a point $Q$ with $\rho(Q)=\sigma$ the complex of stalks is filtered with graded
pieces $V_\pi^\bullet$, $\pi\le\sigma$. It is exact for every $\sigma$; by induction on
$\sigma$, all the complexes $V_\pi^\bullet$ are exact. Hence so is
$H^s(K;\mathcal R_t^\bullet)$, which is filtered with graded pieces
$H^s(X_\pi)\otimes V_\pi^\bullet$.
\end{proof}

\smallskip\noindent\emph{The groups $H^r(C_q^\bullet)$.}
For a finite set $B$ with at least two elements let
$A_B=\widetilde H^{|B|-3}(\Delta_{0,B\sqcup\{\bullet\}};\Q)$, which is $\Q$ if $|B|=2$, and put
$A_B=\Q$ if $|B|=1$. By \S\ref{subsec:whitehouse} this is the only nonzero reduced
cohomology group of $\Delta_{0,B\sqcup\{\bullet\}}$, it has dimension $(|B|-1)!$, and
$A_B\cong\sgn\otimes\Lie_B$ as an $S_B$-module. We place $A_B$ in degree $|B|-1$. For a
partition $\pi$ of a finite set, let $A_\pi=\bigotimes_{B\in\pi}A_B$, formed with the
Koszul sign rule. Its degree is the number of elements of the set minus $|\pi|$, and the
sum of $\dim A_\pi$ over the partitions of a set of $m$ elements into $a$ blocks is the
unsigned Stirling number of the first kind $\stir{m}{a}=|s(m,a)|$.

Fix a partition $\pi$ of $I$ with $|\pi|\ge2$. A simplex $T$ has $\pi(T)=\pi$ if and only
if it consists of the splits $s_B$, for the blocks $B$ of $\pi$ with $|B|\ge2$, and of a
simplex, possibly empty, of each of the complexes $\Delta_{0,B\sqcup\{\bullet\}}$. So the
part of $G_q^\bullet$ with $\pi(T)=\pi$ is the tensor product of $H^q(X_\pi)$ with the
augmented cochain complexes of these simplicial complexes, and its cohomology is
$A_\pi\otimes H^q(X_\pi)$, in degree $r=m-|\pi|$. Filtering $G_q^\bullet$ by $|\pi(T)|$, we
find that $H^*(G_q^\bullet)$ is the cohomology of the complex with the terms
\begin{equation}
\label{eq:flag-complex}
 \bigoplus_{|\pi|=m-r}A_\pi\otimes H^q(X_\pi),\qquad 0\le r\le m-2,
\end{equation}
whose differential merges two blocks of $\pi$ and is induced by restriction to the smaller
flat. Indeed, the first page of the filtration lies in the degrees $r=m-|\pi|$, so only its
first differential can be nonzero; this comes from the splits that divide $v_0$ and merge
exactly two of the branches at $v_0$, since the splits that merge more branches lower
$|\pi(T)|$ by at least two.

For $q=0$ we write $A^r=\bigoplus_{|\pi|=m-r}A_\pi$. The complex $G_0^\bullet$ is the augmented
cochain complex of $\Delta_{0,\ell}$, so that
\begin{equation}
\label{eq:A-exact}
 0\longrightarrow A^0\longrightarrow A^1\longrightarrow\cdots\longrightarrow A^{m-2}
 \quad\text{is exact except at $A^{m-2}$,}
\end{equation}
where its cohomology is
$\widetilde H^{\ell-4}(\Delta_{0,\ell};\Q)\cong\sgn\otimes\Wh_\ell$. By definition this group is
$A_I$. In a simplex $T$ of top dimension of $\Delta_{0,\ell}$ all vertices are trivalent, so
$\pi(T)$ has two blocks; hence the projection of the top cochains onto $A_I$ factors through
a map $A^{m-2}\to A_I$, which merges the two blocks and whose kernel is the image of
$A^{m-3}$. So for every finite set $J$ with at least two elements the spaces $A_\pi$, over all
partitions $\pi$ of $J$, form an exact complex, whose differential merges two blocks.

Let $q>0$. If $n$ is odd, the restriction maps between different flats are zero, by
Theorem~\ref{thmF}\ref{tF5}. By Lemma~\ref{lem:root-vertex},
\begin{equation}
\label{eq:E2-odd}
 H^{m-a}(C_q^\bullet)\cong\bigoplus_{|\pi|=a}A_\pi\otimes H^q(K_{n,a-1}),
\end{equation}
of dimension $\stir{m}{a}$ times the number of Gram types $(a,S)$ with $q(a,S)=q$. If $n$
is even, put
\[
 a_S=2\max S+2,\qquad q_S=\tfrac n2-1+4\|S\|
\]
for a set $S$ of $\frac n2$ positive integers. By Theorem~\ref{thmF}, $H^q(X_\pi)$ has as a
basis the classes $\chi_S$ with $q_S=q$ and $a_S\le|\pi|$, and restriction to a smaller flat
sends $\chi_S$ to $\chi_S$ or to zero. So \eqref{eq:flag-complex} is the direct sum, over the
sets $S$ with $q_S=q$, of the truncated complexes $A^0\to\cdots\to A^{m-a_S}$. Since
$a_S\ge n+2\ge4$, by \eqref{eq:A-exact} each of these has cohomology only in its last degree
$r=m-a_S$, and its dimension there is
\begin{equation}
\label{eq:E2-even}
 u(m,a_S)\coloneqq\Bigl|\sum_{r\le m-a_S}(-1)^r\dim A^r\Bigr|
 =\Bigl|\sum_{j\ge a_S}s(m,j)\Bigr| .
\end{equation}

\smallskip\noindent\emph{Degeneration.}
The row $q=0$ of \eqref{eq:openSS} contributes only to the total degree
$r+q=m-2=\ell-3$. If $n$ is odd, then $q(a,S)=a+c_n+4\delta$ with $\delta\ge0$
(\S\ref{subsec:degrees}), so the rows with $q>0$ contribute only to the total degrees
$m-a+q(a,S)=m+c_n+4\delta$, which are congruent modulo $4$ and larger than $m$. If $n$ is
even, they contribute only to the total degrees $m-a_S+q_S$. These have the same parity as
$m+\frac n2-1$, and they are at least $m$, since $q_S-a_S$ is smallest for $S=S_{\min}$, where
it is $c_n^\crit-(n+2)=\frac12(n-2)(n+3)\ge0$. A differential raises the total degree by one,
so all differentials after $d_1$ vanish, and by semisimplicity
\begin{equation}
\label{eq:open-sum}
 H^k_c\bigl(\Mcal_\ell(S^n);\Q\bigr)\cong\bigoplus_{r+q=k}H^r(C_q^\bullet)
\end{equation}
as $S_\ell$-modules. This proves Theorem~\ref{thmL} up to the identification of the action
of $S_\ell$ on the rows with $q>0$.

\smallskip\noindent\emph{The action of $S_\ell$ for odd $n$.}
For $1\le c\le k$ let $\Eul{k}{c}=\sgn\otimes\bigoplus_{|\Pi|=c}\bigotimes_{B\in\Pi}\Lie_B$,
the sum over the partitions $\Pi$ of $[k]$ into $c$ blocks; this is the Eulerian
representation of $S_k$, see \cite{ER}. Whitehouse's modules satisfy
\cite[Thm.~3.4]{Whi}
\begin{equation}
\label{eq:whitehouse-lift}
 \Lift{\ell}{a}=\sum_{c=1}^{a}\bigl(\Ind_{S_{\ell-1}}^{S_\ell}\Eul{\ell-1}{c}
 -\Eul{\ell}{c}\bigr),\qquad 1\le a\le\ell-1,
\end{equation}
in the representation ring; in particular $\Lift{\ell}{1}=\sgn\otimes\Wh_\ell$.

\begin{lemma}
\label{lem:odd-complex}
Let $n\ge3$ be odd, and let $\lambda=(a,S)$ be a Gram type with $a\le m$ and
$q=q(\lambda)$. The groups
\[
 C_\lambda^r=\bigoplus_{|T|=r}\ \bigoplus_{v}\Gcal_\lambda(\fl(v))\otimes\mathrm{or}(T)
 \subseteq C_q^r,
\]
where $v$ runs over the internal vertices of $\Gamma_T$ and
$\Gcal_\lambda(L)\cong\bigwedge^aV_L$ is as in Proposition~\ref{prop:hook}, form an
$S_\ell$-stable subcomplex. We have $H^r(C_\lambda^\bullet)=0$ for $r\ne m-a$, and
$H^{m-a}(C_\lambda^\bullet)\cong\Lift{\ell}{a}$ as $S_\ell$-modules.
\end{lemma}

\begin{proof}
Let $P\sqcup P'=L$ be a split. A forgetful copy of the Gram class on $\Mqt{L}{n}$ restricts
to zero on the corresponding stratum if its flag set meets $P$ and $P'$ in at least two
elements each, and otherwise to a forgetful copy on one of the two factors. In terms of
$\bigwedge^aV_L$, the component of the restriction in $\Gcal_\lambda(P\sqcup\{\bullet\})$ is
induced by the map $L\to P\sqcup\{\bullet\}$ that sends $P'$ to $\bullet$. So the groups
$C_\lambda^r$ form a subcomplex, and it is $S_\ell$-stable by Proposition~\ref{prop:hook}.

For an internal vertex $v$ of $\Gamma_T$ let $\Pi(T,v)$ be the partition of $[\ell]$ into the
branches at $v$. We filter $C_\lambda^\bullet$ by $|\Pi(T,v)|$. As in the computation of
$H^*(G_q^\bullet)$, the graded piece belonging to a partition $\Pi$ with $k$ blocks has
cohomology $\bigwedge^aV_\Pi\otimes A_\Pi$, in degree $\ell-k$. So $H^*(C_\lambda^\bullet)$ is
the cohomology of the complex with the terms
\[
 W^k=\bigoplus_{|\Pi|=k}\textstyle\bigwedge^aV_\Pi\otimes A_\Pi,\qquad a+1\le k\le\ell,
\]
in degree $\ell-k$, whose differential merges two blocks, as in \eqref{eq:flag-complex}.

\emph{Vanishing.} Let $B_0$ be the block of $\Pi$ that contains $\ell$. The products
of $a$ different vectors $e_B-e_{B_0}$, $B\ne B_0$, form a basis of
$\bigwedge^aV_\Pi$, indexed by the sets $\mathcal J$ of $a$ blocks different from
$B_0$. If $B$ is merged with $B_0$, then $e_B-e_{B_0}$ is mapped to zero, and if two
blocks of $\mathcal J$ are merged, the product is mapped to zero. So the number of
labels in $\bigcup\mathcal J$ does not decrease under the differential, and it is
unchanged only if both merged blocks lie outside $\mathcal J$. We filter by this
number. The graded pieces are sums over the families $\mathcal J$ of $a$ disjoint
nonempty subsets of $[m]$, and the piece of $\mathcal J$ is
$\bigotimes_{B\in\mathcal J}A_B$ tensored with the complex of the spaces $A_{\Pi'}$
over all partitions $\Pi'$ of $[\ell]\setminus\bigcup\mathcal J$. By the remark
after \eqref{eq:A-exact} this complex is exact, unless $\bigcup\mathcal J=[m]$. So
the cohomology of $C_\lambda^\bullet$ is concentrated at $k=a+1$, that is, in degree
$m-a$, and it has dimension $\stir{m}{a}$.

\emph{Character.} Hence $H^{m-a}(C_\lambda^\bullet)=\sum_k(-1)^{k-a-1}W^k$ in the
representation ring. A permutation that exchanges two blocks with $j$ elements acts on
$A_\Pi$ with the additional sign $(-1)^{j-1}$, and its sign in $S_\ell$ is $(-1)^j$. So
$A_\Pi\cong\sgn\otimes\sgn_\Pi\otimes\bigotimes_{B\in\Pi}\Lie_B$, where $\sgn_\Pi$ is the sign
of the induced permutation of the blocks. Since
$\bigwedge^aV_\Pi\otimes\sgn_\Pi\cong\bigwedge^{k-1-a}V_\Pi$ for $|\Pi|=k$, we get
\[
 \sgn\otimes W^k\cong\bigoplus_{|\Pi|=k}\textstyle\bigwedge^{k-1-a}V_\Pi\otimes
 \bigotimes_{B\in\Pi}\Lie_B .
\]
Let $\mathsf L=\sum_{j\ge1}\ch\Lie_j$. In the representation ring
$\bigwedge^iV_\Pi=\sum_{j\ge0}(-1)^j\bigwedge^{i-j}\Q^\Pi$, and the characteristic of the
module $\bigoplus_{|\Pi|=k}\bigwedge^i\Q^\Pi\otimes\bigotimes_B\Lie_B$, summed over $\ell$, is
$e_i[\mathsf L]\,h_{k-i}[\mathsf L]$. Therefore the characteristic of
$\sgn\otimes H^{m-a}(C_\lambda^\bullet)$ is the part of degree $\ell$ of
\[
 \Bigl(\sum_{i\ge0}(-1)^ie_i[\mathsf L]\Bigr)\Bigl(\sum_{c>a}h_c[\mathsf L]\Bigr)
 =(1-p_1)\sum_{c>a}h_c[\mathsf L] .
\]
Here we used that $\sum_{c\ge0}h_c[\mathsf L]=(1-p_1)^{-1}$ is the characteristic of the free
associative algebra, by the Poincar\'e--Birkhoff--Witt theorem, and that the first factor is
its inverse. So $H^{m-a}(C_\lambda^\bullet)$ is equal to
$\sum_{c>a}(\Eul{\ell}{c}-\Ind\Eul{\ell-1}{c})$. This is \eqref{eq:whitehouse-lift}, because
$\sum_{c\ge1}\Eul{\ell}{c}$ and $\sum_{c\ge1}\Ind\Eul{\ell-1}{c}$ are both the regular
representation.
\end{proof}

\begin{proof}[Proof of Theorem~\ref{thmL} for odd $n$]
For given $a$ and $q$ consider the map of $S_\ell$-modules
\[
 \bigoplus_\lambda H^{m-a}(C_\lambda^\bullet)\longrightarrow H^{m-a}(C_q^\bullet),
\]
the sum over the Gram types $\lambda=(a,S)$ with $q(\lambda)=q$. By
Lemma~\ref{lem:root-vertex} and \eqref{eq:E2-odd}, its target is spanned by the classes of
$b_T^*\chi_S$ for simplices $T$ with $|\pi(T)|=a$ and $|T|=m-a$. For these the vertex $v_0$
has valence $a+1$ and the other vertices are trivalent, $b_T^*\chi_S$ lies in
$\Gcal_\lambda(\fl(v_0))$, and $b_T^*\chi_S\otimes\mathrm{or}(T)$ is a cocycle, because Gram
classes vanish on the boundary (Theorem~\ref{thm:boundary}). So the map is
surjective. Both sides have the same dimension, by \eqref{eq:E2-odd} and
Lemma~\ref{lem:odd-complex}, so it is an isomorphism, and the theorem follows from
\eqref{eq:open-sum}.
\end{proof}

\smallskip\noindent\emph{The action of $S_\ell$ for even $n$.}
For $4\le a\le m$ let $U_\ell^{(a)}$ be the quotient of the $S_\ell$-module
$\bigoplus_T\mathrm{or}(T)$, over the simplices $T$ with $m-a$ elements whose tree has one
vertex of valence $a+1$ and otherwise only trivalent vertices, by the following relations,
in which $s\wedge T'$ denotes $T'\cup\{s\}$, oriented by $s$ followed by $T'$.
\begin{enumerate}[label=\textup{(\Alph*)},leftmargin=*,itemsep=1.5pt]
\item \label{ua} If $\Gamma_{T'}$ has one vertex of valence $a+1$, one vertex $w$ of valence
four, and otherwise only trivalent vertices, then $\sum_ss\wedge T'=0$, the sum over the
three splits $s$ that divide $w$.
\item \label{ub} If $\Gamma_{T'}$ has one vertex $v$ of valence $a+2$ and otherwise only
trivalent vertices, and if $i\in\fl(v)$, then $\sum_{j\ne i}s_{ij}\wedge T'=0$, where
$s_{ij}$ divides $v$ and separates the flags $i,j$ from the others.
\end{enumerate}

\begin{lemma}
\label{lem:even-module}
We have $\dim U_\ell^{(a)}\le u(m,a)$, with $u(m,a)$ as in \eqref{eq:E2-even}.
\end{lemma}

\begin{proof}
Let $T$ be a simplex as in the definition, $v$ the vertex of valence $a+1$, and $B_0$ the
branch at $v$ that contains $\ell$. If $|B_0|\ge2$, the edge from $v$ to $B_0$ ends at a
trivalent vertex, with two further branches $C$ and $B_0'$, where $\ell\in B_0'$. Contract
this edge; relation \ref{ub} for the flag $i$ of $C$ expresses the generator of $T$ through
generators for which the branch containing $\ell$ is $B_0'$. By induction, $U_\ell^{(a)}$ is
spanned by the simplices with $B_0=\{\ell\}$, that is, with $v=v_0$ and $|\pi(T)|=a$, and by
\ref{ua} these span a quotient of $A^{m-a}$. Now let $T'$ be as in \ref{ub} with $v=v_0$. The
relation for $i\ne\ell$ expresses $s_{i\ell}\wedge T'$ as
$-\sum_{j\ne i,\ell}s_{ij}\wedge T'$. Summing over $i$ and using the relation for $\ell$, we
find that $2\sum s_{ij}\wedge T'=0$, the sum over the pairs $\{i,j\}$ of flags different from
$\ell$. This is the image of $T'$ under the differential $A^{m-a-1}\to A^{m-a}$. So
$U_\ell^{(a)}$ is a quotient of the cokernel of this differential, whose dimension is
$u(m,a)$ by \eqref{eq:A-exact}.
\end{proof}

\begin{proof}[Proof of Theorem~\ref{thmL} for even $n$]
Let $S$ be a set of $\frac n2$ positive integers with $a_S=a\le m$ and $q_S=q$. The Gram
class $\beta_S=b^*\chi_S$ on $a$ inputs vanishes on every boundary stratum of $\Mqt{L}{n}$,
$|L|=a+1$, and it is invariant under $S_L$, by
Proposition~\ref{prop:even-boundary}\ref{eb1}, since $a=2\max S+2$. So for $T$ as in the
definition of $U_\ell^{(a)}$, the class $\beta_S$, placed at the vertex of valence $a+1$, is
a cocycle in $C_q^{m-a}$, and in this way $\bigoplus_T\mathrm{or}(T)$ is mapped equivariantly
to $H^{m-a}(C_q^\bullet)$. The relations hold in the target. The sum in \ref{ua} is the
differential of $\beta_S\otimes T'$. The sum in \ref{ub} is the differential of
$f_i^*\beta_S\otimes T'$, where $f_i$ forgets the flag $i$ of $v$; indeed $f_i^*\beta_S$
restricts to $\beta_S$ on the strata given by the splits $s_{ij}$, and to zero on the
others. So we obtain a map of $S_\ell$-modules
\[
 \bigoplus_{a_S=a,\ q_S=q}U_\ell^{(a)}\longrightarrow H^{m-a}(C_q^\bullet).
\]
It is surjective, by Lemma~\ref{lem:root-vertex} and the computation of
$H^{m-a}(G_q^\bullet)$, as for odd $n$. By Lemma~\ref{lem:even-module} and
\eqref{eq:E2-even}, the dimension of its source is at most that of its target. So it is an
isomorphism.

For $n=2$ and $S=\{j\}$ we have $a=2j+2$ and $q=4j$, so that $m-a+q=\ell-3+2j$. By
\eqref{eq:open-sum} and Remark~\ref{rem:noduality},
\[
 U_\ell^{(2j+2)}\cong H^{\ell-3+2j}_c\bigl(\Mcal_\ell(S^2);\Q\bigr)
 \cong H^{\ell-3-2j}\bigl(M_{0,\ell}(\C);\Q\bigr).
\]
The module $U_\ell^{(a)}$ does not depend on $n$, and $a_S$ is even for every $S$. So
$U_\ell^{(a_S)}\cong H^{\ell-1-a_S}(M_{0,\ell}(\C);\Q)$ for all even $n$, and the theorem
follows from \eqref{eq:open-sum}.
\end{proof}

\begin{remark}
\label{rem:odd-a}
Only the modules $U_\ell^{(a)}$ with $a$ even occur in Theorem~\ref{thmL}, but
\[
 U_\ell^{(a)}\cong H^{\ell-1-a}\bigl(M_{0,\ell}(\C);\Q\bigr)
\]
as $S_\ell$-modules for every $a$ with $4\le a\le\ell-1$. To see this, replace the
rooted blow-down $\Mqt{\ell}{2}\to K_{2,\ell-2}=\CP^{\ell-3}/\mathrm{conj}$ by the
blow-down $\Mq_{0,\ell}(\C)\to\CP^{\ell-3}$ (see Proposition~\ref{prop:cgk}). The
arguments of Section~\ref{sec:additive} still apply, since they use only the gluing maps,
the forgetful maps, the blow-down, and the path connectedness of the spaces; for three
inputs $\Mq_{0,4}(\C)\cong S^2$ is not contractible, but the idempotents $p_i$ of
Lemma~\ref{lem:commute} are then all equal to the projection onto degree zero. The
arguments of this subsection apply as well. The flats
are now $X_\pi\cong\CP^{|\pi|-2}$, and the Leray spectral sequences degenerate, since
all cohomology groups are in even degrees. The role of the classes $\chi_S$ with
$a_S=a$ is played by the power $x^{a-2}$ of the hyperplane class, which restricts to
zero on $X_\pi$ exactly when $|\pi|<a$. Its pullback to $\Mq_{0,a+1}(\C)$ is the
orientation class, which is invariant under $S_{a+1}$ and vanishes on the boundary.
The rows $q=2a-4$ of \eqref{eq:openSS} contribute to the total degrees $\ell-5+a$,
which increase with $q$, so no differentials remain, and
$U_\ell^{(a)}\cong H^{\ell-5+a}_c(M_{0,\ell}(\C);\Q)$. The claim follows by Poincar\'e
duality. Complex conjugation acts on $x^{a-2}$ by $(-1)^a$, so $x^{a-2}$ is the pullback
of a class of $K_{2,\ell-2}$ if and only if $a$ is even; this is why the odd values of $a$
do not occur for $n=2$.
\end{remark}

The groups in Theorem~\ref{thmL}, with the action of $S_{\ell-1}$, can also be found
without the quartet compactification. By Theorem~\ref{thmA}, $\Mcal_\ell(S^n)$ is the
complement in the Gram body $K_{n,\ell-2}$ of the flats $X_\pi$, where $\pi$ is not the
partition into singletons, and \eqref{eq:flag-complex} is the first term of the spectral
sequence of this stratification \cite{Pet}; compare the formula of Goresky and MacPherson
\cite{GMP,DGM} for arrangements of linear subspaces. The degeneration argument is the
same. It is the action of $S_\ell$ that requires the symmetric compactification.

\begin{example}
\label{ex:open-small}
For $n=3$ the Gram types with at most eight inputs are $(5,\{1\})$, $(7,\{1\})$, and
$(7,\{2\})$, of degrees $8$, $10$, and $14$. So $H^k_c(\Mcal_8(S^3);\Q)$ is
$\sgn\otimes\Wh_8$ for $k=5$, $\Lift{8}{5}\oplus\sgn$ for $k=10$, and $\sgn$ for $k=14$, and
it is zero otherwise; the dimensions are $720$, $175+1$, and $1$, and
\[
\Lift{8}{5}\cong S^{(5,1^3)}\oplus S^{(3,3,1,1)}\oplus S^{(3,2,1^3)}\oplus S^{(2,2,1^4)}.
\]
For $\ell=9$ the nonzero groups are $\sgn\otimes\Wh_9$ in degree $6$,
$\Lift{9}{5}\oplus\Lift{9}{7}$ in degree $11$, and $\Lift{9}{7}\cong S^{(3,1^6)}$ in
degree $15$, of dimensions $5040$, $1960+28$, and $28$. For $n=4$ and $\ell=9$ the sets
$\{1,2\}$, $\{1,3\}$, and $\{2,3\}$ give $H^2(M_{0,9}(\C);\Q)$, of dimension $295$, in degree
$15$, and trivial modules in degrees $17$ and $21$.
\end{example}

Theorem~\ref{thmL} gives the Euler characteristics of Theorem~\ref{thmC} again, in a
different form. A third way to compute them uses only the Euler characteristics of the
quartet compactifications. By the Mayer--Vietoris formula for the
cover $\{B_s\}$,
$\chi_c(\Mcal_\ell(S^n))=\chi(\Mqt{\ell}{n})-\chi(\partial \Mqt{\ell}{n})
=\sum_S(-1)^{|S|}\chi(B_S)$, the sum being over all simplices $S$ of $\Delta_{0,\ell}$,
the empty one included.

\begin{proposition}
\label{prop:chi-open}
Let $n\ge2$, and let $T(z)$ be the power series without constant term determined by
\[
T=z-\sum_{k\ge2}\chi(\Mqt{k+1}{n})\,\frac{T^k}{k!}.
\]
Then
$\sum_{\ell\ge3}\chi_c\bigl(\Mcal_\ell(S^n)\bigr)\,\frac{z^{\ell-1}}{(\ell-1)!}=z-T(z)$.
\end{proposition}

\begin{proof}
Each simplex $S$ of $\Delta_{0,\ell}$ is the set of splits of a stable tree, and
$(-1)^{|S|}\chi(B_S)$ is the product of a factor $-1$ for each internal edge and a
factor $\chi(\Mqt{\fl(v)}{n})$ for each internal vertex. Root the trees at the leaf
$\ell$. A branch is either a leaf or an internal edge followed by a vertex with at
least two branches, so the exponential generating function of the weighted
branches satisfies the stated equation, and a tree is a vertex adjacent to $\ell$
with at least two branches, which gives $\sum_{k\ge2}\chi(\Mqt{k+1}{n})T^k/k!=z-T$.
\end{proof}

The numbers $\chi(\Mqt{k}{n})$ are given by Theorem~\ref{thmH}\ref{tH2} at $t=-1$. So
Proposition~\ref{prop:chi-open} computes the Euler characteristics of all the open moduli
spaces from the Betti numbers of the quartet compactifications.

\section{Open Problems}
\label{sec:problems}

We conclude with some questions that are left open by the results above.

\begin{problem}
\label{prob:geometric}
Theorem~\ref{thmL} expresses $H^*_c(\Mcal_\ell(S^n);\Q)$ through the cohomology of
$M_{0,\ell}(\C)$ for even $n$ and, by \cite{ER}, through that of
$\Conf_\ell(\mathrm{SU}_2)/\mathrm{SU}_2$ for odd $n$. Is there a geometric explanation, by
maps or correspondences between these spaces?
\end{problem}

\begin{problem}
\label{prob:ordinary}
Compute the ordinary cohomology $H^*(\Mcal_\ell(S^n);\Q)$ for $n\ge3$, which is not related
to $H^*_c$ by duality (Remark~\ref{rem:noduality}), and the cohomology of the strata $T_j$ of
constant span for $2\le j\le\ell-4$.
\end{problem}

\begin{problem}
\label{prob:ring}
Determine the ring $H^*(\Mqt{\ell}{n};\Q)$. For even $n$ it is generated by forgetful
pullbacks of Gram classes, and the relations are to be found. For $n=3$ the first case not
covered by Theorem~\ref{thm:ring13} is $\ell=14$, where triple products of critical
classes appear.
\end{problem}

\begin{problem}
\label{prob:koszul}
Find a presentation of the operad $H_*(\Mqt{\bullet+1}{n};\Q)$. Is it Koszul, with
$H^*_c(\Mcal_{\bullet+1}(S^n);\Q)$ as its Koszul dual, up to duality and suspension, as is the
case for $\Mq_{0,\bullet+1}(\C)$ by \cite{Get}? In the proof of Theorem~\ref{thmL} the
cohomology of the complexes $C_q^\bullet$ is concentrated on trees with trivalent vertices
and at most one further vertex, which carries a Gram class; this is what one expects for a
Koszul operad, see \cite[Ch.~7]{LoV}.
\end{problem}

\begin{problem}
\label{prob:formal}
Is $\Mqt{\ell}{n}$ rationally formal for all $\ell$ and $n$? More strongly, is
$\Mqt{\bullet+1}{n}$ formal as an operad, that is, connected to its homology operad by
quasi-isomorphisms of operads of chain complexes? This is true for
$\Mq_{0,\bullet+1}(\C)$ \cite{GNPR}, for the little $n$-disks operads
\cite{Ko,LV,FW}, and, over $\R$, for the framed little $n$-disks operads with $n$
even \cite{KW}. Are the Gram bodies $K_{n,d}$ rationally formal for $n\equiv2,3\pmod4$ and
$n\ge6$?
\end{problem}

\begin{problem}
\label{prob:integral}
What are the integral cohomology and the homotopy type of $\Mqt{\ell}{n}$? The torsion in the
homology of the Gram bodies $K_{n,d}$ has order two \cite{KBCL}. Is this also true for
$\Mqt{\ell}{n}$?
\end{problem}


\begin{thebibliography}{99}

\bibitem{Agr} A.~A.~Agrachev, \emph{On the space of symmetric operators with multiple
ground states}, Funktsional.\ Anal.\ i Prilozhen.\ 45 (2011), no.~4, 1--15; English
transl., Funct.\ Anal.\ Appl.\ 45 (2011), 241--251.

\bibitem{AguiarMahajan} M.~Aguiar, S.~Mahajan, \emph{Hopf monoids in the
category of species}, in: Hopf Algebras and Tensor Categories, Contemp.\ Math.\
585, Amer.\ Math.\ Soc., Providence, RI, 2013, pp.~17--124;
arXiv:1210.3120. Numbering of results as in the arXiv version.

\bibitem{AK} F.~Ardila, C.~J.~Klivans, \emph{The Bergman complex of a matroid and
phylogenetic trees}, J.\ Combin.\ Theory Ser.\ B 96 (2006), 38--49.

\bibitem{Arn} V.~I.~Arnol'd, \emph{The cohomology ring of the colored braid
group}, Mat.\ Zametki 5 (1969), 227--231; English transl., Math.\ Notes 5 (1969),
138--140.

\bibitem{AS} S.~Axelrod, I.~M.~Singer, \emph{Chern--Simons perturbation theory.
II}, J.\ Differential Geom.\ 39 (1994), 173--213.

\bibitem{BBLSW} E.~Babson, A.~Bj\"orner, S.~Linusson, J.~Shareshian, V.~Welker,
\emph{Complexes of not $i$-connected graphs}, Topology 38 (1999), 271--299.

\bibitem{Bar} H.~Barcelo, \emph{On the action of the symmetric group on the free
Lie algebra and the partition lattice}, J.\ Combin.\ Theory Ser.\ A 55 (1990),
93--129.

\bibitem{BLL} F.~Bergeron, G.~Labelle, P.~Leroux, \emph{Combinatorial Species
and Tree-like Structures}, Encyclopedia Math.\ Appl.\ 67, Cambridge Univ.\
Press, Cambridge, 1998.

\bibitem{BHV} L.~J.~Billera, S.~P.~Holmes, K.~Vogtmann, \emph{Geometry of the
space of phylogenetic trees}, Adv.\ Appl.\ Math.\ 27 (2001), 733--767.

\bibitem{Bjo80} A.~Bj\"orner, \emph{Shellable and Cohen--Macaulay partially
ordered sets}, Trans.\ Amer.\ Math.\ Soc.\ 260 (1980), 159--183.

\bibitem{Bjo} A.~Bj\"orner, \emph{On the homology of geometric lattices},
Algebra Universalis 14 (1982), 107--128.

\bibitem{BCR} J.~Bochnak, M.~Coste, M.-F.~Roy, \emph{Real Algebraic Geometry},
Ergeb.\ Math.\ Grenzgeb.\ (3) 36, Springer, Berlin, 1998.

\bibitem{Bor} K.~Borsuk, \emph{On the imbedding of systems of compacta in
simplicial complexes}, Fund.\ Math.\ 35 (1948), 217--234.

\bibitem{BotI} B.~Botvinnik, \emph{Canonical metrics on punctured spheres, I: the
mass matrix and the polygon model}, preprint, 2026, arXiv:2611.20272.

\bibitem{BotII} B.~Botvinnik, \emph{Canonical metrics on punctured spheres, II:
compactified moduli spaces of black holes}, preprint, 2026, arXiv:2611.20282.

\bibitem{BG} A.~K.~Bousfield, V.~K.~A.~M.~Gugenheim, \emph{On $PL$ de Rham
theory and rational homotopy type}, Mem.\ Amer.\ Math.\ Soc.\ 8 (1976),
no.~179.

\bibitem{Bre} G.~E.~Bredon, \emph{Introduction to Compact Transformation
Groups}, Pure Appl.\ Math.\ 46, Academic Press, New York, 1972.

\bibitem{Bredon} G.~E.~Bredon, \emph{Sheaf Theory}, 2nd ed., Grad.\ Texts in
Math.\ 170, Springer, New York, 1997.

\bibitem{BCS} F.~Brown, S.~Carr, L.~Schneps, \emph{The algebra of cell-zeta
values}, Compos.\ Math.\ 146 (2010), 731--771.

\bibitem{Bun} P.~Buneman, \emph{The recovery of trees from measures of
dissimilarity}, in: Mathematics in the Archaeological and Historical Sciences,
Edinburgh Univ.\ Press, 1971, 387--395.

\bibitem{CGK} L.~Chen, A.~Gibney, D.~Krashen, \emph{Pointed trees of projective
spaces}, J.\ Algebraic Geom.\ 18 (2009), 477--509.

\bibitem{CEF} T.~Church, J.~S.~Ellenberg, B.~Farb, \emph{FI-modules and
stability for representations of symmetric groups}, Duke Math.\ J.\ 164 (2015),
1833--1910.

\bibitem{Cohen} F.~R.~Cohen, \emph{The homology of $\mathcal C_{n+1}$-spaces,
$n\ge0$}, in: F.~R.~Cohen, T.~J.~Lada, J.~P.~May, \emph{The Homology of Iterated
Loop Spaces}, Lecture Notes in Math.\ 533, Springer, Berlin, 1976, pp.~207--351.

\bibitem{DCP} C.~De Concini, C.~Procesi, \emph{Wonderful models of subspace
arrangements}, Selecta Math.\ (N.S.) 1 (1995), 459--494.

\bibitem{DGM} P.~Deligne, M.~Goresky, R.~MacPherson, \emph{L'alg\`ebre de cohomologie
du compl\'ement, dans un espace affine, d'une famille finie de sous-espaces affines},
Michigan Math.\ J.\ 48 (2000), 121--136.

\bibitem{DM} P.~Deligne, G.~D.~Mostow, \emph{Monodromy of hypergeometric functions
and non-lattice integral monodromy}, Inst.\ Hautes \'Etudes Sci.\ Publ.\ Math.\ 63
(1986), 5--89.

\bibitem{Dev} S.~L.~Devadoss, \emph{Tessellations of moduli spaces and the mosaic
operad}, in: Homotopy Invariant Algebraic Structures (Baltimore, MD, 1998),
Contemp.\ Math.\ 239, AMS, Providence, RI, 1999, 91--114.

\bibitem{DHSS} V.~Dotsenko, E.~Hoefel, S.~Shadrin, G.~Solomadin, \emph{Operads of
moduli spaces of points in $\C^d$ revisited}, preprint, 2025, arXiv:2509.20331.

\bibitem{DE} A.~Douady, C.~J.~Earle, \emph{Conformally natural extension of
homeomorphisms of the circle}, Acta Math.\ 157 (1986), 23--48.

\bibitem{DC} G.~C.~Drummond-Cole, \emph{Homotopically trivializing the circle in the
framed little disks}, J.\ Topol.\ 7 (2014), 641--676.

\bibitem{DCH} G.~C.~Drummond-Cole, G.~Horel, \emph{Homotopy transfer and
formality}, Ann.\ Inst.\ Fourier 71 (2021), 2079--2116.

\bibitem{ER} N.~Early, V.~Reiner, \emph{On configuration spaces and Whitehouse's lifts
of the Eulerian representations}, J.\ Pure Appl.\ Algebra 223 (2019), 4524--4535.

\bibitem{EHKR} P.~Etingof, A.~Henriques, J.~Kamnitzer, E.~M.~Rains, \emph{The
cohomology ring of the real locus of the moduli space of stable curves of genus
$0$ with marked points}, Ann.\ of Math.\ (2) 171 (2010), 731--777.

\bibitem{Fei} E.~M.~Feichtner, \emph{Complexes of trees and nested set complexes},
Pacific J.\ Math.\ 227 (2006), 271--286.

\bibitem{FS} E.~M.~Feichtner, B.~Sturmfels, \emph{Matroid polytopes, nested sets and
Bergman fans}, Port.\ Math.\ (N.S.) 62 (2005), 437--468.

\bibitem{Fol} J.~Folkman, \emph{The homology groups of a lattice}, J.\ Math.\
Mech.\ 15 (1966), 631--636.

\bibitem{Fre} B.~Fresse, \emph{Homotopy of Operads and Grothendieck--Teichm\"uller
Groups. Part 1: The Algebraic Theory and its Topological Background}, Math.\ Surveys
Monogr.\ 217, Amer.\ Math.\ Soc., Providence, RI, 2017.

\bibitem{FW} B.~Fresse, T.~Willwacher, \emph{The intrinsic formality of
$E_n$-operads}, J.\ Eur.\ Math.\ Soc.\ 22 (2020), 2047--2133.

\bibitem{FH} W.~Fulton, J.~Harris, \emph{Representation Theory: A First
Course}, Grad.\ Texts in Math.\ 129, Springer, New York, 1991.

\bibitem{FM} W.~Fulton, R.~MacPherson, \emph{A compactification of configuration
spaces}, Ann.\ of Math.\ (2) 139 (1994), 183--225.

\bibitem{Gai} G.~Gaiffi, \emph{The actions of $S_{n+1}$ and $S_n$ on the cohomology ring
of a Coxeter arrangement of type $A_{n-1}$}, Manuscripta Math.\ 91 (1996), 83--94.

\bibitem{GKS} P.~Gallardo, M.~Kerr, L.~Schaffler, \emph{Geometric interpretation of
toroidal compactifications of moduli of points in the line and cubic surfaces}, Adv.\
Math.\ 381 (2021), Paper No.~107632.

\bibitem{GaR} P.~Gallardo, E.~Routis, \emph{Wonderful compactifications of the moduli
space of points in affine and projective space}, Eur.\ J.\ Math.\ 3 (2017), 520--564.

\bibitem{GHP} L.~Gerritzen, F.~Herrlich, M.~van der Put, \emph{Stable $n$-pointed trees of
projective lines}, Indag.\ Math.\ 50 (1988), 131--163.

\bibitem{Get} E.~Getzler, \emph{Operads and moduli spaces of genus $0$ Riemann
surfaces}, in: The Moduli Space of Curves (Texel Island, 1994), Progr.\ Math.\
129, Birkh\"auser, Boston, 1995, 199--230.

\bibitem{GK} E.~Getzler, M.~M.~Kapranov, \emph{Cyclic operads and cyclic
homology}, in: Geometry, Topology, \& Physics, Conf.\ Proc.\ Lecture Notes Geom.\
Topology IV, Int.\ Press, Cambridge, MA, 1995, 167--201.

\bibitem{GR} C.~Godsil, G.~Royle, \emph{Algebraic Graph Theory}, Grad.\ Texts
in Math.\ 207, Springer, New York, 2001.

\bibitem{GMP} M.~Goresky, R.~MacPherson, \emph{Stratified Morse Theory}, Ergeb.\ Math.\
Grenzgeb.\ (3) 14, Springer, Berlin, 1988.

\bibitem{GNPR} F.~Guill\'en Santos, V.~Navarro, P.~Pascual, A.~Roig,
\emph{Moduli spaces and formal operads}, Duke Math.\ J.\ 129 (2005), 291--335.

\bibitem{HS} P.~Hanlon, R.~P.~Stanley, \emph{A $q$-deformation of a trivial symmetric
group action}, Trans.\ Amer.\ Math.\ Soc.\ 350 (1998), 4445--4459.

\bibitem{Has} B.~Hassett, \emph{Moduli spaces of weighted pointed stable curves},
Adv.\ Math.\ 173 (2003), 316--352.

\bibitem{HM} K.~Hulek, Y.~Maeda, \emph{Revisiting the moduli space of $8$ points on
$\mathbb{P}^1$}, Adv.\ Math.\ 463 (2025), Paper No.~110126.

\bibitem{Kad} T.~Kadeishvili, \emph{Cohomology $C_\infty$-algebra and
rational homotopy type}, in: Algebraic Topology --- Old and New, Banach Center
Publ.\ 85, Polish Acad.\ Sci., Warsaw, 2009, pp.~225--240.

\bibitem{Kam} Y.~Kamiyama, \emph{Euler characteristic of the moduli space of polygons
in higher-dimensional Euclidean space}, Kyushu J.\ Math.\ 54 (2000), 333--369.

\bibitem{KLM} M.~Kapovich, B.~Leeb, J.~J.~Millson, \emph{Convex functions on
symmetric spaces, side lengths of polygons and the stability inequalities for
weighted configurations at infinity}, J.\ Differential Geom.\ 81 (2009), 297--354.

\bibitem{KM} M.~Kapovich, J.~J.~Millson, \emph{The symplectic geometry of polygons
in Euclidean space}, J.\ Differential Geom.\ 44 (1996), 479--513.

\bibitem{Keel} S.~Keel, \emph{Intersection theory of moduli space of stable
$n$-pointed curves of genus zero}, Trans.\ Amer.\ Math.\ Soc.\ 330 (1992),
545--574.

\bibitem{KBCL} D.~G.~Kendall, D.~Barden, T.~K.~Carne, H.~Le, \emph{Shape and
Shape Theory}, Wiley Series in Probability and Statistics, Wiley, Chichester,
1999.

\bibitem{KW} A.~Khoroshkin, T.~Willwacher, \emph{Real models for the framed little
$n$-disks operads}, J.\ Topol.\ 18 (2025), Paper No.~e70042.

\bibitem{KiM} Y.-H.~Kiem, H.-B.~Moon, \emph{Moduli spaces of weighted pointed stable
rational curves via GIT}, Osaka J.\ Math.\ 48 (2011), 1115--1140.

\bibitem{Kir} F.~C.~Kirwan, \emph{Partial desingularisations of quotients of
nonsingular varieties and their Betti numbers}, Ann.\ of Math.\ (2) 122 (1985),
41--85.

\bibitem{Kly74} A.~A.~Klyachko, \emph{Lie elements in the tensor algebra}, Sibirsk.\ Mat.\
Zh.\ 15 (1974), 1296--1304; English transl., Siberian Math.\ J.\ 15 (1974), 914--920.

\bibitem{Kly} A.~A.~Klyachko, \emph{Spatial polygons and stable configurations of points in
the projective line}, in: Algebraic Geometry and its Applications (Yaroslavl', 1992),
Aspects Math.\ E25, Vieweg, Braunschweig, 1994, 67--84.

\bibitem{Knu} F.~F.~Knudsen, \emph{The projectivity of the moduli space of stable
curves. II. The stacks $M_{g,n}$}, Math.\ Scand.\ 52 (1983), 161--199.

\bibitem{Ko} M.~Kontsevich, \emph{Operads and motives in deformation
quantization}, Lett.\ Math.\ Phys.\ 48 (1999), 35--72.

\bibitem{Kuiper} N.~H.~Kuiper, \emph{The quotient space of $\CP(2)$ by complex
conjugation is the $4$-sphere}, Math.\ Ann.\ 208 (1974), 175--177.

\bibitem{LV} P.~Lambrechts, I.~Voli\'c, \emph{Formality of the little $N$-disks
operad}, Mem.\ Amer.\ Math.\ Soc.\ 230 (2014), no.~1079.

\bibitem{LoV} J.-L.~Loday, B.~Vallette, \emph{Algebraic Operads}, Grundlehren Math.\ Wiss.\
346, Springer, Heidelberg, 2012.

\bibitem{Mac} I.~G.~Macdonald, \emph{Symmetric Functions and Hall Polynomials}, 2nd ed.,
Oxford Math.\ Monogr., Oxford Univ.\ Press, 1995.

\bibitem{Massey} W.~S.~Massey, \emph{The quotient space of the complex
projective plane under conjugation is a $4$-sphere}, Geom.\ Dedicata 2 (1973),
371--374.

\bibitem{Mil} T.~J.~Miller, \emph{On the formality of $(k-1)$-connected compact manifolds of
dimension less than or equal to $4k-2$}, Illinois J.\ Math.\ 23 (1979), 253--258.

\bibitem{MS} J.~W.~Milnor, J.~D.~Stasheff, \emph{Characteristic Classes}, Ann.\ of Math.\
Stud.\ 76, Princeton Univ.\ Press, Princeton, NJ, 1974.

\bibitem{OV} A.~Oancea, D.~Vaintrob, \emph{The Deligne--Mumford operad as a trivialization of
the circle action}, Algebr.\ Geom.\ Topol.\ 26 (2026), 1229--1291.

\bibitem{OS} P.~Orlik, L.~Solomon, \emph{Combinatorics and topology of
complements of hyperplanes}, Invent.\ Math.\ 56 (1980), 167--189.

\bibitem{Pet} D.~Petersen, \emph{A spectral sequence for stratified spaces and configuration
spaces of points}, Geom.\ Topol.\ 21 (2017), 2527--2555.

\bibitem{Qui} D.~Quillen, \emph{Homotopy properties of the poset of nontrivial
$p$-subgroups of a group}, Adv.\ Math.\ 28 (1978), 101--128.

\bibitem{Rains} E.~M.~Rains, \emph{The homology of real subspace arrangements}, J.\ Topol.\ 3
(2010), 786--818.

\bibitem{RW} A.~Robinson, S.~Whitehouse, \emph{The tree representation of
$\Sigma_{n+1}$}, J.\ Pure Appl.\ Algebra 111 (1996), 245--253.

\bibitem{Scho} I.~J.~Schoenberg, \emph{Linkages and distance geometry. I. Linkages},
Indag.\ Math.\ 31 (1969), 43--52.

\bibitem{Schu} D.~Sch\"utz, \emph{Homology of moduli spaces of linkages in
high-dimensional Euclidean space}, Algebr.\ Geom.\ Topol.\ 13 (2013), 1183--1224.

\bibitem{Sin} D.~P.~Sinha, \emph{Manifold-theoretic compactifications of
configuration spaces}, Selecta Math.\ (N.S.) 10 (2004), 391--428.

\bibitem{Sma} S.~Smale, \emph{A Vietoris mapping theorem for homotopy}, Proc.\
Amer.\ Math.\ Soc.\ 8 (1957), 604--610.

\bibitem{Spa} E.~H.~Spanier, \emph{Algebraic Topology}, McGraw-Hill, New York,
1966.

\bibitem{SpSt} D.~Speyer, B.~Sturmfels, \emph{The tropical Grassmannian}, Adv.\
Geom.\ 4 (2004), 389--411.

\bibitem{Sta82} R.~P.~Stanley, \emph{Some aspects of groups acting on finite posets}, J.\
Combin.\ Theory Ser.\ A 32 (1982), 132--161.

\bibitem{Sta} R.~P.~Stanley, \emph{Enumerative Combinatorics, Vol.~2},
Cambridge Stud.\ Adv.\ Math.\ 62, Cambridge Univ.\ Press, Cambridge, 1999.

\bibitem{Sullivan} D.~Sullivan, \emph{Infinitesimal computations in topology},
Inst.\ Hautes \'Etudes Sci.\ Publ.\ Math.\ 47 (1977), 269--331.

\bibitem{Su} S.~Sundaram, \emph{On the topology of two partition posets with
forbidden block sizes}, J.\ Pure Appl.\ Algebra 155 (2001), 271--304.

\bibitem{Tos} P.~Tosteson, \emph{Stability in the homology of Deligne--Mumford
compactifications}, Compos.\ Math.\ 157 (2021), 2635--2656.

\bibitem{Vas} V.~A.~Vassiliev, \emph{Complements of discriminants of smooth
maps: topology and applications}, Transl.\ Math.\ Monographs 98, AMS, 1992.

\bibitem{Vog} K.~Vogtmann, \emph{Local structure of some $\mathrm{Out}(F_n)$-complexes},
Proc.\ Edinburgh Math.\ Soc.\ 33 (1990), 367--379.

\bibitem{Wa} M.~L.~Wachs, \emph{Poset topology: tools and applications}, in:
Geometric Combinatorics, IAS/Park City Math.\ Ser.\ 13, AMS, 2007, 497--615.

\bibitem{Wes} C.~Westerland, \emph{Operads of moduli spaces of points in $\C^d$}, Proc.\ Amer.\
Math.\ Soc.\ 141 (2013), 3029--3035.

\bibitem{Whi} S.~Whitehouse, \emph{The Eulerian representations of $\Sigma_n$ as restrictions
of representations of $\Sigma_{n+1}$}, J.\ Pure Appl.\ Algebra 115 (1997), 309--320.

\end{thebibliography}
\end{document}